\documentclass[10pt, reqno]{amsart}
\usepackage{amssymb, latexsym}
\usepackage{amsmath}
\usepackage{amsthm}
\usepackage{graphicx}
\usepackage{hyperref}
\usepackage{titletoc}
\usepackage{color, xcolor}
\usepackage{amsthm, amsmath, amssymb}
\usepackage{amsthm, amsmath, amssymb}
\usepackage{mathrsfs}
\usepackage{bigints}
\usepackage{comment}

\hypersetup{
    colorlinks=true,
    linkcolor=blue,
    citecolor=black,
    urlcolor=blue
}

\usepackage{mathrsfs}

\numberwithin{equation}{section}
\newtheorem{theorem}{Theorem}[section]
\newtheorem{proposition}[theorem]{Proposition}
\newtheorem{lemma}[theorem]{Lemma}

\usepackage{multirow}
\usepackage[font=bf, aboveskip=15pt]{caption}
\usepackage[toc, page]{appendix}

\theoremstyle{definition}

\newcommand{\R} {\mathbb R}

\newcommand{\cuad}{{\sqcap\kern-.68em\sqcup}}

\newcommand{\e}{\epsilon}

\newcommand{\be}{\begin{equation}}
\newcommand{\ee}{\end{equation}}

\newtheorem{remark}[theorem]{Remark}

\def\R{{\mathfrak R}}

\def\begeq{\begin{equation}}
\def\endeq{\end{equation}}
\def\p{\partial}

\def\lf{\left}
\def\ri{\right}

\def\R{\Bbb R}

\allowdisplaybreaks

\begin{document}

\title
[Gross-Pitaevskii system]
{Solutions with one dimensional concentration for a  Gross-Pitaevskii  system   in $\R^N, N=2,3$}

\author{Lipeng Duan}
\address{Lipeng Duan,
\newline\indent School of Mathematics and Information Science, Guangzhou University,
\newline\indent Guangzhou 510006, P. R. China.
}
\email{lpduan777@sina.com}

\author{Qidong Guo}
\address{Qidong Guo,
\newline\indent  School of Mathematical Science, Anhui University,
\newline\indent Hefei 230601, P.R. CHINA
}
\email{qdguo@ahu.edu.cn}

\begin{abstract}
	We construct positive solutions concentrating along a common closed curve for the singularly perturbed cubic Schr\"odinger system
	\[
	\begin{cases}
		-\epsilon^2\Delta u_1 + P({\bf y})u_1
		= \mu_1u_1^3 + \beta u_2^2u_1 ,     \\
		-\epsilon^2\Delta u_2+P({\bf y})u_2
		=\mu_2u_2^3+\beta u_1^2u_2,
	\end{cases}
	\qquad {\bf y} \in \mathbb R^N , \quad N=2,3,
	\]
	where \(P\) is a smooth uniformly positive potential and \(\mu_1,\mu_2>0\).
	We consider the weakly attractive regime \(0<\beta<\min\{\mu_1,\mu_2\}\) and the strongly attractive regime \(\beta>\max\{\mu_1,\mu_2\}\).
	The concentration curve is stationary and nondegenerate for the weighted length \(\int_\Gamma P^{(5-N)/2}\,ds\).
	For sufficiently small \(\epsilon\) satisfying suitable spectral gap conditions, the two components have proportional leading profiles and decay exponentially away from the curve.
		
	The analysis combines the geometry of the normal bundle along the curve
	with the spectral properties of the linearization at the synchronized
	profile, which depend on the coupling parameter $\beta$.
	In three dimensions, torsion enters through the normal connection and couples the two normal displacement functions.
	The linearization splits into two scalar branches and has Morse index two for weak attraction and one for strong attraction, producing two or one families of  resonances, respectively.
	These geometric and spectral effects are treated through an inner--outer reduction in the full vector space, without imposing proportionality on the correction terms.

\vspace{4mm}

\vspace{2mm}
\vspace{2mm}

\end{abstract}


\date{\today}


\maketitle

\tableofcontents

\section{Introduction} \label{Section1}

We study the singularly perturbed nonlinear Schr\"odinger system
\begin{align}\label{ellptic system-epsilon}
	\begin{cases}
		-\epsilon^2\Delta u_1+P_1({\bf y})u_1 =\mu_1u_1^3+\beta u_2^2u_1,\\[2mm]
		-\epsilon^2\Delta u_2+P_2({\bf y})u_2 =\mu_2u_2^3+\beta u_1^2u_2,
	\end{cases}
	\qquad {\bf y}\in\mathbb R^N,\, N=2,3,
\end{align}
where \(\epsilon>0\) is small,  \(P_i({\bf y}) \ge C>0\)   are  smooth  potentials, \(\mu_i > 0, i=1,2\), and \(\beta \in \mathbb{R}\) is a coupling constant.
Gross--Pitaevskii equations provide a mean-field description of dilute Bose gases \cite{Gross,Pitaevskii,Lieb2,Bloch}, and coupled versions describe interacting condensate components \cite{Pethick-Smith,Bao}.
The system above describes stationary two-component states.
We focus on the physically relevant cases \(N=2\) and $3$ which describe effectively planar and spatial condensates, respectively \cite{Bao}.
The coefficients \(\mu_i\) give the strength of the focusing self-interactions.  Positive and negative \(\beta\) describe attractive and repulsive interspecies interactions, respectively.

Variational methods have been used to study existence and multiplicity results
for coupled nonlinear Schr\"odinger systems. Lin and Wei
\cite{LinWei2005} studied ground states by minimizing the energy
on a Nehari manifold. Chen and Zou \cite{ChenZou2013} identified
a sharp coupling threshold for the existence of positive least
energy solutions in the parameter regimes they considered.
Liu and Wang \cite{LiuWang2008} used invariant sets of gradient
flows and minimax arguments to obtain multiple bound states.
Readers can refer to \cite{LiuWang2010,Mandel2015,LiuLiuWang2015} for further variational results on coupled systems.

Lyapunov--Schmidt reduction gives more precise information about where
the components concentrate.
For radial potentials, Peng and Wang \cite{PengWang2013} constructed infinitely many positive multibump vector solutions with either synchronized or segregated peaks, depending on the coupling regime.
In the synchronized case, the two components concentrate at the same points and their leading profiles near each point are constant multiples of the same scalar profile. We use \emph{synchronized solutions} in this sense.
In the segregated case, the two components concentrate at different points.
He and Wang \cite{HeWang2016} constructed nodal vector solutions with clustered peaks,
while Peng, Wang and Wang \cite{PengWangWang2019} showed that, in a system with three components, two components can share their peaks while the third concentrates elsewhere.
Related results include spike solutions for linearly coupled systems \cite{LongWang2015} and for systems with magnetic fields \cite{LiuPeng2017}, as well as infinitely many positive segregated solutions for potentials without radial symmetry \cite{WangYangZheng2019}.
These works concern concentration at points.
It is natural to ask whether there exists a synchronized solution whose two components concentrate on the same set of positive dimension.

\medskip
\noindent{\bfseries The scalar equation and concentration on submanifolds.}

When \(\beta=0\), rescaling each component by \(\sqrt{\mu_i}\) reduces its equation to the scalar cubic Schr\"odinger equation.
Classical perturbative and variational constructions yield point-concentrating semiclassical states near suitable critical points or critical levels of the potential \cite{Rabinowitz1992,Wang1993,FloerWein1986,Ambrosetti,AmbMalSecc2001,delPFelmer1996,delPFelmer1997,Oh1990,LinNiTak1988}.

For high-dimensional concentration, Ambrosetti, Malchiodi and Ni \cite{AMNconjecture1,AMNconjecture2} studied the scalar equation
\[
-\epsilon^2\Delta v+P(|{\bf y}|)v=v^p,\qquad p>1,
\]
and obtained positive radial solutions concentrating on spheres.
The concentration radius is determined by the critical points of the reduced energy
\(M(r)=r^{N-1}P(r)^{(p+1)/(p-1)-1/2}\).
The factor \(r^{N-1}\) accounts for the surface area of the sphere,
while the power of \(P(r)\) arises from the energy of the rescaled
one-dimensional normal profile.
Bartsch and Peng \cite{BP,BP1,BP2} developed related constructions for higher-dimensional concentration sets in symmetric settings.

For a smooth compact \(k\)-dimensional submanifold \(K\subset\mathbb R^N\) without boundary,
Ambrosetti, Malchiodi and Ni \cite[Section~8]{AMNconjecture1} proposed
the weighted-volume functional
\begin{equation}\label{criterion}
	K\longmapsto\int_K P^{\,\frac{p+1}{p-1}-\frac{N-k}{2}}
	\,d\operatorname{vol}_K.
\end{equation}
A more difficult question is to identify the geometric conditions for
nonradial concentration on such a submanifold. The formal necessary
condition derived there is
\begin{equation}\label{intro:AMN-necessary}
	\left(\frac{p+1}{p-1}-\frac{N-k}{2}\right)\nabla^\perp P
	=P\mathbf H\qquad\text{on }K,
\end{equation}
where \(\mathbf H\) is the trace of the second fundamental form of
\(K\), and \(\nabla^\perp P\) is the normal projection of \(\nabla P\).
This is the stationarity condition for \eqref{criterion}.
They conjectured that stationarity, together with suitable
nondegeneracy, permits the construction of concentrating solutions,
in general along a sequence \(\epsilon_j\to0\).

Del Pino, Kowalczyk and Wei \cite{delPKowWei1} proved the planar
closed-curve case without radial symmetry of the potential.
For a smooth uniformly positive \(P\) on \(\mathbb R^2\), they
constructed positive solutions concentrating along a stationary,
nondegenerate closed curve for
\(\int_\Gamma P^{(p+1)/(p-1)-1/2}\,ds\).
The solutions decay exponentially away from the curve and exist for
sufficiently small parameters satisfying a spectral gap condition.
Extensions to hypersurfaces and more general submanifolds appear in
\cite{WangWeiYang,MahmoudiSubiabreYao2015}. Complex-valued curve
concentration with oscillating phases and electromagnetic variants
were studied in \cite{machiodi,Wangzhao}. Boundary concentration and
clustering layers are treated in
\cite{Wei-xu-yang,SWei-Yang,WeiYang,DY10,LPY2007,GuoYang,Malchodi1}.

\medskip
\noindent{\bfseries The curve problem and our main result.}

The finite-dimensional constructions for systems and the scalar weighted-volume criterion \eqref{criterion} suggest a coupled analogue of the Ambrosetti--Malchiodi--Ni conjecture.
For the cubic system with common-potential $P$, the candidate functional is
\begin{equation}\label{intro:coupled-criterion}
	K\longmapsto\int_K P^{\sigma_k}\,d\operatorname{vol}_K,
	\qquad \sigma_k=2-\frac{N-k}{2}.
\end{equation}
The corresponding prediction is the existence of positive solutions
concentrating along stationary, normally nondegenerate \(K\),
generally along suitable sequences \(\epsilon_j\to0\).
In each normal space the leading profiles are proportional to
\(\alpha_i\sqrt{P(q)}\,W_{N-k}(\sqrt{P(q)}\,z/\epsilon)\),
where \(q\in K\), \(z\in N_qK\), and \(W_{N-k}\) is the positive
radial \(H^1(\mathbb R^{N-k})\) solution of \(-\Delta w+w=w^3\) in the \((N-k)\)-dimensional normal space.
To the best of our knowledge, concentration along a general closed curve for the coupled cubic Schr\"odinger system considered here has not been studied by a reduction that allows the two component corrections to vary independently.
We consider \(N=2,3\) and \(k=1\), and set \(\sigma=\sigma_1=(5-N)/2\).

We thus turn to concentration along the same closed curve for both components of \eqref{ellptic system-epsilon}.
Throughout the rest of this paper we impose the common-potential assumption
\begin{align}\label{H1}
	P_1({\bf y})=P_2({\bf y})=P({\bf y}).
	\tag{H1}
\end{align}
We consider the two attractive coupling regimes
\[
\beta\in
\bigl(0,\min\{\mu_1,\mu_2\}\bigr)
\cup
\bigl(\max\{\mu_1,\mu_2\},+\infty\bigr).
\tag{H2}
\label{H2}
\]
The normal space to a curve has dimension \(d=N-1\).
Freezing the potential on \(\Gamma\) and rescaling the normal variables gives the limit system
\begin{align}\label{limit-system}
	\begin{cases}
		-\Delta U_1+U_1=\mu_1U_1^3+\beta U_2^2U_1,\\[2mm]
		-\Delta U_2+U_2=\mu_2U_2^3+\beta U_1^2U_2,
	\end{cases}
	\qquad \text{in }\mathbb R^{d}.
\end{align}
Let \(W\) denote the positive radial \(H^1(\mathbb R^d)\) solution of the following equation; see \cite{weinstein1983} for existence
and \cite{Kwong1989} for uniqueness.
\begin{align}\label{sdgpositive}
	-\Delta W+W=W^3,\qquad \text{in }\mathbb R^{d}.
\end{align}
The synchronized profile \(U=(U_1,U_2) = (\alpha_1W, \alpha_2W)\) satisfies \eqref{limit-system} if
\(\mu_1\alpha_1^2 + \beta\alpha_2^2
= \beta\alpha_1^2 + \mu_2\alpha_2^2
= 1\).
In particular, the formulas
\[
\alpha_1=\sqrt{\frac{\mu_2-\beta}{\mu_1\mu_2-\beta^2}},
\qquad
\alpha_2=\sqrt{\frac{\mu_1-\beta}{\mu_1\mu_2-\beta^2}}
\]
give positive coefficients for
\(-\sqrt{\mu_1\mu_2} < \beta < \min\{\mu_1,\mu_2\}\)
or
\(\beta > \max\{\mu_1,\mu_2\}\).

Under \eqref{H1}, any positive solution \(v_\epsilon\) of
\[
-\epsilon^2\Delta v_\epsilon+Pv_\epsilon=v_\epsilon^3
\]
gives the exact synchronized pair
\((\alpha_1v_\epsilon,\alpha_2v_\epsilon)\).
Thus the existence prediction for exactly proportional components
is inherited from the scalar problem.
The analysis below treats corrections in the full two-component
space, allowing their relative amplitudes to vary.
This requires more spectral information than the scalar construction.
Nondegeneracy excludes additional zero modes, while the Morse index
counts the negative modes.
Oscillations along the curve can produce resonance in these negative modes, a phenomenon also encountered in layer constructions \cite{delPKowWei0,delPKowWeiYang}.
In \eqref{H2}, the normal linearization has only the
translation kernel, but has two negative modes for weak attraction
and one for strong attraction; see Appendix~\ref{Appendix}.

Let \(\Gamma\subset \mathbb{R}^N\) be a smooth simple closed curve with arclength parametrization \(\gamma(\theta)\), \(0\leq\theta<\ell=|\Gamma|\).
Write \(\kappa\) for the curvature and, in dimension three, \(\tau\) for the torsion. With \(\nu\) and \(\bar\nu\) denoting the principal normal and binormal, respectively, the Fermi coordinates are
\begin{align}\label{fermi}
	{\bf y} = \gamma(\theta) + t_1\nu(\theta) + t_2\bar\nu(\theta),
	\qquad |t_1|,|t_2| < \delta_0,  \quad 0 \leq \theta < \ell.
\end{align}
Here \(\delta_0 > 0\) is sufficiently small.

For a normal field \(g\), the normal connection is the normal
projection of its derivative along \(\Gamma\):
\[
D_\theta^\perp g=g'-\langle g',T\rangle T,\qquad T=\gamma'.
\]
In the Frenet frame, \(g=g_1\nu+g_2\bar\nu\) therefore satisfies
\[
D_\theta^\perp g
=(g_1'-\tau g_2)\nu+(g_2'+\tau g_1)\bar\nu.
\]
So, torsion measures the rotation of the Frenet frame within the normal plane along \(\Gamma\).
When torsion is nonzero, these terms can couple the two normal displacements.
This is the geometric difference from the planar scalar construction of \cite{delPKowWei1}.
Although torsion is absent from the stationarity condition \eqref{stationary}, it enters the second variation and the Jacobi operator in \textbf{(B1)}
and appears in the reduced equations \eqref{s63-reduced-f1}--\eqref{s63-reduced-f2}.

The weighted length of $\Gamma_{(g_1,g_2)}$ is given by the functional of $(g_1,g_2)$
\begin{equation}
	J(g_1,g_2)
	=\int_0^\ell P^\sigma(g_1,g_2,\theta)
	\left[(1-\kappa g_1)^2+
	(g_1'-\tau g_2)^2+(g_2'+\tau g_1)^2\right]^{1/2}
	\,d\theta ,
\end{equation}
where \(P\) and \(\sigma=(5-N)/2\) are as above.
The \emph{stationary assumption} for the curve $\Gamma$ means that the first variation of the functional $J(g_1,g_2)$ at $g_i=0$, $i=1,2$, is equal to $0$.
Therefore
\begin{align}\label{stationary}
	(P^\sigma)_{t_1}(0,0,\theta)-\kappa P^\sigma(0,0,\theta)=0,
	\qquad
	(P^\sigma)_{t_2}(0,0,\theta)=0.
\end{align}
Based on \eqref{stationary}, we deduce the second variation of $J(g_1,g_2)$  is
\[
\begin{aligned}
	J''(0)[h,h]
	=\int_0^\ell\Big\{
	P^\sigma\big[(h_1'-\tau h_2)^2+(h_2'+\tau h_1)^2\big]
	+\big[(P^\sigma)_{t_1t_1}-2\kappa^2P^\sigma\big]h_1^2
	+2(P^\sigma)_{t_1t_2}h_1h_2
	+(P^\sigma)_{t_2t_2}h_2^2\Big\}\,d\theta .
\end{aligned}
\]
Therefore the \emph{non-degeneracy assumption} can be written as follows:

\medskip
\noindent\textbf{(B1).}
\textit{The periodic Jacobi problem associated with the second variation has only the zero solution. Precisely, the system}
\begin{equation}\label{Jacobi}
	\begin{cases}
		(h_1'-\tau h_2)'
		+\sigma\frac{P_\theta}{P}(h_1'-\tau h_2)
		-\tau(h_2'+\tau h_1)
		-\left[\sigma\frac{P_{t_1t_1}}{P}
		-(\sigma^{-1}+1)\kappa^2\right]h_1
		-\sigma\frac{P_{t_1t_2}}{P}h_2=0,\\[2mm]
		(h_2'+\tau h_1)'
		+\sigma\frac{P_\theta}{P}(h_2'+\tau h_1)
		+\tau(h_1'-\tau h_2)
		-\sigma\frac{P_{t_1t_2}}{P}h_1
		-\sigma\frac{P_{t_2t_2}}{P}h_2=0,\\[2mm]
		h_j(0)=h_j(\ell),\qquad h_j'(0)=h_j'(\ell),\qquad j=1,2.
	\end{cases}
\end{equation}
\textit{admits only the trivial solution}
\[
h_1\equiv0,\qquad h_2\equiv0.
\]
\textit{In particular, for \(N=2\),  a normal variation of $\Gamma$ has only one
component, $h\nu$. Thus the planar counterpart of the
two-component nondegeneracy condition \textbf{(B1)} is that
the following scalar periodic problem, with $\sigma=3/2$,}
\begin{equation}\label{Jacobi-planar}
	\begin{cases}
		h''+\dfrac32\dfrac{P_\theta}{P}h'
		-\left[\dfrac32\dfrac{P_{t_1t_1}}{P}
		-\dfrac53\kappa^2\right]h=0,\\[2mm]
		h(0)=h(\ell),\qquad h'(0)=h'(\ell)
	\end{cases}
\end{equation}
\textit{has only the zero solution.}
\medskip


The negative eigenvalues of the normal linearization create a different solvability issue.
Let \(Z(x)\) be a corresponding negative-mode.
For a correction of the form \(e(\theta)Z(x)\),
the model operator in \eqref{linearphi1} of Section~\ref{Section5.2} shows that the leading linear part of the equation for the amplitude \(e\) is
\[
\epsilon^2\varpi(\theta)^{-2}e''(\theta)+\lambda e(\theta),
\qquad
\varpi(\theta)=\sqrt{P(\gamma(\theta))}.
\]
So, the amplitude $e(\theta)$ can resonate with periodic oscillations along \(\Gamma\).
The condition below excludes these resonances for each branch present in \eqref{H2}.
We use the weighted period
\[
\varpi(\theta)=\sqrt{P(\gamma(\theta))},\qquad
\hat\ell=\int_0^\ell\varpi(\theta)\,d\theta,
\]
consistent with \eqref{ell}.
The positive numbers \(\lambda_0\) and \(\hat\lambda_0\) represent the negative normal eigenvalues with the sign convention explained in Appendix~A.


\medskip
\noindent\textbf{(B2).}
\textit{For a fixed sufficiently small \(c_1>0\), assume that}
\begin{align}\label{gap condition1}
	|j^2\epsilon^2-\lambda_*|\ge c_1\epsilon
	\qquad\text{for all } j\in\mathbb N.
\end{align}
\textit{In the weakly attractive regime, also assume
	\(|j^2\epsilon^2-\tilde\lambda_*|\ge c_2\epsilon\) for all
	\(j\in\mathbb N\), with a fixed sufficiently small \(c_2>0\).
	Here}
\begin{align}\label{lambda*}
	\lambda_*=\frac{\lambda_0\hat\ell^2}{4\pi^2},
	\qquad
	\tilde\lambda_*=\frac{\hat\lambda_0\hat\ell^2}{4\pi^2}.
\end{align}
The eigenvalues \(\lambda_0\) and \(\hat\lambda_0\) correspond to the sign convention in \eqref{eigenvalue} and \eqref{reduced new problem-1}, respectively.
\medskip

We can now state the main result.

\begin{theorem}
	\label{theorem 1.1}
Assume that conditions \eqref{H1} and \eqref{H2} hold and that the smooth simple
closed curve \(\Gamma\) and the potential \(P\) satisfy the stationarity condition \eqref{stationary} and the nondegeneracy condition \textbf{(B1)}.
Then, for every sufficiently small \(\epsilon>0\) satisfying \textbf{(B2)}, problem \eqref{ellptic system-epsilon} has a positive solution \((u_{1\epsilon},u_{2\epsilon})\) with the following properties.

	\smallskip
	\noindent $\clubsuit$
	For ${\bf y}$ given by \eqref{fermi} in the neighbourhood of $\Gamma$, $(u_{1\epsilon}, u_{2\epsilon})$  has  the local profile
	\begin{equation}
		\label{taketheform}
		u_{i\epsilon}({\bf y})\,=\,
		\begin{cases}
			\alpha_i P^{\frac 12}(0, 0, \theta)\, W\Bigg( P^{\frac 12}(0, 0, \theta)\, \frac{(t_1, t_2)} \epsilon\Bigg)\big(1+o(1)\big),   \, \, N=3,  \\[4mm]
			\alpha_i P^{\frac 12}(0,  \theta)\, W\Bigg( P^{\frac 12}(0,  \theta)\, \frac{t_1} \epsilon\Bigg)\big(1+o(1)\big),  \, \, N=2,
		\end{cases}
	\end{equation}
	with $i =1, 2$ and  where $W$ is the positive solution of \eqref{sdgpositive}.

	\smallskip
	\noindent$\clubsuit$
	The solution $(u_{1\epsilon}, u_{2\epsilon})$ satisfies globally
	$$u_{i\epsilon}({\bf y})\,\leq\, C\exp \Big(-\frac{c_0}{\epsilon} {\mathrm{dist}} ({\bf y}, \Gamma)\Big),$$
	where $c_0$ and $C$ are two positive constants independent of $\epsilon$.
\end{theorem}

\medskip
\noindent{\bfseries Remark on the full linearization.}

	The nondegeneracy statement and negative-mode count are given in
	Lemmas~\ref{lem:transverse-nondegeneracy} and \ref{lemma on eigenvalue}
	of Appendix~A.
	The normal linearization at \(U\) is defined by	\(\mathbb{L}\), see \eqref{L}.
	A orthogonal change of the component variables splits it into
	\[
	L_3=-\Delta+1-3W^2,\qquad
	L_\chi=-\Delta+1-\chi W^2,
	\qquad \chi=3-2\beta(\alpha_1^2+\alpha_2^2).
	\]
	The first branch acts in the  direction \((\alpha_1,\alpha_2)\), and the second in the perpendicular direction \((-\alpha_2,\alpha_1)\).
	For weak attraction, \(1<\chi<3\) and the second branch contributes
	one additional negative eigenvalue; for strong attraction,
	\(\chi<1\) and that branch is positive. In both regimes the kernel is
	\(\operatorname{span}\{\partial_{x_j}U:1\le j\le N-1\}\), while
	the real Morse index is respectively two or one.
	The distinction between nondegeneracy and the Morse index is also
	relevant in the vortex analysis of \cite{delPinoLiuMussoWeiYangGL}.
	The second spectral gap in \textbf{(B2)} is a condition of the
	full-vector reduction used here; it is not required merely to obtain
	an exactly proportional pair from a scalar solution.

\medskip
\noindent{\bfseries Outline of the construction.}

We adapt the inner--outer construction of \cite{delPKowWei1}. Here we provide only the proof of Theorem \ref{theorem 1.1} in the case $N=3.$ Since the case $N=2$ is simpler, its proof is omitted.
The normal displacement enters through the covariant combinations
\(q_1=f_1'-\tau f_2\) and \(q_2=f_2'+\tau f_1\), which retain the rotation of the normal frame.
In the local approximation,
the stationarity condition and the radial Pohozaev identities ensure that the right-hand side of the first correction equation is orthogonal to the translation modes; see \eqref{projection-T1-step1}.
The negative modes are included in the approximation with amplitudes along the curve, so that the terms responsible for resonance remain explicit in the residual.

We next solve the coupled projected problem without requiring the two correction components to be proportional.
For each fixed point in the curve, we impose orthogonality to the normal translation modes and to the eigenspaces corresponding to the negative eigenvalues of the normal linearized operator.
Following the approach of \cite{delPKowWei1}, we work in a sufficiently thin tubular neighborhood of $\Gamma$ and treat the curvature terms and, for $N=3$, the torsion terms as perturbations of the leading operator.
The terms involving $f_k''$ require a separate estimate: the $H^2$ bound on $f_k$ gives only $L^2$ control of $f_k''$ along $\Gamma$.
We therefore use mixed Sobolev estimates in the normal and tangential variables to control the products of these coefficients with derivatives of the correction.
This yields the uniform $H^2$ estimate \eqref{pro estimate H2-l2-mathcal} for
the projected linear problem, which we then use to solve the nonlinear inner problem.

Last, we solve the reduced problem.
Projection onto translation modes then produces the Jacobi system,
whereas projection onto negative modes produces the amplitude equations.
Condition \textbf{(B1)} gives the geometric inverse estimate \eqref{estimatefor f1f2};
\textbf{(B2)} keeps the amplitude equations away from resonance and gives the \(C/\epsilon\) amplitude inverse estimate in Proposition~\ref{linear theory for e}.
Section~\ref{Section8} combines the small Lipschitz terms with the
compact remainder to solve the reduced periodic system.

\medskip
\noindent{\bfseries Further questions.}

A further open question is how to extend the full-system reduction for \eqref{ellptic system-epsilon} from the two attractive regimes in \eqref{H2} to the repulsive regime \(-\sqrt{\mu_1\mu_2}<\beta<0\), taking into account the additional negative modes and the possible enlargement of the kernel at exceptional coupling parameters.

Prescribed-mass problems also provide a related direction.
Variational existence and multiplicity results for normalized Schr\"odinger equations and systems are available in \cite{bartsch2013,bartsch2018,bartsch2016,bartsch2017,bartsch2019}.
For properties of normalized Gross--Pitaevskii ground states, we see
\cite{Guo JMPA,Guo-luo-peng,KG} for example.
Normalized solutions for exponents approaching the mass-critical value from either side were studied in \cite{Guoqidong1}.
Point concentration has also been studied for normalized Gross--Pitaevskii equations and Schr\"odinger--Newton systems \cite{GS,Guo,Guo1,Luo,Guoqing-chunhua}.
For systems with a prescribed total mass, Huang, Pistoia, Troestler and Wang \cite{HuangPistoiaTroestlerWang} constructed solutions whose components concentrate at a common nondegenerate critical point of a suitable linear combination of the trapping potentials, extending the scalar approach of Pellacci, Pistoia, Vaira and Verzini \cite{Pistoia}.
For normalized scalar Gross--Pitaevskii equations, Guo, Tian and Zhou \cite{Zhouyang} obtained curve-like concentration under radial symmetry.
More recently, Duan, Wei and Yang \cite{DWY} constructed normalized solutions concentrating along closed curves for general trapping potentials, subject to additional geometric and technical assumptions.
Their concentration curves depend on the parameter and have lengths that are not uniformly bounded, in contrast to the fixed curve considered here.
These results suggest a normalized analogue of Theorem~\ref{theorem 1.1}.
Let $V$ be a common trapping potential and let $\rho>0$ be
the prescribed total mass. Consider the system
\[
\begin{cases}
	-\Delta v_1+V(y)v_1
	=\lambda v_1+\mu_1v_1^3+\beta v_1v_2^2,
	& y\in\mathbb R^N,\\[1mm]
	-\Delta v_2+V(y)v_2
	=\lambda v_2+\mu_2v_2^3+\beta v_1^2v_2,
	& y\in\mathbb R^N,\\[1mm]
	\displaystyle\int_{\mathbb R^N}(v_1^2+v_2^2)\,dy=\rho,
\end{cases}
\]
where $\lambda$ is the Lagrange multiplier associated with
the total-mass constraint.

For $\beta$ satisfying \textbf{(H2)}, a natural question is
whether there is a limiting regime of the prescribed mass $\rho$
in which this system admits positive solutions whose two
components concentrate along the same closed curve $\Gamma_\rho$.
The formal reduction suggests that, if $\lambda_\rho$ denotes
the corresponding Lagrange multiplier and $V-\lambda_\rho>0$
near $\Gamma_\rho$, the relevant curves should be stationary
for the weighted length
\[
\Gamma\longmapsto
\int_\Gamma (V-\lambda_\rho)^{(5-N)/2}\,ds.
\]
The problem is to identify the mass regime in which concentration
occurs and to determine how the mass constraint selects the
multiplier and the concentration curve.

\medskip

The paper is organized as follows. Section~\ref{Section3} derives the equations in local coordinates, and the next section constructs the approximate solution.
Section~\ref{Section5} carries out the gluing and solves the projected problem. Section~\ref{Section6} computes the reduced equations, and Section~\ref{Section8} solves the resulting periodic system.
The normal spectral analysis is given in the appendix.

\medskip

 \medskip
\section{Some preliminaries and preparing works} \label{Section3}
The substitution
\begin{equation}\label{definitionofy}
 u_i ({\bf y}) \,=\, \tilde v_i(y)\quad\mbox{with}\quad {\bf y} = \epsilon y,  i=1,2
\end{equation}
in problem \eqref{ellptic system-epsilon} will imply that
\begin{align}  \label{ellptic system-1}
\begin{cases}
- \Delta \tilde v_1 + P(\e y)\tilde v_1 = \mu_1 \tilde v_1^3 + \beta \tilde v_2^2 \tilde v_1,  \\[3mm]
-\Delta \tilde v_2 + P(\e y)\tilde v_2 = \mu_2 \tilde v_2^3 + \beta \tilde v_1^2 \tilde v_2,
\end{cases}
~~  y\in \mathbb{R}^N, N=2,3,
\end{align}
Next, we express equation \eqref{ellptic system-1}  in Fermi coordinates.
Let \( (s_1, s_2, z) = \epsilon^{-1}(t_1,  t_2, \theta) \) be natural stretched coordinates associated to the curve \( \Gamma_\epsilon = \epsilon^{-1}\Gamma \), now defined for
\begin{align} \label{s12z}
 z \in [0, \epsilon^{-1}\ell), \quad s_1\in (-\epsilon^{-1}\delta_0, \epsilon^{-1}\delta_0), \quad s_2\in (-\epsilon^{-1}\delta_0, \epsilon^{-1}\delta_0).
\end{align}

\medskip
\subsection{ The local forms of the equations in Fermi coordinates $(s_1, s_2, z)$}\label{Section3.1}\
 We mainly consider $N = 3$; the case $N = 2$  can be easily adapted.
The following coordinate derivatives use the Frenet formulas \cite[Chapter~1]{docarmo}.
We have
\begin{align}
\frac{\p y} {\p s_1} =  \nu(\theta),   \quad   \frac{\p y} {\p s_2}  = \bar \nu(\theta),
\end{align}
\begin{align}
   \frac{\p y} {\p  z}  = \gamma'(\theta) + \epsilon s_1 \nu'(\theta) + \epsilon s_2\bar \nu'(\theta)
 = (1-\epsilon s_1\kappa)\gamma' - \epsilon \tau s_2  \nu + \epsilon \tau s_1  \bar{\nu} .
\end{align}
Here and below, unless otherwise stated, $\kappa$, $\tau$ and their derivatives are evaluated at $\theta=\varepsilon z$.
In the Fermi coordinates $(s_1, s_2,  z)$ given in \eqref{s12z}, the   metric matrix  of ${\mathbb R}^3$ can be locally written as
 \[
g= \begin{pmatrix}
g_{11} & g_{12} & g_{13} \\
g_{21} & g_{22} & g_{23} \\
g_{31} & g_{32} & g_{33}
\end{pmatrix}, \text{with}~g_{ij} = g_{ji}.
\]
	Using the above expressions of $y_{s_1}$, $y_{s_2}$ and $y_z$, we obtain
	\begin{align*}
		& g_{11}=1,\qquad g_{12}=0,\qquad g_{22}=1,\\
		& g_{13}= \langle \nu,y_z\rangle=-\epsilon\tau s_2,\qquad
		g_{23}= \langle \bar\nu,y_z\rangle=\epsilon\tau s_1,\\
		& g_{33}= \langle y_z,y_z\rangle
		=(1-\epsilon s_1\kappa)^2+\epsilon^2\tau^2(s_1^2+s_2^2).
	\end{align*}
	Hence, putting
\begin{align} \label{mathfrak a s1s2z}
	\mathfrak a_\epsilon (s_1, s_2, z)=1-\epsilon s_1\kappa(\e z),
\end{align}
	we have
	\[
	g=\left(g_{ij}\right)_{1\le i, j\le 3} = \begin{pmatrix}
		1 &  0 & -\epsilon \tau s_2  \\
		0 & 1 & \epsilon \tau s_1 \\
		-\epsilon \tau s_2 &  \epsilon \tau s_1 &  \mathfrak a_\epsilon^2+\epsilon^2 \tau^2(s_1^2+s_2^2)
	\end{pmatrix},
	\]
	and
	\[
	g^{-1} =
	\begin{pmatrix}
		1+\dfrac{\epsilon^2\tau^2s_2^2}{\mathfrak a_\epsilon^2}
		&
		-\dfrac{\epsilon^2\tau^2s_1s_2}{\mathfrak a_\epsilon^2}
		&
		\dfrac{\epsilon\tau s_2}{\mathfrak a_\epsilon^2}
		\\[3mm]
		-\dfrac{\epsilon^2\tau^2s_1s_2}{\mathfrak a_\epsilon^2}
		&
		1+\dfrac{\epsilon^2\tau^2s_1^2}{\mathfrak a_\epsilon^2}
		&
		-\dfrac{\epsilon\tau s_1}{\mathfrak a_\epsilon^2}
		\\[3mm]
		\dfrac{\epsilon\tau s_2}{\mathfrak a_\epsilon^2}
		&
		-\dfrac{\epsilon\tau s_1}{\mathfrak a_\epsilon^2}
		&
		\dfrac{1}{\mathfrak a_\epsilon^2}
	\end{pmatrix}.
	\]
	Moreover,
	\[
	\det(g)=\mathfrak a_\epsilon^2=(1-\epsilon s_1\kappa)^2.
	\]

Then by Beltrami-Laplace operator, we have
	\begin{align}
		\Delta_g f
		&=\frac1{\mathfrak a_\epsilon}\Bigg[
		\frac{\p}{\p s_1}\left(
		\mathfrak a_\epsilon g^{11}f_{s_1}+\mathfrak a_\epsilon g^{12}f_{s_2}+\mathfrak a_\epsilon g^{13}f_z
		\right) \nonumber\\
		&\qquad\quad
		+\frac{\p}{\p s_2}\left(
		\mathfrak a_\epsilon g^{21}f_{s_1}+\mathfrak a_\epsilon g^{22}f_{s_2}+\mathfrak a_\epsilon g^{23}f_z
		\right) \nonumber\\
		&\qquad\quad
		+\frac{\p}{\p z}\left(
		\mathfrak a_\epsilon g^{31}f_{s_1}+\mathfrak a_\epsilon g^{32}f_{s_2}+\mathfrak a_\epsilon g^{33}f_z
		\right)
		\Bigg].
	\end{align}

Substituting the above expression of $g^{-1}$, we can write the Laplace--Beltrami operator as follows.
Then
\begin{align} \label{laplac in sz}
        \Delta_g f
        ={}&\frac1{\mathfrak a_\epsilon}\Bigg\{
        \frac{\partial}{\partial s_1}\bigg[
        \left(\mathfrak a_\epsilon+\frac{\epsilon^2\tau^2s_2^2}{\mathfrak a_\epsilon}\right)f_{s_1}
        -\frac{\epsilon^2\tau^2s_1s_2}{\mathfrak a_\epsilon}f_{s_2}
        +\frac{\epsilon\tau s_2}{\mathfrak a_\epsilon}f_z
        \bigg] \nonumber\\
        &\quad+
        \frac{\partial}{\partial s_2}\bigg[
        -\frac{\epsilon^2\tau^2s_1s_2}{\mathfrak a_\epsilon}f_{s_1}
        +\left(\mathfrak a_\epsilon+\frac{\epsilon^2\tau^2s_1^2}{\mathfrak a_\epsilon}\right)f_{s_2}
        -\frac{\epsilon\tau s_1}{\mathfrak a_\epsilon}f_z
        \bigg] \nonumber\\
        &\quad+
        \frac{\partial}{\partial z}\bigg[
        \frac{\epsilon\tau s_2}{\mathfrak a_\epsilon}f_{s_1}
        -\frac{\epsilon\tau s_1}{\mathfrak a_\epsilon}f_{s_2}
        +\frac1{\mathfrak a_\epsilon} f_z
        \bigg]
        \Bigg\}.
\end{align}
Using
\[
        (\mathfrak a_\epsilon)_{s_1}=-\epsilon\kappa,
        \qquad (\mathfrak a_\epsilon)_{s_2}=0,
        \qquad (\mathfrak a_\epsilon)_z=-\epsilon^2s_1\kappa',
        \qquad (\epsilon\tau)_z=\epsilon^2\tau',
\]
we expand each derivative in \eqref{laplac in sz} and obtain
\begin{align} \label{laplac in sz1}
        \Delta_g f
        ={}&\left(1+\frac{\epsilon^2\tau^2s_2^2}{\mathfrak a_\epsilon^2}\right)f_{s_1s_1}
        +\left(1+\frac{\epsilon^2\tau^2s_1^2}{\mathfrak a_\epsilon^2}\right)f_{s_2s_2}
        +\frac1{\mathfrak a_\epsilon^2}f_{zz} \nonumber\\
        &\quad-\frac{2\epsilon^2\tau^2s_1s_2}{\mathfrak a_\epsilon^2}f_{s_1s_2}
        +\frac{2\epsilon\tau s_2}{\mathfrak a_\epsilon^2}f_{s_1z}
        -\frac{2\epsilon\tau s_1}{\mathfrak a_\epsilon^2}f_{s_2z} \nonumber\\
        &\quad+\bigg[-\frac{\epsilon\kappa}{\mathfrak a_\epsilon}
        -\frac{\epsilon^2\tau^2s_1}{\mathfrak a_\epsilon^2}
        +\frac{\epsilon^2\tau's_2}{\mathfrak a_\epsilon^2}
        +\frac{\epsilon^3\kappa\tau^2s_2^2}{\mathfrak a_\epsilon^3}
        +\frac{\epsilon^3\tau\kappa's_1s_2}{\mathfrak a_\epsilon^3}
        \bigg]f_{s_1} \nonumber\\
        &\quad+\bigg[-\frac{\epsilon^2\tau^2s_2}{\mathfrak a_\epsilon^2}
        -\frac{\epsilon^2\tau's_1}{\mathfrak a_\epsilon^2}
        -\frac{\epsilon^3\kappa\tau^2s_1s_2}{\mathfrak a_\epsilon^3}
        -\frac{\epsilon^3\tau\kappa's_1^2}{\mathfrak a_\epsilon^3}
        \bigg]f_{s_2}  +\frac{\epsilon^2(\kappa\tau s_2+s_1\kappa')}{\mathfrak a_\epsilon^3}f_z .
\end{align}
By the expression of $\mathfrak a_\epsilon$ given in
\eqref{mathfrak a s1s2z}, it is equivalent to
\begin{align} \label{laplac in sz0}
        \Delta_g f
        ={}&f_{s_1s_1}+f_{s_2s_2}+f_{zz}
        -\left(\epsilon\kappa+\epsilon^2s_1\kappa^2\right)f_{s_1}
        +2\epsilon\tau\left(s_2f_{s_1z}-s_1f_{s_2z}\right) \nonumber\\
        &+\epsilon^2\tau^2
        \left(s_2^2f_{s_1s_1}+s_1^2f_{s_2s_2}
        -2s_1s_2f_{s_1s_2}-s_1f_{s_1}-s_2f_{s_2}\right) \nonumber\\
	        &+\epsilon^2\tau'
	        \left(s_2f_{s_1}-s_1f_{s_2}\right)
	        +\mathcal R_\epsilon(f) .
	\end{align}
		where
		\begin{align}\label{R-epsilon-explicit}
		\mathcal R_\epsilon(f)
		={}&
		\epsilon s_1a_0f_{zz}
		+\epsilon^2s_1a_1f_z+\epsilon^2s_2a_2f_z
		+\epsilon^2s_1s_2a_3f_{s_1z}
		+\epsilon^2s_1^2a_4f_{s_2z}
		\nonumber\\
		&+\epsilon^3s_1s_2^2a_5f_{s_1s_1}
		+\epsilon^3s_1^2s_2a_6f_{s_1s_2}
		+\epsilon^3s_1^3a_7f_{s_2s_2}
		\nonumber\\
		&+\epsilon^3
		\left(s_1^2a_8+s_1s_2a_9+s_2^2a_{10}\right)f_{s_1}
		+\epsilon^3
		\left(s_1^2a_{11}+s_1s_2a_{12}\right)f_{s_2}.
		\end{align}
		Here \(a_\ell=a_\ell(\epsilon s_1,\epsilon s_2,\epsilon z)\),
		\(\ell=0,\ldots,12\), are smooth functions.  The first term
		\(\epsilon s_1a_0f_{zz}\) represents
		\[
		\left(\frac1{(1-\epsilon s_1\kappa)^2}-1\right)f_{zz}.
		\]
		The displayed torsion terms in
		\eqref{laplac in sz0} which are not contained in \(\mathcal R_\epsilon\) will be
		kept separately in the operator \(\mathcal T_\epsilon\) below.

When $N=2$, we have the simpler expression
	\begin{align} \label{}
		\Delta_g f
		&=f_{ss}+f_{zz}
		-\frac{\epsilon\kappa}{1-\epsilon s\kappa}f_s
		+\left(\frac{1}{(1-\epsilon s\kappa)^2}-1\right)f_{zz}
		+\frac{\epsilon^2s\kappa'}{(1-\epsilon s\kappa)^3}f_z \nonumber\\
		&=f_{ss}+f_{zz}
		-\frac{\epsilon\kappa}{1-\epsilon s\kappa}f_s
		+\frac{2\epsilon s\kappa-\epsilon^2s^2\kappa^2}{(1-\epsilon s\kappa)^2}f_{zz}
		+\frac{\epsilon^2s\kappa'}{(1-\epsilon s\kappa)^3}f_z .
	\end{align}
In the neighborhood of $\tilde \Gamma_\epsilon$, by taking the Taylor expansion, we have
	\begin{align}  \label{expansion of P}
		P(\epsilon y)
		&= P(0,0,\theta)+\epsilon s_1P_{t_1}(0,0,\theta) \nonumber\\
		&\quad
		+\frac12\epsilon^2\left[
		s_1^2P_{t_1t_1}(0,0,\theta)
		+2s_1s_2P_{t_1t_2}(0,0,\theta)
		+s_2^2P_{t_2t_2}(0,0,\theta)
		\right] \nonumber\\
	&\quad
	+\epsilon^3\left[
	\rho_1s_1^3+\rho_2s_1^2s_2+\rho_3s_1s_2^2+\rho_4s_2^3
	\right].
\end{align}
	for certain smooth functions
$\rho_m=\rho_m(\epsilon s_1,\epsilon s_2,\epsilon z)$, $m=1,2,3,4$.
Note that we used the condition $P_{t_2}(0, 0,  \theta)\equiv 0$.
Combining \eqref{laplac in sz0} and \eqref{expansion of P},  we now express equation \eqref{ellptic system-1} using the coordinates $(s_1, s_2, z)$ as
		\begin{align}\label{system_st}
			&-\tilde{v}_{i, s_1s_1}-\tilde{v}_{i, s_2s_2}-\tilde{v}_{i, zz}
			+\left(\epsilon \kappa+\epsilon^2s_1\kappa^2\right)\tilde v_{i,s_1}
			+P(0,0,\theta)\tilde v_i
		+\epsilon s_1P_{t_1}(0,0,\theta)\tilde v_i \nonumber\\
		&\quad
			+\frac12\epsilon^2\left[
			s_1^2P_{t_1t_1}(0,0,\theta)
			+2s_1s_2P_{t_1t_2}(0,0,\theta)
			+s_2^2P_{t_2t_2}(0,0,\theta)
			\right]\tilde v_i
			+\mathcal T_\epsilon(\tilde v_i)
			+\mathbb B_0(\tilde v_i)  \nonumber\\
			&= \mu_i\tilde v_i^3+\beta\tilde v_j^2\tilde v_i,\qquad i\neq j,\quad i,j\in\{1,2\},
		\end{align}
	where
	\[
	\begin{aligned}
		\mathcal T_\epsilon(\tilde v_i):={}&
		-2\epsilon\tau\left(s_2\tilde v_{i,s_1z}-s_1\tilde v_{i,s_2z}\right)
		-\epsilon^2\tau^2
		\left(s_2^2\tilde v_{i,s_1s_1}+s_1^2\tilde v_{i,s_2s_2}
		-2s_1s_2\tilde v_{i,s_1s_2}-s_1\tilde v_{i,s_1}-s_2\tilde v_{i,s_2}\right)
		\\
		&-\epsilon^2\tau'
		\left(s_2\tilde v_{i,s_1}-s_1\tilde v_{i,s_2}\right),
	\end{aligned}
	\]
and
		\begin{align}  \label{B0}
			\mathbb{B}_0 (\tilde v_i)
			={}&
			-\mathcal R_\epsilon(\tilde v_i)
		+\epsilon^3\left[
		\rho_1s_1^3+\rho_2s_1^2s_2+\rho_3s_1s_2^2+\rho_4s_2^3
			\right]\tilde v_i .
		\end{align}

\medskip

\subsection{ The local forms of the equations in  new coordinates $(x_1, x_2 ,z)$}
We write $(x,z)=(x_1,x_2,z)$. Primes denote derivatives with respect to
$\theta=\epsilon z$.

We let
\[
\varpi(\theta) = P^{\frac{1}{2}}(0, 0,  \theta),
\]
and define $v_i(x_1, x_2, z), i=1,2$ by the relation
\begin{align}   \label{definition of x1x2}
\tilde v_i(s_1, s_2, z) =  \varpi(\epsilon z) v_i(x_1, x_2,  z), \quad
x_k =  \varpi(\epsilon z)(s_k- f_k(\epsilon z)), \quad k=1,2,
\end{align}
where $f_k :[0, \ell) \mapsto{\mathbb R}, k=1,2$ with the constraint \eqref{constraint-f}  are  functions to be chosen later.
 We now rewrite equation \eqref{system_st} with respect to the new coordinates $(x_1, x_2, z)$.  We  have
 \begin{align}
\tilde{v}_{i,s_1} = \varpi^2 v_{i,x_1}, \quad
\tilde{v}_{i,s_2} = \varpi^2 v_{i,x_2}, \quad
\tilde{v}_{i,s_1s_1} = \varpi^3 v_{i,x_1x_1},  \quad
\tilde{v}_{i,s_2s_2} = \varpi^3 v_{i,x_2x_2},
\end{align}
 \begin{align}
\tilde{v}_{i,z}  &
= \epsilon \varpi'(\e z) v_i + \varpi \frac{dv_i}{dz}
 \nonumber
   \\[2mm]
&    = \epsilon \varpi'(\e z) v_i  +   \varpi  \left[
v_{i,x_1}x_{1,z} + v_{i,x_2}x_{2,z} + v_{i,z} \right]
 \nonumber
   \\[2mm]
&
= \epsilon \varpi'(\e z) \left( v_i + x_1 v_{i,x_1} + x_2 v_{i,x_2} \right) - \epsilon \varpi^2 \left( f_1'(\e z) v_{i,x_1} +  f_2'(\e z)  v_{i,x_2} \right) + \varpi v_{i,z},
\end{align}
\begin{align}
\tilde{v}_{i,zs_1}
&=\frac{\partial}{\partial z}\big(\varpi^2 v_{i,x_1}\big) \nonumber\\[2mm]
&=2\epsilon\varpi\varpi'v_{i,x_1}
+\varpi^2\big(v_{i,x_1x_1}x_{1,z}+v_{i,x_1x_2}x_{2,z}+v_{i,x_1z}\big) \nonumber\\[2mm]
&=\epsilon\varpi\varpi'\left(2v_{i,x_1}+x_1v_{i,x_1x_1}+x_2v_{i,x_1x_2}\right)
-\epsilon\varpi^3\left(f_1'v_{i,x_1x_1}+f_2'v_{i,x_1x_2}\right)
+\varpi^2v_{i,x_1z},
\end{align}
\begin{align}
\tilde{v}_{i,zs_2}
&=\frac{\partial}{\partial z}\big(\varpi^2 v_{i,x_2}\big) \nonumber\\[2mm]
&=2\epsilon\varpi\varpi'v_{i,x_2}
+\varpi^2\big(v_{i,x_2x_2}x_{2,z}+v_{i,x_1x_2}x_{1,z}+v_{i,x_2z}\big) \nonumber\\[2mm]
&=\epsilon\varpi\varpi'\left(2v_{i,x_2}+x_2v_{i,x_2x_2}+x_1v_{i,x_1x_2}\right)
-\epsilon\varpi^3\left(f_2'v_{i,x_2x_2}+f_1'v_{i,x_1x_2}\right)
+\varpi^2v_{i,x_2z},
\end{align}
\begin{align}
 \tilde{v}_{i,zz} &    = \epsilon^2 \varpi'' v_i + 2\epsilon \varpi' \frac{dv_i}{dz}  +  \varpi \frac{d^2 v_i}{dz^2}
  \nonumber
   \\[2mm]
&    =    \epsilon^2 \varpi'' v_i +2 \epsilon \varpi' \left[
v_{i,x_1}x_{1,z} + v_{i,x_2}x_{2,z} + v_{i,z} \right]  +  \varpi \frac{d^2 v_i}{dz^2}
  \nonumber
   \\[2mm]
&    =     \epsilon^2 \varpi'' v_i +  2 \epsilon \varpi' \left[
\epsilon\sum_{j=1}^2v_{i,x_j}  \bigg(\frac{ \varpi'}{\varpi} x_j  -   \varpi f_j'\bigg) + v_{i,z} \right]
  \nonumber
   \\[2mm]
&     \quad  +\epsilon^2\varpi\left[\sum_{j=1}^2v_{i,x_j x_j}  \bigg(\frac{ \varpi'}{\varpi} x_j  -   \varpi f_j'\bigg)^2  + 2  v_{i,x_1 x_2} \bigg(\frac{ \varpi'}{\varpi} x_1  -   \varpi f_1'\bigg)\bigg(\frac{ \varpi'}{\varpi} x_2  -   \varpi f_2'\bigg) \right]
  \nonumber
   \\[2mm]
&     \quad  +2\epsilon \varpi\sum_{j=1}^2v_{i,x_j z} \bigg(\frac{ \varpi'}{\varpi} x_j  -   \varpi f_j'\bigg) +\epsilon^2 \varpi\sum_{j=1}^2 v_{i,x_j}   \left[ \frac{ \varpi''}{\varpi} x_j - 2  \varpi' f_j'   - \varpi f_j''  \right]
  \nonumber
   \\[2mm]
&     \quad  +\varpi v_{i,zz},
\end{align}
where we used
\begin{align}
& x_{k,z} =   \epsilon \varpi'(\e z)(s_k - f_k) - \varpi f_{k,z} = \epsilon \frac{ \varpi'}{\varpi} x_k  - \e \varpi f_k',    \quad  x_{k,zs_k}  = \epsilon \varpi',
\\[1mm] &
x_{k,zz} =   \epsilon^2\left[\varpi''(\e z)(s_k - f_k)  - 2 \varpi' f_k'   - \varpi f_k''  \right] = \epsilon^2 \frac{ \varpi''}{\varpi} x_k - 2\epsilon^2 \varpi' f_k'   - \epsilon^2\varpi f_k'',
\end{align}
for $k=1,2$, and
\begin{align}
\frac{d^2 v_i}{dz^2}   &  =   \frac{d}{dz} \left( v_{i,x_1} x_{1,z} + v_{i,x_2} x_{2,z} + v_{i,z} \right) \nonumber
  \\
&=
\big( v_{i,x_1 x_1} x_{1,z} + v_{i,x_1 x_2} x_{2,z} + v_{i,x_1 z} \big) x_{1,z} + v_{i,x_1} x_{1,zz}
\nonumber
  \\
& \quad +
\big( v_{i,x_2 x_1} x_{1,z} + v_{i,x_2 x_2} x_{2,z} + v_{i,x_2 z} \big) x_{2,z} + v_{i,x_2} x_{2,zz}
\nonumber
  \\
& \quad +
v_{i,z x_1} x_{1,z} + v_{i,z x_2} x_{2,z} + v_{i,zz}.
\end{align}
for $i=1,2$.
Then we get
 \begin{align}   \label{equation in cotdinates x1x2z}
    &-v_{i, x_1x_1}    -      v_{i, x_2x_2}   -    \varpi^{-2}v_{i, zz}
    + v_i          \nonumber
  \\[2mm]
&   +  \mathbb{B}_1(v_i)    + \mathbb{B}_2(v_i)   + \varpi^{-3}\mathbb{B}_0 (\tilde v_i)
   =  \mu_i v_i^3 + \beta   v_j^2 v_i,\quad i\neq j, i, j\in \{1,2\},
\end{align}
where $\mathbb{B}_0 (\tilde v_i) $ is given in \eqref{B0},
\begin{align} \label{0B1}
\mathbb{B}_1(v_i)  ={}&   \epsilon \frac{\kappa}{\varpi}v_{i,x_1}  +
\epsilon\varpi^{-2}
\left(\frac{x_1}{\varpi}+f_1\right)P_{t_1}v_i.
\end{align}
The contribution of \(\mathcal T_\epsilon(\tilde v_i)\) has been incorporated into
\(\mathbb B_2\). Using $s_j=x_j/\varpi+f_j$ and the derivatives above, the contribution of
$\mathcal T_\epsilon(\tilde v_i)$ in the $(x_1, x_2,z)$ coordinates is
\begin{align*}
 \varpi^{-3}\mathcal T_\epsilon(\tilde v_i)
 ={}&-\frac{2\epsilon\tau}{\varpi^2}
 \Big[(x_2+\varpi f_2)v_{i,x_1z}
 -(x_1+\varpi f_1)v_{i,x_2z}\Big]\\
 &-\frac{2\epsilon^2\tau}{\varpi^2}\sum_{j=1}^2
 \left(\frac{\varpi'}{\varpi}x_j-\varpi f_j'\right)
 \Big[(x_2+\varpi f_2)v_{i,x_1x_j}
 -(x_1+\varpi f_1)v_{i,x_2x_j}\Big]\\
 &-\frac{\epsilon^2\tau^2}{\varpi^2}
 \Big[(x_2+\varpi f_2)^2v_{i,x_1x_1}
 +(x_1+\varpi f_1)^2v_{i,x_2x_2}\\
 &\hspace{12mm}-2(x_1+\varpi f_1)(x_2+\varpi f_2)v_{i,x_1x_2}
 -(x_1+\varpi f_1)v_{i,x_1}-(x_2+\varpi f_2)v_{i,x_2}\Big]\\
 &-\frac{\epsilon^2}{\varpi^2}
 \left(\frac{4\tau\varpi'}{\varpi}+\tau'\right)
 \Big[(x_2+\varpi f_2)v_{i,x_1}
 -(x_1+\varpi f_1)v_{i,x_2}\Big].
\end{align*}
Through the covariant quantities
\begin{align}
	q_1(\theta):=f_1'(\theta)-\tau(\theta) f_2(\theta),\qquad q_2(\theta):=f_2'(\theta)+\tau(\theta) f_1(\theta), \label{normal-covariant-q}
\end{align}
we obtain
 \begin{align}\label{B1}
 \mathbb{B}_2(v_i)
= {}&
\epsilon^2\varpi^{-1}
\left(\frac{x_1}{\varpi}+f_1\right)\kappa^2v_{i,x_1}
\nonumber\\
&-\epsilon^2\varpi^{-2}
\Bigg[
v_{i,x_1x_1}
\left(\frac{\varpi'}{\varpi}x_1+\tau x_2-\varpi q_1\right)^2
+v_{i,x_2x_2}
\left(\frac{\varpi'}{\varpi}x_2-\tau x_1-\varpi q_2\right)^2
\Bigg]
\nonumber\\
&-2\epsilon^2\varpi^{-2}v_{i,x_1x_2}
\left(\frac{\varpi'}{\varpi}x_1+\tau x_2-\varpi q_1\right)
\left(\frac{\varpi'}{\varpi}x_2-\tau x_1-\varpi q_2\right)
\nonumber\\
&-2\epsilon\varpi^{-2}
\Bigg[
v_{i,x_1z}\left(\frac{\varpi'}{\varpi}x_1+\tau x_2-\varpi q_1\right)
+v_{i,x_2z}\left(\frac{\varpi'}{\varpi}x_2-\tau x_1-\varpi q_2\right)
\Bigg]
\nonumber\\
&-\epsilon^2\varpi^{-2}
\Bigg\{
v_{i,x_1}\left[
\left(\frac{\varpi''}{\varpi}-\tau^2\right)x_1
+\left(2\tau\frac{\varpi'}{\varpi}+\tau'\right)x_2
-2\varpi'q_1-\varpi(q_1'+\tau q_2)
\right]
\nonumber\\
&\hspace{14mm}
 +v_{i,x_2}\left[
\left(\frac{\varpi''}{\varpi}-\tau^2\right)x_2
-\left(2\tau\frac{\varpi'}{\varpi}+\tau'\right)x_1
-2\varpi'q_2-\varpi(q_2'-\tau q_1)
\right]
\Bigg\}
-\epsilon^2\varpi^{-3}\varpi''v_i
\nonumber\\
&-2\epsilon^2\varpi^{-3}\varpi'
\Bigg[
v_{i,x_1}\left(\frac{\varpi'}{\varpi}x_1+\tau x_2-\varpi q_1\right)
 +
v_{i,x_2}\left(\frac{\varpi'}{\varpi}x_2-\tau x_1-\varpi q_2\right)
\Bigg]
-2\epsilon\varpi^{-3}\varpi'v_{i,z}
\nonumber\\
&+
\frac12\epsilon^2\varpi^{-2}
\left(\frac{x_1}{\varpi}+f_1\right)^2P_{t_1t_1}v_i
+
\epsilon^2\varpi^{-2}
\left(\frac{x_1}{\varpi}+f_1\right)
\left(\frac{x_2}{\varpi}+f_2\right)P_{t_1t_2}v_i
\nonumber\\
&+
\frac12\epsilon^2\varpi^{-2}
\left(\frac{x_2}{\varpi}+f_2\right)^2P_{t_2t_2}v_i.
 \end{align}

  \medskip
  \subsection{Notation and conventions}
  In all what follows, we will make the following assumptions on the parameters $f_1, f_2$ and $e_1, e_2$
\begin{align} \label{constraint-f}
\|f_k\|_* :\,=\,
\left\|f_k\right\|_{L^2(0,  \ell)}
+\left\|f_k'\right\|_{L^2(0,  \ell)}
+\left\|f_k''\right\|_{L^2(0,  \ell)}
\leq C \epsilon, \quad k =1,2,
\end{align}
\begin{align} \label{constraint-e}
\|e_k\|_{**} : \,=\,
\|e_k\|_{L^{\infty}(0,  \ell)}
 +  \epsilon\|e_k'\|_{L^2 (0,  \ell)}
 +  \epsilon^2\|e_k''\|_{L^2(0,  \ell)}
 \leq C\epsilon ,\quad k=1,2.
\end{align}

\medskip
We end this section by providing a collection of notation.
{Throughout the paper, ${\mathfrak S}$ represents the strip in $\mathbb{R}^3$ of the form
\begin{equation}
\label{huaxies}
{\mathfrak S}=\Big\{ (x_1, x_2, z): \quad (x_1, x_2)\in {\mathbb R}^2, \quad 0<z<  \frac{\ell}{\epsilon}\Big\}.
\end{equation}
}

 \medskip
\medskip

\section{Approximate solution and its error}

This section basically follows the approximate-solution construction in
the scalar model \cite{delPKowWei1}.
For general background on Lyapunov--Schmidt reduction and
the construction of concentrating solutions, see
\cite[Chapter~2]{CPY2019}.
We first take the  positive  solution $(U_1, U_2)$  of the limit system  \eqref{limit-system}  as an approximate solution of  problem \eqref{equation in cotdinates x1x2z}.
Next, we put the positive resonant eigendirections into the approximation $(\mathrm{v}_1, \mathrm{v}_2)$, see \eqref{mathrrm v12}.   We substitute the approximate solution into the error function and classify the resulting terms according to the order of $\epsilon$.    Next, by adding  correction functions, we  cancel out  the order-$\epsilon$ terms, thereby obtaining a suitable approximate solution and error expression.

\subsection{The first approximation  and its error}
 We denote
 \begin{align}
 S(v_1, v_2) =   \left( S_1, S_2\right)  (v_1, v_2),
 \end{align}
 where
    \begin{align}
    &S_i (v_1, v_2)  =   -v_{i, x_1x_1}    -      v_{i, x_2x_2}   -    \varpi^{-2}v_{i, zz}
    + v_i          \nonumber
  \\[2mm]
& \qquad \qquad \quad    + \mathbb{B}_1(v_i)    + \mathbb{B}_2(v_i)   + \varpi^{-3}\mathbb{B}_0 (\tilde v_i)
 - \mu_i v_i^3 - \beta   v_j^2 v_i,\quad i\neq j, i, j\in \{1,2\}.
\end{align}
Since \((U_1, U_2)\) is independent of \(z\) and solves the limiting system
\[
-\Delta_xU_i+U_i-\mu_iU_i^3-\beta U_j^2U_i=0,    \quad i\neq j, i, j\in \{1,2\},
\]
we have the exact identity
\begin{align}\label{SU-exact}
S_i(U_1, U_2)
=
\mathbb B_1(U_i)+\mathbb B_2(U_i)+\varpi^{-3}\mathbb B_0(\tilde U_i),
\end{align}
where $\tilde U_i (s_1, s_2, z) = \varpi(\e z)  U_i (x_1, x_2,  z). $


Because \(U_{i,z}=U_{i,x_kz}=0\),  \eqref{0B1} and \eqref{B1} gives
\begin{align}\label{SU-order-decomposition}
 S_i(U_1, U_2)
={}&
\epsilon\varpi^{-1}\kappa U_{i,x_1} +
\epsilon\varpi^{-2}
\left(\frac{x_1}{\varpi}+f_1\right)P_{t_1}U_i
+
\epsilon^2\varpi^{-1}
\left(\frac{x_1}{\varpi}+f_1\right)\kappa^2U_{i,x_1}
\nonumber\\[1mm]
&-
\epsilon^2\varpi^{-2}
\Bigg[
\left(\frac{\varpi'}{\varpi}x_1+\tau x_2-\varpi q_1\right)^2
U_{i,x_1x_1}
+
\left(\frac{\varpi'}{\varpi}x_2-\tau x_1-\varpi q_2\right)^2
U_{i,x_2x_2}
\Bigg]
\nonumber\\[1mm]
&-
2\epsilon^2\varpi^{-2}U_{i,x_1x_2}
\left(\frac{\varpi'}{\varpi}x_1+\tau x_2-\varpi q_1\right)
\left(\frac{\varpi'}{\varpi}x_2-\tau x_1-\varpi q_2\right)
\nonumber\\[1mm]
&-
\epsilon^2\varpi^{-2}
\Bigg\{
U_{i,x_1}\left[
\left(\frac{\varpi''}{\varpi}-\tau^2\right)x_1
+\left(2\tau\frac{\varpi'}{\varpi}+\tau'\right)x_2
-2\varpi'q_1-\varpi(q_1'+\tau q_2)
\right]
\nonumber\\
&\hspace{16mm}
+U_{i,x_2}\left[
\left(\frac{\varpi''}{\varpi}-\tau^2\right)x_2
-\left(2\tau\frac{\varpi'}{\varpi}+\tau'\right)x_1
-2\varpi'q_2-\varpi(q_2'-\tau q_1)
\right]
\Bigg\}
\nonumber\\[1mm]
&-
\epsilon^2\varpi^{-3}\varpi''U_i
-
2\epsilon^2\varpi^{-3}\varpi'
\Bigg[
U_{i,x_1}\left(\frac{\varpi'}{\varpi}x_1+\tau x_2-\varpi q_1\right)
+
U_{i,x_2}\left(\frac{\varpi'}{\varpi}x_2-\tau x_1-\varpi q_2\right)
\Bigg]
\nonumber\\[1mm]
&
+
\frac12\epsilon^2\varpi^{-2}
\left(\frac{x_1}{\varpi}+f_1\right)^2P_{t_1t_1}U_i
+
\epsilon^2\varpi^{-2}
\left(\frac{x_1}{\varpi}+f_1\right)
\left(\frac{x_2}{\varpi}+f_2\right)P_{t_1t_2}U_i
\nonumber\\[1mm]
&+
\frac12\epsilon^2\varpi^{-2}
\left(\frac{x_2}{\varpi}+f_2\right)^2P_{t_2t_2}U_i + \varpi^{-3}\mathbb B_0(\tilde U_i)
\nonumber\\[1mm]
: =&   \epsilon(\mathcal S^1)_i+
\epsilon(\mathcal S^2)_i+
\epsilon^2(\mathcal S^3)_i+
\epsilon^2(\mathcal S^4)_i+
\varpi^{-3}\mathbb B_0(\tilde U_i), \quad \text{with}~ i =1,2,
\end{align}
where
\begin{align}\label{S1-system-odd}
\big(\mathcal S^1\big)_i
=
\frac{\kappa}{\varpi}U_{i,x_1}
+
\frac{P_{t_1}}{\varpi^3}x_1U_i,  \quad \big(\mathcal S^2\big)_i
=
\frac{P_{t_1}}{\varpi^2}f_1U_i,
\end{align}
\begin{align}\label{S3-system-odd}
\big(\mathcal S^3\big)_i
={}&
\frac{\kappa^2}{\varpi}f_1U_{i,x_1}
\nonumber\\
&+
\left(\frac{2\varpi'}{\varpi^2}x_1q_1+\frac{2\tau}{\varpi}x_2q_1\right)U_{i,x_1x_1}
+
\left(\frac{2\varpi'}{\varpi^2}x_2q_2-\frac{2\tau}{\varpi}x_1q_2\right)U_{i,x_2x_2}
\nonumber\\
&+
\left[
\frac{2\varpi'}{\varpi^2}(x_1q_2+x_2q_1)
+\frac{2\tau}{\varpi}(x_2q_2-x_1q_1)
\right]U_{i,x_1x_2}
\nonumber\\
&+
\left[
\frac{4\varpi'}{\varpi^2}q_1
+\frac1{\varpi}(q_1'+\tau q_2)
\right]U_{i,x_1}
+
\left[
\frac{4\varpi'}{\varpi^2}q_2
+\frac1{\varpi}(q_2'-\tau q_1)
\right]U_{i,x_2}
\nonumber\\[1mm]
&+
\varpi^{-3}x_1f_1P_{t_1t_1}U_i
+
\varpi^{-3}\left(x_1f_2+x_2f_1\right)P_{t_1t_2}U_i
+
\varpi^{-3}x_2f_2P_{t_2t_2}U_i ,
\end{align}
and
\begin{align}\label{S4-system-even}
\big(\mathcal S^4\big)_i
={}&
\frac{\kappa^2}{\varpi^2}x_1U_{i,x_1}
-\varpi^{-2} \bigg[
\left(\frac{\varpi'}{\varpi}x_1+\tau x_2\right)^2U_{i,x_1x_1}
+\left(\frac{\varpi'}{\varpi}x_2-\tau x_1\right)^2U_{i,x_2x_2} \bigg]
\nonumber\\
&
-2\varpi^{-2}\left(\frac{\varpi'}{\varpi}x_1+\tau x_2\right)
\left(\frac{\varpi'}{\varpi}x_2-\tau x_1\right)U_{i,x_1x_2}
-
\left[
q_1^2U_{i,x_1x_1}
+q_2^2U_{i,x_2x_2}
+2q_1q_2U_{i,x_1x_2}
\right]
\nonumber\\[1mm]
&
-\varpi^{-2}
\Bigg[
\left\{
\left(\frac{\varpi''}{\varpi}-\tau^2\right)x_1
+\left(2\tau\frac{\varpi'}{\varpi}+\tau'\right)x_2
\right\}U_{i,x_1}
+\left\{
\left(\frac{\varpi''}{\varpi}-\tau^2\right)x_2
-\left(2\tau\frac{\varpi'}{\varpi}+\tau'\right)x_1
\right\}U_{i,x_2}
\Bigg]
\nonumber\\[1mm]
&
-2\frac{\varpi'}{\varpi^3}
\Big[
\left(\frac{\varpi'}{\varpi}x_1+\tau x_2\right)U_{i,x_1}
+\left(\frac{\varpi'}{\varpi}x_2-\tau x_1\right)U_{i,x_2}
\Big]
-\frac{\varpi''}{\varpi^3}U_i
+
\frac12\varpi^{-2}
\left(\frac{x_1^2}{\varpi^2}+f_1^2\right)P_{t_1t_1}U_i
\nonumber\\[1mm]
&
+\varpi^{-2}\left(\frac{x_1x_2}{\varpi^2}+f_1f_2\right)P_{t_1t_2}U_i
+
\frac12\varpi^{-2}\left(\frac{x_2^2}{\varpi^2}+f_2^2\right)P_{t_2t_2}U_i.
\end{align}

By the definition of \(\mathbb B_0\) in \eqref{B0}, the last term in
\eqref{SU-order-decomposition}, namely
\(\varpi^{-3}\mathbb B_0(\widetilde U_i)\), contains an explicit factor
\(\epsilon^3\), for \(i=1,2\).
From \eqref{R-epsilon-explicit} and \eqref{B0}, we see that the low-regularity terms in
\(\varpi^{-3}\mathbb B_0(\widetilde U_i)\) are contained only in
\[
-\varpi^{-3}\epsilon \left(\frac{x_1} {\varpi} + f_1 \right)  a_0
\left(\varpi(\e z) U_i \right)_{zz}.
\]
The torsion terms have already been separated in \(\mathbb B_2\).  Hence, in this
\(\mathbb B_0\)-part, the low-regularity contribution involves only  \(f_1''\) and \(f_2''\).
By
\begin{align}
 &-\varpi^{-3}\epsilon \left(\frac{x_1} {\varpi} + f_1 \right)  a_0  \left(\varpi(\e z) U_i \right)_{zz}
	\nonumber\\
& =
	-\varpi^{-3}\epsilon \left(\frac{x_1} {\varpi} + f_1 \right)  a_0  \Bigg\{     \epsilon^2 \varpi''  U_i +  2 \epsilon \varpi' \left[
\epsilon\sum_{j=1}^2 U_{i,x_j}  \bigg(\frac{ \varpi'}{\varpi} x_j  -   \varpi f_j'\bigg)\right]
  \nonumber
   \\[2mm]
&     \quad  +\epsilon^2\varpi\left[\sum_{j=1}^2U_{i,x_j x_j}  \bigg(\frac{ \varpi'}{\varpi} x_j  -   \varpi f_j'\bigg)^2  + 2 U_{i,x_1 x_2} \bigg(\frac{ \varpi'}{\varpi} x_1  -   \varpi f_1'\bigg)\bigg(\frac{ \varpi'}{\varpi} x_2  -   \varpi f_2'\bigg) \right]
  \nonumber
   \\[2mm]
&     \quad    +\epsilon^2 \varpi
\left[
U_{i,x_1}\left(\frac{\varpi''}{\varpi}x_1-2\varpi'f_1'-\varpi f_1''\right)
 +U_{i,x_2}\left(\frac{\varpi''}{\varpi}x_2-2\varpi'f_2'-\varpi f_2''\right)
\right]
 \Bigg\},
\end{align}
we know  the less regular term in
\(\varpi^{-3}\mathbb B_0(\widetilde U_i)\) is
\[
\varpi^{-1}\epsilon^3 \left(\frac{x_1} {\varpi} + f_1 \right)  a_0
\left(U_{i,x_1}f_1''+U_{i,x_2}f_2''\right).
\]
Therefore,  we decompose $\varpi^{-3}\mathbb B_0(\widetilde U_i)$ as
\begin{align}
\varpi^{-3}\mathbb B_0(\widetilde U_i) =      \varpi^{-3}\mathbb B_{01}(\widetilde U_i)  + \varpi^{-3}\mathbb B_{02}(\widetilde U_i),
\end{align}
where
\begin{align}  \label{expression of B01U1}
\varpi^{-3}\mathbb B_{01}(\widetilde U_i)
    = \varpi^{-1}\epsilon^3
\left(\frac{x_1} {\varpi} + f_1 \right)  a_0
\left(U_{i,x_1}f_1''+U_{i,x_2}f_2''\right).
\end{align}

Therefore, we get
\begin{align}
 S_i(U_1, U_2) =  \epsilon(\mathcal S^1)_i+
\epsilon(\mathcal S^2)_i+
\epsilon^2(\mathcal S^3)_i+
\epsilon^2(\mathcal S^4)_i+
 \varpi^{-3}\mathbb B_{01}(\widetilde U_i)  + \varpi^{-3}\mathbb B_{02}(\widetilde U_i), \quad \text{with}~ i =1,2.
\end{align}

\subsection{The second approximation and its error}

According to the local equation \eqref{equation in cotdinates x1x2z}, the residual operator is
\begin{align}\label{new-S-operator}
S_i(v_1,v_2)
:=&
-v_{i,x_1x_1}-v_{i,x_2x_2}-\varpi^{-2}v_{i,zz}+v_i
+ \mathbb{B}_1(v_i)    + \mathbb{B}_2(v_i)   + \varpi^{-3}\mathbb{B}_0 (\tilde v_i)
\nonumber\\[1mm]
&
-\mu_i v_i^3-\beta v_j^2v_i,
\qquad i\neq j,~ i,j\in\{1,2\}.
\end{align}

For \(\Phi=(\Phi_1,\Phi_2)\), expansion of \(S\) at \((U_1, U_2)\) gives
\begin{align}\label{S-U-Phi-expansion-general}
	S\left((U_1, U_2)+(\Phi_1, \Phi_2)\right)
	={}&
	S(U_1, U_2) +\mathcal L_0(\Phi_1, \Phi_2)
	\nonumber\\[1mm]
&-\varpi^{-2}\left(\Phi_{1,zz}, \Phi_{2,zz}\right)
	+\left(\mathbb B_1(\Phi_1),  \mathbb B_1(\Phi_2)\right)  +   \left(\mathbb B_2(\Phi_1),  \mathbb B_2(\Phi_2)\right)
		\nonumber\\[1mm]
&
+\varpi^{-3}\left(\mathbb B_0(\widetilde\Phi_1),  \mathbb B_0(\widetilde\Phi_2) \right)
	+\mathcal N_0\left(\Phi_1, \Phi_2\right).
\end{align}
 Note that we used the convention $ \tilde\Phi_i(s_1,s_2, z) = \varpi(\theta) \Phi_i (x_1, x_2, z)  $ in \eqref{S-U-Phi-expansion-general}.
Here the principal linearization is
\begin{align}
\mathcal L_0(\Phi_1, \Phi_2)   = \left(\mathcal L_0^1, \mathcal L_0^2 \right) (\Phi_1, \Phi_2),
\end{align}
with
\begin{align}\label{LS-linearized-operator}
\mathcal L_0^i(\Phi_1, \Phi_2)
:=&
-\Delta_x\Phi_i+\Phi_i
-3\mu_iU_i^2\Phi_i
-\beta U_j^2\Phi_i
-2\beta U_iU_j\Phi_j,
\qquad  i\neq j,~ i,j\in\{1,2\}.
\end{align}
The nonlinear remainder in \eqref{S-U-Phi-expansion-general} is given explicitly by
\begin{align}
\mathcal N_0(\Phi_1, \Phi_2)   = \left(\mathcal N_0^1, \mathcal N_0^2 \right) (\Phi_1, \Phi_2),
\end{align}
with
\begin{align}\label{NU-general-expression}
 \mathcal N_0^i(\Phi_1, \Phi_2)
:={}&-\mu_i\left(3U_i\Phi_i^2+\Phi_i^3\right)
 -\beta\left(
2U_j\Phi_j\Phi_i
+U_i\Phi_j^2
+\Phi_j^2\Phi_i
\right),
\qquad  i\neq j,~ i,j\in\{1,2\}.
\end{align}

We now put the resonant modes into the  approximation.
For problem \eqref{equation in cotdinates x1x2z}, we define its second  approximate solution as
\begin{align}   \label{mathrrm v12}
 &(\mathrm{v}_1, \mathrm{v}_2) (x_1, x_2, z) \nonumber
\\[2mm]
&=    \begin{cases}
(U_1, U_2) (x_1, x_2) + \epsilon e_1(\e z)(\frac{\mathrm b}{3-\mathrm a}(\beta)\mathcal Z,     \mathcal Z)(x_1, x_2)+  \epsilon e_2(\e z)   \left(  \frac{\mathrm a-3}{\mathrm b} \hat{\mathcal Z},   \hat  {\mathcal Z} \right)(x_1, x_2),
\\[2mm]      \quad \quad \quad \quad \quad \quad    \text{if}~ \beta \in     (0, \min\{\mu_1, \mu_2\});\\[4mm]
(U_1(x_1, x_2),  U_2(x_1, x_2))  + \epsilon e_1(\e z) (\frac{\mathrm b}{3-\mathrm a}(\beta)\mathcal Z,     \mathcal Z) (x_1, x_2),
\\[2mm]      \quad \quad \quad \quad \quad \quad    \text{if}~ \beta \in    (\max\{\mu_1, \mu_2\},\infty),
\end{cases}
\end{align}
where $\mathcal Z $  is  the eigenfunction of  positive eigenvalue $\lambda_0$ to problem \eqref{eigenvalue}  and $\hat{\mathcal Z}$ is  the eigenfunction of  positive eigenvalue $\hat\lambda_0$ to problem \eqref{reduced new problem-1}.
 For convenience, we write
\begin{align}\label{psi-components-first-approximation}
{\mathrm z}_1(x_1, x_2):=  \frac{\mathrm b}{3-\mathrm a}\mathcal Z(x_1, x_2), \quad  {\mathrm z}_2(x_1, x_2):=  \mathcal Z(x_1, x_2),
\end{align}
and
\begin{align} \label{psi-components-first-approximation-1}
\widehat{\mathrm z}_1(x_1, x_2):=  \frac{\mathrm a-3}{\mathrm b}\hat{\mathcal Z}(x_1, x_2),  \quad \widehat{\mathrm z}_2(x_1, x_2):=  \hat{\mathcal Z}(x_1, x_2).
\end{align}
Moreover, we  define
 \begin{align}   \label{q-first-approximation-case-one}
\mathfrak k_i (x_1, x_2, z)=    \begin{cases}
 \left[e_1(\epsilon z){\mathrm z}_i(x_1, x_2)
+e_2(\epsilon z)\widehat{\mathrm z}_i(x_1, x_2)\right],
  \text{if}~\beta \in     (0, \min\{\mu_1, \mu_2\});\\[4mm]
  e_1(\epsilon z){\mathrm z}_i(x_1, x_2),
  \text{if}~ \beta \in    (\max\{\mu_1, \mu_2\},\infty).
\end{cases}
\end{align}
For convenience, we make the following convention
\begin{align}
e_2(\theta) \equiv 0, ~\text{if}~\beta \in    (\max\{\mu_1, \mu_2\},\infty).
\end{align}
 Then we can rewrite $(\mathrm{v}_1, \mathrm{v}_2) $ as
 \begin{align}    \label{second approximation concise}
 (\mathrm{v}_1, \mathrm{v}_2) (x_1, x_2, z)
=     (U_1, U_2) (x_1, x_2) +  \epsilon\left(\mathfrak k_1,  \mathfrak k_2\right) (x_1, x_2, z).
\end{align}
 Next, we will give the expression of error  $S(\mathrm{v}_1, \mathrm{v}_2)  = \left( S_1(\mathrm{v}_1, \mathrm{v}_2), S_2(\mathrm{v}_1, \mathrm{v}_2)\right)$.


By \eqref{S-U-Phi-expansion-general} and \eqref{second approximation concise},  there holds
\begin{align}\label{SW0-case-one-master}
	S\left((U_1, U_2)+\epsilon(\mathfrak k_1,  \mathfrak k_2)\right)
	={}&
	S(U_1, U_2) +\epsilon\mathcal L_0(\mathfrak k_1,  \mathfrak k_2)
	\nonumber\\[1mm]
&-\epsilon\varpi^{-2}\left(\mathfrak k_{1,zz}, \mathfrak k_{2,zz}\right)
	+\epsilon\left(\mathbb B_1(\mathfrak k_1),  \mathbb B_1(\mathfrak k_2)\right)  +  \epsilon \left(\mathbb B_2(\mathfrak k_1),  \mathbb B_2(\mathfrak k_2)\right)
		\nonumber\\[1mm]
&
+\epsilon\varpi^{-3}\left(\mathbb B_0(\widetilde{\mathfrak k}_1),  \mathbb B_0(\widetilde{\mathfrak k}_2) \right)
	+\mathcal N_0\left(\epsilon\mathfrak k_1, \epsilon\mathfrak k_2\right),
\end{align}
i.e.
\begin{align}\label{SW0-case-one-master-1}
	S_i\left((U_1, U_2)+\epsilon(\mathfrak k_1,  \mathfrak k_2)\right)
	={}&
	S_i(U_1, U_2) +\epsilon\mathcal L_0^i (\mathfrak k_1,  \mathfrak k_2)
 -\epsilon\varpi^{-2}\,\mathfrak k_{i,zz}
	+ \epsilon\mathbb B_1(\mathfrak k_i)  +    \epsilon\mathbb B_2(\mathfrak k_i)
		\nonumber\\[1mm]
&
+\epsilon\varpi^{-3}\mathbb B_0(\widetilde{\mathfrak k}_i)
	+\mathcal N_0^i \left(\epsilon\mathfrak k_1, \epsilon\mathfrak k_2\right),
\end{align}
where we used the convention $\widetilde{\mathfrak k}_i(s_1, s_2, z)  = \varpi(\e z) {\mathfrak k}_i(x_1, x_2, z). $
We calculate all the terms on the last line of \eqref{SW0-case-one-master} in detail.

\smallskip
\noindent$\clubsuit$
First, the eigenvalue equation \eqref{linearization eigenvalue problem}  gives
\begin{align}\label{case-one-linear-terms}
 \mathcal L_0^i(\mathfrak k_1,  \mathfrak k_2)
	&=-\Delta_x {\mathfrak k}_i +{\mathfrak k}_i
	-3\mu_iU_i^2 {\mathfrak k}_i
	-\beta U_j^2 {\mathfrak k}_i
	-2\beta U_iU_j {\mathfrak k}_j \nonumber\\
	&=  e_1 \Big[-\Delta_x {\mathrm z}_i+{\mathrm z}_i
	-3\mu_iU_i^2 {\mathrm z}_i
	-\beta U_j^2 {\mathrm z}_i
	-2\beta U_iU_j {\mathrm z}_j \Big]
	\nonumber\\
	&\quad+  e_2\Big[-\Delta_x \widehat{\mathrm z}_i+\widehat{\mathrm z}_i
	-3\mu_iU_i^2 \widehat{\mathrm z}_i
	-\beta U_j^2\widehat{\mathrm z}_i
	-2\beta U_iU_j \widehat{\mathrm z}_j \Big]
	  \nonumber\\
	&=  e_1 \Big[-\Delta_x {\mathrm z}_i+{\mathrm z}_i
	-W^2 ( \mathrm a {\mathrm z}_i
	+ \mathrm b {\mathrm z}_j) \Big]  + e_2 \Big[-\Delta_x \widehat{\mathrm z}_i+\widehat{\mathrm z}_i
	-W^2 ( \mathrm b \widehat{\mathrm z}_i
	+ \mathrm c \widehat{\mathrm z}_j) \Big]  \nonumber\\
	&=
	- \left[ \lambda_0e_1{\mathrm z}_i +  \hat\lambda_0e_2 \widehat{\mathrm z}_i \right],  \quad i\neq j,~ i,j\in\{1,2\}.
\end{align}

\smallskip
\noindent$\clubsuit$
The direct calculation shows
\begin{align}\label{case-one-z-terms}
-\epsilon\varpi^{-2}\mathfrak k_{i,zz}
=-\epsilon^3\varpi^{-2}\left[e_1''{\mathrm z}_i + e_2''\widehat{\mathrm z}_i \right], 	\quad i=1,2.
\end{align}

\smallskip
\noindent$\clubsuit$
Next we calculate the term \(\epsilon\mathbb B_1({\mathfrak k}_i )\).   Since \(\epsilon{\mathfrak k}_i =\epsilon\big[ e_1{\mathrm z}_i + e_2 \widehat{\mathrm z}_i \big], i=1,2 \), a direct substitution
in \eqref{0B1} gives
\begin{align}\label{B1-q-case-one-calculation}
\epsilon\mathbb B_1({\mathfrak k}_i )
={}&
\epsilon^2
\left\{
\frac{\kappa}{\varpi}  \big[ e_1{\mathrm z}_{i, x_1} + e_2 \widehat{\mathrm z}_{i, x_1} \big]
+\frac{P_{t_1}}{\varpi^2}
\left(\frac{x_1}{\varpi}+f_1\right)\big[ e_1{\mathrm z}_i + e_2 \widehat{\mathrm z}_i \big]
\right\}.
\end{align}

\smallskip
\noindent$\clubsuit$
For the term $\epsilon\mathbb B_2({\mathfrak k}_i )$, we have
\begin{align}\label{B2-q-case-one-calculation}
\epsilon\mathbb B_2({\mathfrak k}_i )
={}&
\epsilon^3
\Bigg\{
\frac{\kappa^2}{\varpi}
\left(\frac{x_1}{\varpi}+f_1\right) \big[ e_1{\mathrm z}_{i, x_1} + e_2 \widehat{\mathrm z}_{i, x_1} \big]
\nonumber\\
&
-\frac1{\varpi^2}
\left(\frac{\varpi'}{\varpi}x_1+\tau x_2-\varpi q_1\right)^2
\big( e_1{\mathrm z}_{i, x_1x_1} + e_2 \widehat{\mathrm z}_{i, x_1x_1} \big)
\nonumber\\
&
-\frac1{\varpi^2}
\left(\frac{\varpi'}{\varpi}x_2-\tau x_1-\varpi q_2\right)^2
\big( e_1{\mathrm z}_{i, x_2x_2} + e_2 \widehat{\mathrm z}_{i, x_2x_2} \big)
\nonumber\\
&
-\frac{2}{\varpi^2}
\left(\frac{\varpi'}{\varpi}x_1+\tau x_2-\varpi q_1\right)
\left(\frac{\varpi'}{\varpi}x_2-\tau x_1-\varpi q_2\right)
\big[ e_1{\mathrm z}_{i, x_1 x_2}+ e_2 \widehat{\mathrm z}_{i, x_1x_2} \big]
\nonumber\\
&
-\frac{2}{\varpi^2}
\bigg[
\left(\frac{\varpi'}{\varpi}x_1+\tau x_2-\varpi q_1\right)
 \big( e_1'{\mathrm z}_{i, x_1} + e_2' \widehat{\mathrm z}_{i, x_1} \big)
+\left(\frac{\varpi'}{\varpi}x_2-\tau x_1-\varpi q_2\right)
 \big( e_1'{\mathrm z}_{i, x_2} + e_2' \widehat{\mathrm z}_{i, x_2} \big)
\bigg]
\nonumber\\
&
-\frac1{\varpi^2}
\Bigg\{
\left[
\left(\frac{\varpi''}{\varpi}-\tau^2\right)x_1
+\left(2\tau\frac{\varpi'}{\varpi}+\tau'\right)x_2
-2\varpi'q_1-\varpi(q_1'+\tau q_2)
\right]
 \big[ e_1{\mathrm z}_{i, x_1} + e_2 \widehat{\mathrm z}_{i, x_1} \big]
\nonumber\\
&\hspace{10mm}
+\left[
\left(\frac{\varpi''}{\varpi}-\tau^2\right)x_2
-\left(2\tau\frac{\varpi'}{\varpi}+\tau'\right)x_1
-2\varpi'q_2-\varpi(q_2'-\tau q_1)
\right]
 \big[ e_1{\mathrm z}_{i, x_2} + e_2 \widehat{\mathrm z}_{i, x_2} \big]
\Bigg\}
\nonumber\\
&
-\frac{\varpi''}{\varpi^3} \big[ e_1{\mathrm z}_i + e_2 \widehat{\mathrm z}_i \big]
\nonumber\\
&
-\frac{2\varpi'}{\varpi^3}
\bigg[
\left(\frac{\varpi'}{\varpi}x_1+\tau x_2-\varpi q_1\right)
 \big( e_1{\mathrm z}_{i, x_1}  + e_2 \widehat{\mathrm z}_{i, x_1} \big)
+\left(\frac{\varpi'}{\varpi}x_2-\tau x_1-\varpi q_2\right)
 \big( e_1{\mathrm z}_{i, x_2}  + e_2 \widehat{\mathrm z}_{i, x_2} \big)
\bigg]
\nonumber\\
&
-\frac{2\varpi'}{\varpi^3}\big[ e_1'{\mathrm z}_i + e_2' \widehat{\mathrm z}_i \big]
+\frac{P_{t_1t_1}}{2\varpi^2}
\left(\frac{x_1}{\varpi}+f_1\right)^2 \big[ e_1{\mathrm z}_i + e_2 \widehat{\mathrm z}_i \big]
\nonumber\\
&
+\frac{P_{t_1t_2}}{\varpi^2}
\left(\frac{x_1}{\varpi}+f_1\right)
\left(\frac{x_2}{\varpi}+f_2\right)
\big[ e_1{\mathrm z}_i + e_2\widehat{\mathrm z}_i \big]
+\frac{P_{t_2t_2}}{2\varpi^2}
\left(\frac{x_2}{\varpi}+f_2\right)^2
\big[ e_1{\mathrm z}_i + e_2\widehat{\mathrm z}_i\big]
\Bigg\}.
\end{align}
Furthermore, we can decompose $\epsilon\mathbb B_2({\mathfrak k}_i )$ as
\begin{align}  \label{decompose of B2ki}
\epsilon\mathbb B_2({\mathfrak k}_i ) = \epsilon\mathbb{B}_{21} ({\mathfrak k}_i )  + \epsilon\mathbb{B}_{22} ({\mathfrak k}_i )+  \epsilon\mathbb{B}_{23} ({\mathfrak k}_i ),
\end{align}
where
\begin{align}   \label{B21ki}
 \epsilon\mathbb{B}_{21} ({\mathfrak k}_i )   ={}&
 \e^3\frac1{\varpi}
 \Big[
(q_1'+\tau q_2)\big( e_1{\mathrm z}_{i, x_1} + e_2 \widehat{\mathrm z}_{i, x_1} \big)
 +(q_2'-\tau q_1)\big( e_1{\mathrm z}_{i, x_2} + e_2 \widehat{\mathrm z}_{i, x_2} \big)
 \Big],
\end{align}
and
\begin{align}   \label{B23ki}
 & \epsilon\mathbb{B}_{23} ({\mathfrak k}_i )  \nonumber\\
&
 = -\epsilon^3\frac{2}{\varpi^2}
\bigg[
\left(\frac{\varpi'}{\varpi}x_1+\tau x_2-\varpi q_1\right)
 \big( e_1'{\mathrm z}_{i, x_1} + e_2' \widehat{\mathrm z}_{i, x_1} \big)
+\left(\frac{\varpi'}{\varpi}x_2-\tau x_1-\varpi q_2\right)
 \big( e_1'{\mathrm z}_{i, x_2} + e_2' \widehat{\mathrm z}_{i, x_2} \big)
\bigg]
\nonumber\\
& \quad -\epsilon^3\frac{2\varpi'}{\varpi^3}\big[ e_1'{\mathrm z}_i + e_2' \widehat{\mathrm z}_i \big].
 \end{align}
Note that \( \mathbb{B}_{21} ({\mathfrak k}_i )\) contains the less regular terms involving $f_1'', f_2''$.

Finally, by \eqref{B0}, we know that
 the term $\varpi^{-3}\mathbb B_0(\widetilde{\mathfrak k}_i)$  contains an explicit factor of $\epsilon^3$.
	For later use in the reduction procedure, we extract the less regular terms from  $\epsilon\varpi^{-3}\mathbb B_0(\widetilde{\mathfrak k}_i)$; as above, the torsion terms have already been separated in \(\mathbb B_2\).
	From \eqref{B0},  it follows that the low-regularity terms are contained only in
	$-\varpi^{-3}\epsilon^2 \left(\frac{x_1} {\varpi} + f_1 \right)  a_0  \left(\varpi(\e z) {\mathfrak k}_i \right)_{zz}  $.
	By
	\begin{align}
	 &   -\varpi^{-3}\epsilon^2 \left(\frac{x_1} {\varpi} + f_1 \right)  a_0  \left(\varpi(\e z) {\mathfrak k}_i \right)_{zz}
	\nonumber\\
	={}&
	-\varpi^{-3}\epsilon^2 \left(\frac{x_1} {\varpi} + f_1 \right)  a_0  \Bigg\{     \epsilon^2 \varpi'' {\mathfrak k}_i +  2 \epsilon \varpi' \left[
	\epsilon\sum_{j=1}^2 {\mathfrak k}_{i,x_j}  \bigg(\frac{ \varpi'}{\varpi} x_j  -   \varpi f_j'\bigg) + {\mathfrak k}_{i,z} \right]
  	\nonumber
  	 \\[2mm]
	&   +\epsilon^2\varpi\left[\sum_{j=1}^2{\mathfrak k}_{i,x_j x_j}  \bigg(\frac{ \varpi'}{\varpi} x_j  -   \varpi f_j'\bigg)^2  + 2  {\mathfrak k}_{i,x_1 x_2} \bigg(\frac{ \varpi'}{\varpi} x_1  -   \varpi f_1'\bigg)\bigg(\frac{ \varpi'}{\varpi} x_2  -   \varpi f_2'\bigg) \right]
  	\nonumber
  	 \\[2mm]
	&  +2\epsilon \varpi\sum_{j=1}^2{\mathfrak k}_{i,x_j z} \bigg(\frac{ \varpi'}{\varpi} x_j  -   \varpi f_j'\bigg)
	\nonumber\\[1mm]
	&
	+
	\epsilon^2 \varpi
	\left[
	{\mathfrak k}_{i,x_1}\left(\frac{\varpi''}{\varpi}x_1-2\varpi'f_1'-\varpi f_1''\right)
	+{\mathfrak k}_{i,x_2}\left(\frac{\varpi''}{\varpi}x_2-2\varpi'f_2'-\varpi f_2''\right)
	\right]
  	+\varpi {\mathfrak k}_{i,zz}\Bigg\},
	\end{align}
		 we know that the less regular term is
	 \begin{align}  \label{B01ki}
		&
		\varpi^{-1}\epsilon^4 \left(\frac{x_1} {\varpi} + f_1 \right)  a_0
		\left({\mathfrak k}_{i,x_1}f_1''+{\mathfrak k}_{i,x_2}f_2''\right)
	  	-   \varpi^{-2}\epsilon^2 \left(\frac{x_1} {\varpi} + f_1 \right)  a_0 {\mathfrak k}_{i,zz}
	   	\nonumber
  	 	\\[2mm]
		={}&
		\varpi^{-1}\epsilon^4\left(\frac{x_1} {\varpi} + f_1 \right)  a_0
		\Big[
		\big( e_1{\mathrm z}_{i, x_1} + e_2\widehat{\mathrm z}_{i, x_1} \big)f_1''
		+\big( e_1{\mathrm z}_{i, x_2} + e_2\widehat{\mathrm z}_{i, x_2} \big)f_2''
		\Big]
		\nonumber
		\\[2mm]
		&-   \varpi^{-2}\epsilon^4 \left(\frac{x_1} {\varpi} + f_1 \right)  a_0  \big[ e_1''{\mathrm z}_i + e_2''\widehat{\mathrm z}_i \big]
	   \nonumber
  		 \\[2mm]
		: =& \epsilon\varpi^{-3}\mathbb B_{01}(\widetilde{\mathfrak k}_i).
	 	\end{align}
		 For convenience, we decompose the term $\epsilon\varpi^{-3}\mathbb B_{0}(\widetilde{\mathfrak k}_i)$ as
		 \begin{align}   \label{decompose of B0ki}
		 \epsilon\varpi^{-3}\mathbb B_{0}(\widetilde{\mathfrak k}_i) = \epsilon\varpi^{-3}\mathbb B_{01}(\widetilde{\mathfrak k}_i)+\epsilon \varpi^{-3}\mathbb B_{02}(\widetilde{\mathfrak k}_i).
		 \end{align}

Substituting \eqref{case-one-linear-terms},\eqref{case-one-z-terms}, \eqref{decompose of B2ki},  \eqref{B1-q-case-one-calculation} and \eqref{decompose of B0ki} into \eqref{SW0-case-one-master}, we obtain
\begin{align}\label{SW0-case-one-collected}
S_i(\mathrm{v}_1, \mathrm{v}_2)  &= \epsilon(\mathcal S^1)_i+
\epsilon(\mathcal S^2)_i+
\epsilon^2(\mathcal S^3)_i+
\epsilon^2(\mathcal S^4)_i
 -\epsilon \left[ \lambda_0e_1{\mathrm z}_i +  \hat\lambda_0e_2 \widehat{\mathrm z}_i \right] -\epsilon^3\varpi^{-2}\left[e_1''{\mathrm z}_i + e_2''\widehat{\mathrm z}_i \right]
	 		\nonumber\\[1mm]
& \quad 	+ \epsilon\mathbb B_1(\mathfrak k_i)
+\mathcal N_0^i \left(\epsilon\mathfrak k_1, \epsilon\mathfrak k_2\right) + \epsilon\mathbb{B}_{23} ({\mathfrak k}_i )
+    \underbrace{\epsilon\mathbb{B}_{21} ({\mathfrak k}_i )   +
 \varpi^{-3}\mathbb B_{01}(\widetilde U_i)  +\epsilon\varpi^{-3}\mathbb B_{01}(\widetilde{\mathfrak k}_i)}_{\text{low regular terms}}
	 \nonumber\\[1mm]
& \quad
 \underbrace{+\epsilon\mathbb{B}_{22} ({\mathfrak k}_i ) + \epsilon\varpi^{-3}\mathbb B_{02}(\widetilde{\mathfrak k}_i)
	+\varpi^{-3}\mathbb B_{02}(\widetilde U_i)}_{\text{be of order}~O(\epsilon^3)  }.
\end{align}
Note that the expression of $\epsilon(\mathcal S^1)_i+\epsilon(\mathcal S^2)_i, \epsilon^2(\mathcal S^3)_i,  \epsilon^2(\mathcal S^4)_i,   \varpi^{-3}\mathbb B_{01}(\widetilde U_i)  $ are given in \eqref{S1-system-odd}, \eqref{S3-system-odd}, \eqref{S4-system-even},  \eqref{expression of B01U1},
 and the expressions for the remaining terms in  \eqref{SW0-case-one-collected} have all been given in this section.

\subsection{The  third  approximate solution via eliminating the order-$\epsilon$ error}
In this part, we want to construct a correction function to eliminate the terms $\epsilon \mathcal S^1 = \left(\epsilon(\mathcal S^1)_1, \epsilon(\mathcal S^1)_2 \right)$ and $\epsilon \mathcal S^2 = \left(\epsilon(\mathcal S^2)_1, \epsilon(\mathcal S^2)_2 \right)$ in the error $\left(S_1(\mathrm{v}_1, \mathrm{v}_2), S_2(\mathrm{v}_1, \mathrm{v}_2)\right) $.

The stationarity relation \eqref{stationary} and $\varpi(\theta)=P^{\frac{1}{2}}(0,0,\theta)$ show that
\[
\frac{P_{t_1}(0,0,\theta)}{\varpi^2}=\frac{\kappa}{\sigma}.
\]
Using \(U_i=\alpha_iW\), we rewrite  $(\mathcal S^1)_i$ and $(\mathcal S^2)_i$ as
\begin{align}\label{S1-S2-system-simplified}
(\mathcal S^1)_i
=&
\alpha_i
\frac{\kappa}{\varpi}
\left(W_{x_1}+\frac1\sigma x_1W\right),
\nonumber\\[1mm]
(\mathcal S^2)_i
=&
\alpha_i\frac{\kappa}{\sigma}f_1W,
\qquad i=1,2.
\end{align}
We need solutions of
\begin{align}\label{Phi1-cancellation1}
	 \mathcal L_0^i(\Phi_1, \Phi_2)
	=-\left[(\mathcal S^1)_i+(\mathcal S^2)_i\right],
	\qquad i=1,2.
\end{align}

Denote
\[
T_k=(\partial_{x_k}U_1,\partial_{x_k}U_2)
=\left(\alpha_1 W_{x_k},  \alpha_2 W_{x_k}\right) ,
\qquad k=1,2.
\]
The problem \eqref{Phi1-cancellation1} is solvable provided that
\[
\int_{\mathbb R^{N-1}}(\mathcal S^1 + \mathcal S^2)\cdot T_k\,{\mathrm d}x=0,
\qquad k=1,2.
\]

Indeed, since \(\mathcal S^2\) is even and $T_k$ are odd,
\[
\int_{\mathbb R^{N-1}}\mathcal S^2\cdot T_k\,{\mathrm d}x=0,
\qquad k=1,2.
\]
By radial symmetry,
\[
\int_{\mathbb R^{N-1}}W_{x_1}W_{x_2}\,{\mathrm d}x=0,
\qquad
\int_{\mathbb R^{N-1}}x_1WW_{x_2}\,{\mathrm d}x=0.
\]
So
\[
\int_{\mathbb R^{N-1}}\mathcal S^1\cdot T_2\,{\mathrm d}x = 0
\]
For \(T_1\), from \eqref{S1-system-odd},
\begin{align}\label{projection-T1-step1}
	\int_{\mathbb R^{N-1}}\mathcal S^1\cdot T_1\,{\mathrm d}x
	=&
	\sum_{i=1}^2\alpha_i^2
	\left[
	\frac{\kappa}{\varpi}\int_{\mathbb R^{N-1}}W_{x_1}^2\,{\mathrm d}x
	+
	\frac{P_{t_1}}{\varpi^3}
	\int_{\mathbb R^{N-1}}x_1WW_{x_1}\,{\mathrm d}x
	\right] \nonumber\\
	=&
	\sum_{i=1}^2\alpha_i^2
	\left[
	\frac{\kappa}{\varpi}\int_{\mathbb R^{N-1}}W_{x_1}^2\,{\mathrm d}x
	-
	\frac{\kappa}{\varpi} \frac{1}{2\sigma}
	\int_{\mathbb R^{N-1}}W^2\,{\mathrm d}x
	\right] \nonumber\\
	=&
	\sum_{i=1}^2\alpha_i^2 \frac{\kappa}{\varpi}
	\left[
	\frac{1}{5-N}- \frac{1}{2\sigma}\right]
	\int_{\mathbb R^{N-1}}W^2\,{\mathrm d}x,
\end{align}
where we used the Pohozaev identity
\begin{align*}
	\frac{d-2}{2} \int_{\mathbb R^{d}} |\nabla W|^2\,{\mathrm d}x + \frac{d}{2}\int_{\mathbb R^{d}}W^2\,{\mathrm d}x = \frac{d}{4}\int_{\mathbb R^{d}}W^4\,{\mathrm d}x
\end{align*}
and the radial symmetry of $W$ in the last equation.
So, the problem \eqref{Phi1-cancellation1} is solvable provided that
\begin{align}\label{pohozaev-sigma-identity}
	\sigma=\frac{5-N}{2}.
\end{align}

Since
\[
\mathrm a \alpha_1 + \mathrm b \alpha_2
= \alpha_1(\mathrm a +\mathrm b \frac{\alpha_2}{\alpha_1})
= \alpha_1(\mathrm a -\mathrm b \frac{\mathrm a-3}{\mathrm b})
= 3\alpha_1
\]
and
\[
\mathrm b \alpha_1 + \mathrm c \alpha_2
= \alpha_2(\mathrm b \frac{\alpha_1}{\alpha_2}+ \mathrm c)
= \alpha_2(\mathrm b \frac{\mathrm b}{3 - \mathrm a} + \mathrm c )
= 3\alpha_2,
\]
we have
\[
\begin{pmatrix}
	\mathrm a & \mathrm b\\
	\mathrm b & \mathrm c
\end{pmatrix}
 \begin{pmatrix}
	\alpha_1\\
\alpha_2
\end{pmatrix}
=3  \begin{pmatrix}
	\alpha_1\\
\alpha_2
\end{pmatrix}.
\]
Thus, for every scalar function \(h\),

\begin{align}\label{alpha-reduction1}
\begin{cases}
	 \mathcal L_0^1\left(\alpha_1 h, \alpha_2 h\right)
	=&
	 \alpha_1\big(-\Delta_xh+h\big) - \left( \mathrm a \alpha_1 + \mathrm b \alpha_2\right) W^2
		   h \\
	&= \alpha_1 \big(-\Delta_xh+h - 3W^2 h \big)
	= \alpha_1\mathscr Lh;
	\\[3mm]
		 \mathcal L_0^2\left(\alpha_1 h, \alpha_2 h\right)
		 =&
	 \alpha_2\big(-\Delta_xh+h\big) -\left(\mathrm b \alpha_1 + \mathrm c \alpha_2\right)  W^2  h \\
	&= \alpha_2 \big(-\Delta_xh+h - 3W^2 h \big)
	= \alpha_2\mathscr Lh
	\end{cases}
\end{align}
where
 \begin{align}  \label{mathscr Lh}
\mathscr L(h) = -\Delta_xh+h - 3W^2 h.
\end{align}
So the solvability of \eqref{Phi1-cancellation1} is determined by the solvability following equations:
\begin{equation}\label{W1-W2-problems}
	\begin{split}
	\mathscr L(\mathfrak w_1)
	=&
	-\left(W_{x_1}+\frac1\sigma x_1W\right),
	\qquad
	\int_{\mathbb R^{N-1}}\mathfrak w_1W_{x_k}\,{\mathrm d}x=0,
	\quad k=1,2,
	\\[1mm]
	\mathscr L(\mathfrak w_2)
	=&
	-W,
	\qquad
	\int_{\mathbb R^{N-1}}\mathfrak w_2W_{x_k}\,{\mathrm d}x=0,
	\quad k=1,2.
\end{split}
\end{equation}
In fact, we have


\begin{equation}\label{W1-explicit-formula}
\mathfrak w_1(x_1, x_2)=
\frac1{5-N}\left(x_1W(x_1, x_2)+\frac12 |x|^2W_{x_1}(x_1, x_2)\right)
+c_1W_{x_1}(x_1, x_2),
\end{equation}
where the constant $c_1$ is uniquely determined by the orthogonality condition
\[
\int_{\mathbb R^{N-1}}\mathfrak w_1W_{x_1}\,{\mathrm d}x=0.
\]
Precisely,
\begin{equation}\label{c1-definition}
c_1=-
\frac{
\displaystyle\int_{\mathbb R^{N-1}}
\frac1{5-N}\left(x_1W+\frac12 |x|^2W_{x_1}\right)W_{x_1}\,{\mathrm d}x
}{
\displaystyle\int_{\mathbb R^{N-1}}W_{x_1}^2\,{\mathrm d}x
}.
\end{equation}
For $N=2$ and hence $d=1$, \eqref{W1-explicit-formula} reduces to the scalar formula corresponding to \cite[(2.22)]{delPKowWei1}, up to the sign convention of our residual operator.

By standard calculation, we have

\begin{equation}\label{W2-explicit-formula}
\mathfrak w_2(x_1, x_2)=\frac12 W(x_1, x_2)+\frac12 x\cdot\nabla W(x_1, x_2).
\end{equation}

Define
\begin{align}\label{Phi1-definition}
\Phi_i(x_1, x_2, z)
=&
\alpha_i
\left[
 {\mathbf b}_1(\epsilon z)\mathfrak w_1(x_1, x_2)
+f_1(\epsilon z){\mathbf b}_2(\epsilon z)\mathfrak w_2(x_1, x_2)
\right],
\qquad i=1,2,
\end{align}
where
\begin{align}
{\mathbf b}_1(\theta)=&\frac{\kappa(\theta)}{\varpi(\theta)},
\qquad
{\mathbf b}_2(\theta)=\frac{\kappa(\theta)}{\sigma}.
\end{align}
Then, by \eqref{alpha-reduction1} and \eqref{W1-W2-problems},
\begin{align}\label{Phi1-cancellation}
  \mathcal L_0^i(\Phi_1, \Phi_2)
=&
\alpha_i
\left[
 {\mathbf b}_1\mathscr L(\mathfrak w_1)
+f_1 {\mathbf b}_2\mathscr L(\mathfrak w_2)
\right]
\nonumber\\
=&
-\alpha_i
\left[
\frac{\kappa}{\varpi}
\left(W_{x_1}+\frac1\sigma x_1W\right)
+
\frac{\kappa}{\sigma}f_1W
\right]
=
-[(\mathcal S^1)_i+(\mathcal S^2)_i],
\qquad i=1,2.
\end{align}

Therefore we take
\begin{align}\label{second}
\left({\mathfrak v}_1, {\mathfrak v}_2\right) (x_1, x_2, z)	 =  (U_1, U_2) (x_1, x_2) +  \epsilon\left(\mathfrak k_1,  \mathfrak k_2\right) (x_1, x_2, z) + \epsilon\left(\Phi_1, \Phi_2\right)(x_1, x_2, z)
\end{align}
as {\bf the  third  approximate solution}. Now, we calculate $S\left({\mathfrak v}_1, {\mathfrak v}_2\right)$.

Since
\[
 \left({\mathfrak v}_1, {\mathfrak v}_2\right) = \left({\rm v}_1, {\rm v}_2\right) + \epsilon\left(\Phi_1, \Phi_2\right),
\]
the exact Taylor expansion at \( \left({\rm v}_1, {\rm v}_2\right) \) gives
\begin{align}\label{SW1-general-expansion}
S_i \left({\mathfrak v}_1, {\mathfrak v}_2\right)
={}&
 S_i\left({\rm v}_1, {\rm v}_2\right)
+\epsilon\mathcal L_1^i \left(\Phi_1, \Phi_2\right)
-\epsilon\varpi^{-2}\Phi_{i, zz}
\nonumber\\[2mm]
&+\epsilon\mathbb B_1(\Phi_i) +\epsilon\mathbb B_2(\Phi_i)
+\epsilon\varpi^{-3}\mathbb B_0(\widetilde\Phi_i)
+\mathcal N_1^i \left(\epsilon\Phi_1, \epsilon\Phi_2\right),\quad \quad i\neq j,~ i,j\in\{1,2\}.
\end{align}
Here
\begin{align}\label{Si7}
 & \mathcal L_1^i \left(\Phi_1, \Phi_2\right)
\nonumber\\
& :={}
-\Delta_x \Phi_i +\Phi_i
-3\mu_i{\rm v}_i^2 \Phi_i
-\beta{\rm v}_j^2 \Phi_i
-2\beta {\rm v}_i {\rm v}_j \Phi_j \nonumber\\
& ={}
\mathcal L_0^i \left(\Phi_1, \Phi_2\right)
-\Big[
3\mu_i\big(2U_i(\epsilon\mathfrak k_i)+(\epsilon\mathfrak k_i)^2\big)\Phi_i
+\beta\big(2U_j(\epsilon\mathfrak k_j)+(\epsilon\mathfrak k_j)^2\big)\Phi_i
\nonumber\\
&\hspace{18mm}
+2\beta\big(U_i(\epsilon\mathfrak k_j)+U_j(\epsilon\mathfrak k_i)
+(\epsilon\mathfrak k_i)(\epsilon\mathfrak k_j)\big)\Phi_j
\Big],    \nonumber\\
& ={}
\mathcal L_0^i \left(\Phi_1, \Phi_2\right)
\nonumber\\
& \quad \underbrace{
-\epsilon W \Big[
 \big(6\mu_i\alpha_i\mathfrak k_i + 2\beta\alpha_j \mathfrak k_j \big) \Phi_i
+2\beta(\alpha_i \mathfrak k_j +\alpha_j \mathfrak k_i) \Phi_j \Big]
-\epsilon^2\Big[ \big(3\mu_i (\mathfrak k_i)^2 + \beta(\mathfrak k_j)^2 \big) \Phi_i
+2\beta \mathfrak k_i\mathfrak k_j \Phi_j \Big]}_{:= \epsilon\mathscr S_{i, 7}}
\nonumber\\
& :=  \mathcal L_0^i \left(\Phi_1, \Phi_2\right)  +  \epsilon\mathscr S_{i, 7}
\quad i\neq j,~ i,j\in\{1,2\},
\end{align}
and the nonlinear remainder contains only the terms at least quadratic in $\left(\epsilon\Phi_1, \epsilon\Phi_2\right)$:
\begin{align}\label{NW0-Phi1}
\mathcal N_1^i \left(\epsilon\Phi_1, \epsilon\Phi_2\right)
:={}&
-\mu_i\left[
3{\rm v}_i(\epsilon\Phi_i)^2
+(\epsilon\Phi_i)^3
\right]
\nonumber\\[1mm]
&-\beta\left[
2{\rm v}_j(\epsilon\Phi_j)(\epsilon\Phi_i)
+{\rm v}_i(\epsilon\Phi_j)^2
+(\epsilon\Phi_j)^2(\epsilon\Phi_i)
\right]   \nonumber\\[1mm]
={}&
-\epsilon^2W\alpha_i\Bigg[
3\mu_i\alpha_i^2
\left(
 {\mathbf b}_1\mathfrak w_1
+f_1{\mathbf b}_2\mathfrak w_2
\right)^2 +\beta\alpha_j^2\left(
 {\mathbf b}_1\mathfrak w_1
+f_1{\mathbf b}_2\mathfrak w_2
\right)^2
\nonumber\\[1mm]
&  +2\beta\alpha_j^2  \left(
 {\mathbf b}_1\mathfrak w_1
+f_1{\mathbf b}_2\mathfrak w_2
\right)\left(
 {\mathbf b}_1\mathfrak w_1
+f_1{\mathbf b}_2\mathfrak w_2
\right)
\Bigg]
\nonumber\\[1mm]
&\underbrace{-\epsilon^3\left[
3\mu_i\mathfrak k_i\Phi_i^2
+2\beta \mathfrak k_j\Phi_i\Phi_j
+\beta \mathfrak k_i\Phi_j^2
+\mu_i\Phi_i^3
+\beta\Phi_i\Phi_j^2
\right]}_{\text{be of order $O(\e^3)$}},
\quad i\neq j,~ i,j\in\{1,2\}.
\end{align}

Using \eqref{Phi1-definition},
we  decompose $\mathcal N_1^i \left(\epsilon\Phi_1, \epsilon\Phi_2\right)$ as
\begin{align}   \label{decompose of N1phi}
\mathcal N_1^i \left(\epsilon\Phi_1, \epsilon\Phi_2\right) : = \epsilon^2{\mathscr S}_{i, 5} +   \epsilon^2{\mathscr S}_{i, 6},
\end{align}
where
\begin{align}  \label{Si5}
\epsilon^2{\mathscr S}_{i, 5} &  =  -6\epsilon^2W\alpha_i \left(\beta\alpha_j^2 +  \mu_i\alpha_i^2  \right)
{\mathbf b}_1{\mathbf b}_2\mathfrak w_2\mathfrak w_1 f_1 \nonumber\\
&  =  -6\epsilon^2W\alpha_i
{\mathbf b}_1{\mathbf b}_2\mathfrak w_2\mathfrak w_1 f_1 .
\end{align}
\begin{align}\label{Si6}
\epsilon^2{\mathscr S}_{i, 6}
={}&
-3\epsilon^2W\alpha_i \left(\beta\alpha_j^2 +  \mu_i\alpha_i^2  \right)
\left[
{\mathbf b}_1^2\mathfrak w_1^2
+f_1^2{\mathbf b}_2^2\mathfrak w_2^2
\right]
\nonumber\\[1mm]
&-\epsilon^3\left[
3\mu_i\mathfrak k_i\Phi_i^2
+2\beta \mathfrak k_j\Phi_i\Phi_j
+\beta \mathfrak k_i\Phi_j^2
+\mu_i\Phi_i^3
+\beta\Phi_i\Phi_j^2
\right]  \nonumber\\
={}&
-3\epsilon^2W\alpha_i
\left[
{\mathbf b}_1^2\mathfrak w_1^2
+f_1^2{\mathbf b}_2^2\mathfrak w_2^2
\right]
\nonumber\\[1mm]
&-\epsilon^3\left[
3\mu_i\mathfrak k_i\Phi_i^2
+2\beta \mathfrak k_j\Phi_i\Phi_j
+\beta \mathfrak k_i\Phi_j^2
+\mu_i\Phi_i^3
+\beta\Phi_i\Phi_j^2
\right],
\quad i\neq j,~ i,j\in\{1,2\}.
\end{align}

Using \eqref{Phi1-cancellation},  \eqref{decompose of N1phi}, \eqref{SW1-general-expansion} becomes
\begin{align}\label{SW1-after-cancellation}
 S_i \left({\mathfrak v}_1, {\mathfrak v}_2\right)
={}&
 S_i\left({\rm v}_1, {\rm v}_2\right)
-\epsilon\big[(\mathcal S^1)_i+(\mathcal S^2)_i\big]
-\epsilon\varpi^{-2}\Phi_{i, zz} + \epsilon\mathbb B_1(\Phi_i)
+\epsilon\varpi^{-3}\mathbb B_0(\widetilde\Phi_i)
\nonumber\\[1mm]
& +\epsilon\mathbb B_2(\Phi_i)
 + \epsilon^2{\mathscr S}_{i, 5} +   \epsilon^2{\mathscr S}_{i, 6} +  \epsilon^2 {\mathscr S}_{i, 7},
\quad i\neq j,~ i,j\in\{1,2\}.
\end{align}
By some calculations, we provide the following derivative facts.  In the formulas below all coefficients
are evaluated at \(\theta=\epsilon z\), and primes denote \(\theta\)-derivatives.  For \(k,l=1,2\),
\begin{align}\label{Phi1-derivatives}
\Phi_{i, x_k}
={}&
\alpha_i
\left[
{\mathbf b}_1\mathfrak w_{1,x_k}
+f_1{\mathbf b}_2\mathfrak w_{2,x_k}
\right],\quad \quad \quad \quad \,\,
\Phi_{i, x_kx_l}
={}
\alpha_i
\left[
{\mathbf b}_1\mathfrak w_{1,x_kx_l}
+f_1{\mathbf b}_2\mathfrak w_{2,x_kx_l}
\right],
\nonumber\\[2mm]
\Phi_{i, z}
={}&
\epsilon\alpha_i
\left[
{\mathbf b}_1'\mathfrak w_1
+\big(f_1'{\mathbf b}_2+f_1{\mathbf b}_2'\big)\mathfrak w_2
\right],
\quad \quad
\Phi_{i, x_kz}
={}
\epsilon\alpha_i
\left[
{\mathbf b}_1'\mathfrak w_{1,x_k}
+\big(f_1'{\mathbf b}_2+f_1{\mathbf b}_2'\big)\mathfrak w_{2,x_k}
\right],
\nonumber\\[2mm]
\Phi_{i, zz}
={}&
\epsilon^2\alpha_i
\left[
{\mathbf b}_1''\mathfrak w_1
+\big(f_1''{\mathbf b}_2+2f_1'{\mathbf b}_2'+f_1{\mathbf b}_2''\big)\mathfrak w_2
\right],
\qquad i=1,2.
\end{align}

\smallskip
\noindent$\clubsuit$
Recall
\begin{align}     \label{0B1new}
\mathbb{B}_1(v_i)  =   \epsilon \frac{\kappa}{\varpi}v_{i,x_1}  +
\epsilon\varpi^{-2}
\left(\frac{x_1}{\varpi}+f_1\right)P_{t_1}v_i = \epsilon  {\mathbf b}_1v_{i,x_1}  +
\epsilon {\mathbf b}_2
\left(\frac{x_1}{\varpi}+f_1\right)v_i
\end{align}
Substituting \eqref{Phi1-derivatives} into  \eqref{0B1new} , we obtain   the expression of
$\epsilon\mathbb B_1(\Phi_i)$
 \begin{align}   \label{decompose0B1new}
 \epsilon\mathbb B_1(\Phi_i) & = \epsilon^2 \alpha_i\Bigg\{
  {\mathbf b}_1
\left({\mathbf b}_1\mathfrak w_{1,x_1}
+f_1{\mathbf b}_2\mathfrak w_{2,x_1}\right)
+  {\mathbf b}_2
\left(\frac{x_1}{\varpi}+f_1\right)
\left({\mathbf b}_1\mathfrak w_1+f_1{\mathbf b}_2\mathfrak w_2\right)
\Bigg\}
  \nonumber\\[1mm]
& =:   \epsilon^2{\mathscr S}_{i, 1} +   \epsilon^2{\mathscr S}_{i, 2},
 \end{align}
 where
 \begin{align}\label{Si1}
  \epsilon^2{\mathscr S}_{i, 1}  =  \epsilon^2 \alpha_i\left\{
{\mathbf b}_1{\mathbf b}_2\mathfrak w_{2,x_1}f_1
+
 {\mathbf b}_1  {\mathbf b}_2\mathfrak w_1  f_1 +  \frac{{\mathbf b}_2^2}{\varpi}\mathfrak w_2 x_1  f_1
\right\},
 \end{align}
 and
  \begin{align}   \label{B1-expanded}
  \epsilon^2{\mathscr S}_{i, 2}  = \epsilon^2 \alpha_i\left\{
{\mathbf b}_1^2\mathfrak w_{1,x_1}
+
  {\mathbf b}_2^2\mathfrak w_2  f_1^2 +  \frac{{\mathbf b}_1  {\mathbf b}_2}{\varpi}\mathfrak w_1 x_1
\right\}.
 \end{align}

\smallskip
\noindent$\clubsuit$
Moreover, we have
\begin{align}\label{Phi1-B1-expanded}
 \epsilon\mathbb B_2(\Phi_i)
={}&
\alpha_i\epsilon^3\Bigg\{
\frac{\kappa^2}{\varpi}
\left(\frac{x_1}{\varpi}+f_1\right)
\left({\mathbf b}_1\mathfrak w_{1,x_1}
+f_1{\mathbf b}_2\mathfrak w_{2,x_1}\right)
\nonumber\\[1mm]
&\hspace{7mm}
-\frac1{\varpi^2}
\bigg[
\left(\frac{\varpi'}{\varpi}x_1+\tau x_2-\varpi q_1\right)^2
\left({\mathbf b}_1\mathfrak w_{1,x_1x_1}
+f_1{\mathbf b}_2\mathfrak w_{2,x_1x_1}\right)
\nonumber\\
&\hspace{18mm}
+\left(\frac{\varpi'}{\varpi}x_2-\tau x_1-\varpi q_2\right)^2
\left({\mathbf b}_1\mathfrak w_{1,x_2x_2}
+f_1{\mathbf b}_2\mathfrak w_{2,x_2x_2}\right)
\bigg]
\nonumber\\
&\hspace{7mm}
-\frac{2}{\varpi^2}
\left(\frac{\varpi'}{\varpi}x_1+\tau x_2-\varpi q_1\right)
\left(\frac{\varpi'}{\varpi}x_2-\tau x_1-\varpi q_2\right)
\left({\mathbf b}_1\mathfrak w_{1,x_1x_2}
+f_1{\mathbf b}_2\mathfrak w_{2,x_1x_2}\right)
\nonumber\\
&\hspace{7mm}
-\frac{2}{\varpi^2}
\Bigg[
\left(\frac{\varpi'}{\varpi}x_1+\tau x_2-\varpi q_1\right)
\left[
{\mathbf b}_1'\mathfrak w_{1,x_1}
+\big(f_1'{\mathbf b}_2+f_1{\mathbf b}_2'\big)\mathfrak w_{2,x_1}
\right]
\nonumber\\
&\hspace{18mm}
+\left(\frac{\varpi'}{\varpi}x_2-\tau x_1-\varpi q_2\right)
\left[
{\mathbf b}_1'\mathfrak w_{1,x_2}
+\big(f_1'{\mathbf b}_2+f_1{\mathbf b}_2'\big)\mathfrak w_{2,x_2}
\right]
\Bigg]
\nonumber\\
&\hspace{7mm}
-\frac1{\varpi^2}
\Bigg\{
\left[
\left(\frac{\varpi''}{\varpi}-\tau^2\right)x_1
+\left(2\tau\frac{\varpi'}{\varpi}+\tau'\right)x_2
-2\varpi'q_1-\varpi(q_1'+\tau q_2)
\right]
\left({\mathbf b}_1\mathfrak w_{1,x_1}
+f_1{\mathbf b}_2\mathfrak w_{2,x_1}\right)
\nonumber\\
&\hspace{18mm}
+\left[
\left(\frac{\varpi''}{\varpi}-\tau^2\right)x_2
-\left(2\tau\frac{\varpi'}{\varpi}+\tau'\right)x_1
-2\varpi'q_2-\varpi(q_2'-\tau q_1)
\right]
\left({\mathbf b}_1\mathfrak w_{1,x_2}
+f_1{\mathbf b}_2\mathfrak w_{2,x_2}\right)
\Bigg\}
\nonumber\\
&\hspace{7mm}
-\frac{\varpi''}{\varpi^3}
\left({\mathbf b}_1\mathfrak w_1+f_1{\mathbf b}_2\mathfrak w_2\right)
\nonumber\\
&\hspace{7mm}
-\frac{2\varpi'}{\varpi^3}
\bigg[
\left(\frac{\varpi'}{\varpi}x_1+\tau x_2-\varpi q_1\right)
\left({\mathbf b}_1\mathfrak w_{1,x_1}
+f_1{\mathbf b}_2\mathfrak w_{2,x_1}\right)
\nonumber\\
&\hspace{18mm}
+\left(\frac{\varpi'}{\varpi}x_2-\tau x_1-\varpi q_2\right)
\left({\mathbf b}_1\mathfrak w_{1,x_2}
+f_1{\mathbf b}_2\mathfrak w_{2,x_2}\right)
\bigg]
\nonumber\\
&\hspace{7mm}
-\frac{2\varpi'}{\varpi^3}
\left[
{\mathbf b}_1'\mathfrak w_1
+\big(f_1'{\mathbf b}_2+f_1{\mathbf b}_2'\big)\mathfrak w_2
\right]
+\frac{P_{t_1t_1}}{2\varpi^2}
\left(\frac{x_1}{\varpi}+f_1\right)^2
\left({\mathbf b}_1\mathfrak w_1+f_1{\mathbf b}_2\mathfrak w_2\right)
\nonumber\\
&\hspace{7mm}
+\frac{P_{t_1t_2}}{\varpi^2}
\left(\frac{x_1}{\varpi}+f_1\right)
\left(\frac{x_2}{\varpi}+f_2\right)
\left({\mathbf b}_1\mathfrak w_1+f_1{\mathbf b}_2\mathfrak w_2\right)
+\frac{P_{t_2t_2}}{2\varpi^2}
\left(\frac{x_2}{\varpi}+f_2\right)^2
\left({\mathbf b}_1\mathfrak w_1+f_1{\mathbf b}_2\mathfrak w_2\right)
\Bigg\}  \nonumber\\
&=: \epsilon^3{\mathscr S}_{i, 3}
+ \epsilon^3{\mathscr S}_{i, 4},
\qquad i=1,2.
\end{align}
where
\begin{align}  \label{mathscr 31i}
\epsilon^3{\mathscr S}_{i, 3}  ={}&
\frac{\alpha_i\epsilon^3}{\varpi}
\Big[
(q_1'+\tau q_2)
\left({\mathbf b}_1\mathfrak w_{1,x_1}
+f_1{\mathbf b}_2\mathfrak w_{2,x_1}\right)
+(q_2'-\tau q_1)
\left({\mathbf b}_1\mathfrak w_{1,x_2}
+f_1{\mathbf b}_2\mathfrak w_{2,x_2}\right)
\Big].
\end{align}
\begin{align}
\epsilon^3{\mathscr S}_{i, 4}
={}&
\alpha_i\epsilon^3\Bigg\{
\frac{\kappa^2}{\varpi}
\left(\frac{x_1}{\varpi}+f_1\right)
\left({\mathbf b}_1\mathfrak w_{1,x_1}
+f_1{\mathbf b}_2\mathfrak w_{2,x_1}\right)
\nonumber\\[1mm]
&\hspace{7mm}
-\frac1{\varpi^2}
\bigg[
\left(\frac{\varpi'}{\varpi}x_1+\tau x_2-\varpi q_1\right)^2
\left({\mathbf b}_1\mathfrak w_{1,x_1x_1}
+f_1{\mathbf b}_2\mathfrak w_{2,x_1x_1}\right)
\nonumber\\
&\hspace{18mm}
+\left(\frac{\varpi'}{\varpi}x_2-\tau x_1-\varpi q_2\right)^2
\left({\mathbf b}_1\mathfrak w_{1,x_2x_2}
+f_1{\mathbf b}_2\mathfrak w_{2,x_2x_2}\right)
\bigg]
\nonumber\\
&\hspace{7mm}
-\frac{2}{\varpi^2}
\left(\frac{\varpi'}{\varpi}x_1+\tau x_2-\varpi q_1\right)
\left(\frac{\varpi'}{\varpi}x_2-\tau x_1-\varpi q_2\right)
\left({\mathbf b}_1\mathfrak w_{1,x_1x_2}
+f_1{\mathbf b}_2\mathfrak w_{2,x_1x_2}\right)
\nonumber\\
&\hspace{7mm}
-\frac{2}{\varpi^2}
\Bigg[
\left(\frac{\varpi'}{\varpi}x_1+\tau x_2-\varpi q_1\right)
\left[
{\mathbf b}_1'\mathfrak w_{1,x_1}
+\big(f_1'{\mathbf b}_2+f_1{\mathbf b}_2'\big)\mathfrak w_{2,x_1}
\right]
\nonumber\\
&\hspace{18mm}
+\left(\frac{\varpi'}{\varpi}x_2-\tau x_1-\varpi q_2\right)
\left[
{\mathbf b}_1'\mathfrak w_{1,x_2}
+\big(f_1'{\mathbf b}_2+f_1{\mathbf b}_2'\big)\mathfrak w_{2,x_2}
\right]
\Bigg]
\nonumber\\
&\hspace{7mm}
-\frac1{\varpi^2}
\Bigg\{
\left[
\left(\frac{\varpi''}{\varpi}-\tau^2\right)x_1
+\left(2\tau\frac{\varpi'}{\varpi}+\tau'\right)x_2
-2\varpi'q_1
\right]
\left({\mathbf b}_1\mathfrak w_{1,x_1}
+f_1{\mathbf b}_2\mathfrak w_{2,x_1}\right)
\nonumber\\
&\hspace{18mm}
+\left[
\left(\frac{\varpi''}{\varpi}-\tau^2\right)x_2
-\left(2\tau\frac{\varpi'}{\varpi}+\tau'\right)x_1
-2\varpi'q_2
\right]
\left({\mathbf b}_1\mathfrak w_{1,x_2}
+f_1{\mathbf b}_2\mathfrak w_{2,x_2}\right)
\Bigg\}
\nonumber\\
&\hspace{7mm}
-\frac{\varpi''}{\varpi^3}
\left({\mathbf b}_1\mathfrak w_1+f_1{\mathbf b}_2\mathfrak w_2\right)
\nonumber\\
&\hspace{7mm}
-\frac{2\varpi'}{\varpi^3}
\bigg[
\left(\frac{\varpi'}{\varpi}x_1+\tau x_2-\varpi q_1\right)
\left({\mathbf b}_1\mathfrak w_{1,x_1}
+f_1{\mathbf b}_2\mathfrak w_{2,x_1}\right)
\nonumber\\
&\hspace{18mm}
+\left(\frac{\varpi'}{\varpi}x_2-\tau x_1-\varpi q_2\right)
\left({\mathbf b}_1\mathfrak w_{1,x_2}
+f_1{\mathbf b}_2\mathfrak w_{2,x_2}\right)
\bigg]
\nonumber\\
&\hspace{7mm}
-\frac{2\varpi'}{\varpi^3}
\left[
{\mathbf b}_1'\mathfrak w_1
+\big(f_1'{\mathbf b}_2+f_1{\mathbf b}_2'\big)\mathfrak w_2
\right]
\nonumber\\
&\hspace{7mm}
+\frac{P_{t_1t_1}}{2\varpi^2}
\left(\frac{x_1}{\varpi}+f_1\right)^2
\left({\mathbf b}_1\mathfrak w_1+f_1{\mathbf b}_2\mathfrak w_2\right)
\nonumber\\
&\hspace{7mm}
+\frac{P_{t_1t_2}}{\varpi^2}
\left(\frac{x_1}{\varpi}+f_1\right)
\left(\frac{x_2}{\varpi}+f_2\right)
\left({\mathbf b}_1\mathfrak w_1+f_1{\mathbf b}_2\mathfrak w_2\right)
\nonumber\\
&\hspace{7mm}
+\frac{P_{t_2t_2}}{2\varpi^2}
\left(\frac{x_2}{\varpi}+f_2\right)^2
\left({\mathbf b}_1\mathfrak w_1+f_1{\mathbf b}_2\mathfrak w_2\right)
\Bigg\},
\quad i=1,2.
\end{align}
 Finally, we extract the  less regular  term from $\epsilon\varpi^{-3}\mathbb B_0(\widetilde\Phi_i).$ By the definition of  $\mathbb B_0$ given in \eqref{B0}, we know that the   less regular  terms contained  in $\epsilon\varpi^{-3}\mathbb B_0(\widetilde\Phi_i)$     are
\begin{align} \label{B01tildePhi}
& \varpi^{-1}\epsilon^4 \left(\frac{x_1} {\varpi} + f_1 \right)  a_0
\left(\Phi_{i,x_1}f_1''+\Phi_{i,x_2}f_2''\right)    - \varpi^{-2}\epsilon^2 \left(\frac{x_1} {\varpi} + f_1 \right)  a_0\Phi_{i, zz}
\nonumber\\
& = \varpi^{-1}\epsilon^4 \left(\frac{x_1} {\varpi} + f_1 \right)  a_0
\left(\Phi_{i,x_1}f_1''+\Phi_{i,x_2}f_2''\right)
\nonumber\\
&  \quad
   - \varpi^{-2}\epsilon^4 \left(\frac{x_1} {\varpi} + f_1 \right)  a_0\alpha_i
\left[
{\mathbf b}_1''\mathfrak w_1
+\big(f_1''{\mathbf b}_2+2f_1'{\mathbf b}_2'+f_1{\mathbf b}_2''\big)\mathfrak w_2
\right],
 \nonumber\\
& : = \epsilon\varpi^{-3}\mathbb B_{01}(\widetilde\Phi_i).
\end{align}
   We now decompose this term as
   \begin{align}
   \epsilon\varpi^{-3}\mathbb B_0(\widetilde\Phi_i) =  \epsilon\varpi^{-3}\mathbb B_{01}(\widetilde\Phi_i)   +\epsilon\varpi^{-3}\mathbb B_{02}(\widetilde\Phi_i).
   \end{align}

Combining \eqref{SW0-case-one-collected}, \eqref{SW1-after-cancellation}, \eqref{decompose0B1new}, \eqref{Phi1-B1-expanded}, \eqref{decompose of B2ki} and \eqref{decompose of B0ki}, we get
\begin{align}\label{SW1-case-two-S1-component}
 S_i \left({\mathfrak v}_1, {\mathfrak v}_2\right) &=
\epsilon^2(\mathcal S^3)_i+
\epsilon^2(\mathcal S^4)_i  +  \epsilon^2{\mathscr S}_{i, 1} +   \epsilon^2{\mathscr S}_{i, 2} +\epsilon^2{\mathscr S}_{i, 5} +   \epsilon^2{\mathscr S}_{i, 6}+\epsilon^2 {\mathscr S}_{i, 7}
-\epsilon\varpi^{-2}\Phi_{i,zz}
		\nonumber\\[1mm]
& \quad
 -\epsilon \left[ \lambda_0e_1{\mathrm z}_i +  \hat\lambda_0e_2 \widehat{\mathrm z}_i \right] -\epsilon^3\varpi^{-2}\left[e_1''{\mathrm z}_i + e_2''\widehat{\mathrm z}_i \right]   + \epsilon\mathbb B_1(\mathfrak k_i)
+\mathcal N_0^i \left(\epsilon\mathfrak k_1, \epsilon\mathfrak k_2\right)+ \epsilon\mathbb{B}_{23} ({\mathfrak k}_i )
 		\nonumber\\[1mm]
& \quad 	+    \underbrace{\epsilon\mathbb{B}_{21} ({\mathfrak k}_i )   +
 \varpi^{-3}\mathbb B_{01}(\widetilde U_i)  +\epsilon\varpi^{-3}\mathbb B_{01}(\widetilde{\mathfrak k}_i)+\epsilon^3{\mathscr S}_{i, 3} +\epsilon\varpi^{-3}\mathbb B_{01}(\widetilde\Phi_i)}_{\text{low regular terms}}
 \nonumber\\[1mm]
& \quad
 \underbrace{+\epsilon\varpi^{-3}\mathbb B_{02}(\widetilde\Phi_i)
 +\epsilon\mathbb{B}_{22} ({\mathfrak k}_i ) + \epsilon\varpi^{-3}\mathbb B_{02}(\widetilde{\mathfrak k}_i)
	+\varpi^{-3}\mathbb B_{02}(\widetilde U_i) +\epsilon^3{\mathscr S}_{i, 4}}_{\text{be of order}~O(\epsilon^3)  }, \, \, \,  i =1, 2.
\end{align}

\medskip

\section{The gluing procedure to derive the projected form of equation  (\ref{ellptic system-1})}
\label{Section5}

\subsection{ The gluing procedure} \label{Section5.1}\

The gluing method from \cite{delPKowWei1} will be used to transform problem \eqref{ellptic system-1} in ${\mathbb R}^3$
into a projected version on the infinite strip ${\mathfrak S}$, in which we can use the local coordinates $(x_1, x_2, z)$ in \eqref{definition of x1x2}.
We define a smooth cut-off function
$
\eta_{3\delta}^{\epsilon}(|(s_1, s_2)|) \,=\, \eta_{3\delta}(\epsilon \sqrt{s_1^2+ s_2^2}),
$
where $\eta_{\delta}(t)$ is given by
$$
\eta_{\delta}(t) \,=\, 1\ \mbox{ for }\ 0\leq t\leq \delta
\qquad \mbox{and}\qquad
\eta_{\delta}(t) \,=\, 0
\ \mbox{ for }\ t>2\delta,
$$
for any fixed $\delta\leq \frac{\delta_0}{100}$ with small $\delta_0$ given in (\ref{fermi}).
For problem \eqref{ellptic system-1}, the global approximation $\left(\mathbf{v}_1(y), \mathbf{v}_2(y)\right)$ on the whole space ${\mathbb R}^3$ can be defined simply in the form
\begin{equation}\label{defofbfU}
	\mathbf{v}_i(y) \,=\,
	\eta_{3\delta}^\epsilon\left(\sqrt{s_1^2+ s_2^2}\right) \varpi(\epsilon z){\mathfrak v}_i(x_1, x_2, z), \quad \forall\,y \in {\mathbb R}^3,
\end{equation}
where the local approximate solution $\left({\mathfrak v}_1,    {\mathfrak v}_2\right)(x_1, x_2, z)$ is defined in \eqref{second} and the relations between $y$, $(s_1, s_2,  z)$ and $ (x_1, x_2,z)$
are given in \eqref{fermi},  \eqref{definitionofy}, \eqref{s12z}, \eqref{definition of x1x2}.

\medskip
For a perturbation term
\begin{align} \label{varPsi12}
	\left(\varPsi_1, \varPsi_2 \right)(y), ~\text{with}~ \varPsi_i(y)= \eta_{3\delta}^{\epsilon}(\sqrt{s_1^2+ s_2^2}){\tilde\phi}_i(y) + {\tilde\psi}_i(y), \, i=1,2, \end{align}
the  vector-valued function
$$\left(\tilde{v}_1, \tilde{v}_2\right)(y) \,=\,  \left(\mathbf{v}_1, \mathbf{v}_2\right)(y)+\left(\varPsi_1, \varPsi_2 \right)(y)$$
satisfies (\ref{ellptic system-1}) if the pairs $({{\tilde\phi}_1}, {{ \tilde \phi}_2}), ({{\tilde\psi}_1}, {{ \tilde \psi}_2})$ satisfy the following coupled system:
\begin{align}
	\eta_{3\delta}^{\epsilon}\mathbf{L}_i({{\tilde\phi}_1}, {{ \tilde \phi}_2})
	\,=\,
	\eta_{\delta}^{\epsilon}\Big[-{\mathcal E}_i
	+ \mathbf{N}_i\big(\varPsi_1, \varPsi_2\big)
	-3\mu_i\,\mathbf{v}_i^2 {\tilde\psi}_i-\beta \mathbf{v}_j^2{\tilde\psi}_i
	-2\beta \mathbf{v}_i\mathbf{v}_j{\tilde\psi}_j\Big],
	\label{equivalent-system-1}
\end{align}
\begin{align} \label{equivalent-system-2}
	\Delta \tilde \psi_i-   P(\e y) \tilde \psi_i + (1-\eta_{\delta}^{\epsilon}) \left[3\mu_i\mathbf{v}_i^2 \, {\tilde\psi}_i +\beta \mathbf{v}_j^2{\tilde\psi}_i
	+2\beta \mathbf{v}_i\mathbf{v}_j{\tilde\psi}_j \right]  & \,=\, -\epsilon^2 [\Delta \eta_{3\delta}]_{\epsilon y}{ \tilde \phi}_i-2\epsilon [\nabla \eta_{3\delta}]_{\epsilon y} \cdot
	\nabla{\tilde\phi}_i
	-(1-\eta_{\delta}^{\epsilon}){\mathcal E}_i
	\nonumber
	\\[2mm]
	&\quad +(1-\eta_{\delta}^{\epsilon})\mathbf{N}_i\big(\varPsi_1, \varPsi_2\big),
\end{align}
with
\begin{align*}
	\mathbf{L}_i({{\tilde\phi}_1}, {{ \tilde \phi}_2}) \,=\, \Delta{\tilde\phi}_i -  P(\e y){\tilde\phi}_i +3\mu_i\mathbf{v}_i^2{\tilde\phi}_i +\beta \mathbf{v}_j^2{\tilde\phi}_i
	+2\beta \mathbf{v}_i\mathbf{v}_j{\tilde\phi}_j,
\end{align*}
\begin{align*}
	{\mathcal E}_i \,=\, \Delta \mathbf{v}_i -   P(\e y)\mathbf{v}_i+\mu_i \mathbf{v}_i^3 +\beta \mathbf{v}_j^2 \mathbf{v}_i,
\end{align*}
and
\begin{align}
	\mathbf{N}_i\big(\varPsi_1, \varPsi_2\big)
	:={}&-\mu_i\left(3\mathbf{v}_i\varPsi_i^2+\varPsi_i^3\right)
	-\beta\left(
	2\mathbf{v}_j\varPsi_j\varPsi_i
	+\mathbf{v}_i\varPsi_j^2
	+\varPsi_j^2\varPsi_i
	\right),
\end{align}
for $i\neq j,~ i,j\in\{1,2\}$.
The term ${ {\mathcal E}}= \left({{\mathcal E}}_1,  {{\mathcal E}}_2 \right)$ can be locally recast in $(x_1, x_2, z)$ coordinate system by the relation
\begin{equation}\label{errorrelationinterior}
	{{\mathcal E}}_i (y)\,=\, -\varpi^3(\e z)\, S_i \left({\mathfrak v}_1, {\mathfrak v}_2\right), \quad \text{for $\epsilon\sqrt{s_1^2+ s_2^2}\leq 10\delta$ and $i=1,2$},
\end{equation}
where for the explicit expression of  $S_i \left({\mathfrak v}_1, {\mathfrak v}_2\right)$, the reader can refer to \eqref{SW1-case-two-S1-component}.

First, given a small $ \tilde {\phi}_i$ satisfying the following decay property
\begin{equation}\label{decay-assumption}
	|\nabla {\tilde\phi}_i|\,+\, |{\tilde\phi}_i|\,\leq\, e^{- { \upsilon_1\, \delta}/{\epsilon}}, \, \, \, \, \mbox{for}\, \, \, \sqrt{s_1^2+ s_2^2}>\delta/\epsilon, \, \, i=1,2,
\end{equation}
where $\upsilon_1$ is a very small positive constant, we will solve system (\ref{equivalent-system-2}).
Note that the nonlinear operator $\mathbf{N}$ has a power-like behaviour with power greater than one, and a direct application of contraction mapping principle yields
that (\ref{equivalent-system-2}) has a unique (small) solution $\left({\tilde\psi}_1, {\tilde\psi}_2\right),  {\tilde\psi}_i \,=\, {\tilde\psi}_i({\tilde\phi}_1, {\tilde\phi}_2)$ with
\begin{equation}\label{contraction-varphi}
	\|{\tilde\psi}_i({\tilde\phi}_1, {\tilde\phi}_2)\|_{L^{\infty}}\,\leq \, C\, \epsilon \lf[\sum_{i=1}^2 \|{\tilde\phi}_i\|_{L^{\infty}(\sqrt{s_1^2+ s_2^2}>\frac{\delta}{\epsilon})}\,+\, \sum_{i=1}^2 \|\nabla {\tilde\phi}_i\|_{L^{\infty}(\sqrt{s_1^2+ s_2^2}>\frac{\delta}{\epsilon})}\ri]\,+\,
	e^{-\frac{ \upsilon_2 \delta}{\epsilon}}, \, \, i =1,2,
\end{equation}
where $\sqrt{s_1^2+ s_2^2}>\delta/\epsilon$ denotes the complement of $\delta/\epsilon$-neighbourhood of
$\Gamma_\epsilon$ and $\upsilon_2$ denotes a small positive constant.
Moreover, the nonlinear operator $\tilde {\psi}_i$ satisfies a Lipschitz condition of the form
\begin{align*}
	&\|{\tilde\psi}_i({\tilde\phi}_{1,1}, {\tilde\phi}_{2,1})   -{\tilde\psi}_i({\tilde\phi}_{1,2}, {\tilde\phi}_{2,2})\|_{L^{\infty}}
	\nonumber \\[2mm]
	&\leq
	C\epsilon \sum_{i=1}^2\lf[ \|{\tilde\phi}_{i,1}-{\tilde\phi}_{i,2}\|_{L^{\infty}(\sqrt{s_1^2+ s_2^2}>\delta/\epsilon)}+\|\nabla {\tilde\phi}_{i,1}-\nabla {\tilde\phi}_{i,2}\|_{L^{\infty}(\sqrt{s_1^2+ s_2^2}>
		\delta/\epsilon)}\ri].
\end{align*}

Therefore, after solving (\ref{equivalent-system-2}),
we can concern (\ref{equivalent-system-1}) as a local nonlinear problem involving  $\left({\tilde\psi}_1, {\tilde\psi}_2\right),  {\tilde\psi}_i \,=\, {\tilde\psi}_i({\tilde\phi}_1, {\tilde\phi}_2)$,
which can be expressed in local coordinates $(x_1, x_2, z)$.
Using Fermi coordinates \eqref{fermi}, \eqref{definitionofy} and the calculations in Section \ref{Section3}, especially \eqref{expansion of P}, \eqref{definition of x1x2},   \eqref{equation in cotdinates x1x2z},   \eqref{0B1} and \eqref{B1}, we give the following lemma.
\begin{lemma}
	By the relation
	\begin{align}
		{\tilde\phi}_i(y) = \varpi(\epsilon z) \phi_i(x_1, x_2, z), \quad \text{for $\epsilon\sqrt{s_1^2+ s_2^2}\leq 10\delta$},
		\label{relation betwen tildephi and phi}
	\end{align}
	we have
	\begin{align}
		\tilde{\mathcal L}_i \left(\phi_1, \phi_2\right)
		\,=\,
		\frac{1}{\varpi^3}\mathbf{L}_i({\tilde\phi}_1, {\tilde\phi}_2), \quad \text{for $\epsilon\sqrt{s_1^2+ s_2^2}\leq 10\delta$},
	\end{align}
	where
	\begin{align}\label{expression of mathcal L}
		\tilde{\mathcal L}_i \left(\phi_1, \phi_2\right) \,=\, L_i(\phi_1, \phi_2) \ -\ \chi(\epsilon|(s_1, s_2)|) \big[\, \mathbb B_1(\phi_i)+ \mathbb B_2(\phi_i)+ \varpi^{-3}\mathbb B_0(\tilde\phi_i)\,\big],
	\end{align}
	with
	\begin{align}\label{definition of L2operator}
		L_i(\phi_1, \phi_2) =   \varpi^{-2}\phi_{i, zz}   + \phi_{i, x_1x_1} +\phi_{i, x_2x_2} - \phi_i+ (\eta_{3\delta}^{\epsilon}(|s|))^2\bigl[3\mu_i{\mathfrak v}_i^2 \phi_i+ \beta {\mathfrak v}_j^2 \phi_i
		+2\beta  {\mathfrak v}_i {\mathfrak v}_j\phi_j\bigr].
	\end{align}
	In the above, the smooth cut-off function $\chi (r)$ is given by
	$$
	\chi(t) \,=\, 1, \quad \text{if}~t<10\delta, \qquad \chi(t) \,=\, 0, \quad\text{if}\ t>20\delta,
	$$
	and the operators $\mathbb B_i, i =0,1,2$  have been given in \eqref{B0}, \eqref{0B1}, \eqref{B1}.
	On the other hand, for the local form of the nonlinear part, we denote by the notation
	\begin{align}\label{Nmathcal0}
		{\mathcal N}_i(\phi_1, \phi_2)
		\,=\,
		\frac{1}{\varpi^3}\left[\,  \mathbf{N}_i\big(\varPsi_1, \varPsi_2\big)- 3\mu_i\,\mathbf{v}_i^2 {\tilde\psi}_i-\beta \mathbf{v}_j^2{\tilde\psi}_i
		-2\beta \mathbf{v}_i\mathbf{v}_j{\tilde\psi}_j \,\right],
		\quad \text{for $\epsilon\sqrt{s_1^2+ s_2^2}\leq 10\delta$},
	\end{align}
	where $(\varPsi_1, \varPsi_2)$  is defined in  \eqref{varPsi12}  and ${\tilde\psi}_i$ is concerned as an operator of $(\tilde\phi_1, \tilde\phi_2)$.
\end{lemma}

\medskip
Note that the approximate solution $(\mathbf{v}_1, \mathbf{v}_2)$ has unknown parameter pair $(f_1, f_2, e_1, e_2)$, see \eqref{defofbfU}.
We will deal with the following projected problem:
for given $(f_1, f_2, e_1, e_2)$ with constraints in \eqref{constraint-f}-\eqref{constraint-e}, finding
functions $(\phi_1, \phi_2)\in H^2({\mathfrak S}) \times H^2({\mathfrak S}) $, \, and $c_1(\cdot), c_2(\cdot), d_1(\cdot), d_2(\cdot) \in L^2(0, \ell/\epsilon)$,
such that
\begin{align} \label{project 6.13}
	\tilde{\mathcal L}_i \left(\phi_1, \phi_2\right) & \,=\, \eta_\delta^\epsilon(|(s_1,s_2)|) \Big[-\frac{1}{\varpi^3}{\mathcal E}_i +  {\mathcal N}_i(\phi_1, \phi_2)\Big]
	\nonumber\\[1mm]
	& \quad
	+ \chi(\epsilon|(s_1, s_2)|)\left[\sum_{k=1}^2c_k(z)U_{i, x_k} + d_1(z)  {\mathrm z}_i + d_2(z)  \hat{\mathrm z}_i\right], \quad \text{for}\,(x_1, x_2, z)\in \mathfrak S,
\end{align}

\begin{equation}
	\phi_i(x_1, x_2, 0)\,=\, \phi_i(x_1, x_2,  \ell/\epsilon), \qquad \phi_{i,z} (x_1, x_2, 0) \,=\, \phi_{i,z}(x_1, x_2, \ell/\epsilon),
	\quad
	(x_1, x_2) \in \R^2,
	\label{periodic condition}
\end{equation}

\begin{align}
	\label{projectedproblem3}
	\sum_{i=1}^2 \int_{\R^2}\phi_i(x_1, x_2, z){\mathrm z}_i \,{\mathrm d}x  & =\sum_{i=1}^2 \int_{\R^2}\phi_i(x_1, x_2, z)\hat{\mathrm z}_i \,{\mathrm d}x \nonumber
	\\[2mm]
	&\,=\,  \sum_{i=1}^2\int_{\R^2}\phi_i(x_1, x_2, z) U_{i, x_k} \,{\mathrm d}x
	\,=\, 0, \quad k =1,2, \, \,  z\in (0, \frac\ell\epsilon),
\end{align}
where the definition of $\mathfrak S$ has been given in \eqref{huaxies} and we used  ${\mathrm d} x$ to denote ${\mathrm d} x_1\,{\mathrm d} x_2$ for convenience.

\smallskip
To solve Problems \eqref{project 6.13}-\eqref{projectedproblem3}, we need to establish the following linearized resolvent theory.

\medskip
\subsection{ Solvability of the linear problem}\label{Section5.2}\
\[
\beta\in(0,\min\{\mu_1,\mu_2\})\cup(\max\{\mu_1,\mu_2\},+\infty),
\]
\[
(\widehat\lambda_0,\widehat{\mathrm z},e_2,d_2):=(0,(0,0),0,0),
\qquad \beta>\max\{\mu_1,\mu_2\}.
\]

We shall mention that we here basically follow the method in \cite{delPKowWei1} to show the resolution theory for the linear problem.
We recall the nonlinear operator
\begin{align}
	\mathbb{L} = \left(\mathbb{L}_1\left(\phi_1, \phi_2\right), \mathbb{L}_2\left(\phi_1, \phi_2\right) \right),
\end{align}
where
\begin{align}
	\mathbb{L}_i\left(\phi_1, \phi_2\right) =  \phi_{i, x_1x_1} +\phi_{i, x_2x_2} - \phi_i+ 3\mu_iU_i^2 \phi_i+ \beta  U_j^2 \phi_i
	+2\beta  U_i U_j\phi_j,  \, \, i\neq j,~ i,j\in\{1,2\}.
\end{align}
For given vector value function $(h_1, h_2): \mathfrak S\to \R^2, $
we  consider the linear  system
\begin{align} \label{linearphi1}
	\begin{cases}
		\varpi^{-2}\phi_{1, zz}   +  \mathbb{L}_1\left(\phi_1, \phi_2\right) = h_1,
		\,\,\, &(x_1, x_2, z)\in \mathfrak S,  \\[3mm]
		\varpi^{-2}\phi_{2, zz}   +  \mathbb{L}_2\left(\phi_1, \phi_2\right) = h_2,
		\,\,\, & (x_1, x_2, z)\in \mathfrak S,
		\\[3mm]
		\phi_i(x_1, x_2, 0)\,=\, \phi_i(x_1, x_2,  \ell/\epsilon), \, \,  \phi_{i, z} (x_1, x_2, 0) \,=\, \phi_{i, z}(x_1, x_2, \ell/\epsilon),   &i=1,2,   (x_1, x_2) \in \R^2,
		\\[3mm]
		\sum_{i=1}^2 \int_{\R^2}\phi_i(x_1, x_2, z){\mathrm z}_i \,{\mathrm d}x =\sum_{i=1}^2 \int_{\R^2}\phi_i(x_1, x_2, z)\hat{\mathrm z}_i \,{\mathrm d}x
		\,=\, 0,    & 0<z<\frac\ell\epsilon,
		\\[3mm]
		\sum_{i=1}^2\int_{\R^2}\phi_i(x_1, x_2, z) U_{i, x_1} \,{\mathrm d}x =  \sum_{i=1}^2\int_{\R^2}\phi_i(x_1, x_2, z) U_{i, x_2} \,{\mathrm d}x =0, \quad\quad\quad  \quad\,  &0<z<\frac\ell\epsilon,
	\end{cases}
\end{align}
and then give the following lemma.
\begin{lemma}\label{linear lemma6-1}
	Suppose $(\phi_1, \phi_2)$ solves \eqref{linearphi1}. Then there exists a constant $C>0$, independent of $\epsilon$, such that
	\begin{align} \label{norm h2 mathfrak S estimate}
		\|(\phi_1, \phi_2)\|_{H^2(\mathfrak S)} \leq C \sum_{i=1}^2\|h_i\|_{L^2(\mathfrak S)},
	\end{align}
	where the  norm  $\|\cdot\|_{_{H^2(\mathfrak S)}}$ is given by
	\begin{align} \label{norm h2 mathfrak S}
		\|(\phi_1, \phi_2)\|_{H^2(\mathfrak S)}
		= \left(\sum_{i=1}^2{\displaystyle\int}_{\mathfrak S} \Bigg[\, |\phi_i|^2+\sum_{m=1}^2 |\phi_{i, x_m}|^2+ |D^2_x\phi_i|^2 +\sum_{m=1}^2\Big|\phi_{i, x_m z}\Big|^2
		+ \Big|\phi_{i, z}\Big|^2 + \Big|\phi_{i, zz}\Big|^2 \, \Bigg] \,{\mathrm d}x\, {\mathrm d}z \right)^{\frac12}.
	\end{align}
	
\end{lemma}
\begin{proof}
	We first consider  the case $\varpi \equiv 1$
	\begin{align}   \label{varpi=1linearphi1}
		\begin{cases}
			\phi_{1, zz}   + \Delta_x\phi_{1}- \phi_1+ 3\mu_1U_1^2 \phi_1+ \beta  U_2^2 \phi_1
			+2\beta  U_1  U_2\phi_2= h_1,
			\,\,\,(x_1, x_2, z)\in \mathfrak S,  \\[3mm]
			\phi_{2, zz}   + \Delta_x\phi_{2} - \phi_2+ 3\mu_2U_2^2 \phi_2+ \beta  U_1^2 \phi_2
			+2\beta  U_2 U_1\phi_1= h_2,
			\,\,\,(x_1, x_2, z)\in \mathfrak S,
			\\[3mm]
			\phi_i(x_1, x_2, 0)\,=\, \phi_i(x_1, x_2,  \ell/\epsilon), \, \,  \phi_{i, z} (x_1, x_2, 0) \,=\, \phi_{i, z}(x_1, x_2, \ell/\epsilon), \quad\quad\quad \, i=1,2,   (x_1, x_2) \in \R^2,
			\\[3mm]
			\sum_{i=1}^2 \int_{\R^2}\phi_i(x_1, x_2, z){\mathrm z}_i \,{\mathrm d}x =\sum_{i=1}^2 \int_{\R^2}\phi_i(x_1, x_2, z)\hat{\mathrm z}_i \,{\mathrm d}x
			\,=\, 0,  \quad\quad\quad  \quad\quad\quad\, 0<z<\frac\ell\epsilon,
			\\[3mm]
			\sum_{i=1}^2\int_{\R^2}\phi_i(x_1, x_2, z) U_{i, x_1} \,{\mathrm d}x =  \sum_{i=1}^2\int_{\R^2}\phi_i(x_1, x_2, z) U_{i, x_2} \,{\mathrm d}x =0, \quad\quad\quad  \quad\, 0<z<\frac\ell\epsilon.
		\end{cases}
	\end{align}
	We express $h_i, \phi_i, i=1, 2 $ as
	\begin{align} \label{fourier-h}
		h_i(x_1, x_2, z) = \sum_{k=0}^\infty \Big[h_{i, 1k} (x_1, x_2)\cos \frac{2\pi\epsilon kz}{\ell} + h_{i, 2k} (x_1, x_2)\sin \frac{2\pi\epsilon kz}{\ell}\Big],
		\\[2mm]
		\label{fourier-phi}\phi_i(x_1, x_2, z) = \sum_{k=0}^\infty \Big[\phi_{i, 1k} (x_1, x_2)\cos \frac{2\pi\epsilon kz}{\ell} + \phi_{i, 2k} (x_1, x_2)\sin \frac{2\pi\epsilon kz}{\ell}\Big].
	\end{align}
	\[
	h_{i,20}=\phi_{i,20}=0,\qquad i=1,2.
	\]
	Then for $l=1,2$ and $k=0,1,2,\cdots$,  we get the following system
	\begin{align} \label{linear philk1}
		- \frac{\epsilon^2k^2 4\pi^2}{{\ell}^2}\phi_{i, lk}+\left[\p_{x_1x_1} + \p_{x_2x_2} \right]  \phi_{i, lk} - \phi_{i, lk}+ 3\mu_iU_i^2  \phi_{i, lk} + \beta  U_j^2 \phi_{i, lk}
		+2\beta  U_1  U_2 \phi_{j, lk} = h_{i, lk},
	\end{align}
	with $  i\neq j,~ i,j\in\{1,2\},$
	and $\left(\phi_{1, lk},  \phi_{2, lk}\right)$ satisfy  the orthogonality conditions
	\begin{align} \label{linear philk2}
		\sum_{i=1}^2 \int_{\mathbb R^2}\phi_{i, lk} {\mathrm z}_i \,{\mathrm d}x = \sum_{i=1}^2 \int_{\mathbb R^2}\phi_{i, lk} \hat{\mathrm z}_i \,{\mathrm d}x=  \sum_{i=1}^2\int_{\mathbb R^2}\phi_{i, lk} U_{i, x_m}\,{\mathrm d}x \,=\, 0.
	\end{align}
	Consider the bilinear form
	\begin{align*}
		B\left((\psi_1, \psi_2),  (\psi_1, \psi_2) \right) = \int_{\mathbb R^2}\Bigg[\sum_{i=1}^2\Big[ |\nabla_{x} \psi_i|^2+ (1-3\mu_iU_i^2)|\psi_i|^2\Big] - \beta\left(U_2^2\psi_1^2+  U_1^2\psi_2^2 + 4U_1 U_2\psi_1\psi_2\right)   \Bigg] \,{\mathrm d}x,
	\end{align*}
	where $\nabla_{x} = (\p_{x_1}, \p_{x_2}) $.
	Since \eqref{linear philk2}, we can get
	\begin{align} \label{bilinear 1}
		\sum_{i=1}^2 \|\phi_{i, lk}\|^2_{L^2({\mathbb R}^2)} +  \sum_{i=1}^2  \sum_{m=1}^2 \|\p_{x_m}\phi_{i, lk}\|^2_{L^2({\mathbb R}^2)} \leq C B\left((\phi_{1, lk}, \phi_{2, lk}), (\phi_{1, lk}, \phi_{2, lk})\right),
	\end{align}
	with $l =1,2$.
	
	\smallskip\noindent$\clubsuit$\
	Using \eqref{linear philk1} and \eqref{bilinear 1}, we   claim that
	\begin{align} \label{lin7-12}
		\Bigg[1+\frac{\epsilon^4k^4}{\ell^4}\Bigg] \sum_{i=1}^2 \|\phi_{i, lk}\|^2_{L^2({\mathbb R}^2)}
		+ \Bigg[1+\frac{\epsilon^2k^2}{\ell^2}\Bigg]  \sum_{i=1}^2 \sum_{m=1}^2\|\p_{x_m}\phi_{i, lk}\|^2_{L^2({\mathbb R}^2)} \leq C \sum_{i=1}^2\|h_{i, lk}\|^2_{L^2({\mathbb R}^2)}.
	\end{align}
	In fact, from \eqref{linear philk1} and \eqref{bilinear 1}, we have
	\begin{align*}
		\Bigg[1+\frac{\epsilon^2k^2}{\ell^2}\Bigg]  \sum_{i=1}^2\|\phi_{i, lk}\|^2_{L^2({\mathbb R}^2)} +  \sum_{i=1}^2 \sum_{m=1}^2\|\p_{x_m}\phi_{i, lk}\|^2_{L^2({\mathbb R}^2)} \leq C \sum_{i=1}^2\|h_{i, lk}\|^2_{L^2({\mathbb R}^2)}.
	\end{align*}
	If $ \frac{\epsilon^2k^2}{\ell^2} \leq 1$, then we have $ \frac{\epsilon^4k^4}{\ell^4} \leq \frac{\epsilon^2k^2}{\ell^2}$. We can obtain \eqref{lin7-12}  directly .
	
	\noindent If $ \frac{\epsilon^2k^2}{\ell^2} \geq 1$, then from \eqref{linear philk1}, we have
	\begin{align*}
		\frac{\epsilon^2k^2}{\ell^2} B((\phi_{1, lk},\phi_{2, lk}),(\phi_{1, lk},\phi_{2, lk})) + \frac{\epsilon^4k^4}{\ell^4}\sum_{i=1}^2 \|\phi_{i, lk}\|^2_{L^2({\mathbb R}^2)} &\leq C\sum_{i=1}^2\|h_{i, lk}\|^2_{L^2({\mathbb R}^2)}\\[1mm] &\quad +(1-c)\frac{\epsilon^4k^4}{\ell^4}\sum_{i=1}^2 \|\phi_{i, lk}\|^2_{L^2({\mathbb R}^2)},
	\end{align*}
	i.e.,
	\begin{align*}
		\frac{\epsilon^2k^2}{\ell^2} B((\phi_{1, lk},\phi_{2, lk}),(\phi_{1, lk},\phi_{2, lk})) + c\frac{\epsilon^4k^4}{\ell^4}\sum_{i=1}^2 \|\phi_{i, lk}\|^2_{L^2({\mathbb R}^2)} \leq C\sum_{i=1}^2\|h_{i, lk}\|^2_{L^2({\mathbb R}^2)},
	\end{align*}
	with $c\in (0, 1)$.
	Then by \eqref{bilinear 1}, we get \eqref{lin7-12}.
	
	\smallskip\noindent$\clubsuit$\
	By \eqref{lin7-12} and \eqref{linear philk1}, we can directly get
	\begin{align}\label{second order estiamte}
		\sum_{i=1}^2\|D_x^2\phi_{i,lk}\|^2_{L^2({\mathbb R}^2)}=\sum_{i=1}^2 \|\Delta_x\phi_{i,lk}\|^2_{L^2({\mathbb R}^2)} \leq C\sum_{i=1}^2\|h_{i, lk}\|^2_{L^2({\mathbb R}^2)}.
	\end{align}

	From the expression of $\phi_i$ as in \eqref{fourier-phi}, we have
	\begin{align*}
		\phi_{i, x_m}(x_1, x_2, z)&= \sum_{k=0}^\infty \Big[\p_{x_m}\phi_{i, 1k} (x_1, x_2)\cos \frac{2\pi\epsilon kz}{\ell} + \p_{x_m}\phi_{i, 2k} (x_1, x_2)\sin \frac{2\pi\epsilon kz}{\ell}\Big],
		\\[2mm]
		\phi_{i, x_mx_l}(x_1, x_2, z)&= \sum_{k=0}^\infty \Big[\p_{x_mx_l} \phi_{i, 1k} (x_1, x_2)\cos \frac{2\pi\epsilon kz}{\ell} + \p_{x_m x_l} \phi_{i, 2k} (x_1, x_2)\sin \frac{2\pi\epsilon kz}{\ell}\Big],
		\\[2mm]
		\phi_{i,z} (x_1, x_2, z)& = \sum_{k=0}^\infty \frac{2\pi\epsilon k}{\ell} \Big[-\phi_{i, 1k} (x_1, x_2)\sin \frac{2\pi\epsilon kz}{\ell} + \phi_{i, 2k} (x_1, x_2)\cos \frac{2\pi\epsilon kz}{\ell}\Big],
		\\[2mm]
		\phi_{i, zz}(x_1, x_2, z)& =  -\sum_{k=0}^\infty \frac{4\pi^2\epsilon^2 k^2}{\ell^2} \Big[\phi_{i, 1k} (x_1, x_2)\cos \frac{2\pi\epsilon kz}{\ell} + \phi_{i, 2k} (x_1, x_2)\sin \frac{2\pi\epsilon kz}{\ell}\Big],
		\\[2mm]
		\phi_{i, x_mz}(x_1, x_2, z)& = \sum_{k=0}^\infty \frac{2\pi\epsilon k}{\ell} \Big[-\p_{x_m}\phi_{i, 1k} (x_1, x_2)\sin \frac{2\pi\epsilon kz}{\ell} + \p_{x_m}\phi_{i, 2k} (x_1, x_2)\cos \frac{2\pi\epsilon kz}{\ell}\Big],
	\end{align*}
	with $m, l = 1, 2$.
	Therefore, we can derive that
	\begin{align*}
		\|\phi_i\|_{L^2(\mathfrak S)}^2 & \le C \frac{\ell}{2\e}\sum_{k=0}^\infty \left[\|\phi_{i, 1k}\|^2_{L^2({\mathbb R}^2)}+ \|\phi_{i, 2k}\|^2_{L^2({\mathbb R}^2)}\right],
		\\[2mm]
		\|\phi_{i, x_m}\|_{L^2(\mathfrak S)}^2 & \le C \frac{\ell}{2\e}\sum_{k=0}^\infty \left[\|\p_{x_m}\phi_{i, 1k}\|^2_{L^2({\mathbb R}^2)}+ \|\p_{x_m}\phi_{i, 2k}\|^2_{L^2({\mathbb R}^2)}\right],
		\\[2mm]
		\|\phi_{i, x_mx_l}\|_{L^2(\mathfrak S)}^2 &\le C \frac{\ell}{2\e} \sum_{k=0}^\infty \left[\|\p_{x_m x_l}\phi_{i, 1k}\|^2_{L^2({\mathbb R}^2)}+ \|\p_{x_m x_l}\phi_{i, 2k}\|^2_{L^2({\mathbb R}^2)}\right],
		\\[2mm]
		\|\phi_{i, z}\|_{L^2(\mathfrak S)}^2 &\le C  \frac{\ell}{2\e} \sum_{k=0}^\infty \left[\epsilon^2k^2\|\phi_{i, 1k}\|^2_{L^2({\mathbb R}^2)}+ \epsilon^2k^2\|\phi_{i, 2k}\|^2_{L^2({\mathbb R}^2)}\right],
		\\[2mm]
		\|\phi_{i,  zz}\|_{L^2(\mathfrak S)}^2 &\le C\frac{\ell}{2\e}\sum_{k=0}^\infty \left[\epsilon^4k^4\|\phi_{i, 1k}\|^2_{L^2({\mathbb R}^2)}+ \epsilon^4k^4\|\phi_{i, 2k}\|^2_{L^2({\mathbb R}^2)}\right],
		\\[2mm]
		\|\phi_{i, x_mz}\|_{L^2(\mathfrak S)}^2 &\le C \frac{\ell}{2\e} \sum_{k=0}^\infty \left[\epsilon^2k^2\|\p_{x_m}\phi_{i, 1k}\|^2_{L^2({\mathbb R}^2)}+ \epsilon^2k^2\|\p_{x_m}\phi_{i, 2k}\|^2_{L^2({\mathbb R}^2)}\right].
	\end{align*}
	Then from \eqref{lin7-12}, \eqref{second order estiamte}, we have
	\begin{align*}
		& \sum_{i=1}^2\left[ \|\phi_i\|_{L^2(\mathfrak S)}^2 +   \sum_{m=1}^2 \|\phi_{i, x_m}\|_{L^2(\mathfrak S)}^2+  \|D^2_x\phi_{i}\|_{L^2(\mathfrak S)}^2 +   \|\phi_{i, z}\|_{L^2(\mathfrak S)}^2 +   \|\phi_{i,  zz}\|_{L^2(\mathfrak S)}^2 +   \sum_{m=1}^2\|\phi_{i, x_mz}\|_{L^2(\mathfrak S)}^2\right]
		\nonumber\\[2mm]
		& \leq \frac{C}{\epsilon}\sum_{i=1}^2\sum_{l=1}^2\sum_{k=0}^\infty \|h_{i, lk}\|^2_{L^2({\mathbb R}^2)} \leq  C \sum_{i=1}^2\|h_i\|_{L^2(\mathfrak S)}^2.
	\end{align*}
	This finishes the proof of \eqref{norm h2 mathfrak S estimate} in the case $\varpi\equiv 1$.

	If  $\varpi\equiv 1$ not holds, we  will reduce   problem  \eqref{linearphi1} to a small perturbation of a problem \eqref{varpi=1linearphi1}   in which  the estimate for \eqref{varpi=1linearphi1}  is applicable.  We will achieve this by introducing a change of variables that eliminates the weight $ \varpi^{-2} \) in front of $ \phi_{i, zz} \).
	We let
	\begin{equation}\label{arcchange}
	\phi_i(x_1, x_2, z) = \varphi_i\left(x_1, x_2, \varrho(z) \right), \quad \varrho(z) = \epsilon^{-1} \int_0^{\epsilon z} \varpi(r) dr.
\end{equation}
	The map \( \varrho : [0, \ell/\epsilon) \to [0, \hat{\ell}/\epsilon) \) is a diffeomorphism, where
	\begin{equation}\label{ell}
		\hat{\ell} = \int_0^\ell \varpi(r) \, dr.
	\end{equation}
	We denote then
	\[
	\phi_{i, z} = \varpi \varphi_{i, \varrho}, \quad \phi_{i, zz} = \varpi^2 (\epsilon z) \varphi_{i,  \varrho\varrho} + \epsilon \varpi' (\epsilon z) \varphi_{i, \varrho},
	\]
	
	\[
	\widetilde h_i(x,\varrho):=h_i(x,\varrho^{-1}(\varrho)),\qquad
	a(\varrho):=\frac{\varpi'(\epsilon\varrho^{-1}(\varrho))}
	{\varpi^2(\epsilon\varrho^{-1}(\varrho))},
	\]
	\[
	\varphi_{i,\varrho\varrho}+\mathbb L_i(\varphi_1,\varphi_2)
	=\widetilde h_i-\epsilon a(\varrho)\varphi_{i,\varrho},\qquad
	\|\widetilde h_i\|_{L^2(\hat{\mathfrak S})}\le C\|h_i\|_{L^2(\mathfrak S)}.
	\]
	while differentiation in \( x= (x_1, x_2)\) does not change. Then we get
	\begin{align}
		\|D^{\alpha}_x\phi_i\|_{L^2(\mathfrak S)}^2  &   =  \int_{\R^2} \int_0^{\frac\ell \e} |D^{\alpha}_x\phi_i(x_1, x_2, z)|^2 \,{\mathrm d}x   \,{\mathrm d}z
		\nonumber\\[2mm]
		&
		= \int_{\R^2} \int_0^{\frac{\hat\ell} \e} \frac1\varpi|D^{\alpha}_x\varphi_i(x_1, x_2, \varrho)|^2 \,{\mathrm d}x   \,{\mathrm d}\varrho  \le C \|D^{\alpha}_x\varphi_i\|_{L^2(\hat{\mathfrak S})}^2,
	\end{align}
	\begin{align}
		\|\phi_{i, z}\|_{L^2(\mathfrak S)}^2  &   = \int_{\R^2} \int_0^{\frac\ell \e} |\phi_{i, z}(x_1, x_2, z)|^2 \,{\mathrm d}x   \,{\mathrm d}z
		\nonumber\\[2mm]
		& = \int_{\R^2} \int_0^{\frac{\hat\ell} \e}  \varpi|\varphi_{i, \varrho}(x_1, x_2, \varrho)|^2 \,{\mathrm d}x   \,{\mathrm d}\varrho  \le C \|\varphi_{i, \varrho}\|_{L^2(\hat{\mathfrak S})}^2,
	\end{align}
	\begin{align}
		\|\phi_{i, x_mz}\|_{L^2(\mathfrak S)}^2   &  = \int_{\R^2} \int_0^{\frac\ell \e} |\phi_{i, x_mz}(x_1, x_2, z)|^2 \,{\mathrm d}x  \,{\mathrm d}z
		\nonumber\\[2mm]
		& = \int_{\R^2} \int_0^{\frac{\hat\ell} \e}  \varpi|\varphi_{i, x_m\varrho}(x_1, x_2, \varrho)|^2 \,{\mathrm d}x  \,{\mathrm d}\varrho  \le C \|\varphi_{i, x_m\varrho}\|_{L^2(\hat{\mathfrak S})}^2,
	\end{align}
	\begin{align}
		\|\phi_{i, zz}\|_{L^2(\mathfrak S)}^2   &  = \int_{\R^2} \int_0^{\frac\ell \e} |\phi_{i, zz}(x_1, x_2, z)|^2 \,{\mathrm d}x \,{\mathrm d}z \nonumber
		\\[2mm]
		&  = \int_{\R^2} \int_0^{\frac{\hat\ell} \e}  \frac1\varpi\left|\varpi^2 (\epsilon z) \varphi_{i,  \varrho\varrho} + \epsilon \varpi' (\epsilon z) \varphi_{i, \varrho}\right|^ 2 \,{\mathrm d}x  \,{\mathrm d}\varrho
		\nonumber\\[2mm]
		&   \le C \epsilon^2\|\varphi_{i, \varrho}\|_{L^2(\hat{\mathfrak S})}^2 +  C\|\varphi_{i, \varrho\varrho}\|_{L^2(\hat{\mathfrak S})}^2
	\end{align}
	where  $|\alpha| \le 2$, and
	$\hat {\mathfrak S} = \mathbb R^{N-1}\times(0,{\hat\ell}/\epsilon).$
	Then we have
	\begin{align}
		\|(\phi_1, \phi_2)\|_{H^2({\mathfrak S})} \le C  \|(\varphi_1, \varphi_2)\|_{H^2(\hat{\mathfrak S})}
	\end{align}
	Using estimate \eqref{norm h2 mathfrak S estimate}  with the case $\varpi\equiv 1$, we get
	\begin{align}
		\|(\varphi_1, \varphi_2)\|_{H^2(\hat{\mathfrak S})} \leq C \sum_{i=1}^2\left[\|h_i\left(x_1, x_2, \varrho^{-1}(\varrho) \right)\|_{L^2(\hat {\mathfrak S})}+ \epsilon\|\varphi_{i, \varrho}\|_{L^2(\hat{\mathfrak S})} \right].
	\end{align}
	Therefore, we get \eqref{norm h2 mathfrak S estimate}.

\end{proof}

Next, we consider the following projected problem
\begin{align}
	\label{pro-linearphi1}
	& \varpi^{-2}\phi_{i, zz}   +   \mathbb{L}_i\left(\phi_1, \phi_2\right)   \nonumber
	\\[2mm]
	&  =  h_i
	+  \chi(\epsilon|(s_1, s_2)|)\left[\sum_{k=1}^2c_k(z)U_{i, x_k} + d_1(z)  {\mathrm z}_i + d_2(z)  \hat{\mathrm z}_i\right], \,  i\neq j,~ i,j\in\{1,2\}, \text{for}\,(x_1, x_2, z)\in \mathfrak S,
\end{align}
\begin{align}
	\label{pro-linearphi1-boun}
	\phi_i(x_1, x_2, 0)\,=\, \phi_i(x_1, x_2,  \ell/\epsilon), \, \,  \phi_{i, z} (x_1, x_2, 0) \,=\, \phi_{i, z}(x_1, x_2, \ell/\epsilon), \quad\quad\quad \, i=1,2,   (x_1, x_2) \in \R^2,
\end{align}
\begin{align}
	\label{pro-linearphi1-condition2}
	\sum_{i=1}^2 \int_{\R^2}\phi_i(x_1, x_2, z){\mathrm z}_i \,{\mathrm d}x  & =\sum_{i=1}^2 \int_{\R^2}\phi_i(x_1, x_2, z)\hat{\mathrm z}_i \,{\mathrm d}x
	\nonumber
	\\[2mm]
	&\,=\,  \sum_{i=1}^2\int_{\R^2}\phi_i(x_1, x_2, z) U_{i, x_k} \,{\mathrm d}x
	\,=\, 0, \quad k =1,2, \, \,  z\in (0, \frac\ell\epsilon).
\end{align}

\begin{lemma} \label{pro-linear lemma6-1}
	Problem \eqref{pro-linearphi1}-\eqref{pro-linearphi1-condition2} has a unique solution with the estimates
	\begin{align} \label{pro estimate H2-l2}
		\|(\phi_1, \phi_2)\|_{H^2(\mathfrak S)} \leq C \sum_{i=1}^2\|h_i\|_{L^2(\mathfrak S)}.
	\end{align}
\end{lemma}
\begin{proof}
	An analogous proof to that of this lemma can be found in  \cite{delPKowWei1}; for the sake of convenience, we omit it here.
\end{proof}

\medskip
Consider the projection problem
\begin{align}
	\label{L@-pro-linearphi1}
	& \tilde{\mathcal L}_i \left(\phi_1, \phi_2\right)    \nonumber
	\\[2mm]
	&  =  h_i
	+  \chi(\epsilon|(s_1, s_2)|)\left[\sum_{k=1}^2c_k(z)U_{i, x_k} + d_1(z)  {\mathrm z}_i + d_2(z)  \hat{\mathrm z}_i\right], \,  i\neq j,~ i,j\in\{1,2\}, \text{for}\,(x_1, x_2, z)\in \mathfrak S,
\end{align}
\begin{align}
	\label{L2-pro-linearphi1-boun}
	\phi_i(x_1, x_2, 0)\,=\, \phi_i(x_1, x_2,  \ell/\epsilon), \, \,  \phi_{i, z} (x_1, x_2, 0) \,=\, \phi_{i, z}(x_1, x_2, \ell/\epsilon), \quad\quad\quad \, i=1,2,   (x_1, x_2) \in \R^2,
\end{align}
\begin{align}
	\label{L2-pro-linearphi1-condition1}
	\sum_{i=1}^2 \int_{\R^2}\phi_i(x_1, x_2, z){\mathrm z}_i \,{\mathrm d}x =\sum_{i=1}^2 \int_{\R^2}\phi_i(x_1, x_2, z)\hat{\mathrm z}_i \,{\mathrm d}x
	\,=\, 0,  \quad 0<z<\frac\ell\epsilon,
\end{align}
and
\begin{align}
	\label{L2-pro-linearphi1-condition2}
	\sum_{i=1}^2\int_{\R^2}\phi_i(x_1, x_2, z) U_{i, x_1} \,{\mathrm d}x =  \sum_{i=1}^2\int_{\R^2}\phi_i(x_1, x_2, z) U_{i, x_2} \,{\mathrm d}x =0, \quad 0<z<\frac\ell\epsilon.
\end{align}
The operator $\tilde{\mathcal L} = \left(\tilde{\mathcal L}_1, \tilde{\mathcal L}_2\right)$ is given in \eqref{expression of mathcal L}.
\begin{lemma}
	Problem \eqref{L@-pro-linearphi1}-\eqref{L2-pro-linearphi1-condition2} has a unique solution with the estimates
	\begin{align} \label{pro estimate H2-l2-mathcal}
		\|(\phi_1, \phi_2)\|_{H^2(\mathfrak S)} \leq C \sum_{i=1}^2\|h_i\|_{L^2(\mathfrak S)},
	\end{align}
	for a universal constant $C$.
\end{lemma}
\begin{proof}
	By Lemma \ref{pro-linear lemma6-1}, combined with the Contraction Mapping Theorem, the proof can be completed.
\end{proof}

\subsection{ Solving the nonlinear intermediate problem}\label{Section5.3}\

In this part, by using the facts given in the above, we will solve problem \eqref{project 6.13}-\eqref{projectedproblem3}.
Denote \begin{equation*}
	{\mathcal E}_{i, 2} =  \epsilon \chi\varpi^3\left[ \lambda_0e_1{\mathrm z}_i +  \hat\lambda_0e_2 \hat{\mathrm z}_i \right] +\epsilon^3\chi\varpi\left[e_1''{\mathrm z}_i + e_2''\hat{\mathrm z}_i \right]
\end{equation*}
and decompose ${\mathcal E}_i$ as
\begin{align}  \label{decompose mathcal E}
	{\mathcal E}_i = {\mathcal E}_{i,1} + {\mathcal E}_{i,2}, \, \text{with}~i =1,2.
\end{align}
The term $ -\varpi^{-3}{\mathcal E}_{i, 2} $
has precisely the form $r_1\chi {\mathrm z}_i$  and  $r_2\chi \hat{\mathrm z}_i$  can be absorbed in the term.
Therefore, problem \eqref{project 6.13}-\eqref{projectedproblem3} can be replaced by the following
\begin{align} \label{projectedproblem1-refined-e11}
	\tilde{\mathcal L}_i \left(\phi_1, \phi_2\right) & \,=\, \eta_\delta^\epsilon(|(s_1,s_2)|) \Big[-\frac{1}{\varpi^3}{\mathcal E}_{i,1} +  {\mathcal N}_i(\phi_1, \phi_2)\Big]
	\nonumber\\[1mm]
	& \quad 
	+ \chi(\epsilon|(s_1, s_2)|)\left[\sum_{k=1}^2c_k(z)U_{i, x_k} +  d_1(z)  {\mathrm z}_i +  d_2(z)  \hat{\mathrm z}_i\right], \quad \text{for}\,(x_1, x_2, z)\in \mathfrak S,
\end{align}

\begin{equation}
	\phi_i(x_1, x_2, 0)\,=\, \phi_i(x_1, x_2,  \ell/\epsilon), \qquad \phi_{i,z} (x_1, x_2, 0) \,=\, \phi_{i,z}(x_1, x_2, \ell/\epsilon),
	\quad
	(x_1, x_2) \in \R^2,
	\label{periodic condition-refined}
\end{equation}

\begin{align}
	\label{projectedproblem3-refined E11}
	\sum_{i=1}^2 \int_{\R^2}\phi_i(x_1, x_2, z){\mathrm z}_i \,{\mathrm d}x & =\sum_{i=1}^2 \int_{\R^2}\phi_i(x_1, x_2, z)\hat{\mathrm z}_i \,{\mathrm d}x
	\nonumber\\[1mm]
	&
	\,=\,  \sum_{i=1}^2\int_{\R^2}\phi_i(x_1, x_2, z) U_{i, x_k} \,{\mathrm d}x
	\,=\, 0, \quad k=1,2, 0<z<\frac\ell\epsilon,
\end{align}

We give the following lemma.
\begin{lemma}
	By  the expression of $S_i \left({\mathfrak v}_1, {\mathfrak v}_2\right)$ in \eqref{SW1-case-two-S1-component} and decomposition \eqref{decompose mathcal E}, we easily get
	\begin{align} \label{estimate of L2mathfrak S-E11}
		\|{\mathcal E}_{i,1}\|_{L^2(\mathfrak S)} \leq C  \left( \epsilon^{\frac32} + \epsilon^{\frac32}\sum_{i=1}^2\|f_i\|_* + \epsilon^{\frac32}\sum_{i=1}^2\|e_i\|_{**}\right)
	\end{align}
	and
	\begin{align} \label{Lipschitz of E11-E12 in mathfrak S}
		\big\|{\mathcal E}_{i,1} (f_1, f_2, e_1, e_2) -  {\mathcal E}_{i,1}  (\hat f_1, \hat f_2, \hat e_1, \hat e_2)\big\|_{L^2(\mathfrak S)} \leq C \epsilon^{\frac32}\sum_{i=1}^2 \Big[\|f_i- \hat f_i\|_*+ \|e_i- \hat e_i\|_{**}  \Big],
	\end{align}
	for $i =1, 2$ and  any $(f_1, f_2, e_1, e_2)$ and $ (\hat f_1, \hat f_2, \hat e_1, \hat e_2)$ satisfy \eqref{constraint-f}-\eqref{constraint-e}.
\end{lemma}

\medskip
By summarizing the above results, we present the following resolution theory.
\begin{proposition}\label{proposition6.5}
	There is a number $D>0$ such that for all $\epsilon$ small enough and all parameters $(f_1, f_2, e_1, e_2)$ satisfy  \eqref{constraint-f}-\eqref{constraint-e},
	problem \eqref{project 6.13}-\eqref{projectedproblem3} has a unique solution $\phi \,=\, \phi(f_1, f_2, e_1, e_2)\in\mathcal B_\epsilon$, which satisfies the estimates
	\begin{align*}
		\sum_{i=1}^2 \| \phi_i\|_{H^2(\mathfrak S)}  & \,\leq\, D \left( \epsilon^{\frac 32} + \epsilon^{\frac 32} \sum_{i=1}^2\|f_i\|_* + \epsilon^{\frac 32} \sum_{i=1}^2\|e_i\|_{**}\right),
	\end{align*}
	Moreover, $\phi$ depends Lipschitz-continuously on the parameters $f_i, e_i, i=1,2$ in the sense of the estimate
	\begin{equation}
		\label{characteriztion}
		\sum_{i=1}^2 \|\phi_i (f_1, f_2, e_1, e_2)\,-\, \phi_i(\hat f_1,  \hat f_2,  \hat e_1,  \hat e_2)\|_{H^2(\mathfrak S)}
		\,\leq\, D\epsilon^{\frac 32}  \sum_{i=1}^2\big [\, \|f_i-\hat f_i\|_{*}\,+\, \|e_i-\hat e_i\|_{**}\, \big],
	\end{equation}
	for any $(f_1, f_2, e_1, e_2)$ and $ (\hat f_1, \hat f_2, \hat e_1, \hat e_2)$ satisfy \eqref{constraint-f}-\eqref{constraint-e}.
	\qed
\end{proposition}

 \medskip
\section{Deriving the reduced system of differential equations}\label{Section6}
After solving problem \eqref{project 6.13}-\eqref{projectedproblem3} in Proposition \ref{proposition6.5},
we shall choose the unknown parameters $f_k, e_k, k=1,2$ to make the Lagrange multipliers $c_k, d_k, k=1,2$ vanish.
In fact, $c_k\equiv 0, d_k\equiv 0, k=1,2$ are equivalent to
\begin{align} \label{project 6.13-1-2}
 \displaystyle{\int_{{\mathbb R}^{2}}}\sum_{i=1}^2\Bigg\{\,  \tilde{\mathcal L}_i \left(\phi_1, \phi_2\right) + \eta_\delta^\epsilon(|(s_1,s_2)|) \Big[\frac{1}{\varpi^3}{\mathcal E}_i -  {\mathcal N}_i(\phi_1, \phi_2)\Big]  \Bigg\}
U_{i, x_k}\,{\mathrm d} x_1\,{\mathrm d} x_2\,=\, 0, \quad k =1,2,
\end{align}
\begin{align} \label{project 6.13-3}
  \displaystyle{\int_{{\mathbb R}^{2}}}\sum_{i=1}^2\Bigg\{\,  \tilde{\mathcal L}_i \left(\phi_1, \phi_2\right) + \eta_\delta^\epsilon(|(s_1,s_2)|) \Big[\frac{1}{\varpi^3}{\mathcal E}_i -  {\mathcal N}_i(\phi_1, \phi_2)\Big]  \Bigg\}
 {\mathrm z}_i\,{\mathrm d} x_1\,{\mathrm d} x_2\,=\, 0,
\end{align}
and
\begin{align} \label{project 6.13-4}
  \displaystyle{\int_{{\mathbb R}^{2}}}\sum_{i=1}^2\Bigg\{\,  \tilde{\mathcal L}_i \left(\phi_1, \phi_2\right) + \eta_\delta^\epsilon(|(s_1,s_2)|) \Big[\frac{1}{\varpi^3}{\mathcal E}_i -  {\mathcal N}_i(\phi_1, \phi_2)\Big]  \Bigg\}
 \hat{\mathrm z}_i\,{\mathrm d} x_1\,{\mathrm d} x_2\,=\, 0.
\end{align}
The calculations of the above terms will be given in Sections \ref{Section6.1}-\ref{Section6.2}.
These will consequently derive the reduced system with differential equations involving the
parameters  $f_k, e_k, k=1,2$, see Section \ref{Section6.3}.

\subsection{ Projections of the error terms}\label{Section6.1}\
For convenience,  in what follows we use ${\mathrm d} x$ to denote ${\mathrm d} x_1\,{\mathrm d} x_2$.
For a vector \((F_1,F_2)\),  we define the projection operators $\mathcal P_j\left[ (F_1,F_2)\right], j=1,2,3,4$ as
\begin{align*}
\mathcal P_1\left[ (F_1,F_2)\right]
:=\sum_{i=1}^2 \alpha_i\int_{\mathbb R^2}
F_i\,W_{x_1}\,{\mathrm d}x, \quad \mathcal P_2\left[ (F_1,F_2)\right]
:=\sum_{i=1}^2 \alpha_i\int_{\mathbb R^2}
F_i\,W_{x_2}\,{\mathrm d}x,
\end{align*}
\begin{align*}
\mathcal P_3\left[ (F_1,F_2)\right]
:=\sum_{i=1}^2  \int_{\mathbb R^2}
F_i\,  {\mathrm z}_i\,{\mathrm d}x, \quad \mathcal P_4\left[ (F_1,F_2)\right]
:=\sum_{i=1}^2  \int_{\mathbb R^2}
F_i\,  \hat{\mathrm z}_i\,{\mathrm d}x
\end{align*}
Set
\[
C_\beta:=\alpha_1^2+\alpha_2^2,\qquad
I_0:=\int_{\mathbb R^2}W_{x_1}^2\,{\mathrm d}x
=\int_{\mathbb R^2}W_{x_2}^2\,{\mathrm d}x,\qquad
\mathfrak C_\beta:=\frac{C_\beta I_0}{\varpi}.
\]
We also recall the notation
\begin{align}
\mathfrak k_i(x_1, x_2, z) =
e_1(\epsilon z){\mathrm z}_i(x_1, x_2)
+e_2(\epsilon z)\widehat{\mathrm z}_i(x_1, x_2).
\end{align}

\subsubsection{Computation for $\frac{1}{\varpi^3}\displaystyle\int_{{\mathbb R}^2}\, \sum_{i=1}^2\eta_\delta^\epsilon(|(s_1, s_2)|) \,{\mathcal E}_i \, U_{i, x_1}  \,{\mathrm d} x$}\label{section6-11} \
By the expression of $\mathcal{E}_i$ given in \eqref{errorrelationinterior},   we have
\begin{align*}
&  -\frac{1}{\varpi^3}\displaystyle\int_{{\mathbb R}^2}\, \eta_\delta^\epsilon(|(s_1, s_2)|) \sum_{i=1}^2\,{\mathcal E}_i \, U_{i, x_1}  \,{\mathrm d} x
=\sum_{i=1}^2\int_{{\mathbb R}^2}\,   \eta_\delta^\epsilon(|(s_1, s_2)|)  S_i \left({\mathfrak v}_1, {\mathfrak v}_2\right)\,  U_{i, x_1} \,{\mathrm d}x
\nonumber\\[1mm]
& =\sum_{i=1}^2\int_{{\mathbb R}^2}\,  \Bigg[\, \epsilon^2(\mathcal S^3)_i+
\epsilon^2(\mathcal S^4)_i  +  \epsilon^2{\mathscr S}_{i, 1} +   \epsilon^2{\mathscr S}_{i, 2} +\epsilon^2{\mathscr S}_{i, 5} +   \epsilon^2{\mathscr S}_{i, 6}+\epsilon^2 {\mathscr S}_{i, 7}
-\epsilon\varpi^{-2}\Phi_{i,zz}
		\nonumber\\[1mm]
& \quad
 -\epsilon \left[ \lambda_0e_1{\mathrm z}_i +  \hat\lambda_0e_2 \widehat{\mathrm z}_i \right] -\epsilon^3\varpi^{-2}\left[e_1''{\mathrm z}_i + e_2''\widehat{\mathrm z}_i \right]   + \epsilon\mathbb B_1(\mathfrak k_i)
+\mathcal N_0^i \left(\epsilon\mathfrak k_1, \epsilon\mathfrak k_2\right) + \epsilon\mathbb{B}_{23} ({\mathfrak k}_i )\Bigg] \,  U_{i, x_1} \,{\mathrm d}x
\nonumber\\[1mm]
& \quad 	+  \sum_{i=1}^2\int_{{\mathbb R}^2}\, \eta_\delta^\epsilon(|(s_1, s_2)|)  \Bigg[\, \epsilon\mathbb{B}_{21} ({\mathfrak k}_i )   +
 \varpi^{-3}\mathbb B_{01}(\widetilde U_i)  +\epsilon\varpi^{-3}\mathbb B_{01}(\widetilde{\mathfrak k}_i)+\epsilon^3{\mathscr S}_{i, 3} +\epsilon\varpi^{-3}\mathbb B_{01}(\widetilde\Phi_i) \Bigg]\,  U_{i, x_1} \,{\mathrm d}x
   \nonumber\\[1mm]
& \quad
+\sum_{i=1}^2\int_{{\mathbb R}^2}\,  \eta_\delta^\epsilon(|(s_1, s_2)|) \Bigg[\,
 \epsilon\varpi^{-3}\mathbb B_{02}(\widetilde\Phi_i)
 +\epsilon\mathbb{B}_{22} ({\mathfrak k}_i ) + \epsilon\varpi^{-3}\mathbb B_{02}(\widetilde{\mathfrak k}_i)
	+\varpi^{-3}\mathbb B_{02}(\widetilde U_i) +\epsilon^3{\mathscr S}_{i, 4}  \Bigg] \,  U_{i, x_1} \,{\mathrm d}x+  \mathfrak G_1(z),
 \end{align*}
 where
 \begin{align}
 &\mathfrak G_1(z)  	\nonumber\\[1mm]
= & \sum_{i=1}^2\int_{{\mathbb R}^2}\,  \left(\eta_\delta^\epsilon(|(s_1, s_2)|) -1\right)\Bigg[\, \epsilon^2(\mathcal S^3)_i+
\epsilon^2(\mathcal S^4)_i  +  \epsilon^2{\mathscr S}_{i, 1} +   \epsilon^2{\mathscr S}_{i, 2} +\epsilon^2{\mathscr S}_{i, 5} +   \epsilon^2{\mathscr S}_{i, 6}+\epsilon^2 {\mathscr S}_{i, 7}
 -\epsilon\varpi^{-2}\Phi_{i,zz}	\nonumber\\[1mm]
& \quad
 -\epsilon \left[ \lambda_0e_1{\mathrm z}_i +  \hat\lambda_0e_2 \widehat{\mathrm z}_i \right] -\epsilon^3\varpi^{-2}\left[e_1''{\mathrm z}_i + e_2''\widehat{\mathrm z}_i \right]   + \epsilon\mathbb B_1(\mathfrak k_i)
+\mathcal N_0^i \left(\epsilon\mathfrak k_1, \epsilon\mathfrak k_2\right)
+ \epsilon\mathbb B_{23}(\mathfrak k_i)  \Bigg] \,  U_{i, x_1} \,{\mathrm d}x.
 \end{align}
By the exponential decay of the term in $S_i \left({\mathfrak v}_1, {\mathfrak v}_2\right)$ with respect to $(x_1, x_2)$,
 we neglect the calculations of the terms in $ \mathfrak G_1(z)$.
  Moreover,  By the expression of $(\mathcal S^4)_i, \epsilon^2{\mathscr S}_{i, 2}$ given in \eqref{S4-system-even}, \eqref{B1-expanded} and the symmetry property for the functions  of the error,     we can verify
  \begin{align}
  \sum_{i=1}^2\int_{{\mathbb R}^2}\Bigg[\, \epsilon^2 (\mathcal S^4)_i + \epsilon^2{\mathscr S}_{i, 2}  -\epsilon\varpi^{-2}\Phi_{i,zz}
 -\epsilon \left[ \lambda_0e_1{\mathrm z}_i +  \hat\lambda_0e_2 \widehat{\mathrm z}_i \right] -\epsilon^3\varpi^{-2}\left[e_1''{\mathrm z}_i + e_2''\widehat{\mathrm z}_i \right]   \Bigg] \,  U_{i, x_1} \,{\mathrm d}x =0.
  \end{align}
   Therefore, we  obtain
    \begin{align*}
&  -\frac{1}{\varpi^3}\displaystyle\int_{{\mathbb R}^2}\, \eta_\delta^\epsilon(|(s_1, s_2)|) \sum_{i=1}^2\,{\mathcal E}_i \, U_{i, x_1}  \,{\mathrm d} x
\nonumber\\[1mm]
& =\sum_{i=1}^2\int_{{\mathbb R}^2}\,  \Bigg[\, \epsilon^2(\mathcal S^3)_i   +  \epsilon^2{\mathscr S}_{i, 1}   +\epsilon^2{\mathscr S}_{i, 5} +   \epsilon^2{\mathscr S}_{i, 6}+\epsilon^2 {\mathscr S}_{i, 7}
  + \epsilon\mathbb B_1(\mathfrak k_i)
+\mathcal N_0^i \left(\epsilon\mathfrak k_1, \epsilon\mathfrak k_2\right)  +\epsilon\mathbb{B}_{23} ({\mathfrak k}_i )  \Bigg] \,  U_{i, x_1} \,{\mathrm d}x
\nonumber\\[1mm]
& \quad 	+  \underbrace{\sum_{i=1}^2\int_{{\mathbb R}^2}\, \eta_\delta^\epsilon(|(s_1, s_2)|)  \Bigg[\, \epsilon\mathbb{B}_{21} ({\mathfrak k}_i )   +
 \varpi^{-3}\mathbb B_{01}(\widetilde U_i)  +\epsilon\varpi^{-3}\mathbb B_{01}(\widetilde{\mathfrak k}_i)+\epsilon^3{\mathscr S}_{i, 3} +\epsilon\varpi^{-3}\mathbb B_{01}(\widetilde\Phi_i) \Bigg]\,  U_{i, x_1} \,{\mathrm d}x}_{:=  \mathcal P_1\left[(\mathcal R_{\rm low}^1,  \mathcal R_{\rm low}^2)\right]}
   \nonumber\\[1mm]
& \quad
+\underbrace{\sum_{i=1}^2\int_{{\mathbb R}^2}\,  \eta_\delta^\epsilon(|(s_1, s_2)|) \Bigg[\,
 \epsilon\varpi^{-3}\mathbb B_{02}(\widetilde\Phi_i)
 +\epsilon\mathbb{B}_{22} ({\mathfrak k}_i ) + \epsilon\varpi^{-3}\mathbb B_{02}(\widetilde{\mathfrak k}_i)
	+\varpi^{-3}\mathbb B_{02}(\widetilde U_i) +\epsilon^3{\mathscr S}_{i, 4}  \Bigg] \,  U_{i, x_1} \,{\mathrm d}x}_{:=    \mathcal P_1\left[(\mathcal R_{\rm high}^1,  \mathcal R_{\rm high}^2)\right]}
 \, +\, \mathfrak G_1(z)  	   \nonumber\\[1mm]
& :=  \epsilon^2 \Bigg[\mathcal P_1\left[ ((\mathcal S^3)_1, (\mathcal S^3)_2)\right]  + \mathcal P_1\left[ ({\mathscr S}_{1, 1}, {\mathscr S}_{2, 1})\right]  + \mathcal P_1\left[ ({\mathscr S}_{1, 5}, {\mathscr S}_{2, 5})\right]  + \mathcal P_1\left[ ({\mathscr S}_{1, 6}, {\mathscr S}_{2, 6})\right]  +   \mathcal P_1\left[ ({\mathscr S}_{1, 7}, {\mathscr S}_{2, 7})\right]   \Bigg]
	   \nonumber\\[1mm]
& \quad + \epsilon \mathcal P_1\left[ (\mathbb B_1(\mathfrak k_1)  ,  \mathbb B_1(\mathfrak k_2))\right]  + \mathcal P_1\left[ \left(\mathcal N_0^1\left(\epsilon\mathfrak k_1, \epsilon\mathfrak k_2\right),     \mathcal N_0^2\left(\epsilon\mathfrak k_1, \epsilon\mathfrak k_2\right)   \right)\right]    +\epsilon \mathcal P_1\left[ (\mathbb B_{23}(\mathfrak k_1)  ,  \mathbb B_{23}(\mathfrak k_2))\right]
	   \nonumber\\[1mm]
& \quad  + \mathcal P_1\left[(\mathcal R_{\rm low}^1,  \mathcal R_{\rm low}^2)\right]
+ \mathcal P_1\left[(\mathcal R_{\rm high}^1,  \mathcal R_{\rm high}^2)\right]
+ \mathfrak G_1(z) .
 \end{align*}
 Next, we compute each of the above terms one by one.

 \smallskip\noindent$\clubsuit$
 We now compute \( \mathcal P_1\left[ ((\mathcal S^3)_1, (\mathcal S^3)_2)\right]\) directly from
\eqref{S3-system-odd}.  First, by the definition of \(\mathcal P_1\), we write
the full expression as
\begin{align*}
 \mathcal P_1\left[ ((\mathcal S^3)_1, (\mathcal S^3)_2)\right]
={}&
\sum_{i=1}^2 \alpha_i\int_{\mathbb R^2}
\Bigg\{
\frac{\kappa^2}{\varpi}f_1U_{i,x_1}                                      \\
&\quad+
\left(\frac{2\varpi'}{\varpi^2}x_1q_1+\frac{2\tau}{\varpi}x_2q_1\right)
U_{i,x_1x_1}
+
\left(\frac{2\varpi'}{\varpi^2}x_2q_2-\frac{2\tau}{\varpi}x_1q_2\right)
U_{i,x_2x_2}                                                              \\
&\quad+
\left[
\frac{2\varpi'}{\varpi^2}(x_1q_2+x_2q_1)
+\frac{2\tau}{\varpi}(x_2q_2-x_1q_1)
\right]U_{i,x_1x_2}                                                       \\
&\quad+
\left[
\frac{4\varpi'}{\varpi^2}q_1
+\frac1{\varpi}(q_1'+\tau q_2)
\right]U_{i,x_1}
+
\left[
\frac{4\varpi'}{\varpi^2}q_2
+\frac1{\varpi}(q_2'-\tau q_1)
\right]U_{i,x_2}                                                          \\
&\quad+
\varpi^{-3}x_1f_1P_{t_1t_1}U_i
+\varpi^{-3}(x_1f_2+x_2f_1)P_{t_1t_2}U_i
+\varpi^{-3}x_2f_2P_{t_2t_2}U_i
\Bigg\}
 W_{x_1}\,{\mathrm d}x.
\end{align*}
Since \(U_i=\alpha_iW\), every displayed term has the common factor
\(C_\beta\).  We next compute the terms one by one.
The geometric curvature term gives
\begin{equation}\label{S3-1}
	\sum_{i=1}^2\alpha_i\int_{\mathbb R^2}
	\frac{\kappa^2}{\varpi}f_1U_{i,x_1}
	 W_{x_1}\,{\mathrm d}x
	=\mathfrak C_\beta\kappa^2f_1 .
\end{equation}
The identities needed for
the second derivative terms are
\[
\begin{gathered}
\int_{\mathbb R^2}x_1W_{x_1x_1}W_{x_1}\,{\mathrm d}x=\int_{\mathbb R^2}x_2W_{x_1x_2}W_{x_1}\,{\mathrm d}x=-\frac12I_0,\qquad
\int_{\mathbb R^2}x_1W_{x_2x_2}W_{x_1}\,{\mathrm d}x=\frac12I_0,
\end{gathered}
\]
while
\[
\int_{\mathbb R^2}x_2W_{x_1x_1}W_{x_1}\,{\mathrm d}x
=\int_{\mathbb R^2}x_2W_{x_2x_2}W_{x_1}\,{\mathrm d}x
=\int_{\mathbb R^2}x_1W_{x_1x_2}W_{x_1}\,{\mathrm d}x
=0 .
\]
Therefore the three second-derivative lines in \eqref{S3-system-odd} give
\begin{align}
&\sum_{i=1}^2\alpha_i\int_{\mathbb R^2}
\left(\frac{2\varpi'}{\varpi^2}x_1q_1+\frac{2\tau}{\varpi}x_2q_1\right)
U_{i,x_1x_1}W_{x_1}\,{\mathrm d}x
=-\mathfrak C_\beta\frac{\varpi'}{\varpi}q_1,  \label{result-1}
\\
&\sum_{i=1}^2\alpha_i\int_{\mathbb R^2}
\left(\frac{2\varpi'}{\varpi^2}x_2q_2-\frac{2\tau}{\varpi}x_1q_2\right)
U_{i,x_2x_2}W_{x_1}\,{\mathrm d}x
=-\mathfrak C_\beta\tau q_2,  \label{result-2}
\\
&\sum_{i=1}^2\alpha_i\int_{\mathbb R^2}
\left[
\frac{2\varpi'}{\varpi^2}(x_1q_2+x_2q_1)
+\frac{2\tau}{\varpi}(x_2q_2-x_1q_1)
\right]
U_{i,x_1x_2}W_{x_1}\,{\mathrm d}x
=-\mathfrak C_\beta\frac{\varpi'}{\varpi}q_1
-\mathfrak C_\beta\tau q_2.  \label{result-3}
\end{align}
The two first-derivative lines in \eqref{S3-system-odd} give
\begin{align}
&\sum_{i=1}^2\int_{\mathbb R^2}
\left[
\frac{4\varpi'}{\varpi^2}q_1
+\frac1{\varpi}(q_1'+\tau q_2)
\right]U_{i,x_1} \alpha_i W_{x_1}\,{\mathrm d}x
=\mathfrak C_\beta\left(
4\frac{\varpi'}{\varpi}q_1+q_1'+\tau q_2
\right),  \label{2-results-1}
\\
&\sum_{i=1}^2\int_{\mathbb R^2}
\left[
\frac{4\varpi'}{\varpi^2}q_2
+\frac1{\varpi}(q_2'-\tau q_1)
\right]U_{i,x_2} \alpha_i W_{x_1}\,{\mathrm d}x=0.  \label{2-results-2}
\end{align}
For the potential terms, the identity
\[
\int_{\mathbb R^2}x_1WW_{x_1}\,{\mathrm d}x
=-\frac12\int_{\mathbb R^2}W^2\,{\mathrm d}x
=-\sigma I_0
\]
gives
\begin{align}  \label{S3-3}
 & \sum_{i=1}^2\alpha_i\int_{\mathbb R^2}
\varpi^{-3}x_1f_1P_{t_1t_1}U_i
 W_{x_1}\,{\mathrm d}x      \nonumber
 \\[2mm] &\quad  + \sum_{i=1}^2\alpha_i\int_{\mathbb R^2}
\varpi^{-3}(x_1f_2+x_2f_1)P_{t_1t_2}U_i
 W_{x_1}\,{\mathrm d}x
 + \sum_{i=1}^2\alpha_i\int_{\mathbb R^2}
\varpi^{-3}x_2f_2P_{t_2t_2}U_i
W_{x_1}\,{\mathrm d}x     \nonumber
 \\[2mm] &
= -\mathfrak C_\beta \sigma  \left[
	 \frac{P_{t_1t_1}}{P} f_1
	 + \frac{P_{t_1t_2}}{P} f_2
	\right].
\end{align}
Consequently, combining \eqref{S3-1},  \eqref{result-1}, \eqref{result-2}, \eqref{result-3}, \eqref{2-results-1}, \eqref{2-results-2},     and \eqref{S3-3} yields
\begin{equation}\label{P1S3}
  \mathcal P_1\left[ ((\mathcal S^3)_1, (\mathcal S^3)_2)\right]
	=\mathfrak C_\beta\left[
	q_1'-\tau q_2+\sigma\frac{P_\theta}{P}q_1
	-\sigma\frac{P_{t_1t_1}}{P}f_1
	-\sigma\frac{P_{t_1t_2}}{P}f_2
	+\kappa^2f_1
	\right].
\end{equation}
Note that $\varpi'/\varpi=\frac12P_\theta/P$ and $\sigma =1$ in the case $N=3$.

 \smallskip\noindent$\clubsuit$
 We now compute \(\mathcal P_1(\mathscr S_{\cdot,1}+\mathscr S_{\cdot,5})\).
By \eqref{Si1} and
\eqref{Si5}, we have
\begin{align*}
 &\mathcal P_1\left[ ({\mathscr S}_{1, 1}, {\mathscr S}_{2, 1})\right]  + \mathcal P_1\left[ ({\mathscr S}_{1, 5}, {\mathscr S}_{2, 5})\right]  \nonumber
 \\
={}&
\sum_{i=1}^2\alpha_i\int_{\mathbb R^2}
\Bigg\{
\alpha_i\left[
{\mathbf b}_1{\mathbf b}_2 f_1\mathfrak w_{2,x_1}
+{\mathbf b}_1{\mathbf b}_2 f_1\mathfrak w_1
+\frac{{\mathbf b}_2^2}{\varpi}x_1f_1\mathfrak w_2
\right]                                                                           \\
&\hspace{28mm}
-6W\alpha_i(\beta\alpha_j^2+\mu_i\alpha_i^2)
{\mathbf b}_1{\mathbf b}_2f_1\mathfrak w_1\mathfrak w_2
\Bigg\}
 W_{x_1}\,{\mathrm d}x .
\end{align*}
Since \(\mu_i\alpha_i^2+\beta\alpha_j^2=1\),
\({\mathbf b}_1{\mathbf b}_2=\kappa^2/(\sigma\varpi)\), and
\({\mathbf b}_2/(\varpi{\mathbf b}_1)=\sigma^{-1}\), this becomes
\[
 \mathcal P_1\left[ ({\mathscr S}_{1, 1}, {\mathscr S}_{2, 1})\right]  + \mathcal P_1\left[ ({\mathscr S}_{1, 5}, {\mathscr S}_{2, 5})\right]
=C_\beta\frac{\kappa^2}{\sigma\varpi}f_1\,K,
\]
where
\[
K:=
\int_{\mathbb R^2}
\left[
\mathfrak w_{2,x_1}+\mathfrak w_1+\sigma^{-1}x_1\mathfrak w_2
-6W\mathfrak w_1\mathfrak w_2
\right]W_{x_1}\,{\mathrm d}x .
\]
It remains to compute \(K\).
 Differentiating
\(\mathscr L\mathfrak w_2=-W\) gives
\[
\mathscr L(\mathfrak w_{2,x_1})
=-W_{x_1}+6WW_{x_1}\mathfrak w_2,
\]
where the operator  $\mathscr L$ is given in \eqref{mathscr Lh}.
Using this identity, \(\mathscr L\mathfrak w_1=-(W_{x_1}+\sigma^{-1}x_1W)\),
\(\int_{\mathbb R^2}\mathfrak w_1W_{x_1}\,{\mathrm d}x=0\), and the self-adjointness of
\(\mathscr L\), we obtain
\begin{align*}
-6\int_{\mathbb R^2}W\mathfrak w_1\mathfrak w_2W_{x_1}\,{\mathrm d}x
={}&
\int_{\mathbb R^2}\mathfrak w_{2,x_1}W_{x_1}\,{\mathrm d}x
+\sigma^{-1}\int_{\mathbb R^2}x_1W\mathfrak w_{2,x_1}\,{\mathrm d}x .
\end{align*}
Therefore
\begin{align*}
K
={}&
2\int_{\mathbb R^2}\mathfrak w_{2,x_1}W_{x_1}\,{\mathrm d}x
+\sigma^{-1}\int_{\mathbb R^2}
x_1\partial_{x_1}(W\mathfrak w_2)\,{\mathrm d}x                                      \\
={}&
2\int_{\mathbb R^2}\mathfrak w_{2,x_1}W_{x_1}\,{\mathrm d}x
-\sigma^{-1}\int_{\mathbb R^2}W\mathfrak w_2\,{\mathrm d}x .
\end{align*}
Finally, from
\(\mathfrak w_2=\frac12W+\frac12x\cdot\nabla W\), we have
\[
\int_{\mathbb R^2}\mathfrak w_{2,x_1}W_{x_1}\,{\mathrm d}x
=\left(1-\frac{N-1}{4}\right)I_0=\frac{\sigma}{2}I_0,
\]
and, using the Pohozaev identity
\(\int_{\mathbb R^2}W^2\,{\mathrm d}x=(5-N)I_0=2\sigma I_0\),
\[
\int_{\mathbb R^2}W\mathfrak w_2\,{\mathrm d}x
=\frac{3-N}{4}\int_{\mathbb R^2}W^2\,{\mathrm d}x
=\frac{\sigma(3-N)}{2} I_0 .
\]
Thus
\[
K=\left[\sigma-\frac{3-N}{2}\right]I_0=I_0,
\]
and hence
\begin{equation}\label{P1S1S5}
	  \mathcal P_1\left[ ({\mathscr S}_{1, 1}, {\mathscr S}_{2, 1})\right]  + \mathcal P_1\left[ ({\mathscr S}_{1, 5}, {\mathscr S}_{2, 5})\right]
	=\mathfrak C_\beta\,\sigma^{-1}\kappa^2f_1.
\end{equation}

 \smallskip\noindent$\clubsuit$  Next, we conisder $\mathcal P_1\left[ ({\mathscr S}_{1, 6}, {\mathscr S}_{2, 6})\right]  $.
  By \eqref{Si6}, the even leading part of
\(\mathscr S_{i,6}\) has zero \(\mathcal P_1\)-projection, and hence
\begin{align}\label{P1Si6}
 \mathcal P_1\left[ ({\mathscr S}_{1, 6}, {\mathscr S}_{2, 6})\right]
={}&
-\epsilon\sum_{i=1, j\neq i}^2\alpha_i\int_{\mathbb R^2}
\Big[
3\mu_i\mathfrak k_i\Phi_i^2
+2\beta\mathfrak k_j\Phi_i\Phi_j
+\beta\mathfrak k_i\Phi_j^2
+\mu_i\Phi_i^3
+\beta\Phi_i\Phi_j^2
\Big]W_{x_1}\,{\mathrm d}x   \nonumber \\
={}&  -\epsilon\sum_{i=1, j\neq i}^2\alpha_i^3\int_{\mathbb R^2} 3\mu_i \big( e_1 {\mathrm z}_i
+e_2 \widehat{\mathrm z}_i\big)\big( {\mathbf b}_1 \mathfrak w_1
+f_1 {\mathbf b}_2 \mathfrak w_2 \big)^2 W_{x_1}\,{\mathrm d}x
\nonumber \\
  &-\epsilon\sum_{i=1, j\neq i}^2\alpha_i^2\alpha_j\int_{\mathbb R^2} 2\beta \big( e_1 {\mathrm z}_j
+e_2 \widehat{\mathrm z}_j\big)\big( {\mathbf b}_1 \mathfrak w_1
+f_1 {\mathbf b}_2 \mathfrak w_2 \big)^2 W_{x_1}\,{\mathrm d}x
\nonumber \\
  &  -\epsilon\sum_{i=1, j\neq i}^2\alpha_j^2\alpha_i\int_{\mathbb R^2} \beta\big( e_1 {\mathrm z}_i
+e_2 \widehat{\mathrm z}_i\big)\big( {\mathbf b}_1 \mathfrak w_1
+f_1 {\mathbf b}_2 \mathfrak w_2 \big)^2 W_{x_1}\,{\mathrm d}x
\nonumber \\
  &  -\epsilon\sum_{i=1, j\neq i}^2\alpha_i^4\int_{\mathbb R^2} \mu_i \big( {\mathbf b}_1 \mathfrak w_1
+f_1 {\mathbf b}_2 \mathfrak w_2 \big)^3 W_{x_1}\,{\mathrm d}x
\nonumber \\
  &-\epsilon\sum_{i=1, j\neq i}^2\alpha_j^2\alpha_i^2\int_{\mathbb R^2} \beta \big( {\mathbf b}_1 \mathfrak w_1
+f_1 {\mathbf b}_2 \mathfrak w_2 \big)^3 W_{x_1}\,{\mathrm d}x
  \nonumber \\
 : ={}&  \epsilon \mathcal F_1 (\theta, f_1, f_2, e_1, e_2).
\end{align}

  \smallskip\noindent$\clubsuit$
  We recall
  \[
\mathfrak k_1=\frac{\alpha_1}{\alpha_2}e_1\mathcal Z
-\frac{\alpha_2}{\alpha_1}e_2\widehat{\mathcal Z},
\qquad
\mathfrak k_2=e_1\mathcal Z+e_2\widehat{\mathcal Z}.
\]
Then
\begin{align*}
	&\sum_{i=1,j\ne i}^2
	\Big[(6\mu_i\alpha_i\mathfrak k_i
	+2\beta\alpha_j\mathfrak k_j)\alpha_i
	+2\beta(\alpha_i\mathfrak k_j+\alpha_j\mathfrak k_i)\alpha_j\Big]
	 \alpha_i \\
	={}&
 \sum_{i=1,j\ne i}^2 \left[6\mu_i \alpha_i^3 \mathfrak k_i
	+ 4\beta \alpha_i^2 \alpha_j  \mathfrak k_j
	+ 2\beta \alpha_i \alpha_j^2 \mathfrak k_i\right] \\
	={}& \frac{6\mathcal Z}{\alpha_2}
 \sum_{i=1,j\ne i}^2\left(\mu_i\alpha_i^2+\beta\alpha_j^2\right)\alpha_i\mathfrak k_i
	={}\frac{6C_\beta}{\alpha_2}e_1\mathcal Z,
\end{align*}
   For the term
  $\mathcal P_1\left[ ({\mathscr S}_{1, 7}, {\mathscr S}_{2, 7})\right]$, by \eqref{Si7}, we have
  \begin{align}  \label{P1Si7}
  & \mathcal P_1\left[ ({\mathscr S}_{1, 7}, {\mathscr S}_{2, 7})\right]
  \nonumber \\
  &
    = -\sum_{i=1, i\ne j}^2 \alpha_i\int_{\mathbb R^2}
W\Big[
\big(6\mu_i\alpha_i\mathfrak k_i
+2\beta\alpha_j\mathfrak k_j\big)\Phi_i
+2\beta(\alpha_i\mathfrak k_j+\alpha_j\mathfrak k_i)\Phi_j
\Big] W_{x_1}\,{\mathrm d}x
  \nonumber \\
  & \quad \underbrace{
-\epsilon\sum_{i=1, i\ne j}^2\alpha_i\int_{\mathbb R^2}
\Big[
\big(3\mu_i\mathfrak k_i^2+\beta\mathfrak k_j^2\big)\Phi_i
+2\beta\mathfrak k_i\mathfrak k_j\Phi_j
\Big] W_{x_1}\,{\mathrm d}x}_{:= \epsilon \mathcal F_2 (\theta, f_1, f_2, e_1, e_2)}
  \nonumber \\
  &
    = e_1\frac{C_\beta}{\alpha_2} {\mathbf b}_1 d_1
 +\epsilon \mathcal F_2 (\theta, f_1, f_2, e_1, e_2)
  \end{align}
  where $d_1 = - 6\int_{\mathbb R^2}W\mathcal Z\mathfrak w_1W_{x_1}\,{\mathrm d}x$.

    \smallskip\noindent$\clubsuit$
    By \eqref{B1-q-case-one-calculation},
    we have
    \begin{align} \label{P1B1}
  & \epsilon \mathcal P_1\left[ (\mathbb B_1(\mathfrak k_1)  ,  \mathbb B_1(\mathfrak k_2))\right]
    \nonumber \\
={}  &
  \epsilon^2\sum_{i=1}^2 \alpha_i\int_{\mathbb R^2} \left\{
\frac{\kappa}{\varpi}  \big[ e_1{\mathrm z}_{i, x_1} + e_2 \widehat{\mathrm z}_{i, x_1} \big]
+\frac{P_{t_1}}{\varpi^2}
\left(\frac{x_1}{\varpi}+f_1\right)\big[ e_1{\mathrm z}_i + e_2 \widehat{\mathrm z}_i \big]
\right\} W_{x_1}\,{\mathrm d}x \nonumber
\\
={}&
\epsilon^2e_1\frac{C_\beta}{\alpha_2}
\left[
\frac{\kappa}{\varpi}\int_{\mathbb R^2}\mathcal Z_{x_1}W_{x_1}\,{\mathrm d}x
+\frac{P_{t_1}}{\varpi^3}\int_{\mathbb R^2}x_1\mathcal Z W_{x_1}\,{\mathrm d}x
\right]   =
\epsilon^2 d_2 e_1 \frac{C_\beta}{\alpha_2} \frac{\kappa}{\varpi},
  \end{align}
  where $d_2 = \left[
\int_{\mathbb R^2}\mathcal Z_{x_1}W_{x_1}\,{\mathrm d}x
+\frac1{\sigma}\int_{\mathbb R^2}x_1\mathcal Z W_{x_1}\,{\mathrm d}x \right]$.

Hence, by \eqref{P1Si7} and \eqref{P1B1}, we have
\begin{align}\label{P1Si7andB1}
	 \epsilon^2\mathcal P_1\left[ ({\mathscr S}_{1, 7}, {\mathscr S}_{2, 7})\right]
	 + \epsilon \mathcal P_1\left[ (\mathbb B_1(\mathfrak k_1)  ,  \mathbb B_1(\mathfrak k_2))\right]
	 = \epsilon^2 (d_1 + d_2) e_1 \frac{C_\beta}{\alpha_2} \frac{\kappa}{\varpi}
	 +\epsilon^3 \mathcal F_2 (\theta, f_1, f_2, e_1, e_2).
\end{align}

      \smallskip\noindent$\clubsuit$
    By \eqref{NU-general-expression},
    we have
    \begin{align}  \label{P1N01ki}
	&  \mathcal P_1\left[ \left(\mathcal N_0^1\left(\epsilon\mathfrak k_1, \epsilon\mathfrak k_2\right),     \mathcal N_0^2\left(\epsilon\mathfrak k_1, \epsilon\mathfrak k_2\right)   \right)\right]
    \nonumber  \\
	 ={}&\sum_{i=1}^2 \alpha_i\int_{\mathbb R^2}\left[-\mu_i\left(3U_i(\epsilon\mathfrak k_i)^2+(\epsilon\mathfrak k_i)^3\right)
	 -\beta\left(
	2U_j\epsilon^2\mathfrak k_j  \mathfrak k_i
	+U_i \epsilon^2\mathfrak k_j^2
	+\epsilon^3\mathfrak k_j^2\mathfrak k_i
	\right)\right]  W_{x_1}\,{\mathrm d}x
    \nonumber  \\
 	={}&  0,
\end{align}
since $U_i$, $\mathfrak k_i$ and $\mathfrak k_j$ are radial in $x$.

      \smallskip\noindent$\clubsuit$
      By \eqref{B23ki} and the identities
      \[
      \sum_{i=1}^2\alpha_i\mathrm z_i
      =\frac{C_\beta}{\alpha_2}\mathcal Z,
      \qquad
      \sum_{i=1}^2\alpha_i\widehat{\mathrm z}_i=0
      \]
      we have
         \begin{align}  \label{P1B23ki}
 &\epsilon \mathcal P_1\left[ (\mathbb B_{23}(\mathfrak k_1)  ,  \mathbb B_{23}(\mathfrak k_2))\right]
 \nonumber\\
&
 = \sum_{i=1}^2\alpha_i\int_{\mathbb R^2}\Bigg\{-\epsilon^3\frac{2}{\varpi^2}
\bigg[
\left(\frac{\varpi'}{\varpi}x_1+\tau x_2-\varpi q_1\right)
 \big( e_1'{\mathrm z}_{i, x_1} + e_2' \widehat{\mathrm z}_{i, x_1} \big)
+\left(\frac{\varpi'}{\varpi}x_2-\tau x_1-\varpi q_2\right)
 \big( e_1'{\mathrm z}_{i, x_2} + e_2' \widehat{\mathrm z}_{i, x_2} \big)
\bigg]
\nonumber\\
& \quad -\epsilon^3\frac{2\varpi'}{\varpi^3}\big[ e_1'{\mathrm z}_i + e_2' \widehat{\mathrm z}_i \big] \Bigg\}W_{x_1}\,{\mathrm d}x
 \nonumber\\
&
 =  -\epsilon^3 \frac{2}{\varpi^2} \int_{\mathbb R^2}
\bigg[
\left(\frac{\varpi'}{\varpi}x_1+\tau x_2-\varpi q_1\right)
\sum_{i=1}^2\alpha_i \big( e_1'{\mathrm z}_{i, x_1} + e_2' \widehat{\mathrm z}_{i, x_1} \big)   \nonumber\\
&\hspace{22mm} +\left(\frac{\varpi'}{\varpi}x_2-\tau x_1-\varpi q_2\right)
\sum_{i=1}^2 \alpha_i\big( e_1'{\mathrm z}_{i, x_2} + e_2' \widehat{\mathrm z}_{i, x_2} \big)
\bigg]
W_{x_1}\,{\mathrm d}x
 \nonumber\\
 &
 =  -\epsilon^3 \frac{2}{\varpi^2} \int_{\mathbb R^2}
 \bigg[
 \left(\frac{\varpi'}{\varpi}x_1+\tau x_2-\varpi q_1\right)
 e_1' \frac{C_\beta}{\alpha_2}\mathcal Z_{x_1}
 +\left(\frac{\varpi'}{\varpi}x_2-\tau x_1-\varpi q_2\right)
 e_1' \frac{C_\beta}{\alpha_2}\mathcal Z_{x_2}
 \bigg]
 W_{x_1}\,{\mathrm d}x    \nonumber\\
 &
 =  \epsilon^3 e_1' \frac{2C_\beta}{\varpi^2\alpha_2} \int_{\mathbb R^2}
 \bigg[
 \varpi \left(q_1 \mathcal Z_{x_1} + q_2 \mathcal Z_{x_2}  \right)
 \bigg]
 W_{x_1}\,{\mathrm d}x    \nonumber\\
 &=  \epsilon^3e_1' \frac{2C_\beta}{\varpi\alpha_2} q_1\int_{\mathbb R^2}
  \mathcal Z_{x_1} W_{x_1}\,{\mathrm d}x    \nonumber\\
&
 =
 \epsilon^3e_1' \frac{2C_\beta}{\varpi\alpha_2} d_3  (f_1'-\tau f_2),    \, \, \text{where}~
 d_3 = \int_{\mathbb R^2}
  \mathcal Z_{x_1} W_{x_1}\,{\mathrm d}x.
\end{align}

        \smallskip\noindent$\clubsuit$    For the less regular term,  we denote
        \begin{align}  \label{P1low}
  \mathcal P_1\left[(\mathcal R_{\rm low}^1,  \mathcal R_{\rm low}^2)\right]  : =  \epsilon^3 \tilde{\mathcal F}_1 (\theta, f_1, f_2, e_1,  e_2).
 \end{align}
          By \eqref{expression of B01U1}, \eqref{B21ki}, \eqref{B01ki}, \eqref{mathscr 31i},  \eqref{B01tildePhi},   we can verify that  there exists a constant $L_1$ such that
          \begin{align}
 &  \left\|\tilde{\mathcal F}_1 (\theta, \tilde f_1, \tilde f_2,  \tilde e_1, \tilde e_2) -  \tilde{\mathcal F}_1 (\theta, f_1, f_2, e_1, e_2) \right\|_{L^2(0,\ell)}
      \nonumber  \\
  &
 \le L_1\sum_{i=1}^2\left[\|\tilde f_i- f_i\|_*  + \|\tilde e_i- e_i \|_{**}   \right],
          \end{align}
  for any $(f_1, f_2, e_1, e_2), (\widetilde f_1, \widetilde f_2, \widetilde e_1, \widetilde e_2)  $ with the constraints in \eqref{constraint-f}, \eqref{constraint-e}.

   \smallskip\noindent$\clubsuit$  Moreover, we denote
   \begin{align}  \label{P1high}
  &  \mathcal P_1\left[(\mathcal R_{\rm high}^1,  \mathcal R_{\rm high}^2)\right]
     \nonumber  \\
  &  = \sum_{i=1}^2\int_{{\mathbb R}^2}\,  \eta_\delta^\epsilon(|(s_1, s_2)|) \Bigg[\,
 \epsilon\varpi^{-3}\mathbb B_{02}(\widetilde\Phi_i)
 +\epsilon\mathbb{B}_{22} ({\mathfrak k}_i ) + \epsilon\varpi^{-3}\mathbb B_{02}(\widetilde{\mathfrak k}_i)
	+\varpi^{-3}\mathbb B_{02}(\widetilde U_i) +\epsilon^3{\mathscr S}_{i, 4}  \Bigg] \,  U_{i, x_1} \,{\mathrm d}x
	\nonumber  \\
  &  =
	\epsilon^3 \mathcal F_3 (\theta, f_1, f_2, e_1, e_2).
  \end{align}

 Now combining  \eqref{P1S3}, \eqref{P1S1S5},  \eqref{P1Si6}, \eqref{P1Si7andB1}, \eqref{P1B23ki}, \eqref{P1N01ki}, \eqref{P1low}, \eqref{P1high}, we  obtain
 \begin{align}\label{s611-final-projection}
&  -\frac{1}{\varpi^3}\displaystyle\int_{{\mathbb R}^2}\, \eta_\delta^\epsilon(|(s_1, s_2)|) \sum_{i=1}^2\,{\mathcal E}_i \, U_{i, x_1}  \,{\mathrm d} x
 	\nonumber  \\
  &  =
\epsilon^2 \frac{C_\beta I_0}{\varpi}\left[ (f_1'-\tau f_2)'
+\sigma\frac{P_\theta}{P}(f_1'-\tau f_2)
-\tau(f_2'+\tau f_1)
-
\left[
\sigma\frac{P_{t_1t_1}}{P}
-(\sigma^{-1}+1)\kappa^2
\right]f_1
-\sigma\frac{P_{t_1t_2}}{P}f_2 \right]
	\nonumber  \\
  & \quad
  + \epsilon^2 e_1 \frac{C_\beta}{\alpha_2} \frac{\kappa}{\varpi}(d_1 + d_2)
+\epsilon^3  \sum_{i =1, 2, 3}   \mathcal F_i(\theta, f_1, f_2, e_1, e_2)
+ \epsilon^3e_1' \frac{2C_\beta}{\varpi\alpha_2} d_3  (f_1'-\tau f_2)
 	\nonumber  \\
  & \quad
     +\epsilon^3 \tilde{\mathcal F}_1 (\theta, f_1, f_2, e_1,  e_2)
  +  O(e^{-\frac{c_0} \epsilon}),
 \end{align}
   where  $ \mathcal F_i(\theta, f_1, f_2, e_1, e_2), i=1, 2,3$
    are  independent of $f_k'', e_k'', k=1,2$ and satisfy
   \begin{align}
   | \mathcal F_i (\theta, f_1, f_2, e_1, e_2) |    \le  C  \sum_{k=1}^2\left(1+ |f_k| + | e_k|  + |f_k'| + \epsilon | e_k'|  \right), i=1,2,3.
   \end{align}

\subsubsection{Computation for $\frac{1}{\varpi^3}\displaystyle\int_{{\mathbb R}^2}\, \sum_{i=1}^2\eta_\delta^\epsilon(|(s_1, s_2)|) \,{\mathcal E}_i \, U_{i, x_2}  \,{\mathrm d} x$}\
Moreover,  By the expression of $(\mathcal S^4)_i, \epsilon^2{\mathscr S}_{i, 2}$ given in \eqref{S4-system-even}, \eqref{B1-expanded} and the symmetry property for the functions  of the error,     we can verify
\begin{align}
	\sum_{i=1}^2\int_{{\mathbb R}^2}\Bigg[\, \epsilon^2 (\mathcal S^4)_i + \epsilon^2{\mathscr S}_{i, 2}  -\epsilon\varpi^{-2}\Phi_{i,zz}
	-\epsilon \left[ \lambda_0e_1{\mathrm z}_i +  \hat\lambda_0e_2 \widehat{\mathrm z}_i \right] -\epsilon^3\varpi^{-2}\left[e_1''{\mathrm z}_i + e_2''\widehat{\mathrm z}_i \right]   \Bigg] \,  U_{i, x_2} \,{\mathrm d}x =0.
\end{align}
 By the expression of $\mathcal{E}_i$ given in \eqref{errorrelationinterior},   similar to the  analysis in Section \ref{section6-11}, we have
\begin{align*}
	&  -\frac{1}{\varpi^3}\displaystyle\int_{{\mathbb R}^2}\, \eta_\delta^\epsilon(|(s_1, s_2)|) \sum_{i=1}^2\,{\mathcal E}_i \, U_{i, x_2}  \,{\mathrm d} x
	\nonumber\\[1mm]
	& =\sum_{i=1}^2\int_{{\mathbb R}^2}\,  \Bigg[\, \epsilon^2(\mathcal S^3)_i   +  \epsilon^2{\mathscr S}_{i, 1}   +\epsilon^2{\mathscr S}_{i, 5} +   \epsilon^2{\mathscr S}_{i, 6}+\epsilon^2 {\mathscr S}_{i, 7}
	+ \epsilon\mathbb B_1(\mathfrak k_i)
	+\mathcal N_0^i \left(\epsilon\mathfrak k_1, \epsilon\mathfrak k_2\right)  +\epsilon\mathbb{B}_{23} ({\mathfrak k}_i )  \Bigg] \,  U_{i, x_2} \,{\mathrm d}x
	\nonumber\\[1mm]
	& \quad 	+  \underbrace{\sum_{i=1}^2\int_{{\mathbb R}^2}\, \eta_\delta^\epsilon(|(s_1, s_2)|)  \Bigg[\, \epsilon\mathbb{B}_{21} ({\mathfrak k}_i )   +
		\varpi^{-3}\mathbb B_{01}(\widetilde U_i)  +\epsilon\varpi^{-3}\mathbb B_{01}(\widetilde{\mathfrak k}_i)+\epsilon^3{\mathscr S}_{i, 3} +\epsilon\varpi^{-3}\mathbb B_{01}(\widetilde\Phi_i) \Bigg]\,  U_{i, x_2} \,{\mathrm d}x}_{:=  \mathcal P_2\left[(\mathcal R_{\rm low}^1,  \mathcal R_{\rm low}^2)\right]}
	\nonumber\\[1mm]
	& \quad
	+\underbrace{\sum_{i=1}^2\int_{{\mathbb R}^2}\,  \eta_\delta^\epsilon(|(s_1, s_2)|) \Bigg[\,
		\epsilon\varpi^{-3}\mathbb B_{02}(\widetilde\Phi_i)
		+\epsilon\mathbb{B}_{22} ({\mathfrak k}_i ) + \epsilon\varpi^{-3}\mathbb B_{02}(\widetilde{\mathfrak k}_i)
		+\varpi^{-3}\mathbb B_{02}(\widetilde U_i) +\epsilon^3{\mathscr S}_{i, 4}  \Bigg] \,  U_{i, x_2} \,{\mathrm d}x}_{:=    \mathcal P_2\left[(\mathcal R_{\rm high}^1,  \mathcal R_{\rm high}^2)\right]}
	\, +\, \mathfrak G_2(z)  	   \nonumber\\[1mm]
	& :=  \epsilon^2 \Bigg[\mathcal P_2\left[ ((\mathcal S^3)_1, (\mathcal S^3)_2)\right]  + \mathcal P_2\left[ ({\mathscr S}_{1, 1}, {\mathscr S}_{2, 1})\right]  + \mathcal P_2\left[ ({\mathscr S}_{1, 5}, {\mathscr S}_{2, 5})\right]  + \mathcal P_2\left[ ({\mathscr S}_{1, 6}, {\mathscr S}_{2, 6})\right]  +   \mathcal P_2\left[ ({\mathscr S}_{1, 7}, {\mathscr S}_{2, 7})\right]   \Bigg]
	\nonumber\\[1mm]
	& \quad + \epsilon \mathcal P_2\left[ (\mathbb B_1(\mathfrak k_1)  ,  \mathbb B_1(\mathfrak k_2))\right]  + \mathcal P_2\left[ \left(\mathcal N_0^1\left(\epsilon\mathfrak k_1, \epsilon\mathfrak k_2\right),     \mathcal N_0^2\left(\epsilon\mathfrak k_1, \epsilon\mathfrak k_2\right)   \right)\right]    +\epsilon \mathcal P_2\left[ (\mathbb B_{23}(\mathfrak k_1)  ,  \mathbb B_{23}(\mathfrak k_2))\right]
	\nonumber\\[1mm]
	& \quad  + \mathcal P_2\left[(\mathcal R_{\rm low}^1,  \mathcal R_{\rm low}^2)\right]
	+ \mathcal P_2\left[(\mathcal R_{\rm high}^1,  \mathcal R_{\rm high}^2)\right]
	+\mathfrak G_2(z),
\end{align*}
where $ \mathfrak G_2(z) \in O(e^{-c_0/\epsilon})$ and  the calculations of $\mathfrak G_2(z)$ are omitted  in the later analysis.
We present the calculation of each of the above terms one by one.

\medskip\noindent$\clubsuit$
We now compute \(\mathcal P_2\left[ ((\mathcal S^3)_1, (\mathcal S^3)_2)\right]\) directly from
\eqref{S3-system-odd}.  First, by the definition of \(\mathcal P_2\), we write
the full expression as
\begin{align*}
	\mathcal P_2\left[ ((\mathcal S^3)_1, (\mathcal S^3)_2)\right]
	={}&
	\sum_{i=1}^2 \alpha_i\int_{\mathbb R^2}
	\Bigg\{
	\frac{\kappa^2}{\varpi}f_1U_{i,x_1}                                      \\
	&\quad+
	\left(\frac{2\varpi'}{\varpi^2}x_1q_1+\frac{2\tau}{\varpi}x_2q_1\right)
	U_{i,x_1x_1}
	+
	\left(\frac{2\varpi'}{\varpi^2}x_2q_2-\frac{2\tau}{\varpi}x_1q_2\right)
	U_{i,x_2x_2}                                                              \\
	&\quad+
	\left[
	\frac{2\varpi'}{\varpi^2}(x_1q_2+x_2q_1)
	+\frac{2\tau}{\varpi}(x_2q_2-x_1q_1)
	\right]U_{i,x_1x_2}                                                       \\
	&\quad+
	\left[
	\frac{4\varpi'}{\varpi^2}q_1
	+\frac1{\varpi}(q_1'+\tau q_2)
	\right]U_{i,x_1}
	+
	\left[
	\frac{4\varpi'}{\varpi^2}q_2
	+\frac1{\varpi}(q_2'-\tau q_1)
	\right]U_{i,x_2}                                                          \\
	&\quad+
	\varpi^{-3}x_1f_1P_{t_1t_1}U_i
	+\varpi^{-3}(x_1f_2+x_2f_1)P_{t_1t_2}U_i
	+\varpi^{-3}x_2f_2P_{t_2t_2}U_i
	\Bigg\}
	W_{x_2}\,{\mathrm d}x.
\end{align*}
Since $U_i=\alpha_iW$, every term has the common factor $C_\beta$.
The geometric curvature term gives
\begin{equation}\label{s612-S3-1}
	\sum_{i=1}^2\alpha_i\int_{\mathbb R^2}
	\frac{\kappa^2}{\varpi}f_1U_{i,x_1}W_{x_2}\,{\mathrm d}x=0.
\end{equation}
The nonzero identities needed for the second-derivative terms are
\begin{align*}
	\int_{\mathbb R^2}x_2W_{x_1x_1}W_{x_2}\,{\mathrm d}x&=\frac12I_0,\\
	\int_{\mathbb R^2}x_2W_{x_2x_2}W_{x_2}\,{\mathrm d}x&=-\frac12I_0,\\
	\int_{\mathbb R^2}x_1W_{x_1x_2}W_{x_2}\,{\mathrm d}x&=-\frac12I_0.
\end{align*}
while
\[
\int_{\mathbb R^2}x_1W_{x_1x_1}W_{x_2}\,{\mathrm d}x
=\int_{\mathbb R^2}x_1W_{x_2x_2}W_{x_2}\,{\mathrm d}x
=\int_{\mathbb R^2}x_2W_{x_1x_2}W_{x_2}\,{\mathrm d}x=0.
\]
Thus the three second-derivative contributions are, respectively,
\begin{align*}
	&C_\beta\int_{\mathbb R^2}\left(\frac{2\varpi'}{\varpi^2}x_1q_1
	+\frac{2\tau}{\varpi}x_2q_1\right)W_{x_1x_1}W_{x_2}\,{\mathrm d}x
	=\mathfrak C_\beta\tau q_1,\\
	&C_\beta\int_{\mathbb R^2}\left(\frac{2\varpi'}{\varpi^2}x_2q_2
	-\frac{2\tau}{\varpi}x_1q_2\right)W_{x_2x_2}W_{x_2}\,{\mathrm d}x
	=-\mathfrak C_\beta\frac{\varpi'}\varpi q_2,\\
	&C_\beta\int_{\mathbb R^2}\left[\frac{2\varpi'}{\varpi^2}(x_1q_2+x_2q_1)
	+\frac{2\tau}{\varpi}(x_2q_2-x_1q_1)\right]W_{x_1x_2}W_{x_2}\,{\mathrm d}x
	=-\mathfrak C_\beta\frac{\varpi'}\varpi q_2
	+\mathfrak C_\beta\tau q_1.
\end{align*}
The first-derivative contributions are
\begin{align*}
	&C_\beta\int_{\mathbb R^2}\left[\frac{4\varpi'}{\varpi^2}q_1
	+\frac1\varpi(q_1'+\tau q_2)\right]W_{x_1}W_{x_2}\,{\mathrm d}x=0,\\
	&C_\beta\int_{\mathbb R^2}\left[\frac{4\varpi'}{\varpi^2}q_2
	+\frac1\varpi(q_2'-\tau q_1)\right]W_{x_2}^2\,{\mathrm d}x
	=\mathfrak C_\beta\left[4\frac{\varpi'}\varpi q_2
	+q_2'-\tau q_1\right].
\end{align*}
Adding these terms and using $2\varpi'/\varpi=P_\theta/P$ and
$\sigma=1$, their total is
\[
\mathfrak C_\beta\left[q_2'+\tau q_1
+\sigma\frac{P_\theta}{P}q_2\right].
\]
For the potential terms, integration by parts and the Pohozaev identity give
\[
\int_{\mathbb R^2}x_2WW_{x_2}\,{\mathrm d}x
=-\frac12\int_{\mathbb R^2}W^2\,{\mathrm d}x=-\sigma I_0,
\qquad
\int_{\mathbb R^2}x_1WW_{x_2}\,{\mathrm d}x=0.
\]
Consequently,
\begin{align*}
	C_\beta\varpi^{-3}f_1P_{t_1t_1}\int_{\mathbb R^2} x_1WW_{x_2}\,{\mathrm d}x&=0,\\
	C_\beta\varpi^{-3}P_{t_1t_2}\int_{\mathbb R^2}(x_1f_2+x_2f_1)WW_{x_2}\,{\mathrm d}x
	&=-\mathfrak C_\beta\sigma\frac{P_{t_1t_2}}P f_1,\\
	C_\beta\varpi^{-3}f_2P_{t_2t_2}\int_{\mathbb R^2} x_2WW_{x_2}\,{\mathrm d}x
	&=-\mathfrak C_\beta\sigma\frac{P_{t_2t_2}}P f_2.
\end{align*}
We therefore obtain
\begin{equation}\label{s612-P2S3}
  \mathcal P_2\left[ ((\mathcal S^3)_1, (\mathcal S^3)_2)\right]
	=\mathfrak C_\beta\left[
	q_2'+\tau q_1+\sigma\frac{P_\theta}{P}q_2
	-\sigma\frac{P_{t_1t_2}}P f_1
	-\sigma\frac{P_{t_2t_2}}P f_2\right].
\end{equation}

\medskip\noindent$\clubsuit$
We now compute \(\mathcal P_2(\mathscr S_{\cdot,1}+\mathscr S_{\cdot,5})\).
By \eqref{Si1} and
\eqref{Si5}, we have
\begin{align*}
	&\mathcal P_2\left[ ({\mathscr S}_{1, 1}, {\mathscr S}_{2, 1})\right]  + \mathcal P_2\left[ ({\mathscr S}_{1, 5}, {\mathscr S}_{2, 5})\right]  \nonumber
	\\
	={}&
	\sum_{i=1}^2\alpha_i\int_{\mathbb R^2}
	\Bigg\{
	\alpha_i\left[
	{\mathbf b}_1{\mathbf b}_2 f_1\mathfrak w_{2,x_1}
	+{\mathbf b}_1{\mathbf b}_2 f_1\mathfrak w_1
	+\frac{{\mathbf b}_2^2}{\varpi}x_1f_1\mathfrak w_2
	\right]
	-6W\alpha_i
	{\mathbf b}_1{\mathbf b}_2f_1\mathfrak w_1\mathfrak w_2
	\Bigg\}
	W_{x_2}\,{\mathrm d}x .
\end{align*}
Since all the terms in braces are even in $x_2$, whereas $W_{x_2}$ is odd in $x_2$, we obtain
\begin{equation}\label{s612-P2S1S5}
	\mathcal P_2\left[({\mathscr S}_{1,1},{\mathscr S}_{2,1})\right]
	+\mathcal P_2\left[({\mathscr S}_{1,5},{\mathscr S}_{2,5})\right]=0.
\end{equation}

\medskip\noindent$\clubsuit$
Next, we consider $\mathcal P_2\left[ ({\mathscr S}_{1, 6}, {\mathscr S}_{2, 6})\right]  $.
By \eqref{Si6}, the even leading part of
\(\mathscr S_{i,6}\) has zero \(\mathcal P_2\)-projection, and hence
\begin{align}\label{s612-P2Si6}
	\mathcal P_2\left[ ({\mathscr S}_{1, 6}, {\mathscr S}_{2, 6})\right]
	={}&
	-\epsilon\sum_{i=1, j\neq i}^2\alpha_i\int_{\mathbb R^2}
	\Big[
	3\mu_i\mathfrak k_i\Phi_i^2
	+2\beta\mathfrak k_j\Phi_i\Phi_j
	+\beta\mathfrak k_i\Phi_j^2
	+\mu_i\Phi_i^3
	+\beta\Phi_i\Phi_j^2
	\Big]W_{x_2}\,{\mathrm d}x   \nonumber \\
	={}&  -\epsilon\sum_{i=1, j\neq i}^2\alpha_i^3\int_{\mathbb R^2} 3\mu_i \big( e_1 {\mathrm z}_i
	+e_2 \widehat{\mathrm z}_i\big)\big( {\mathbf b}_1 \mathfrak w_1
	+f_1 {\mathbf b}_2 \mathfrak w_2 \big)^2 W_{x_2}\,{\mathrm d}x
	\nonumber \\
	&-\epsilon\sum_{i=1, j\neq i}^2\alpha_i^2\alpha_j\int_{\mathbb R^2} 2\beta \big( e_1 {\mathrm z}_j
	+e_2 \widehat{\mathrm z}_j\big)\big( {\mathbf b}_1 \mathfrak w_1
	+f_1 {\mathbf b}_2 \mathfrak w_2 \big)^2 W_{x_2}\,{\mathrm d}x
	\nonumber \\
	&  -\epsilon\sum_{i=1, j\neq i}^2\alpha_j^2\alpha_i\int_{\mathbb R^2} \beta\big( e_1 {\mathrm z}_i
	+e_2 \widehat{\mathrm z}_i\big)\big( {\mathbf b}_1 \mathfrak w_1
	+f_1 {\mathbf b}_2 \mathfrak w_2 \big)^2 W_{x_2}\,{\mathrm d}x
	\nonumber \\
	&  -\epsilon\sum_{i=1, j\neq i}^2\alpha_i^4\int_{\mathbb R^2} \mu_i \big( {\mathbf b}_1 \mathfrak w_1
	+f_1 {\mathbf b}_2 \mathfrak w_2 \big)^3 W_{x_2}\,{\mathrm d}x
	\nonumber \\
	&-\epsilon\sum_{i=1, j\neq i}^2\alpha_j^2\alpha_i^2\int_{\mathbb R^2} \beta \big( {\mathbf b}_1 \mathfrak w_1
	+f_1 {\mathbf b}_2 \mathfrak w_2 \big)^3 W_{x_2}\,{\mathrm d}x
	=0,
\end{align}
The last equality follows because $\mathfrak w_1$, $\mathfrak w_2$ and ${\mathrm z}_i,  \widehat{\mathrm z}_i$ are even in $x_2$.

\medskip\noindent$\clubsuit$
For the term
$\mathcal P_2\left[ ({\mathscr S}_{1, 7}, {\mathscr S}_{2, 7})\right]$, by \eqref{Si7}, we have
\begin{align}  \label{s612-P2Si7}
	& \mathcal P_2\left[ ({\mathscr S}_{1, 7}, {\mathscr S}_{2, 7})\right]
	\nonumber \\
	&
	= -\sum_{i=1}^2 \alpha_i\int_{\mathbb R^2}
	W\Big[
	\big(6\mu_i\alpha_i\mathfrak k_i
	+2\beta\alpha_j\mathfrak k_j\big)\Phi_i
	+2\beta(\alpha_i\mathfrak k_j+\alpha_j\mathfrak k_i)\Phi_j
	\Big] W_{x_2}\,{\mathrm d}x
	\nonumber \\
	& \quad
	-\epsilon\sum_{i=1}^2\alpha_i\int_{\mathbb R^2}
	\Big[
	\big(3\mu_i\mathfrak k_i^2+\beta\mathfrak k_j^2\big)\Phi_i
	+2\beta\mathfrak k_i\mathfrak k_j\Phi_j
	\Big] W_{x_2}\,{\mathrm d}x
	=0.
\end{align}

Here $W$, $\mathfrak k_i$ and $\Phi_i$ are even in $x_2$.

\medskip\noindent$\clubsuit$
By \eqref{B1-q-case-one-calculation},
we have
\begin{align} \label{s612-P2B1}
	& \epsilon \mathcal P_2\left[ (\mathbb B_1(\mathfrak k_1)  ,  \mathbb B_1(\mathfrak k_2))\right]
	\nonumber \\
	={}  &
	\epsilon^2\sum_{i=1}^2 \alpha_i\int_{\mathbb R^2} \left\{
	\frac{\kappa}{\varpi}  \big[ e_1{\mathrm z}_{i, x_1} + e_2 \widehat{\mathrm z}_{i, x_1} \big]
	+\frac{P_{t_1}}{\varpi^2}
	\left(\frac{x_1}{\varpi}+f_1\right)\big[ e_1{\mathrm z}_i + e_2 \widehat{\mathrm z}_i \big]
	\right\} W_{x_2}\,{\mathrm d}x \nonumber
	\\
	={}&
	\epsilon^2e_1\frac{C_\beta}{\alpha_2}
	\left[
	\frac{\kappa}{\varpi}\int_{\mathbb R^2}\mathcal Z_{x_1}W_{x_2}\,{\mathrm d}x
	+\frac{P_{t_1}}{\varpi^3}\int_{\mathbb R^2}x_1\mathcal Z W_{x_2}\,{\mathrm d}x
	\right]   =
	0,
\end{align}
where we used
\[
\int_{\mathbb R^2}\mathcal Z_{x_1}W_{x_2}\,{\mathrm d}x
=\int_{\mathbb R^2}x_1\mathcal ZW_{x_2}\,{\mathrm d}x
=\int_{\mathbb R^2}\mathcal ZW_{x_2}\,{\mathrm d}x=0.
\]
Hence
\begin{align}\label{s612-P2Si7andB1}
	\epsilon^2\mathcal P_2\left[({\mathscr S}_{1,7},{\mathscr S}_{2,7})\right]
	+\epsilon\mathcal P_2\left[(\mathbb B_1(\mathfrak k_1),\mathbb B_1(\mathfrak k_2))\right]=0.
\end{align}

\medskip\noindent$\clubsuit$
By \eqref{NU-general-expression},
we have
\begin{align}  \label{s612-P2N01ki}
	&  \mathcal P_2\left[ \left(\mathcal N_0^1\left(\epsilon\mathfrak k_1, \epsilon\mathfrak k_2\right),     \mathcal N_0^2\left(\epsilon\mathfrak k_1, \epsilon\mathfrak k_2\right)   \right)\right]
	\nonumber  \\
	={}&\sum_{i=1}^2 \alpha_i\int_{\mathbb R^2}\left[-\mu_i\left(3U_i(\epsilon\mathfrak k_i)^2+(\epsilon\mathfrak k_i)^3\right)
	-\beta\left(
	2U_j\epsilon^2\mathfrak k_j  \mathfrak k_i
	+U_i \epsilon^2\mathfrak k_j^2
	+\epsilon^3\mathfrak k_j^2\mathfrak k_i
	\right)\right]  W_{x_2}\,{\mathrm d}x = 0,
\end{align}
since $U_i$, $\mathfrak k_i$ and $\mathfrak k_j$ are radial in $x$.

\medskip\noindent$\clubsuit$
By \eqref{B23ki} and the identities
\[
\sum_{i=1}^2\alpha_i\mathrm z_i
=\frac{C_\beta}{\alpha_2}\mathcal Z,
\qquad
\sum_{i=1}^2\alpha_i\widehat{\mathrm z}_i=0
\]
we have
\begin{align}  \label{s612-P2B23ki}
	&\epsilon \mathcal P_2\left[ (\mathbb B_{23}(\mathfrak k_1)  ,  \mathbb B_{23}(\mathfrak k_2))\right]
	\nonumber\\
	&
	= \sum_{i=1}^2\alpha_i\int_{\mathbb R^2}\Bigg\{-\epsilon^3\frac{2}{\varpi^2}
	\bigg[
	\left(\frac{\varpi'}{\varpi}x_1+\tau x_2-\varpi q_1\right)
	\big( e_1'{\mathrm z}_{i, x_1} + e_2' \widehat{\mathrm z}_{i, x_1} \big)
	+\left(\frac{\varpi'}{\varpi}x_2-\tau x_1-\varpi q_2\right)
	\big( e_1'{\mathrm z}_{i, x_2} + e_2' \widehat{\mathrm z}_{i, x_2} \big)
	\bigg]
	\nonumber\\
	& \quad -\epsilon^3\frac{2\varpi'}{\varpi^3}\big[ e_1'{\mathrm z}_i + e_2' \widehat{\mathrm z}_i \big] \Bigg\}W_{x_2}\,{\mathrm d}x
	\nonumber\\
	&
	=  -\epsilon^3 \frac{2}{\varpi^2} \int_{\mathbb R^2}
	\bigg[
	\left(\frac{\varpi'}{\varpi}x_1+\tau x_2-\varpi q_1\right)
	\sum_{i=1}^2\alpha_i \big( e_1'{\mathrm z}_{i, x_1} + e_2' \widehat{\mathrm z}_{i, x_1} \big)   \nonumber\\[2mm]
	&\hspace{22mm} +\left(\frac{\varpi'}{\varpi}x_2-\tau x_1-\varpi q_2\right)
	\sum_{i=1}^2 \alpha_i\big( e_1'{\mathrm z}_{i, x_2} + e_2' \widehat{\mathrm z}_{i, x_2} \big)
	\bigg]
	W_{x_2}\,{\mathrm d}x
	\nonumber\\
	&
	=  -\epsilon^3 \frac{2}{\varpi^2} \int_{\mathbb R^2}
	\bigg[
	\left(\frac{\varpi'}{\varpi}x_1+\tau x_2-\varpi q_1\right)
	e_1' \frac{C_\beta}{\alpha_2}\mathcal Z_{x_1}
	+\left(\frac{\varpi'}{\varpi}x_2-\tau x_1-\varpi q_2\right)
	e_1' \frac{C_\beta}{\alpha_2}\mathcal Z_{x_2}
	\bigg]
	W_{x_2}\,{\mathrm d}x    \nonumber\\
	&
	=  \epsilon^3 e_1' \frac{C_\beta}{\varpi^2\alpha_2} \int_{\mathbb R^2}
	\bigg[
	\varpi \left(q_1 \mathcal Z_{x_1} + q_2 \mathcal Z_{x_2}  \right)
	\bigg]
	W_{x_2}\,{\mathrm d}x    \nonumber\\
	&=  \epsilon^3e_1' \frac{2C_\beta}{\varpi\alpha_2}  \left(f_2'+\tau f_1\right)d_3,
\end{align}
where  we used the notation $$q_2:=f_2'+\tau f_1,   \quad d_3 =  \int_{\mathbb R^2}  \mathcal Z_{x_2}W_{x_2}\,{\mathrm d}x.  $$

\medskip\noindent$\clubsuit$
For the less regular term,  we denote
\begin{align}  \label{s612-P2low}
	\mathcal P_2\left[(\mathcal R_{\rm low}^1,  \mathcal R_{\rm low}^2)\right]  : =  \epsilon^3 \tilde{\mathcal F}_2 (\theta, f_1, f_2,  e_1,  e_2).
\end{align}
By \eqref{expression of B01U1}, \eqref{B21ki}, \eqref{B01ki}, \eqref{mathscr 31i},  \eqref{B01tildePhi},   we can verify that  there exists a constant $L_2$ such that
\begin{align}
	&  \left\|\tilde{\mathcal F}_2 (\theta, \tilde f_1, \tilde f_2,  \tilde e_1, \tilde e_2) -  \tilde{\mathcal F}_2 (\theta, f_1, f_2, e_1, e_2) \right\|_{L^2(0,\ell)}
	\le L_2\sum_{i=1}^2\left[\|\tilde f_i- f_i\|_*  + \|\tilde e_i- e_i \|_{**}   \right],
\end{align}
for any $(f_1, f_2, e_1, e_2), (\widetilde f_1, \widetilde f_2, \widetilde e_1, \widetilde e_2)  $ with the constraints in \eqref{constraint-f}, \eqref{constraint-e}.

\medskip\noindent$\clubsuit$
Moreover, we denote
\begin{align}  \label{s612-P2high}
	&  \mathcal P_2\left[(\mathcal R_{\rm high}^1,  \mathcal R_{\rm high}^2)\right]
	\nonumber  \\
	&  = \sum_{i=1}^2\int_{{\mathbb R}^2}\,  \eta_\delta^\epsilon(|(s_1, s_2)|) \Bigg[\,
	\epsilon\varpi^{-3}\mathbb B_{02}(\widetilde\Phi_i)
	+\epsilon\mathbb{B}_{22} ({\mathfrak k}_i ) + \epsilon\varpi^{-3}\mathbb B_{02}(\widetilde{\mathfrak k}_i)
	+\varpi^{-3}\mathbb B_{02}(\widetilde U_i) +\epsilon^3{\mathscr S}_{i, 4}  \Bigg] \,  U_{i, x_2} \,{\mathrm d}x
	\nonumber  \\
	&  =
	\epsilon^3 \mathcal F_6 (\theta, f_1, f_2, e_1, e_2).
\end{align}

Now combining \eqref{s612-P2S3}, \eqref{s612-P2S1S5},
\eqref{s612-P2Si6}, \eqref{s612-P2Si7andB1},
\eqref{s612-P2N01ki}, \eqref{s612-P2B23ki},
\eqref{s612-P2low} and \eqref{s612-P2high}, we obtain
\begin{align}\label{s612-final-projection}
	&-\frac1{\varpi^3}\int_{\mathbb R^2}
	\eta_\delta^\epsilon(|(s_1,s_2)|)
	\sum_{i=1}^2\mathcal E_iU_{i,x_2}\,{\mathrm d}x
	\nonumber\\
	&=\epsilon^2\frac{C_\beta I_0}{\varpi}\Bigg[
	(f_2'+\tau f_1)'
	+\sigma\frac{P_\theta}{P}(f_2'+\tau f_1)
	+\tau(f_1'-\tau f_2)
	-\sigma\frac{P_{t_1t_2}}{P}f_1
	-\sigma\frac{P_{t_2t_2}}{P}f_2\Bigg]
	\nonumber\\
	&\quad+\epsilon^3\mathcal F_6(\theta,f_1,f_2,e_1,e_2)
	+  \epsilon^3e_1' \frac{2C_\beta}{\varpi\alpha_2}  \left(f_2'+\tau f_1\right)d_3
	\nonumber\\
	&\quad+\epsilon^3\widetilde{\mathcal F}_2
	(\theta,f_1,f_2,e_1, e_2) +\mathfrak G_2(z),
\end{align}
where $\mathcal F_6$ is independent of $f_k'',e_k''$, $k=1,2$, and satisfies
\begin{align}
	|\mathcal F_6(\theta,f_1,f_2,e_1,e_2)|
	\le C\sum_{i=1}^2
	\left(1+|f_i|+|e_i|+|f_i'|+\epsilon|e_i'|\right).
\end{align}

\subsubsection{Computation for $\frac{1}{\varpi^3}\displaystyle\int_{{\mathbb R}^2}\, \sum_{i=1}^2\eta_\delta^\epsilon(|(s_1, s_2)|) \,{\mathcal E}_i \,  {\mathrm z}_i\,{\mathrm d} x$}\label{section-6-1-3}\
 By \eqref{S3-system-odd}, \eqref{Si5}, \eqref{Si1}, we can  verify that
\begin{align}
	\sum_{i=1}^2\int_{{\mathbb R}^2}\left[\epsilon^2(\mathcal S^3)_i  +  \epsilon^2{\mathscr S}_{i, 1}   +\epsilon^2{\mathscr S}_{i, 5} - \epsilon\hat\lambda_0e_2 \widehat{\mathrm z}_i   -\epsilon^3\varpi^{-2} e_2''\widehat{\mathrm z}_i\right] \,   {\mathrm z}_i \,{\mathrm d}x  =0.
\end{align}
Therefore, we  have
\begin{align}\label{integral on zi}
	&  -\frac{1}{\varpi^3}\displaystyle\int_{{\mathbb R}^2}\, \eta_\delta^\epsilon(|(s_1, s_2)|) \sum_{i=1}^2\,{\mathcal E}_i \,  {\mathrm z}_i  \,{\mathrm d} x
	\nonumber\\[1mm]
	& =\sum_{i=1}^2\int_{{\mathbb R}^2}\,  \Bigg[\,
	\epsilon^2(\mathcal S^4)_i  +   \epsilon^2{\mathscr S}_{i, 2}   +   \epsilon^2{\mathscr S}_{i, 6}+\epsilon^2 {\mathscr S}_{i, 7}
	-\epsilon\varpi^{-2}\Phi_{i,zz}
	\nonumber\\[1mm]
	& \quad
	-\left[ \epsilon \lambda_0e_1{\mathrm z}_i + \epsilon^3\varpi^{-2} e_1''{\mathrm z}_i \right]    + \epsilon\mathbb B_1(\mathfrak k_i)
	+\mathcal N_0^i \left(\epsilon\mathfrak k_1, \epsilon\mathfrak k_2\right)   + \epsilon\mathbb{B}_{23} ({\mathfrak k}_i )\Bigg] \,   {\mathrm z}_i \,{\mathrm d}x
	\nonumber\\[1mm]
	& \quad 	+  \underbrace{\sum_{i=1}^2\int_{{\mathbb R}^2}\, \eta_\delta^\epsilon(|(s_1, s_2)|)  \Bigg[\, \epsilon\mathbb{B}_{21} ({\mathfrak k}_i )   +
		\varpi^{-3}\mathbb B_{01}(\widetilde U_i)  +\epsilon\varpi^{-3}\mathbb B_{01}(\widetilde{\mathfrak k}_i)+\epsilon^3{\mathscr S}_{i, 3} +\epsilon\varpi^{-3}\mathbb B_{01}(\widetilde\Phi_i) \Bigg]\,   {\mathrm z}_i \,{\mathrm d}x}_{:= \mathcal P_3\left[(\mathcal R_{\rm low}^1,  \mathcal R_{\rm low}^2)\right]}
	\nonumber\\[1mm]
	& \quad
	+\underbrace{\sum_{i=1}^2\int_{{\mathbb R}^2}\,  \eta_\delta^\epsilon(|(s_1, s_2)|) \Bigg[\,
		\epsilon\varpi^{-3}\mathbb B_{02}(\widetilde\Phi_i)
		+\epsilon\mathbb{B}_{22} ({\mathfrak k}_i ) + \epsilon\varpi^{-3}\mathbb B_{02}(\widetilde{\mathfrak k}_i)
		+\varpi^{-3}\mathbb B_{02}(\widetilde U_i) +\epsilon^3{\mathscr S}_{i, 4}  \Bigg] \,   {\mathrm z}_i \,{\mathrm d}x}_{: = \mathcal P_3\left[(\mathcal R_{\rm high}^1,  \mathcal R_{\rm high}^2)\right]}
	+  \mathfrak G_3(z)
	\nonumber\\[1mm]
	& :=  \epsilon^2 \Bigg[\mathcal P_3\left[ ((\mathcal S^4)_1, (\mathcal S^4)_2)\right]
	+ \mathcal P_3\left[ ({\mathscr S}_{1, 2}, {\mathscr S}_{2, 2})\right]
	+ \mathcal P_3\left[ ({\mathscr S}_{1, 6}, {\mathscr S}_{2, 6})\right]
	+   \mathcal P_3\left[ ({\mathscr S}_{1, 7}, {\mathscr S}_{2, 7})\right]   \Bigg]
	\nonumber\\[1mm]
	& \quad + \epsilon \mathcal P_3\left[ (\mathbb B_1(\mathfrak k_1)  ,  \mathbb B_1(\mathfrak k_2))\right]
	+ \mathcal P_3\left[ \left(\mathcal N_0^1\left(\epsilon\mathfrak k_1, \epsilon\mathfrak k_2\right),     \mathcal N_0^2\left(\epsilon\mathfrak k_1, \epsilon\mathfrak k_2\right)   \right)\right]
	+\epsilon \mathcal P_3\left[ (\mathbb B_{23}(\mathfrak k_1)  ,  \mathbb B_{23}(\mathfrak k_2))\right]
	\nonumber\\[1mm]
	& \quad  -\epsilon\varpi^{-2}\mathcal P_3\left[(\Phi_{1,zz},  \Phi_{2, zz})\right]   -\left[ \epsilon \lambda_0e_1
	+ \epsilon^3\varpi^{-2} e_1''  \right]\mathcal P_3\left[({\mathrm z}_1, {\mathrm z}_2) \right]   	\nonumber\\[1mm]
	&\quad + \mathcal P_3\left[(\mathcal R_{\rm low}^1,  \mathcal R_{\rm low}^2)\right]
	+ \mathcal P_3\left[(\mathcal R_{\rm high}^1,  \mathcal R_{\rm high}^2)\right]
	+  \mathfrak G_3(z),
\end{align}
where $ \mathfrak G_3(z) \in O(e^{-c_0/\epsilon})$ and we will omit the calculations of $\mathfrak G_3(z)$.

\smallskip\noindent$\clubsuit$
By \eqref{S4-system-even}, we have
\begin{align}
	&  \epsilon^2 \mathcal P_3\left[ ((\mathcal S^4)_1, (\mathcal S^4)_2)\right]
 =
	\epsilon^2\sum_{i=1}^2\int_{{\mathbb R}^2}\,
	\frac{\kappa^2}{\varpi^2}x_1U_{i,x_1}       \frac{\alpha_i}{\alpha_2}\mathcal Z\,{\mathrm d}x    + \sum_{i=1}^5 \mathrm{K}_i,
	\end{align}
	where
	\begin{align}   \label{thrm k1}
	\mathrm{K}_1    & : = - \frac{ \epsilon^2}{\varpi^2}\sum_{i=1}^2\int_{{\mathbb R}^2}\,
	\Bigg\{\,
	\left(\frac{\varpi'}{\varpi}x_1+\tau x_2\right)^2U_{i,x_1x_1}
	+\left(\frac{\varpi'}{\varpi}x_2-\tau x_1\right)^2U_{i,x_2x_2}
	\nonumber\\
	&  \quad \quad \quad
	+2\left(\frac{\varpi'}{\varpi}x_1+\tau x_2\right)
	\left(\frac{\varpi'}{\varpi}x_2-\tau x_1\right)U_{i,x_1x_2}   \Bigg\}  \frac{\alpha_i}{\alpha_2}\mathcal Z\,{\mathrm d}x
	\nonumber\\
	& =  \epsilon^2\frac{C_\beta}{\alpha_2}  \Bigg\{ -   \frac{(\varpi')^2}{\varpi^4}
	\int_{\mathbb R^2} \sum_{j,k=1}^2x_jx_kW_{x_jx_k} \mathcal Z\,{\mathrm d}x    -   \frac{\tau^2}{\varpi^2} \int_{\mathbb R^2}  x\cdot \nabla W \mathcal Z\,{\mathrm d}x \Bigg\},
	\end{align}
		\begin{align}
	\mathrm{K}_2  & :  = -\epsilon^2\sum_{i=1}^2\int_{{\mathbb R}^2}\,
	\left[
	q_1^2U_{i,x_1x_1}
	+q_2^2U_{i,x_2x_2}
	+2q_1q_2U_{i,x_1x_2}
	\right] \frac{\alpha_i}{\alpha_2}\mathcal Z\,{\mathrm d}x
	\nonumber\\
	& =
	  \epsilon^2\frac{C_\beta}{\alpha_2}   \Bigg\{ - \frac{q_1^2+ q_2^2} 2  \int_{\mathbb R^2}  \Delta W\mathcal Z\,{\mathrm d}x  \Bigg\},
	\end{align}
			\begin{align}
	\mathrm{K}_3 :  &   = -\epsilon^2\varpi^{-2}\sum_{i=1}^2\int_{{\mathbb R}^2}\,
	\Bigg[
	\left\{
	\left(\frac{\varpi''}{\varpi}-\tau^2\right)x_1
	+\left(2\tau\frac{\varpi'}{\varpi}+\tau'\right)x_2
	\right\}U_{i,x_1}
		\nonumber\\
	&  \quad \quad \quad \quad
	+\left\{
	\left(\frac{\varpi''}{\varpi}-\tau^2\right)x_2
	-\left(2\tau\frac{\varpi'}{\varpi}+\tau'\right)x_1
	\right\}U_{i,x_2}
	\Bigg]\frac{\alpha_i}{\alpha_2}\mathcal Z\,{\mathrm d}x
		\nonumber\\
	&   =
	\epsilon^2\frac{C_\beta}{\alpha_2}  \Bigg\{  \left(-\frac{\varpi''}{\varpi^3} + \frac {\tau^2}{\varpi^2} \right)\int_{{\mathbb R}^2} x \cdot \nabla W\mathcal Z\,{\mathrm d}x \Bigg\},
	\end{align}
			\begin{align}
	\mathrm{K}_4  : & =  	   \epsilon^2 \sum_{i=1}^2\int_{{\mathbb R}^2}\,   \Bigg\{
	-2\frac{\varpi'}{\varpi^3}
	\Big[
	\left(\frac{\varpi'}{\varpi}x_1+\tau x_2\right)U_{i,x_1}
	+\left(\frac{\varpi'}{\varpi}x_2-\tau x_1\right)U_{i,x_2}
	\Big]
	-\frac{\varpi''}{\varpi^3}U_i \Bigg\}  \frac{\alpha_i}{\alpha_2}\mathcal Z\,{\mathrm d}x
			\nonumber\\
	&   =  	\epsilon^2\frac{C_\beta}{\alpha_2}  \Bigg\{-2\frac{(\varpi')^2}{\varpi^4} \int_{{\mathbb R}^2}\,x \nabla W \mathcal Z\,{\mathrm d}x  -\frac{\varpi''}{\varpi^3} \int_{{\mathbb R}^2}\, W \mathcal Z\,{\mathrm d}x     \Bigg\},
	\end{align}
 			\begin{align}  \label{thrm k5}
	\mathrm{K}_5   & =  	  \frac{\epsilon^2}{\varpi^2}\sum_{i=1}^2\int_{{\mathbb R}^2}\,
	\Bigg\{\frac12
	\left(\frac{x_1^2}{\varpi^2}+f_1^2\right)P_{t_1t_1}U_i
	+ \left(\frac{x_1x_2}{\varpi^2}+f_1f_2\right)P_{t_1t_2}U_i
	+
	\frac12 \left(\frac{x_2^2}{\varpi^2}+f_2^2\right)P_{t_2t_2}U_i \Bigg\} \frac{\alpha_i}{\alpha_2}\mathcal Z\,{\mathrm d}x
			\nonumber\\
	&   =  \epsilon^2\frac{C_\beta}{\alpha_2} \left[ \frac{P_{t_1t_1}f_1^2+2P_{t_1t_2}f_1f_2+P_{t_2t_2}f_2^2}
	{2\varpi^2} \int_{\mathbb R^2} W\mathcal Z\,{\mathrm d}x +\frac{P_{t_1t_1}+P_{t_2t_2}}{4\varpi^4}
	\int_{\mathbb R^2} |x|^2W\mathcal Z\,{\mathrm d}x \right] .
		\end{align}
Therefore, combining \eqref{thrm k1}-\eqref{thrm k5}, we get
\begin{align}\label{integral on zi-1}
	& \epsilon^2 \mathcal P_3\left[ ((\mathcal S^4)_1, (\mathcal S^4)_2)\right]
	\nonumber \\
	={}&\epsilon^2\frac{C_\beta}{\alpha_2}\Bigg\{
	\frac{\kappa^2}{\varpi^2}  \hat{d}_6
	-\frac{(\varpi')^2}{\varpi^4}
  \hat{d}_7
	-\frac{\varpi''}{\varpi^3}  \hat{d}_8
	+\frac{P_{t_1t_1}+P_{t_2t_2}}{4\varpi^4} \hat{d}_9  	-\frac{q_1^2+q_2^2}{2}  	\hat{d}_{10}
	+\frac{P_{t_1t_1}f_1^2+2P_{t_1t_2}f_1f_2+P_{t_2t_2}f_2^2}
	{2\varpi^2} \hat{d}_{11}
	\Bigg\},
\end{align}
where
\begin{align*}
&  \hat{d}_6 = \int_{\mathbb R^2} x_1W_{x_1}\mathcal Z\,{\mathrm d}x, \quad  \hat{d}_7 =  \int_{\mathbb R^2} \left[\sum_{j,k=1}^2x_jx_kW_{x_jx_k}
	+2x\cdot\nabla W\right]\mathcal Z\,{\mathrm d}x\,  \quad  \hat{d}_8 =  \int_{\mathbb R^2} (W+x\cdot\nabla W)\mathcal Z\,{\mathrm d}x,
	\\[2mm] &
	\hat{d}_9 =  \int_{\mathbb R^2} |x|^2W\mathcal Z\,{\mathrm d}x, \quad     	\hat{d}_{10} = \int_{\mathbb R^2} \Delta W\mathcal Z\,{\mathrm d}x, \quad  	\hat{d}_{11} = \int_{\mathbb R^2} W\mathcal Z\,{\mathrm d}x.
\end{align*}

\smallskip\noindent$\clubsuit$
By \eqref{B1-expanded},
\begin{align} \label{integral on zi-2}
	\epsilon^2  \mathcal P_3\left[ ({\mathscr S}_{1, 2}, {\mathscr S}_{2, 2})\right]
	={}&\epsilon^2\sum_{i=1}^2 \int_{\mathbb R^2} \alpha_i
	\left[{\mathbf b}_1^2\mathfrak w_{1,x_1}
	+{\mathbf b}_2^2f_1^2\mathfrak w_2
	+\frac{{\mathbf b}_1{\mathbf b}_2}{\varpi}x_1\mathfrak w_1\right]
	{\mathrm z}_i\,{\mathrm d}x  \nonumber
	\\
	={}&\epsilon^2 \frac{C_\beta}{\alpha_2} \left[
	{\mathbf b}_1^2 \int_{\mathbb R^2} \mathfrak w_{1,x_1}\mathcal Z\,{\mathrm d}x
	+{\mathbf b}_2^2f_1^2 \int_{\mathbb R^2} \mathfrak w_2\mathcal Z\,{\mathrm d}x
	+\frac{{\mathbf b}_1{\mathbf b}_2}{\varpi}
	\int_{\mathbb R^2} x_1\mathfrak w_1\mathcal Z\,{\mathrm d}x\right]   \nonumber
	\\
	={}& \epsilon^2 \frac{C_\beta}{\alpha_2} \left[
	{\mathbf b}_1^2 \hat{d}_1
	+{\mathbf b}_2^2f_1^2  \hat{d}_2
	+\frac{{\mathbf b}_1{\mathbf b}_2}{\varpi}
	\hat{d}_3 \right],
\end{align}
where
\begin{align}
	\hat{d}_1 =  \int_{\mathbb R^2} \mathfrak w_{1,x_1}\mathcal Z\,{\mathrm d}x,  \, \, \hat{d}_2=  \int_{\mathbb R^2} \mathfrak w_2\mathcal Z\,{\mathrm d}x, \, \, \hat{d}_3 =	\int_{\mathbb R^2} x_1\mathfrak w_1\mathcal Z\,{\mathrm d}x.
\end{align}

\smallskip\noindent$\clubsuit$
By \eqref{Si6}, similar to \eqref{s612-P2Si6}, we have
\begin{align}\label{P3Si6}
	&\epsilon^2 \mathcal P_3\left[
	(\mathscr S_{1,6},\mathscr S_{2,6})\right] \nonumber\\
	={}& -3\epsilon^2\sum_{i=1,j\ne i}^2
	\int_{\mathbb R^2}
	W\alpha_i \left(\mathbf b_1^2\mathfrak w_1^2
	+f_1^2\mathbf b_2^2\mathfrak w_2^2\right)
	\frac{\alpha_i}{\alpha_2}\mathcal Z\,{\mathrm d}x
	\nonumber\\
	&\quad-\epsilon^3\sum_{i=1,j\ne i}^2
	\int_{\mathbb R^2}
	\left[
	3\mu_i\mathfrak k_i\Phi_i^2
	+2\beta\mathfrak k_j\Phi_i\Phi_j
	+\beta\mathfrak k_i\Phi_j^2
	+\mu_i\Phi_i^3
	+\beta\Phi_i\Phi_j^2
	\right]\frac{\alpha_i}{\alpha_2}\mathcal Z\,{\mathrm d}x
	\nonumber\\[1mm]
	={}&-\frac{3C_\beta}{\alpha_2}\epsilon^2
	\int_{\mathbb R^2}
	W \left(\mathbf b_1^2\mathfrak w_1^2
	+f_1^2\mathbf b_2^2\mathfrak w_2^2\right)\mathcal Z\,{\mathrm d}x
	\nonumber\\
	&-\frac{\epsilon^3}{\alpha_2}
	\int_{\mathbb R^2}
	\Bigg\{
 \left(\mathbf b_1^2\mathfrak w_1^2
	+f_1^2\mathbf b_2^2\mathfrak w_2^2\right)
	\sum_{i=1,j\ne i}^2
	\left[
	3\mu_i\alpha_i^3\mathfrak k_i
	+2\beta\alpha_i^2\alpha_j\mathfrak k_j
	+\beta\alpha_i\alpha_j^2\mathfrak k_i
	\right]
	\nonumber\\
	&\hspace{15mm}
	+(\mathbf b_1\mathfrak w_1
	+f_1\mathbf b_2\mathfrak w_2)^3
	\sum_{i=1,j\ne i}^2
	\left[\mu_i\alpha_i^4+\beta\alpha_i^2\alpha_j^2\right]
	\Bigg\}\mathcal Z\,{\mathrm d}x
	\nonumber\\
	={}&-\frac{3C_\beta}{\alpha_2} \epsilon^2
	\int_{\mathbb R^2}
	W \left(\mathbf b_1^2\mathfrak w_1^2
	+f_1^2\mathbf b_2^2\mathfrak w_2^2\right)\mathcal Z\,{\mathrm d}x
	\nonumber\\
	&-\frac{\epsilon^3}{\alpha_2}
	\int_{\mathbb R^2}
	\Bigg\{
	3 \left(\mathbf b_1^2\mathfrak w_1^2
	+f_1^2\mathbf b_2^2\mathfrak w_2^2\right)
	\sum_{i=1}^2\alpha_i\mathfrak k_i
	+C_\beta(\mathbf b_1\mathfrak w_1
	+f_1\mathbf b_2\mathfrak w_2)^3
	\Bigg\}\mathcal Z\,{\mathrm d}x
	\nonumber\\
	={}&-\frac{3C_\beta}{\alpha_2} \epsilon^2
	\int_{\mathbb R^2}
	W(\mathbf b_1^2\mathfrak w_1^2
	+f_1^2\mathbf b_2^2\mathfrak w_2^2)\mathcal Z\,{\mathrm d}x
	-\frac{3 C_\beta}{\alpha_2^2} \epsilon^3 e_1
	\int_{\mathbb R^2}
	(\mathbf b_1^2\mathfrak w_1^2
	+f_1^2\mathbf b_2^2\mathfrak w_2^2)\mathcal Z^2\,{\mathrm d}x
	\nonumber\\
	&-\frac{ C_\beta}{\alpha_2} \epsilon^3
	\left[
	3\mathbf b_1^2\mathbf b_2f_1
	\int_{\mathbb R^2}
	\mathfrak w_1^2\mathfrak w_2\mathcal Z\,{\mathrm d}x
	+\mathbf b_2^3f_1^3
	\int_{\mathbb R^2}
	\mathfrak w_2^3\mathcal Z\,{\mathrm d}x
	\right]  \nonumber\\
	={}& \epsilon^2 \frac{ C_\beta}{\alpha_2} \mathbf b_1^2 \hat{d}_4
	+\epsilon^2 \frac{ C_\beta}{\alpha_2}  \mathbf b_2^2 f_1^2 \hat{d}_5
	+ \epsilon^3  \mathcal F_7 (\theta, f_1, f_2, e_1, e_2)  ,
\end{align}
where
\begin{align*}
	\hat{d}_4 =-3 \int_{\mathbb R^2} W   \mathfrak w_1^2\mathcal Z\,{\mathrm d}x, \, \,   \hat{d}_5=  -3\int_{\mathbb R^2} W   \mathfrak w_2^2\mathcal Z\,{\mathrm d}x,
\end{align*}
and
\begin{align}
	\e^3 \mathcal F_7 (\theta, f_1, f_2, e_1, e_2)  &  : = -\epsilon^3 e_1 \frac{3C_\beta}{\alpha_2^2}
	\int_{\mathbb R^2} ({\mathbf b}_1^2\mathfrak w_1^2
	+{\mathbf b}_2^2f_1^2\mathfrak w_2^2)\mathcal Z^2\,{\mathrm d}x\nonumber \\
	&\quad -\epsilon^3\frac{C_\beta}{\alpha_2}\left[
	3{\mathbf b}_1^2{\mathbf b}_2f_1
	\int_{\mathbb R^2} \mathfrak w_1^2\mathfrak w_2\mathcal Z\,{\mathrm d}x
	+{\mathbf b}_2^3f_1^3 \int_{\mathbb R^2} \mathfrak w_2^3\mathcal Z\,{\mathrm d}x\right].
\end{align}

\smallskip\noindent$\clubsuit$
Write $\mathfrak k_1$ and $\mathfrak k_2$ in terms of $e_1,e_2$ as follows:
\[
\mathfrak k_1=\frac{\alpha_1}{\alpha_2}e_1\mathcal Z
-\frac{\alpha_2}{\alpha_1}e_2\widehat{\mathcal Z},
\qquad
\mathfrak k_2=e_1\mathcal Z+e_2\widehat{\mathcal Z}.
\]
Then
\begin{align*}
	&\sum_{i=1,j\ne i}^2
	\Big[(6\mu_i\alpha_i\mathfrak k_i
	+2\beta\alpha_j\mathfrak k_j)\alpha_i
	+2\beta(\alpha_i\mathfrak k_j+\alpha_j\mathfrak k_i)\alpha_j\Big]
	\mathrm z_i\\
	={}& \frac{\mathcal Z}{\alpha_2}
 \sum_{i=1,j\ne i}^2 \left[6\mu_i \alpha_i^3 \mathfrak k_i
	+ 4\beta \alpha_i^2 \alpha_j  \mathfrak k_j
	+ 2\beta \alpha_i \alpha_j^2 \mathfrak k_i\right] \\
	={}& \frac{6\mathcal Z}{\alpha_2}
 \sum_{i=1,j\ne i}^2\left(\mu_i\alpha_i^2+\beta\alpha_j^2\right)\alpha_i\mathfrak k_i
	={}\frac{6C_\beta}{\alpha_2^2}e_1\mathcal Z^2,
\end{align*}
and
\begin{align*}
	&\sum_{i=1,j\ne i}^2
	\left(3\mu_i\alpha_i\mathfrak k_i^2
	+\beta\alpha_i\mathfrak k_j^2
	+2\beta\alpha_j\mathfrak k_i\mathfrak k_j\right)\mathrm z_i
	\\
	&=\frac{\mathcal Z}{\alpha_2}
	\left[(3\mu_1\alpha_1^2+\beta\alpha_2^2)\mathfrak k_1^2
	+(3\mu_2\alpha_2^2+\beta\alpha_1^2)\mathfrak k_2^2
	+4\beta\alpha_1\alpha_2\mathfrak k_1\mathfrak k_2\right]
	\\
	&=\frac{\mathcal Z}{\alpha_2}
	\left[(3-2\beta\alpha_2^2)\mathfrak k_1^2
	+(3-2\beta\alpha_1^2)\mathfrak k_2^2
	+4\beta\alpha_1\alpha_2\mathfrak k_1\mathfrak k_2\right]
	\\
	&=\frac{\mathcal Z}{\alpha_2}
	\left[3(\mathfrak k_1^2+\mathfrak k_2^2)
	-2\beta(\alpha_2\mathfrak k_1-\alpha_1\mathfrak k_2)^2\right]
	\\
	&=\frac{C_\beta}{\alpha_2}
	\left[\frac{3e_1^2}{\alpha_2^2}\mathcal Z^3
	+\frac{(3-2\beta C_\beta)e_2^2}{\alpha_1^2}
	\mathcal Z\widehat{\mathcal Z}^{\,2}\right]
	\\
	&=\frac{C_\beta}{\alpha_2}
	\left[\frac{3e_1^2}{\alpha_2^2}\mathcal Z^3
	+\frac{(\mathrm a+\mathrm c-3)e_2^2}{\alpha_1^2}
	\mathcal Z\widehat{\mathcal Z}^{\,2}\right].
\end{align*}
Thus, by \eqref{Si7}, we get
\begin{align}\label{integral on zi-4}
	&\epsilon^2\mathcal P_3
	\left[(\mathscr S_{1,7},\mathscr S_{2,7})\right]
	\nonumber\\
	&=-\epsilon^2\sum_{i=1,j\ne i}^2
	\int_{\mathbb R^2}W
	\Big[
	(6\mu_i\alpha_i\mathfrak k_i
	+2\beta\alpha_j\mathfrak k_j)\Phi_i
	+2\beta(\alpha_i\mathfrak k_j+\alpha_j\mathfrak k_i)\Phi_j
	\Big]\mathrm z_i\,{\mathrm d}x
	\nonumber\\
	&\quad-\epsilon^3\sum_{i=1,j\ne i}^2
	\int_{\mathbb R^2}
	\Big[
	(3\mu_i\mathfrak k_i^2+\beta\mathfrak k_j^2)\Phi_i
	+2\beta\mathfrak k_i\mathfrak k_j\Phi_j
	\Big]\mathrm z_i\,{\mathrm d}x
	\nonumber\\
	&=-\frac{6\epsilon^2C_\beta}{\alpha_2^2}
	\mathbf b_2f_1e_1
	\int_{\mathbb R^2}W\mathfrak w_2\mathcal Z^2\,{\mathrm d}x
	\nonumber\\
	&\quad-\frac{\epsilon^3C_\beta}{\alpha_2}\mathbf b_2f_1
	\left[
	\frac{3e_1^2}{\alpha_2^2}
	\int_{\mathbb R^2}\mathfrak w_2\mathcal Z^3\,{\mathrm d}x
	+\frac{(\mathrm a+\mathrm c-3)e_2^2}{\alpha_1^2}
	\int_{\mathbb R^2}
	\mathfrak w_2\mathcal Z\widehat{\mathcal Z}^{\,2}\,{\mathrm d}x
	\right]
	\nonumber\\
	&=-\frac{6\epsilon^2C_\beta}{\alpha_2^2}
	\mathbf b_2f_1e_1
	\int_{\mathbb R^2}W\mathfrak w_2\mathcal Z^2\,{\mathrm d}x
	+\epsilon^3\mathcal F_8(\theta,f_1,f_2,e_1,e_2).
\end{align}
where
\begin{align}
	\mathcal F_8(\theta,f_1,f_2,e_1,e_2)
	={}&-\frac{C_\beta}{\alpha_2}\mathbf b_2f_1
	\left[\frac{3e_1^2}{\alpha_2^2}
	\int_{\mathbb R^2}\mathfrak w_2\mathcal Z^3\,{\mathrm d}x
	+\frac{(\mathrm a+\mathrm c-3)e_2^2}{\alpha_1^2}
	\int_{\mathbb R^2}\mathfrak w_2\mathcal Z\widehat{\mathcal Z}^{\,2}\,{\mathrm d}x\right].
\end{align}

\smallskip\noindent$\clubsuit$
Since
\[
\Phi_{i,zz}=\epsilon^2\alpha_i
\left[{\mathbf b}_1''\mathfrak w_1
+\big({\mathbf b}_2f_1''+2{\mathbf b}_2'f_1'
+{\mathbf b}_2''f_1\big)\mathfrak w_2\right],
\]
we have
\begin{align}  \label{integral on zi-5}
	-\epsilon\varpi^{-2}\mathcal P_3\left[(\Phi_{1,zz},  \Phi_{2, zz})\right]
	=-\frac{\epsilon^3C_\beta}{\alpha_2\varpi^2}
	\big({\mathbf b}_2f_1''+2{\mathbf b}_2'f_1'
	+{\mathbf b}_2''f_1\big)\hat{d}_2.
\end{align}

\smallskip\noindent$\clubsuit$
Moreover,  we have
\begin{align}  \label{integral on zi-6}
	& -\left[ \epsilon \lambda_0e_1  + \epsilon^3\varpi^{-2} e_1''  \right]\mathcal P_3\left[({\mathrm z}_1, {\mathrm z}_2) \right]
	\nonumber\\[1mm]
	& =
	-\epsilon\frac{\alpha_1^2+\alpha_2^2}{\alpha_2^2}
	(\lambda_0e_1+\epsilon^2\varpi^{-2}e_1'')
	\int_{\mathbb R^2}\mathcal Z^2\,{\mathrm d}x
	=
	-\epsilon\frac{C_\beta}{\alpha_2^2}
	(\lambda_0e_1+\epsilon^2\varpi^{-2}e_1''),
\end{align}
since
$\int_{\mathbb R^2}\mathcal Z^2\,{\mathrm d}x =1$.

\smallskip\noindent$\clubsuit$
Recalling \eqref{0B1new}, we get
\begin{align}\label{integral on zi-7}
	\epsilon\mathcal P_3
	\left[(\mathbb B_1(\mathfrak k_1),\mathbb B_1(\mathfrak k_2))\right]
	&=\epsilon\sum_{i=1}^2
	\int_{\mathbb R^2}\mathbb B_1(\mathfrak k_i)\mathrm z_i\,{\mathrm d}x
	\nonumber\\
	=&\epsilon^2\sum_{i=1}^2
	\int_{\mathbb R^2}
	\left[
	\mathbf b_1\mathfrak k_{i,x_1}
	+\mathbf b_2\left(\frac{x_1}{\varpi}+f_1\right)\mathfrak k_i
	\right]\mathrm z_i\,{\mathrm d}x
	\nonumber\\
	=&\epsilon^2\mathbf b_2f_1e_1
	\frac{C_\beta}{\alpha_2^2}
	\int_{\mathbb R^2}\mathcal Z^2\,{\mathrm d}x
	= \epsilon^2\mathbf b_2f_1e_1\frac{C_\beta}{\alpha_2^2}.
\end{align}

\smallskip\noindent$\clubsuit$
We now consider the term
$\mathcal P_3[(\mathcal N_0^1(\epsilon\mathfrak k_1,\epsilon\mathfrak k_2),
\mathcal N_0^2(\epsilon\mathfrak k_1,\epsilon\mathfrak k_2))]$.
By \eqref{NU-general-expression}, we have
\begin{align}\label{integral on zi-8}
	&\mathcal P_3[(\mathcal N_0^1(\epsilon\mathfrak k_1,\epsilon\mathfrak k_2),
	\mathcal N_0^2(\epsilon\mathfrak k_1,\epsilon\mathfrak k_2))]
	\nonumber\\
	&=-\frac{\epsilon^2C_\beta}{\alpha_2}
	\left[\frac{3e_1^2}{\alpha_2^2}\int_{\mathbb R^2}W\mathcal Z^3\,{\mathrm d}x
	+\frac{(\mathrm a+\mathrm c-3)e_2^2}{\alpha_1^2}
	\int_{\mathbb R^2}W\mathcal Z\widehat{\mathcal Z}^{\,2}\,{\mathrm d}x\right]
 -\epsilon^3\sum_{i=1,j\ne i}^2\int_{\mathbb R^2}
	(\mu_i\mathfrak k_i^3+\beta\mathfrak k_j^2\mathfrak k_i)\mathrm z_i\,{\mathrm d}x
	\nonumber\\
	& =:   -  \frac{\epsilon^2C_\beta}{\alpha_2}
	\left[ \frac{e_1^2}{\alpha_2^2}\hat{d}_{12}
	+   \frac{(\mathrm a+\mathrm c-3)e_2^2}{\alpha_1^2} \hat{d}_{13} \right] +  \epsilon^3\mathcal F_9(\theta,f_1,f_2,e_1,e_2).
\end{align}
where
\[ \hat{d}_{12} =  3\int_{\mathbb R^2}W\mathcal Z^3\,{\mathrm d}x,     \quad    \hat{d}_{13} =
	\int_{\mathbb R^2}W\mathcal Z\widehat{\mathcal Z}^{\,2}\,{\mathrm d}x,   \]
	and
\[
\mathcal F_9(\theta,f_1,f_2,e_1,e_2)  : = - \sum_{i=1,j\ne i}^2\int_{\mathbb R^2}
	(\mu_i\mathfrak k_i^3+\beta\mathfrak k_j^2\mathfrak k_i)\mathrm z_i\,{\mathrm d}x.
\]

\smallskip\noindent$\clubsuit$
For the term $\epsilon \mathcal P_3\left[ (\mathbb B_{23}(\mathfrak k_1)  ,  \mathbb B_{23}(\mathfrak k_2))\right] $,   by \eqref{B23ki},
we have
\begin{align}   \label{integral on zi-9}
	& \epsilon \mathcal P_3\left[ (\mathbb B_{23}(\mathfrak k_1)  ,  \mathbb B_{23}(\mathfrak k_2))\right]
	\nonumber\\
	&
	= 	\sum_{i=1}^2\int_{\mathbb R^2}\Bigg\{-\epsilon^3\frac{2}{\varpi^2}
	\bigg[
	\left(\frac{\varpi'}{\varpi}x_1+\tau x_2-\varpi q_1\right)
	\big( e_1'{\mathrm z}_{i, x_1} + e_2' \widehat{\mathrm z}_{i, x_1} \big)
	\nonumber\\
	&  \quad  \quad \quad
	+\left(\frac{\varpi'}{\varpi}x_2-\tau x_1-\varpi q_2\right)
	\big( e_1'{\mathrm z}_{i, x_2} + e_2' \widehat{\mathrm z}_{i, x_2} \big)
	\bigg]
	-\epsilon^3\frac{2\varpi'}{\varpi^3}\big[ e_1'{\mathrm z}_i + e_2' \widehat{\mathrm z}_i \big] \Bigg\} {\mathrm z}_i\,{\mathrm d}x
	\nonumber\\
	& =
	-\frac{2\epsilon^3(\alpha_1^2+\alpha_2^2)}{\alpha_2^2\varpi^2}e_1'
	\int_{\mathbb R^2}\Big[\frac{\varpi'}{\varpi}
	(\mathcal Z+x\cdot\nabla\mathcal Z)
	+\tau(x_2\mathcal Z_{x_1}-x_1\mathcal Z_{x_2})
	-\varpi(q_1\mathcal Z_{x_1}+q_2\mathcal Z_{x_2})\Big]
	\mathcal Z\,{\mathrm d}x
	\nonumber\\
	& =  0, 	
\end{align}
since
\[
\int_{\mathbb R^2}(x\cdot\nabla\mathcal Z)\mathcal Z\,{\mathrm d}x
=-\int_{\mathbb R^2}\mathcal Z^2\,{\mathrm d}x,
\qquad
\int_{\mathbb R^2}\mathcal Z_{x_j}\mathcal Z\,{\mathrm d}x=0.
\]

\smallskip\noindent$\clubsuit$
We define
\begin{align*}
	& \mathcal P_3\left[(\mathcal R_{\rm low}^1,  \mathcal R_{\rm low}^2)\right]
	\nonumber \\
	={}&    \sum_{i=1}^2\int_{{\mathbb R}^2}\, \eta_\delta^\epsilon(|(s_1, s_2)|)  \Bigg[\, \epsilon\mathbb{B}_{21} ({\mathfrak k}_i )   +
	\varpi^{-3}\mathbb B_{01}(\widetilde U_i)  +\epsilon\varpi^{-3}\mathbb B_{01}(\widetilde{\mathfrak k}_i)+\epsilon^3{\mathscr S}_{i, 3} +\epsilon\varpi^{-3}\mathbb B_{01}(\widetilde\Phi_i) \Bigg]\,   {\mathrm z}_i \,{\mathrm d}x
	\nonumber \\
	: ={}&  \epsilon^3 \widetilde{\mathcal F}_3 (\theta, f_1, f_2, e_1, e_2)  -   2\frac{C_\beta}{\alpha_2^2} \varpi^{-2}\epsilon^4 e_1''  f_1,
	\end{align*}
By \eqref{expression of B01U1}, \eqref{B21ki}, \eqref{B01ki},
\eqref{mathscr 31i} and \eqref{B01tildePhi}, there exists a constant $L_3$,
independent of sufficiently small $\epsilon$, such that
\begin{align}
	&\left\|\widetilde{\mathcal F}_3
	(\theta,\widetilde f_1,\widetilde f_2,
	\widetilde e_1,\widetilde e_2)
	-\widetilde{\mathcal F}_3
	(\theta,f_1,f_2, e_1, e_2)
	\right\|_{L^2(0,\ell)}
 \le L_3\sum_{i=1}^2
	\left(\|\widetilde f_i-f_i\|_*+
	\|\widetilde e_i-e_i\|_{**}\right),
\end{align}
for any $(f_1, f_2, e_1, e_2), (\widetilde f_1, \widetilde f_2, \widetilde e_1, \widetilde e_2)  $ with the constraints in \eqref{constraint-f}, \eqref{constraint-e}.

\smallskip\noindent$\clubsuit$
For $\mathcal P_3\left[(\mathcal R_{\rm high}^1,  \mathcal R_{\rm high}^2)\right]$, we denote

\begin{align*}
	& \mathcal P_3\left[(\mathcal R_{\rm high}^1,  \mathcal R_{\rm high}^2)\right] \nonumber \\
	={}&\sum_{i=1}^2\int_{\mathbb R^2}\eta_\delta^\epsilon(|(s_1,s_2)|)
	\Big[\epsilon\varpi^{-3}\mathbb B_{02}(\widetilde\Phi_i)
	+\epsilon\mathbb B_{22}(\mathfrak k_i)
	+\epsilon\varpi^{-3}\mathbb B_{02}(\widetilde{\mathfrak k}_i)
	+\varpi^{-3}\mathbb B_{02}(\widetilde U_i)
	+\epsilon^3\mathscr S_{i,4}\Big]{\mathrm z}_i\,{\mathrm d}x
	\nonumber \\
	: ={}&  \epsilon^3 \mathcal F_{10} (\theta, f_1, f_2, e_1, e_2)
\end{align*}

The arguments of the remainder functions are abbreviated; their dependence
on $\epsilon$ and on the lower-order parameter functions and derivatives is suppressed.
Combining \eqref{integral on zi}, \eqref{integral on zi-1},
\eqref{integral on zi-2}, \eqref{P3Si6},
\eqref{integral on zi-4}--\eqref{integral on zi-9}, and the two remainder
projections, we get
\begin{align}\label{s613-final-projection}
	&-\frac1{\varpi^3}\int_{\mathbb R^2}\eta_\delta^\epsilon(|(s_1,s_2)|)
	\sum_{i=1}^2\mathcal E_i\mathrm z_i\,{\mathrm d}x
	\nonumber\\
	&=-\epsilon\frac{C_\beta}{\alpha_2^2}
	\left[\lambda_0(1+\epsilon\mathbf b_2f_1)e_1
	+\epsilon^2\varpi^{-2}e_1''\right]
	-\frac{\epsilon^3C_\beta}{\alpha_2\varpi^2}
	(\mathbf b_2f_1''+2\mathbf b_2'f_1'+\mathbf b_2''f_1)\hat d_2
	\nonumber\\
	&\quad+\frac{\epsilon^2C_\beta}{\alpha_2}\Bigg\{
	\frac{\kappa^2}{\varpi^2}  \hat{d}_6
	-\frac{(\varpi')^2}{\varpi^4}
  \hat{d}_7
	-\frac{\varpi''}{\varpi^3}  \hat{d}_8
	+\frac{P_{t_1t_1}+P_{t_2t_2}}{4\varpi^4} \hat{d}_9  	-\frac{q_1^2+q_2^2}{2}  	\hat{d}_{10}
	+\frac{P_{t_1t_1}f_1^2+2P_{t_1t_2}f_1f_2+P_{t_2t_2}f_2^2}
	{2\varpi^2} \hat{d}_{11}\Bigg\}
	\nonumber\\
	&\quad+\frac{\epsilon^2C_\beta}{\alpha_2}
	\left[\mathbf b_1^2\hat d_1+\mathbf b_2^2f_1^2\hat d_2
	+\frac{\mathbf b_1\mathbf b_2}{\varpi}\hat d_3
	+\mathbf b_1^2\hat d_4+\mathbf b_2^2f_1^2\hat d_5\right]
	- \frac{\epsilon^2C_\beta}{\alpha_2}
	\left[ \frac{e_1^2}{\alpha_2^2}\hat{d}_{12}
	+   \frac{(\mathrm a+\mathrm c-3)e_2^2}{\alpha_1^2} \hat{d}_{13} \right]
	\nonumber\\
	&\quad   -   2\frac{C_\beta}{\alpha_2^2} \varpi^{-2}\epsilon^4 e_1''  f_1
	+\epsilon^3\widetilde{\mathcal F}_3
	(\theta,f_1,f_2,e_1, e_2)
 +\epsilon^3\sum_{i =7, 8, 9, 10} \mathcal F_i(\theta,f_1,f_2,e_1,e_2)+  \mathfrak G_3(z),
\end{align}
where $ \mathcal F_i(\theta,f_1,f_2,e_1,e_2), i =7, 8, 9, 10 $  are    independent of $f_k'',e_k''$, $k=1,2$, and satisfy
\begin{align}
	| \mathcal F_i(\theta,f_1,f_2,e_1,e_2)|
	\le C\sum_{k=1}^2
	\left(1+|f_k|+|e_k|+|f_k'|+\epsilon|e_k'|\right).
\end{align}


\subsubsection{Computation for $\frac{1}{\varpi^3}\displaystyle\int_{{\mathbb R}^2}\, \sum_{i=1}^2\eta_\delta^\epsilon(|(s_1, s_2)|) \,{\mathcal E}_i \,  \widehat{\mathrm z}_i\,{\mathrm d} x$}\
Since $\frac{\alpha_1}{\alpha_2}=\frac{\mathrm b}{3-\mathrm a}$, by \eqref{psi-components-first-approximation-1},
\begin{align} \label{26-10-12}
\widehat{\mathrm z}_1=-\frac{\alpha_2}{\alpha_1}\widehat{\mathcal Z},
\qquad \widehat{\mathrm z}_2=\widehat{\mathcal Z},
\qquad
\sum_{i=1}^2\alpha_i\widehat{\mathrm z}_i
=\sum_{i=1}^2\mathrm z_i\widehat{\mathrm z}_i=0.
\end{align}
By \eqref{S3-system-odd},    \eqref{S4-system-even}, \eqref{B1-expanded},  \eqref{Si5},  \eqref{Si1}, \eqref{Phi1-derivatives} and \eqref{26-10-12},  similar to the analysis in section \ref{section-6-1-3},  we can verify that
\begin{align*}
	&\sum_{i=1}^2\int_{\mathbb R^2}
	\left[\epsilon^2(\mathcal S^3)_i+\epsilon^2(\mathcal S^4)_i  +   \epsilon^2{\mathscr S}_{i, 2}   +\epsilon^2\mathscr S_{i,1}
	+\epsilon^2\mathscr S_{i,5}  	-\epsilon\varpi^{-2}\Phi_{i,zz} -\epsilon\lambda_0e_1\mathrm z_i
	-\epsilon^3\varpi^{-2}e_1''\mathrm z_i\right]
	\widehat{\mathrm z}_i\, {\mathrm d}x =0.
\end{align*}
Therefore, we  have
\begin{align}\label{s614new-master}
	&  -\frac{1}{\varpi^3}\displaystyle\int_{{\mathbb R}^2}\, \eta_\delta^\epsilon(|(s_1, s_2)|) \sum_{i=1}^2\,{\mathcal E}_i \,  \widehat{\mathrm z}_i  \,{\mathrm d}x
	\nonumber\\[1mm]
	& =\sum_{i=1}^2\int_{{\mathbb R}^2}\,  \Bigg[\,
	   \epsilon^2{\mathscr S}_{i, 6}+\epsilon^2 {\mathscr S}_{i, 7}
	-\left[ \epsilon \hat\lambda_0e_2\widehat{\mathrm z}_i + \epsilon^3\varpi^{-2} e_2''\widehat{\mathrm z}_i \right]    + \epsilon\mathbb B_1(\mathfrak k_i)
	+\mathcal N_0^i \left(\epsilon\mathfrak k_1, \epsilon\mathfrak k_2\right)   + \epsilon\mathbb{B}_{23} ({\mathfrak k}_i )\Bigg] \,   \widehat{\mathrm z}_i \,{\mathrm d}x
	\nonumber\\[1mm]
	& \quad 	+  \underbrace{\sum_{i=1}^2\int_{{\mathbb R}^2}\, \eta_\delta^\epsilon(|(s_1, s_2)|)  \Bigg[\, \epsilon\mathbb{B}_{21} ({\mathfrak k}_i )   +
		\varpi^{-3}\mathbb B_{01}(\widetilde U_i)  +\epsilon\varpi^{-3}\mathbb B_{01}(\widetilde{\mathfrak k}_i)+\epsilon^3{\mathscr S}_{i, 3} +\epsilon\varpi^{-3}\mathbb B_{01}(\widetilde\Phi_i) \Bigg]\,   \widehat{\mathrm z}_i \,{\mathrm d}x}_{:= \mathcal P_4\left[(\mathcal R_{\rm low}^1,  \mathcal R_{\rm low}^2)\right]}
	\nonumber\\[1mm]
	& \quad
	+\underbrace{\sum_{i=1}^2\int_{{\mathbb R}^2}\,  \eta_\delta^\epsilon(|(s_1, s_2)|) \Bigg[\,
		\epsilon\varpi^{-3}\mathbb B_{02}(\widetilde\Phi_i)
		+\epsilon\mathbb{B}_{22} ({\mathfrak k}_i ) + \epsilon\varpi^{-3}\mathbb B_{02}(\widetilde{\mathfrak k}_i)
		+\varpi^{-3}\mathbb B_{02}(\widetilde U_i) +\epsilon^3{\mathscr S}_{i, 4}  \Bigg] \,   \widehat{\mathrm z}_i \,{\mathrm d}x}_{: = \mathcal P_4\left[(\mathcal R_{\rm high}^1,  \mathcal R_{\rm high}^2)\right]}
	+  \mathfrak G_4(z)
	\nonumber\\[1mm]
	& :=  \epsilon^2 \Bigg[
	\mathcal P_4\left[ ({\mathscr S}_{1, 6}, {\mathscr S}_{2, 6})\right]
	+   \mathcal P_4\left[ ({\mathscr S}_{1, 7}, {\mathscr S}_{2, 7})\right]   \Bigg]
	\nonumber\\[1mm]
	& \quad + \epsilon \mathcal P_4\left[ (\mathbb B_1(\mathfrak k_1)  ,  \mathbb B_1(\mathfrak k_2))\right]
	+ \mathcal P_4\left[ \left(\mathcal N_0^1\left(\epsilon\mathfrak k_1, \epsilon\mathfrak k_2\right),     \mathcal N_0^2\left(\epsilon\mathfrak k_1, \epsilon\mathfrak k_2\right)   \right)\right]
	+\epsilon \mathcal P_4\left[ (\mathbb B_{23}(\mathfrak k_1)  ,  \mathbb B_{23}(\mathfrak k_2))\right]
	\nonumber\\[1mm]
	& \quad  -\epsilon\varpi^{-2}\mathcal P_4\left[(\Phi_{1,zz},  \Phi_{2, zz})\right]   -\left[ \epsilon \hat\lambda_0e_2
	+ \epsilon^3\varpi^{-2} e_2''  \right]\mathcal P_4\left[(\widehat{\mathrm z}_1, \widehat{\mathrm z}_2) \right]   	\nonumber\\[1mm]
	&\quad + \mathcal P_4\left[(\mathcal R_{\rm low}^1,  \mathcal R_{\rm low}^2)\right]
	+ \mathcal P_4\left[(\mathcal R_{\rm high}^1,  \mathcal R_{\rm high}^2)\right]
	+  \mathfrak G_4(z),
\end{align}
where $ \mathfrak G_4(z) \in O(e^{-c_0/\epsilon})$ and we will omit the calculations of $\mathfrak G_4(z)$.

\smallskip\noindent$\clubsuit$
By \eqref{Si6}, we have
\begin{align}\label{s614new-S6-expansion}
	&\epsilon^2\mathcal P_4[(\mathscr S_{1,6},\mathscr S_{2,6})]
	\nonumber\\
	={}&-3\epsilon^2\sum_{i=1}^2\int_{\mathbb R^2}
	W\alpha_i(\mathbf b_1^2\mathfrak w_1^2
	+f_1^2\mathbf b_2^2\mathfrak w_2^2)\widehat{\mathrm z}_i\,{\mathrm d}x
	\nonumber\\
	&-\epsilon^3\sum_{i=1,j\ne i}^2\int_{\mathbb R^2}
	\left[3\mu_i\mathfrak k_i\Phi_i^2
	+2\beta\mathfrak k_j\Phi_i\Phi_j+\beta\mathfrak k_i\Phi_j^2
	+\mu_i\Phi_i^3+\beta\Phi_i\Phi_j^2\right]
	\widehat{\mathrm z}_i\,{\mathrm d}x
	\nonumber\\
	={}&-\epsilon^3\int_{\mathbb R^2}
	(\mathbf b_1\mathfrak w_1+f_1\mathbf b_2\mathfrak w_2)^2
	\sum_{i=1,j\ne i}^2
	\left[(3\mu_i\alpha_i^2+\beta\alpha_j^2)\mathfrak k_i
	+2\beta\alpha_i\alpha_j\mathfrak k_j\right]
	\widehat{\mathrm z}_i\,{\mathrm d}x
	\nonumber\\
	&\underbrace{-\epsilon^3\int_{\mathbb R^2}
	(\mathbf b_1\mathfrak w_1+f_1\mathbf b_2\mathfrak w_2)^3
	\sum_{i=1,j\ne i}^2
	\alpha_i(\mu_i\alpha_i^2+\beta\alpha_j^2)
	\widehat{\mathrm z}_i\,{\mathrm d}x}_{\equiv 0}.
\end{align}
Since $\mu_i\alpha_i^2+\beta\alpha_j^2=1$, $\widehat{\mathrm z}_j = -\frac{\alpha_i}{\alpha_j} \widehat{\mathrm z}_i, i \ne j$ and
\begin{align*}
	(3\mu_i\alpha_i^2+\beta\alpha_j^2)\widehat{\mathrm z}_i
	+2\beta\alpha_i\alpha_j\widehat{\mathrm z}_j
	=& (3\mu_i\alpha_i^2 + \beta\alpha_j^2 - 2\beta\alpha_i^2) \widehat{\mathrm z}_i  \\
	=& [3 - 2\beta(\alpha_i^2+\alpha_j^2)] \widehat{\mathrm z}_i  \\
	=& (\mathrm a+\mathrm c-3)\widehat{\mathrm z}_i,
\end{align*}
we obtain
\begin{align*}
	&\sum_{i=1,j\ne i}^2
	\left[(3\mu_i\alpha_i^2+\beta\alpha_j^2)\mathfrak k_i
	+2\beta\alpha_i\alpha_j\mathfrak k_j\right]
	\widehat{\mathrm z}_i\\
	={}&\sum_{i=1,j\ne i}^2\mathfrak k_i
	\left[(3\mu_i\alpha_i^2+\beta\alpha_j^2)\widehat{\mathrm z}_i
	+2\beta\alpha_i\alpha_j\widehat{\mathrm z}_j\right]\\
	={}&(\mathrm a+\mathrm c-3)\sum_{i=1}^2
	(e_1\mathrm z_i+e_2\widehat{\mathrm z}_i)\widehat{\mathrm z}_i \\
	={}& \frac{(\mathrm a+\mathrm c-3)C_\beta}{\alpha_1^2}
	e_2\widehat{\mathcal Z}^{2}.
\end{align*}
Consequently, by the oddness of $\mathfrak w_1$ in $x_1$,
\begin{align}\label{s614new-S6}
	&\epsilon^2\mathcal P_4[(\mathscr S_{1,6},\mathscr S_{2,6})]
	\nonumber\\
	={}&-\epsilon^3\frac{(\mathrm a+\mathrm c-3)C_\beta}{\alpha_1^2}e_2
	\int_{\mathbb R^2}(\mathbf b_1\mathfrak w_1
	+f_1\mathbf b_2\mathfrak w_2)^2\widehat{\mathcal Z}^{2}\,{\mathrm d}x
	\nonumber\\
	={}&-\epsilon^3\frac{(\mathrm a+\mathrm c-3)C_\beta}{\alpha_1^2}e_2
	\int_{\mathbb R^2}(\mathbf b_1^2\mathfrak w_1^2
	+f_1^2\mathbf b_2^2\mathfrak w_2^2)\widehat{\mathcal Z}^{2}\,{\mathrm d}x
	\nonumber\\
:={}&\epsilon^3\mathcal F_{11}(\theta,f_1,f_2,e_1,e_2),
\end{align}
where
\begin{align*}
	\mathcal F_{11}(\theta,f_1,f_2,e_1,e_2)
	={}&-\frac{(\mathrm a+\mathrm c-3)C_\beta}{\alpha_1^2}e_2
	\int_{\mathbb R^2}(\mathbf b_1^2\mathfrak w_1^2
	+f_1^2\mathbf b_2^2\mathfrak w_2^2)\widehat{\mathcal Z}^{\,2}\,{\mathrm d}x.
\end{align*}

\smallskip\noindent$\clubsuit$
Write $\mathfrak k_1$ and $\mathfrak k_2$ in terms of $e_1,e_2$ as follows:
\[
\mathfrak k_1=\frac{\alpha_1}{\alpha_2}e_1\mathcal Z
-\frac{\alpha_2}{\alpha_1}e_2\widehat{\mathcal Z},
\qquad \mathfrak k_2=e_1\mathcal Z+e_2\widehat{\mathcal Z}.
\]
Then
\begin{align*}
	&\sum_{i=1,j\ne i}^2
	\Big[(6\mu_i\alpha_i\mathfrak k_i+2\beta\alpha_j\mathfrak k_j)\alpha_i
	+2\beta(\alpha_i\mathfrak k_j+\alpha_j\mathfrak k_i)\alpha_j\Big]
	\widehat{\mathrm z}_i\\
	={}&2\sum_{i=1,j\ne i}^2
	\left[(3\mu_i\alpha_i^2+\beta\alpha_j^2)\mathfrak k_i
	+2\beta\alpha_i\alpha_j\mathfrak k_j\right]\widehat{\mathrm z}_i\\
	={}& \frac{2(\mathrm a+\mathrm c-3)C_\beta}{\alpha_1^2}
	e_2\widehat{\mathcal Z}^{\,2},
\end{align*}
and
\begin{align*}
	&\sum_{i=1,j\ne i}^2
	(3\mu_i\alpha_i\mathfrak k_i^2+\beta\alpha_i\mathfrak k_j^2
	+2\beta\alpha_j\mathfrak k_i\mathfrak k_j)\widehat{\mathrm z}_i\\
	={}&\widehat{\mathcal Z}\left[
	\alpha_2(\beta-3\mu_1)\mathfrak k_1^2
	+\left(3\mu_2\alpha_2-\frac{\beta\alpha_2^3}{\alpha_1^2}\right)\mathfrak k_2^2
	+\frac{2\beta(\alpha_1^2-\alpha_2^2)}{\alpha_1}
	\mathfrak k_1\mathfrak k_2\right]\\
	={}&\widehat{\mathcal Z}\Bigg[
	\frac{3}{\alpha_2}
	\big((\mu_2-\beta)\alpha_2^2-(\mu_1-\beta)\alpha_1^2\big)
	e_1^2\mathcal Z^2\\
	&\qquad+\frac{2(3-2\beta C_\beta)C_\beta}{\alpha_1^2\alpha_2}
	e_1e_2\mathcal Z\widehat{\mathcal Z}
	+\frac{3(\mu_2-\mu_1)\alpha_2C_\beta}{\alpha_1^2}
	e_2^2\widehat{\mathcal Z}^{\,2}\Bigg]\\
	={}&\frac{C_\beta}{\alpha_1^2}
	\left[\frac{2(\mathrm a+\mathrm c-3)}{\alpha_2}
	e_1e_2\mathcal Z\widehat{\mathcal Z}^{\,2}
	+3(\mu_2-\mu_1)\alpha_2e_2^2\widehat{\mathcal Z}^{\,3}\right].
\end{align*}
Here we used
$(\mu_1-\beta)\alpha_1^2=(\mu_2-\beta)\alpha_2^2$
and $\mathrm a+\mathrm c-3=3-2\beta C_\beta$.
Thus, by \eqref{Si7}, we get
\begin{align}\label{s614new-S7}
	&\epsilon^2\mathcal P_4[(\mathscr S_{1,7},\mathscr S_{2,7})]
	\nonumber\\
	={}&-\epsilon^2\sum_{i=1,j\ne i}^2\int_{\mathbb R^2}W
	\Big[(6\mu_i\alpha_i\mathfrak k_i+2\beta\alpha_j\mathfrak k_j)\Phi_i
	+2\beta(\alpha_i\mathfrak k_j+\alpha_j\mathfrak k_i)\Phi_j\Big]
	\widehat{\mathrm z}_i\,{\mathrm d}x
	\nonumber\\
	&-\epsilon^3\sum_{i=1,j\ne i}^2\int_{\mathbb R^2}
	\Big[(3\mu_i\mathfrak k_i^2+\beta\mathfrak k_j^2)\Phi_i
	+2\beta\mathfrak k_i\mathfrak k_j\Phi_j\Big]\widehat{\mathrm z}_i\,{\mathrm d}x
	\nonumber\\
	={}&-\frac{2\epsilon^2(\mathrm a+\mathrm c-3)C_\beta}{\alpha_1^2}
	\mathbf b_2f_1e_2\int_{\mathbb R^2}W\mathfrak w_2
	\widehat{\mathcal Z}^{\,2}\,{\mathrm d}x
	\nonumber\\
	&-\frac{\epsilon^3C_\beta}{\alpha_1^2}\mathbf b_2f_1
	\left[\frac{2(\mathrm a+\mathrm c-3)}{\alpha_2}e_1e_2
	\int_{\mathbb R^2}\mathfrak w_2\mathcal Z\widehat{\mathcal Z}^{\,2}\,{\mathrm d}x
	+3(\mu_2-\mu_1)\alpha_2e_2^2
	\int_{\mathbb R^2}\mathfrak w_2\widehat{\mathcal Z}^{\,3}\,{\mathrm d}x\right]
	\nonumber\\
	={}&\frac{\epsilon^2(\mathrm a+\mathrm c-3)C_\beta}{\alpha_1^2}
	\mathbf b_2f_1e_2 \hat{d}_{14}
	+\epsilon^3\mathcal F_{12}(\theta,f_1,f_2,e_1,e_2),
\end{align}
where
\begin{align*}
\hat{d}_{14} = -2 \int_{\mathbb R^2}W\mathfrak w_2
	\widehat{\mathcal Z}^{\,2}\,{\mathrm d}x
\end{align*}
\begin{align*}
	\mathcal F_{12}(\theta,f_1,f_2,e_1,e_2)
	={}&-\frac{C_\beta}{\alpha_1^2}\mathbf b_2f_1
	\left[\frac{2(\mathrm a+\mathrm c-3)}{\alpha_2}e_1e_2
	\int_{\mathbb R^2}\mathfrak w_2\mathcal Z\widehat{\mathcal Z}^{\,2}\,{\mathrm d}x
	+3(\mu_2-\mu_1)\alpha_2e_2^2
	\int_{\mathbb R^2}\mathfrak w_2\widehat{\mathcal Z}^{\,3}\,{\mathrm d}x\right].
\end{align*}


\smallskip\noindent$\clubsuit$
Moreover, we have
\begin{align}\label{s614new-eigen}
	&-\left[\epsilon\hat\lambda_0e_2+\epsilon^3\varpi^{-2}e_2''\right]
	\mathcal P_4[(\widehat{\mathrm z}_1,\widehat{\mathrm z}_2)]
	\nonumber\\
	={}&-\epsilon\frac{\alpha_1^2+\alpha_2^2}{\alpha_1^2}
	(\hat\lambda_0e_2+\epsilon^2\varpi^{-2}e_2'')
	\int_{\mathbb R^2}\widehat{\mathcal Z}^{\,2}\,{\mathrm d}x
 =-\epsilon\frac{C_\beta}{\alpha_1^2}
	(\hat\lambda_0e_2+\epsilon^2\varpi^{-2}e_2''),
\end{align}
since $\int_{\mathbb R^2}\widehat{\mathcal Z}^{\,2}\,{\mathrm d}x=1$.

\smallskip\noindent$\clubsuit$
Recalling \eqref{0B1new}, we get
\begin{align}\label{s614new-B1}
	\epsilon\mathcal P_4[(\mathbb B_1(\mathfrak k_1),\mathbb B_1(\mathfrak k_2))]
	={}&\epsilon\sum_{i=1}^2\int_{\mathbb R^2}
	\mathbb B_1(\mathfrak k_i)\widehat{\mathrm z}_i\,{\mathrm d}x
	\nonumber\\
	={}&\epsilon^2\sum_{i=1}^2\int_{\mathbb R^2}
	\left[\mathbf b_1\mathfrak k_{i,x_1}
	+\mathbf b_2\left(\frac{x_1}{\varpi}+f_1\right)\mathfrak k_i\right]
	\widehat{\mathrm z}_i\,{\mathrm d}x
	\nonumber\\
	={}&\epsilon^2\mathbf b_2f_1e_2\frac{C_\beta}{\alpha_1^2}
	\int_{\mathbb R^2}\widehat{\mathcal Z}^{\,2}\,{\mathrm d}x
	=\epsilon^2\mathbf b_2f_1e_2\frac{C_\beta}{\alpha_1^2}.
\end{align}

\smallskip\noindent$\clubsuit$
We now consider the term
$\mathcal P_4[(\mathcal N_0^1(\epsilon\mathfrak k_1,\epsilon\mathfrak k_2),
\mathcal N_0^2(\epsilon\mathfrak k_1,\epsilon\mathfrak k_2))]$.
By \eqref{NU-general-expression}, we have
\begin{align}\label{s614new-N0}
	&\mathcal P_4[(\mathcal N_0^1(\epsilon\mathfrak k_1,\epsilon\mathfrak k_2),
	\mathcal N_0^2(\epsilon\mathfrak k_1,\epsilon\mathfrak k_2))]
	\nonumber\\
	={}&-\epsilon^2\sum_{i=1,j\ne i}^2\int_{\mathbb R^2}W
	(3\mu_i\alpha_i\mathfrak k_i^2+\beta\alpha_i\mathfrak k_j^2
	+2\beta\alpha_j\mathfrak k_i\mathfrak k_j)\widehat{\mathrm z}_i\,{\mathrm d}x
	\nonumber\\
	&-\epsilon^3\sum_{i=1,j\ne i}^2\int_{\mathbb R^2}
	(\mu_i\mathfrak k_i^3+\beta\mathfrak k_j^2\mathfrak k_i)
	\widehat{\mathrm z}_i\,{\mathrm d}x
	\nonumber\\
	={}&-\frac{\epsilon^2C_\beta}{\alpha_1^2}
	\left[\frac{2(\mathrm a+\mathrm c-3)}{\alpha_2}e_1e_2
	\int_{\mathbb R^2}W\mathcal Z\widehat{\mathcal Z}^{\,2}\,{\mathrm d}x
	+3(\mu_2-\mu_1)\alpha_2e_2^2
	\int_{\mathbb R^2}W\widehat{\mathcal Z}^{\,3}\,{\mathrm d}x\right]
	\nonumber\\
	&-\epsilon^3\sum_{i=1,j\ne i}^2\int_{\mathbb R^2}
	(\mu_i\mathfrak k_i^3+\beta\mathfrak k_j^2\mathfrak k_i)
	\widehat{\mathrm z}_i\,{\mathrm d}x
	\nonumber\\
	=:{}& \frac{\epsilon^2C_\beta}{\alpha_1^2}
	\left[\frac{(\mathrm a+\mathrm c-3)}{\alpha_2}e_1e_2\hat{d}_{15}
	+(\mu_2-\mu_1)\alpha_2e_2^2
	\hat{d}_{16}\right] + \epsilon^3\mathcal F_{13}(\theta,f_1,f_2,e_1,e_2).
\end{align}
where
\[ \hat{d}_{15} =  -2 \int_{\mathbb R^2}W\mathcal Z\widehat{\mathcal Z}^{\,2}\,{\mathrm d}x,     \quad    \hat{d}_{16} =
	-3\int_{\mathbb R^2}W \widehat{\mathcal Z}^{\,3}\,{\mathrm d}x,   \]
	and
\[
\mathcal F_{13}(\theta,f_1,f_2,e_1,e_2)  : = - \sum_{i=1,j\ne i}^2\int_{\mathbb R^2}
	(\mu_i\mathfrak k_i^3+\beta\mathfrak k_j^2\mathfrak k_i)\widehat{\mathrm z}_i\,{\mathrm d}x.
\]


\smallskip\noindent$\clubsuit$
For the term $\epsilon \mathcal P_4\left[ (\mathbb B_{23}(\mathfrak k_1)  ,  \mathbb B_{23}(\mathfrak k_2))\right] $,   by \eqref{B23ki},
we have
\begin{align}   \label{s614new-B23}
	& \epsilon \mathcal P_4\left[ (\mathbb B_{23}(\mathfrak k_1)  ,  \mathbb B_{23}(\mathfrak k_2))\right]
	\nonumber\\
	&
	= 	\sum_{i=1}^2\int_{\mathbb R^2}\Bigg\{-\epsilon^3\frac{2}{\varpi^2}
	\bigg[
	\left(\frac{\varpi'}{\varpi}x_1+\tau x_2-\varpi q_1\right)
	\big( e_1'{\mathrm z}_{i, x_1} + e_2' \widehat{\mathrm z}_{i, x_1} \big)
	\nonumber\\
	&  \quad  \quad \quad
	+\left(\frac{\varpi'}{\varpi}x_2-\tau x_1-\varpi q_2\right)
	\big( e_1'{\mathrm z}_{i, x_2} + e_2' \widehat{\mathrm z}_{i, x_2} \big)
	\bigg]
	-\epsilon^3\frac{2\varpi'}{\varpi^3}\big[ e_1'{\mathrm z}_i + e_2' \widehat{\mathrm z}_i \big] \Bigg\} \widehat{\mathrm z}_i\,{\mathrm d}x
	\nonumber\\
	& =
	-\frac{2\epsilon^3(\alpha_1^2+\alpha_1^2)}{\alpha_1^2\varpi^2}e_2'
	\int_{\mathbb R^2}\Big[\frac{\varpi'}{\varpi}
	(\widehat{\mathcal Z}+x\cdot\nabla\widehat{\mathcal Z})
	+\tau(x_2\widehat{\mathcal Z}_{x_1}-x_1\widehat{\mathcal Z}_{x_2})
	-\varpi(q_1\widehat{\mathcal Z}_{x_1}+q_2\widehat{\mathcal Z}_{x_2})\Big]
	\widehat{\mathcal Z}\,{\mathrm d}x
	\nonumber\\
	& =  0, 	
\end{align}
since
\[
\int_{\mathbb R^2}(x\cdot\nabla\widehat{\mathcal Z})\widehat{\mathcal Z}\,{\mathrm d}x
=-\int_{\mathbb R^2}\widehat{\mathcal Z}^2\,{\mathrm d}x,
\qquad
\int_{\mathbb R^2}\widehat{\mathcal Z}_{x_j}\widehat{\mathcal Z}\,{\mathrm d}x=0.
\]

\smallskip\noindent$\clubsuit$
We define
\begin{align}\label{less regular term in pro hazi}
	& \mathcal P_4\left[(\mathcal R_{\rm low}^1,  \mathcal R_{\rm low}^2)\right]
	\nonumber \\
	={}&    \sum_{i=1}^2\int_{{\mathbb R}^2}\, \eta_\delta^\epsilon(|(s_1, s_2)|)  \Bigg[\, \epsilon\mathbb{B}_{21} ({\mathfrak k}_i )   +
	\varpi^{-3}\mathbb B_{01}(\widetilde U_i)  +\epsilon\varpi^{-3}\mathbb B_{01}(\widetilde{\mathfrak k}_i)+\epsilon^3{\mathscr S}_{i, 3} +\epsilon\varpi^{-3}\mathbb B_{01}(\widetilde\Phi_i) \Bigg]\,   \widehat{\mathrm z}_i \,{\mathrm d}x
	\nonumber \\
	: ={}&  \epsilon^3 \widetilde{\mathcal F}_4 (\theta, f_1, f_2, e_1,  e_2)  -   2\frac{C_\beta}{\alpha_1^2} \varpi^{-2}\epsilon^4 e_2''  f_1
\end{align}
By \eqref{expression of B01U1}, \eqref{B21ki}, \eqref{B01ki},
\eqref{mathscr 31i} and \eqref{B01tildePhi}, there exists a constant $L_4$,
independent of sufficiently small $\epsilon$, such that
\begin{align*}
	\left\|\widetilde{\mathcal F}_4
	(\theta,\widetilde f_1,\widetilde f_2,
 \widetilde e_1, \widetilde e_2)
	-\widetilde{\mathcal F}_4
	(\theta,f_1,f_2, e_1, e_2)
	\right\|_{L^2(0,\ell)}
 \le L_4\sum_{i=1}^2
	\left(\|\widetilde f_i-f_i\|_*+
	\|\widetilde e_i-e_i\|_{**}\right),
\end{align*}
for any $(f_1, f_2, e_1, e_2), (\widetilde f_1, \widetilde f_2, \widetilde e_1, \widetilde e_2)  $ with the constraints in \eqref{constraint-f}, \eqref{constraint-e}.

\smallskip\noindent$\clubsuit$
For $\mathcal P_4\left[(\mathcal R_{\rm high}^1,  \mathcal R_{\rm high}^2)\right]$, we denote

\begin{align} \label{high order in pro hazi}
	& \mathcal P_4\left[(\mathcal R_{\rm high}^1,  \mathcal R_{\rm high}^2)\right] \nonumber \\
	={}&\sum_{i=1}^2\int_{\mathbb R^2}\eta_\delta^\epsilon(|(s_1,s_2)|)
	\Big[\epsilon\varpi^{-3}\mathbb B_{02}(\widetilde\Phi_i)
	+\epsilon\mathbb B_{22}(\mathfrak k_i)
	+\epsilon\varpi^{-3}\mathbb B_{02}(\widetilde{\mathfrak k}_i)
	+\varpi^{-3}\mathbb B_{02}(\widetilde U_i)
	+\epsilon^3\mathscr S_{i,4}\Big]\widehat{\mathrm z}_i\,{\mathrm d}x
	\nonumber \\
	: ={}&  \epsilon^3 \mathcal F_{14} (\theta, f_1, f_2, e_1, e_2)
\end{align}

The arguments of the remainder functions are abbreviated; their dependence
on $\epsilon$ and on the lower-order parameter functions and derivatives is suppressed.
Combining \eqref{s614new-master},
\eqref{s614new-S6}, \eqref{s614new-S7},
\eqref{s614new-eigen}--\eqref{less regular term in pro hazi},
  we get
\begin{align}\label{s614-final-projection}
	&-\frac1{\varpi^3}\int_{\mathbb R^2}\eta_\delta^\epsilon(|(s_1,s_2)|)
	\sum_{i=1}^2\mathcal E_i\widehat{\mathrm z}_i\,{\mathrm d}x
	\nonumber\\
	={}&-\epsilon\frac{C_\beta}{\alpha_1^2}
	\left[\hat\lambda_0(1+\epsilon\mathbf b_2f_1)e_2
	+\epsilon^2\varpi^{-2}e_2''\right]
	 	\nonumber\\
	&+ \frac{\epsilon^2C_\beta}{\alpha_1^2}
	\left[\frac{(\mathrm a+\mathrm c-3)}{\alpha_2}e_1e_2\hat{d}_{15}
	+(\mu_2-\mu_1)\alpha_2e_2^2
	\hat{d}_{16}\right]
	\nonumber\\
	&-   2\frac{C_\beta}{\alpha_1^2} \varpi^{-2}\epsilon^4 e_2''  f_1 +\epsilon^3  \widetilde{\mathcal F}_4 (\theta, f_1, f_2, e_1,  e_2)
	+\epsilon^3 \sum_{i =11}^{14} \mathcal F_{i}(\theta,f_1,f_2,e_1,e_2) +  \mathfrak G_4(z),
\end{align}
where
\begin{align}
	| \mathcal F_{k}(\theta,f_1,f_2,e_1,e_2) |
	\le C\sum_{i=1}^2
	\left(1+|f_i|+|e_i|+|f_i'|+\epsilon|e_i'|\right), k=11, 12, 13, 14.
\end{align}

\medskip

\subsection{Projections of terms involving the perturbation}
\label{Section6.2}

Recall that
\begin{align}
	\widetilde{\mathcal L}_i(\phi)
	={}&L_i(\phi)-\chi(\epsilon|(s_1,s_2)|)
	\left[\mathbb B_1(\phi_i)+\mathbb B_2(\phi_i)
	+\varpi^{-3}\mathbb B_0(\widetilde\phi_i)\right],
	\label{s62-linearization}\\
	L_i(\phi)
	={}&\varpi^{-2}\phi_{i,zz}+\Delta_x\phi_i-\phi_i
	+(3\mu_i\mathfrak v_i^2+\beta\mathfrak v_j^2)\phi_i
	+2\beta\mathfrak v_i\mathfrak v_j\phi_j,
	\qquad i\in \{1, 2\},  j\ne i.
	\label{s62-Li}
\end{align}
For each $r=1,\ldots,4$, define
\begin{align}
	\Pi_{1,r}(z, f_1,f_2,e_1,e_2)
	&=\mathcal P_r\big[(L_1(\phi_1,\phi_2),L_2(\phi_1,\phi_2))\big],
	\label{Pr1}\\
	\Pi_{2,r}(z, f_1,f_2,e_1,e_2)
	&=-\mathcal P_r\!\left[
	\left(\chi(\epsilon|(s_1,s_2)|)
	\left[\mathbb B_1(\phi_i)+\mathbb B_2(\phi_i)
	+\varpi^{-3}\mathbb B_0(\widetilde\phi_i)\right]\right)_{i=1}^2
	\right],
	\label{Pr2}\\
	\Pi_{3,r}(z, f_1,f_2,e_1,e_2)
	&=-\mathcal P_r\!\left[
	\left(\eta_\delta^\epsilon(|(s_1,s_2)|)
	\mathcal N_i(\phi_1,\phi_2)\right)_{i=1}^2\right].
	\label{Pr3}
\end{align}
Here $(\cdots)_{i=1}^2$ lists the two components, i.e,
\[(A_i)_{i=1}^2 = \left(A_1, A_2\right), \, \, \text{for any}~A_i \in \R.  \]
In particular, the projections in \eqref{Pr1}
are explicitly
\begin{align*}
	\Pi_{1,k}(z, f_1,f_2,e_1,e_2)&=\sum_{i=1}^2\int_{\mathbb R^2}
	L_i(\phi_1,\phi_2)U_{i,x_k}\,{\mathrm d}x,\qquad k=1,2,
	\\
	\Pi_{1,3}(z, f_1,f_2,e_1,e_2)&=\sum_{i=1}^2\int_{\mathbb R^2}
	L_i(\phi_1,\phi_2)\mathrm z_i\,{\mathrm d}x, \quad
	\Pi_{1,4}(z, f_1,f_2,e_1,e_2)=\sum_{i=1}^2\int_{\mathbb R^2}
	L_i(\phi_1,\phi_2)\widehat{\mathrm z}_i\,{\mathrm d}x.
\end{align*}
In particular, the cutoff in \eqref{Pr3} is $\eta_\delta^\epsilon(|(s_1,s_2)|)$, as in
\eqref{project 6.13}.

\smallskip\noindent$\clubsuit$
We first compute $\Pi_{1,r}$. By self-adjointness of the normal linearization at $(U_1,U_2)$, its eigenfunction equations and \eqref{projectedproblem3},
\begin{align}
	&\mathcal P_r\!\left[
	\left(\varpi^{-2}\phi_{i,zz}+\Delta_x\phi_i-\phi_i
	+(3\mu_iU_i^2+\beta U_j^2)\phi_i
	+2\beta U_iU_j\phi_j\right)_{i=1}^2\right]
	\nonumber\\
	=& \varpi^{-2}\mathcal P_r[(\phi_{1,zz},\phi_{2,zz})]
	+\begin{cases}
		0, & r=1,2,\\
		\lambda_0\mathcal P_3[(\phi_1,\phi_2)], & r=3,\\
		\hat\lambda_0\mathcal P_4[(\phi_1,\phi_2)], & r=4
	\end{cases}
	\nonumber\\
	=& 0.
	\label{s62-base-cancellation}
\end{align}
The last equality holds because of condition \eqref{projectedproblem3}.

Since $\mathfrak v_i=U_i+\epsilon(\mathfrak k_i+\Phi_i)$,
we have
\begin{align}
	\Pi_{1,r}(z, f_1,f_2,e_1,e_2)
	={}&\mathcal P_r\!\left[\left(
	\big[3\mu_i(\mathfrak v_i^2-U_i^2)
	+\beta(\mathfrak v_j^2-U_j^2)\big]\phi_i
	+2\beta(\mathfrak v_i\mathfrak v_j-U_iU_j)\phi_j
	\right)_{i=1}^2\right]
	\nonumber\\
	={}&\epsilon\mathcal P_r\!\Big[\Big(
	\big[6\mu_iU_i(\mathfrak k_i+\Phi_i)
	+2\beta U_j(\mathfrak k_j+\Phi_j)\big]\phi_i
	+2\beta\big[U_i(\mathfrak k_j+\Phi_j)
	+U_j(\mathfrak k_i+\Phi_i)\big]\phi_j
	\Big)_{i=1}^2\Big]
	\nonumber\\
	&+\epsilon^2\mathcal P_r\!\Big[\Big(
	\big[3\mu_i(\mathfrak k_i+\Phi_i)^2
	+\beta(\mathfrak k_j+\Phi_j)^2\big]\phi_i
	+2\beta(\mathfrak k_i+\Phi_i)(\mathfrak k_j+\Phi_j)\phi_j
	\Big)_{i=1}^2\Big].
	\label{s62-Pi1-expanded}
\end{align}
The constraints
\eqref{constraint-f}--\eqref{constraint-e} and the boundedness of
the profile functions imply
\[
\sum_{i=1}^2
\left(
\|U_i\|_{L^\infty(\mathbb R^2)}
+\|\mathfrak k_i+\Phi_i\|_{L^\infty(\mathfrak S)}
\right)\le C.
\]
Consequently, for $i\ne j$,
\begin{align*}
	|\mathfrak v_i^2-U_i^2|
	&=\left|
	2\epsilon U_i(\mathfrak k_i+\Phi_i)
	+\epsilon^2(\mathfrak k_i+\Phi_i)^2
	\right|
	\le C\epsilon,\\
	|\mathfrak v_i\mathfrak v_j-U_iU_j|
	&=\left|
	\epsilon\big[U_i(\mathfrak k_j+\Phi_j)
	+U_j(\mathfrak k_i+\Phi_i)\big]
	+\epsilon^2(\mathfrak k_i+\Phi_i)(\mathfrak k_j+\Phi_j)
	\right|
	\le C\epsilon.
\end{align*}
The test functions $U_{i,x_k}$, $\mathrm z_i$ and
$\widehat{\mathrm z}_i$ belong to $L^2(\mathbb R^2)$ and are
independent of $z$ and $\epsilon$. Applying the Cauchy--Schwarz
inequality to the expression for $\Pi_{1,r}$ therefore gives
\[
|\Pi_{1,r}(z, f_1,f_2,e_1,e_2)|
\le C\epsilon
\sum_{i=1}^2\|\phi_i(\cdot,z)\|_{L^2(\mathbb R^2)},
\qquad r=1,\ldots,4.
\]
Integrating with respect to $z$, we obtain
\begin{align*}
\|\Pi_{1,r}\|_{L^2(0,\ell)} = \epsilon^{\frac12} \|\Pi_{1,r}\|_{L^2(0,\ell/\epsilon)}
	&\le C\epsilon^{\frac32}
	\left[
	\int_0^{\ell/\epsilon}
	\left(
	\sum_{i=1}^2\|\phi_i(\cdot,z)\|_{L^2(\mathbb R^2)}
	\right)^2\,dz
	\right]^{1/2}\\
	&\le C \epsilon^{\frac32}
	\sum_{i=1}^2
	\left[
	\int_0^{\ell/\epsilon}\int_{\mathbb R^2}
	|\phi_i(x,z)|^2\,{\mathrm d}x\,dz
	\right]^{1/2} =C \epsilon^{\frac32} \sum_{i=1}^2\|\phi_i\|_{L^2(\mathfrak S)},
\end{align*}
where $C$ is independent of sufficiently small $\epsilon$ and of
the parameters satisfying the above constraints.

\smallskip\noindent$\clubsuit$
We next estimate $\Pi_{2,r}, r=1,\ldots,4$. In the following calculations,
$w_i$ is taken successively to be
\[
\chi(\epsilon|(s_1,s_2)|)U_{i,x_1},\quad
\chi(\epsilon|(s_1,s_2)|)U_{i,x_2},\quad
\chi(\epsilon|(s_1,s_2)|)\mathrm z_i,\quad
\chi(\epsilon|(s_1,s_2)|)\widehat{\mathrm z}_i.
\]
By the exponential decay of the profile functions and the properties
of the cutoff, there exist constants $C,c>0$, independent of
sufficiently small $\epsilon$, such that
\[
|w_i|+|\nabla_xw_i|+|\nabla_x^2w_i|\le Ce^{-c|x|}.
\]
Moreover, \eqref{constraint-f} and the one-dimensional Sobolev
embedding give
\begin{align}  \label{Linftyfe}
\sum_{k=1}^2
\left(
\|f_k\|_{L^\infty(0,\ell)}
+\|f_k'\|_{L^\infty(0,\ell)}
\right)\le C\epsilon.
\end{align}


For $\mathbb B_0(\widetilde\phi_i), \mathbb B_1(\phi_i), \mathbb B_2(\phi_i)$, substituting \eqref{B0},   \eqref{0B1}, \eqref{B1} and integrating by parts in $x_1$  gives
\begin{align}
	&\sum_{i=1}^2\int_{\mathbb R^2}w_i \left[\mathbb B_2(\phi_i) + \mathbb B_1(\phi_i) +\varpi^{-3}\mathbb B_0(\widetilde\phi_i) \right]  \,{\mathrm d}x
	\nonumber\\
	={}&-\frac{\epsilon}{\varpi^3}
	\sum_{i=1}^2\int_{\mathbb R^2}s_1a_0w_i
	\partial_z^2\widetilde\phi_i \,{\mathrm d}x
	-\frac{\epsilon^2}{\varpi^3}\sum_{i=1}^2
	\int_{\mathbb R^2}(s_1a_1+s_2a_2)w_i
	\partial_z\widetilde\phi_i \,{\mathrm d}x
	\nonumber\\
	&-\frac{\epsilon^2}{\varpi^3}
	\sum_{i=1}^2\int_{\mathbb R^2}w_i
	\left(
	s_1s_2a_3\partial_{s_1z}\widetilde\phi_i
	+s_1^2a_4\partial_{s_2z}\widetilde\phi_i
	\right)\,{\mathrm d}x
	\nonumber\\
	&-\frac{\epsilon^3}{\varpi^3}
	\sum_{i=1}^2\int_{\mathbb R^2}w_i
	\left(
	s_1s_2^2a_5\partial_{s_1s_1}\widetilde\phi_i
	+s_1^2s_2a_6\partial_{s_1s_2}\widetilde\phi_i
	+s_1^3a_7\partial_{s_2s_2}\widetilde\phi_i
	\right)\,{\mathrm d}x
	\nonumber\\
	&-\frac{\epsilon^3}{\varpi^3}
	\sum_{i=1}^2\int_{\mathbb R^2}w_i
	\Big[
	(s_1^2a_8+s_1s_2a_9+s_2^2a_{10})
	\partial_{s_1}\widetilde\phi_i
	+(s_1^2a_{11}+s_1s_2a_{12})
	\partial_{s_2}\widetilde\phi_i
	\Big]\,{\mathrm d}x
	\nonumber\\
	&+\frac{\epsilon^3}{\varpi^2}
	\sum_{i=1}^2\int_{\mathbb R^2}
	(\rho_1s_1^3+\rho_2s_1^2s_2
	+\rho_3s_1s_2^2+\rho_4s_2^3)w_i\phi_i\,{\mathrm d}x
	\nonumber\\
	 &  +
	\sum_{i=1}^2\Bigg[\epsilon\int_{\mathbb R^2}\phi_i
	\left[
	-\frac{\kappa}{\varpi}\partial_{x_1}w_i
	+\frac{P_{t_1}}{\varpi^2}
	\left(\frac{x_1}{\varpi}+f_1\right)w_i
	\right]\,{\mathrm d}x
	\nonumber\\  & +
	\frac{\epsilon^2\kappa^2}{\varpi}
	\int_{\mathbb R^2}
	\left(\frac{x_1}{\varpi}+f_1\right)w_i\phi_{i,x_1}\,{\mathrm d}x
	\nonumber\\
	&-\frac{\epsilon^2}{\varpi^2}
	\int_{\mathbb R^2}w_i
	\Bigg[
	\left(\frac{\varpi'}{\varpi}x_1+\tau x_2-\varpi q_1\right)^2
	\phi_{i,x_1x_1}
	+\left(\frac{\varpi'}{\varpi}x_2-\tau x_1-\varpi q_2\right)^2
	\phi_{i,x_2x_2}
	\nonumber\\
	&\hspace{25mm}
	+2\left(\frac{\varpi'}{\varpi}x_1+\tau x_2-\varpi q_1\right)
	\left(\frac{\varpi'}{\varpi}x_2-\tau x_1-\varpi q_2\right)
	\phi_{i,x_1x_2}
	\Bigg]\,{\mathrm d}x
	\nonumber\\
	&-\frac{2\epsilon}{\varpi^2}
	\int_{\mathbb R^2}w_i
	\left[
	\left(\frac{\varpi'}{\varpi}x_1+\tau x_2-\varpi q_1\right)
	\phi_{i,x_1z}
	+\left(\frac{\varpi'}{\varpi}x_2-\tau x_1-\varpi q_2\right)
	\phi_{i,x_2z}
	\right]\,{\mathrm d}x
	\nonumber\\
	&-\frac{\epsilon^2}{\varpi^2}
	\int_{\mathbb R^2}w_i
	\Bigg\{
	\left[
	\left(\frac{\varpi''}{\varpi}-\tau^2\right)x_1
	+\left(2\tau\frac{\varpi'}{\varpi}+\tau'\right)x_2
	-2\varpi'q_1-\varpi(q_1'+\tau q_2)
	\right]\phi_{i,x_1}
	\nonumber\\
	&\hspace{15mm}
	+\left[
	\left(\frac{\varpi''}{\varpi}-\tau^2\right)x_2
	-\left(2\tau\frac{\varpi'}{\varpi}+\tau'\right)x_1
	-2\varpi'q_2-\varpi(q_2'-\tau q_1)
	\right]\phi_{i,x_2}
	\Bigg\}\,{\mathrm d}x
	\nonumber\\
	&-\frac{\epsilon^2\varpi''}{\varpi^3}
	\int_{\mathbb R^2}w_i\phi_i\,{\mathrm d}x
	-\frac{2\epsilon\varpi'}{\varpi^3}
	\int_{\mathbb R^2}w_i\phi_{i,z}\,{\mathrm d}x
	\nonumber\\
	&-\frac{2\epsilon^2\varpi'}{\varpi^3}
	\int_{\mathbb R^2}w_i
	\left[
	\left(\frac{\varpi'}{\varpi}x_1+\tau x_2-\varpi q_1\right)
	\phi_{i,x_1}
	+\left(\frac{\varpi'}{\varpi}x_2-\tau x_1-\varpi q_2\right)
	\phi_{i,x_2}
	\right]\,{\mathrm d}x
	\nonumber\\
	&+\frac{\epsilon^2}{2\varpi^2}
	\int_{\mathbb R^2}w_i \phi_i
	\left[
	P_{t_1t_1}\left(\frac{x_1}{\varpi}+f_1\right)^2
	+2P_{t_1t_2}
	\left(\frac{x_1}{\varpi}+f_1\right)
	\left(\frac{x_2}{\varpi}+f_2\right)
	+P_{t_2t_2}\left(\frac{x_2}{\varpi}+f_2\right)^2
	\right]\,{\mathrm d}x \Bigg].
	\label{s62-B2-full}
\end{align}
Here $s_k=x_k/\varpi+f_k$, and   $\widetilde\phi_i(s,z)=\varpi(\epsilon z)\phi_i(x,z)$.
The chain rule gives
\begin{align*}
	\partial_{s_k}\widetilde\phi_i
	&=\varpi^2\phi_{i,x_k}, \quad
	\partial_{s_ks_l}\widetilde\phi_i
	=\varpi^3\phi_{i,x_kx_l},\\
	\partial_z\widetilde\phi_i
	&=\varpi\phi_{i,z}+\epsilon\varpi'\phi_i
	+\epsilon\varpi\sum_{k=1}^2
	\left(\frac{\varpi'}{\varpi}x_k-\varpi f_k'\right)
	\phi_{i,x_k},\\
	\partial_{s_kz}\widetilde\phi_i
	&=\varpi^2\phi_{i,x_kz}
	+2\epsilon\varpi\varpi'\phi_{i,x_k}
	+\epsilon\varpi^2\sum_{l=1}^2
	\left(\frac{\varpi'}{\varpi}x_l-\varpi f_l'\right)
	\phi_{i,x_kx_l}, \\
	\partial_z^2\widetilde\phi_i
	 & ={}\varpi\phi_{i,zz}
	+2\epsilon\varpi'\phi_{i,z}
	+2\epsilon\varpi\sum_{k=1}^2
	\left(\frac{\varpi'}{\varpi}x_k-\varpi f_k'\right)
	\phi_{i,x_kz}
	+\epsilon^2\varpi''\phi_i\\
	&+\epsilon^2\varpi\sum_{k,l=1}^2
	\left(\frac{\varpi'}{\varpi}x_k-\varpi f_k'\right)
	\left(\frac{\varpi'}{\varpi}x_l-\varpi f_l'\right)
	\phi_{i,x_kx_l}\\
	&+\epsilon^2\sum_{k=1}^2
	\left[
	\left(\varpi''+\frac{2(\varpi')^2}{\varpi}\right)x_k
	-4\varpi\varpi'f_k'
	-\varpi^2f_k''
	\right]\phi_{i,x_k}.
\end{align*}
We now decompose as
 \begin{align}
	\sum_{i=1}^2\int_{\mathbb R^2}w_i \left[\mathbb B_2(\phi_i) + \mathbb B_1(\phi_i) +\varpi^{-3}\mathbb B_0(\widetilde\phi_i) \right]  \,{\mathrm d}x
	  : =   \widetilde\Pi_{2,r}(z, f_1,f_2,e_1,e_2)  + \Pi_{2,r}^*(z, f_1,f_2,e_1,e_2),
	\label{s62-B2-full}
\end{align}
where
\begin{align}
\Pi_{2,r}^*(z, f_1,f_2,e_1,e_2)  &   =
\frac{\epsilon}{\varpi}
	 \sum_{k=1}^2 f_k'' \int_{\mathbb R^2}(x_1/\varpi+f_1) a_0w_i  \phi_{i,x_k}
	  \,{\mathrm d}x    +\frac{\epsilon}{\varpi^2}
	\int_{\mathbb R^2} \left(\frac1{(1-\epsilon s_1\kappa)^2}-1\right)w_i
	 \phi_{i, zz} \,{\mathrm d}x
		\nonumber\\
	& +
	\frac{\epsilon^2}{\varpi}  \left[ (f_1''-\tau'f_2-\tau f_2')
	\int_{\mathbb R^2}w_i   \phi_{i,x_1}  +   (f_2''+\tau'f_1+\tau f_1')
	\int_{\mathbb R^2}w_i   \phi_{i,x_2} \right]
\end{align}
 contains less regular terms
and  $\widetilde\Pi_{2,r}(z, f_1,f_2,e_1,e_2) $ is independent of $f_k'', e_k'', k=1,2$.
 By some tedious but straightforward calculations,  we have
 \begin{align}   \label{P2r*}
 \|\widetilde\Pi_{2,r}(z, f_1,f_2,e_1,e_2) \|_{L^2(0,  {\ell}  )}  \le C\epsilon^{\frac 32} \sum_{i=1}^2\|\phi_i\|_{H^2(\mathfrak S)},
 \end{align}
 and
 \begin{align}    \label{P2r**}
  & \|
 \Pi_{2,r}^*(z, f_1,f_2,e_1,e_2) \|_{L^2(0, \frac{\ell} \e)}
 		\nonumber\\   &\le \e^2 \sum_{k=1}^2
\left(
\|f_k\|_{L^\infty(0,\ell)}
+\|f_k'\|_{L^\infty(0,\ell)} \right) \sum_{i=1}^2\|\phi_i\|_{H^2(\mathfrak S)}  +C\epsilon^{3/2}
	\left(\sum_{k=1}^2\|f_k''\|_{L^2(0,\ell)}\right)
	\sum_{i=1}^2\|\phi_i\|_{H^2(\mathfrak S)}.
  \end{align}
  Here we used \eqref{Linftyfe} and the following relations  to get  \eqref{P2r*} -\eqref{P2r**}.
\begin{align*}
	\|f_k''(\epsilon z)\|_{L^2(0,\ell/\epsilon)}
	&=\epsilon^{-1/2}\|f_k''\|_{L^2(0,\ell)},\\
	\| \|\phi_i(\cdot, z) \|_{L^2(\R^2)} \|_{L^\infty((0,\ell/\epsilon)}
	&\le C\left(
	\|\phi_i\|_{L^2(\mathfrak S)}
	+\|\phi_{i,z}\|_{L^2(\mathfrak S)}
	\right) \le C\|\phi_i\|_{H^2(\mathfrak S)}.
\end{align*}
Moreover, we have
 \begin{align}    \label{P2r**}
  & \|
 \Pi_{2,r}^*(z, \widetilde f_1, \widetilde f_2, \widetilde e_1, \widetilde e_2) -  \Pi_{2,r}^*(z,  f_1,   f_2,   e_1, e_2) \|_{L^2(0, \frac{\ell} \e)}
 	 \nonumber   \\
		 &  \le  C\epsilon^{3/2}
	\sum_{i=1}^2\|\phi_i\|_{H^2(\mathfrak S)} \sum_{i=1}^2
	\left(\|\widetilde f_i-f_i\|_*+
	\|\widetilde e_i-e_i\|_{**}\right)
	 \nonumber   \\
		 &  \le  C\epsilon^{3}
	  \sum_{i=1}^2
	\left(\|\widetilde f_i-f_i\|_*+
	\|\widetilde e_i-e_i\|_{**}\right),
 \end{align}
for any $(f_1, f_2, e_1, e_2), (\widetilde f_1, \widetilde f_2, \widetilde e_1, \widetilde e_2)  $ with the constraints in \eqref{constraint-f}, \eqref{constraint-e}.

\smallskip\noindent$\clubsuit$
Finally, we calculate $\Pi_{3,r}$.
Set $\psi_i=\varpi^{-1}\widetilde\psi_i$ and
$t_i=\phi_i+\psi_i$. On the support of $\eta_\delta^\epsilon$, we have
$\eta_{3\delta}^\epsilon=1$. Hence,
\[
\varPsi_i
=\widetilde\phi_i+\widetilde\psi_i
=\varpi(\phi_i+\psi_i)
=\varpi t_i.
\]
By \eqref{Nmathcal0}, we obtain
\begin{align}
	\Pi_{3,r}
	={}&\mathcal P_r\!\Bigg[
	\Bigg(
	\eta_\delta^\epsilon(|(s_1,s_2)|)
	\Big\{
	\mu_i(3\mathfrak v_it_i^2+t_i^3)
	+\beta(2\mathfrak v_jt_jt_i+\mathfrak v_it_j^2+t_j^2t_i)
	\nonumber\\
	&\hspace{24mm}
	+(3\mu_i\mathfrak v_i^2+\beta\mathfrak v_j^2)\psi_i
	+2\beta\mathfrak v_i\mathfrak v_j\psi_j
	\Big\}
	\Bigg)_{i=1}^2
	\Bigg],
	\qquad j=3-i.
	\label{s62-Pi3-expanded}
\end{align}

The approximate profiles $\mathfrak v_i$ are uniformly bounded.
Assume that
\begin{align}\label{psi_k}
\max_{k=1,2}
\|\psi_k\|_{L^\infty(
	\operatorname{supp}\eta_\delta^\epsilon(|(s_1,s_2)|))}
\le 1.
\end{align}
Using the uniform bounds on $\mathfrak v_i$, we obtain, on the
support of the cutoff,
\begin{align*}
	&\left|
	\mu_i(3\mathfrak v_i t_i^2+t_i^3)
	+\beta(2\mathfrak v_jt_jt_i+\mathfrak v_it_j^2+t_j^2t_i)
	+(3\mu_i\mathfrak v_i^2+\beta\mathfrak v_j^2)\psi_i
	+2\beta\mathfrak v_i\mathfrak v_j\psi_j
	\right|\\
	&\le
	C\left(
	|t_i|^2+|t_i|^3+|t_it_j|+|t_j|^2
	+|t_j|^2|t_i|+|\psi_i|+|\psi_j|
	\right).
\end{align*}
Young's inequality gives
\[
|t_it_j|
\le \frac12|t_i|^2+\frac12|t_j|^2,
\qquad
|t_j|^2|t_i|
\le \frac23|t_j|^3+\frac13|t_i|^3.
\]
Moreover, since $t_k=\phi_k+\psi_k$ and $|\psi_k|\le1$,
\begin{align*}
	|t_k|^2
	&\le 2|\phi_k|^2+2|\psi_k|^2
	\le 2|\phi_k|^2+2|\psi_k|,\\
	|t_k|^3
	&\le 4|\phi_k|^3+4|\psi_k|^3
	\le 4|\phi_k|^3+4|\psi_k|.
\end{align*}
Combining these inequalities, we conclude that
\begin{align*}
	&\left|
	\mu_i(3\mathfrak v_i t_i^2+t_i^3)
	+\beta(2\mathfrak v_jt_jt_i+\mathfrak v_it_j^2+t_j^2t_i)
	+(3\mu_i\mathfrak v_i^2+\beta\mathfrak v_j^2)\psi_i
	+2\beta\mathfrak v_i\mathfrak v_j\psi_j
	\right|\\
	\le&
	C\sum_{k=1}^2
	\left(|t_k|^2+|t_k|^3+|\psi_k|\right)
	\le
	C\sum_{k=1}^2
	\left(|\phi_k|^2+|\phi_k|^3+|\psi_k|\right),
\end{align*}
where $C$ is independent of $\epsilon$.

By the definition of $\mathcal P_r$, we have
\begin{align*}
	\Pi_{3,r}(z)
	={}&\sum_{i=1}^2\int_{\mathbb R^2}
	\eta_\delta^\epsilon(|(s_1,s_2)|)
	\Big[
	\mu_i(3\mathfrak v_i t_i^2+t_i^3)
	+\beta(2\mathfrak v_jt_jt_i+\mathfrak v_it_j^2+t_j^2t_i)\\
	&\hspace{25mm}
	+(3\mu_i\mathfrak v_i^2+\beta\mathfrak v_j^2)\psi_i
	+2\beta\mathfrak v_i\mathfrak v_j\psi_j
	\Big] w_i
	\,{\mathrm d}x,
	\qquad j=3-i.
\end{align*}
Applying H\"older's inequality in the normal variables
and using the preceding pointwise estimate, we obtain
\begin{align*}
	|\Pi_{3,r}(z)|
	\le{}&
	C\sum_{i=1}^2
	\left(
	\|\phi_i\|_{L^\infty(\mathfrak S)}
	+\|\phi_i\|_{L^\infty(\mathfrak S)}^2
	\right)
	\|\phi_i(\cdot,z)\|_{L^2(\mathbb R^2)}\\
	&+C\sum_{i=1}^2
	\|\psi_i\|_{L^\infty(
		\operatorname{supp}\eta_\delta^\epsilon(|(s_1,s_2)|))}.
\end{align*}
Taking the $L^2(0,\ell/\epsilon)$ norm, we obtain
\begin{align*}
	\|\Pi_{3,r}\|_{L^2(0,\ell/\epsilon)}
	\le{}&
	C\sum_{i=1}^2
	\left(
	\|\phi_i\|_{L^\infty(\mathfrak S)}
	+\|\phi_i\|_{L^\infty(\mathfrak S)}^2
	\right)
	\|\phi_i\|_{L^2(\mathfrak S)}\\
	&+C\epsilon^{-1/2}\sum_{i=1}^2
	\|\psi_i\|_{L^\infty(
		\operatorname{supp}\eta_\delta^\epsilon(|(s_1,s_2)|))}.
\end{align*}

Using the Sobolev estimate
\[
\|\phi_i\|_{L^\infty(\mathfrak S)}
\le C\|\phi_i\|_{H^2(\mathfrak S)},
\]
whose constant is uniform for sufficiently small $\epsilon$,
we conclude that
\begin{align*}
	\|\Pi_{3,r}\|_{L^2(0,\ell/\epsilon)}
	\le C\Bigg[
	&\left(\sum_{i=1}^2
	\|\phi_i\|_{H^2(\mathfrak S)}\right)^2
	+\left(\sum_{i=1}^2
	\|\phi_i\|_{H^2(\mathfrak S)}\right)^3
	\nonumber\\
	&+\epsilon^{-1/2}\sum_{i=1}^2
	\|\psi_i\|_{L^\infty(
		\operatorname{supp}\eta_\delta^\epsilon(|(s_1,s_2)|))}
	\Bigg],
	\qquad r=1,\ldots,4.
\end{align*}
The term involving $\psi_i$ is kept explicitly in this estimate.
By \eqref{decay-assumption} and \eqref{contraction-varphi},
and since $\psi_i=\varpi^{-1}\widetilde\psi_i$ with
$\varpi$ uniformly bounded away from zero, we have
\begin{align*}
	&\epsilon^{-1/2}\sum_{i=1}^2
	\|\psi_i\|_{L^\infty(
		\operatorname{supp}\eta_\delta^\epsilon(|(s_1,s_2)|))}\\
	\le&  \epsilon^{-1/2} \left[C\epsilon\sum_{k=1}^{2}\left(\|\tilde{\phi}_k\|_{L^\infty(|s|>\frac{\delta}{\epsilon})}
	+ \|\nabla\tilde{\phi}_k\|_{L^\infty(|s|>\frac{\delta}{\epsilon})}\right)
	+ e^{-\upsilon_2\delta/\epsilon}\right] \\
	\le&
	C\left(
	\epsilon^{1/2}e^{-\upsilon_1\delta/\epsilon}
	+\epsilon^{-1/2}e^{-\upsilon_2\delta/\epsilon}
	\right)
	\le Ce^{-c/\epsilon},
\end{align*}
where $c>0$ is independent of $\epsilon$.
Thus, the inequality \eqref{psi_k} holds and
\begin{align}\label{s62-nonlinear-bound}
	\|\Pi_{3,r}\|_{L^2(0,\ell)}
	\le C\e^{\frac 12} \Bigg[
	\left(\sum_{i=1}^2
	\|\phi_i\|_{H^2(\mathfrak S)}\right)^2
	+\left(\sum_{i=1}^2
	\|\phi_i\|_{H^2(\mathfrak S)}\right)^3
	+ Ce^{-c/\epsilon}
	\Bigg],
	\qquad r=1,\ldots,4.
\end{align}

Now we summarize the above calculations and present the following lemma.
\begin{lemma} \label{Lemma 6-1}
 Recall the definitions of $ \Pi_{1,r}, \Pi_{2,r}, \Pi_{3,r}, r =1,2,3, 4$ given in \eqref{Pr1}-\eqref{Pr3}. We have the estimates
\begin{align*}
 & \|\Pi_{i,r} (z, f_1,f_2,e_1,e_2)\|_{L^2(0,\ell)}   \le
	   C \epsilon^{3},    \quad \text{for}~i =1, 2, 3, \, r= 1,2,3, 4.
	 \end{align*}
 Moreover, we have  the decompositions
 \begin{align}
 \left[ \Pi_{1,r} + \Pi_{2,r} +\Pi_{3,r} \right] (z, f_1,f_2,e_1,e_2)   : =  \widetilde\Pi_{r}(z, f_1,f_2,e_1,e_2) +  \Pi_{r}^*(z, f_1,f_2,e_1,e_2)
 \end{align}
 In the above, the terms $ \widetilde\Pi_{r}(z, f_1,f_2,e_1,e_2), r= 1, 2, 3, 4$ define compact operators of pair $(f_1,f_2,e_1,e_2)$ into $L^2(0,  \ell)$, while the terms $\Pi_{2,r}^*, r= 1, 2, 3, 4$ satisfy
  \begin{align}    \label{Pr*}
  & \|
 \Pi_{r}^*(z, \widetilde f_1, \widetilde f_2, \widetilde e_1, \widetilde e_2) -  \Pi_{r}^*(z,  f_1,   f_2,   e_1, e_2) \|_{L^2(0,  \ell)}
 	 \nonumber   \\
		 &  \le  C\epsilon^{3}
	  \sum_{i=1}^2
	\left(\|\widetilde f_i-f_i\|_*+
	\|\widetilde e_i-e_i\|_{**}\right),
 \end{align}
 for any $(f_1, f_2, e_1, e_2), (\widetilde f_1, \widetilde f_2, \widetilde e_1, \widetilde e_2)  $ with the constraints in \eqref{constraint-f}, \eqref{constraint-e}.

\end{lemma}

\subsection{The reduced system}
\label{Section6.3}

We derive the equations for $(f_1,f_2,e_1,e_2)$ from
\eqref{project 6.13-1-2}--\eqref{project 6.13-4}.
Recall that
\[
\mathfrak C_\beta=\frac{C_\beta I_0}{\varpi},
\qquad
q_1=f_1'-\tau f_2,
\qquad
q_2=f_2'+\tau f_1.
\]

By  Lemma \ref{Lemma 6-1}, the projection conditions
\eqref{project 6.13-1-2}--\eqref{project 6.13-4}
are equivalent to
\begin{align}
	-\frac1{\varpi^3}\mathcal P_r\!\left[
	\left(
	\eta_\delta^\epsilon(|(s_1,s_2)|)\mathcal E_i
	\right)_{i=1}^2
	\right]
	=  \widetilde\Pi_{r}(z, f_1,f_2,e_1,e_2) +  \Pi_{r}^*(z, f_1,f_2,e_1,e_2),
	\qquad r=1,\ldots,4.
	\label{s63-balance}
\end{align}

\smallskip\noindent$\clubsuit$
Taking $k=1$ in \eqref{project 6.13-1-2} and using
\eqref{s63-balance}, we have
\[
-\frac1{\varpi^3}\int_{\mathbb R^2}
\eta_\delta^\epsilon(|(s_1,s_2)|)
\sum_{i=1}^2\mathcal E_iU_{i,x_1}\,{\mathrm d}x
=  \widetilde\Pi_{1}(z, f_1,f_2,e_1,e_2) +  \Pi_{1}^*(z, f_1,f_2,e_1,e_2).
\]
Substituting \eqref{s611-final-projection} and dividing
by $\epsilon^2 \frac{C_\beta I_0}{\varpi}$, we obtain
\begin{align}
	&(f_1'-\tau f_2)'
	+\sigma\frac{P_\theta}{P}(f_1'-\tau f_2)
	-\tau(f_2'+\tau f_1)
	-\left[
	\sigma\frac{P_{t_1t_1}}P
	-(\sigma^{-1}+1)\kappa^2
	\right]f_1
	-\sigma\frac{P_{t_1t_2}}P f_2
	\nonumber\\
	&=
	-\frac{\kappa(d_1+d_2)}{\alpha_2I_0}e_1 + \epsilon e_1' \frac{2}{I_0\alpha_2} d_3  (f_1'-\tau f_2)
   + \mathcal K_1(z, f_1,f_2,e_1,e_2)   +  \mathcal M_1(z, f_1,f_2,e_1,e_2)
	\label{s63-reduced-f1}
\end{align}
where
\begin{align*}
\mathcal K_1(z, f_1,f_2,e_1,e_2)  =  -\frac{\varpi\epsilon}{ C_\beta I_0}
	  \sum_{i =1, 2, 3}     \mathcal F_i (z, f_1,f_2,e_1,e_2)   +\varpi\frac{ \widetilde\Pi_{1}  (z, f_1,f_2,e_1,e_2)  }
	{\epsilon^2 C_\beta I_0},
\end{align*}
\begin{align*}
\mathcal M_1(z, f_1,f_2,e_1,e_2)  =  -\epsilon\frac{\varpi\widetilde{\mathcal F}_1  (z, f_1,f_2,e_1,e_2)}{ C_\beta I_0} + \varpi\frac{\Pi_{1}^*  (z, f_1,f_2,e_1,e_2)  }
	{\epsilon^2 C_\beta I_0}.
\end{align*}

\smallskip\noindent$\clubsuit$
Taking $k=2$ in \eqref{project 6.13-1-2} and using
\eqref{s63-balance}, we have
\[
-\frac1{\varpi^3}\int_{\mathbb R^2}
\eta_\delta^\epsilon(|(s_1,s_2)|)
\sum_{i=1}^2\mathcal E_iU_{i,x_2}\,{\mathrm d}x
= \widetilde\Pi_{2} +  \Pi_{2}^*.
\]
Substituting \eqref{s612-final-projection} and dividing
by $\epsilon^2\mathfrak C_\beta$, we obtain
\begin{align}
	&(f_2'+\tau f_1)'
	+\sigma\frac{P_\theta}{P}(f_2'+\tau f_1)
	+\tau(f_1'-\tau f_2)
	-\sigma\frac{P_{t_1t_2}}P f_1
	-\sigma\frac{P_{t_2t_2}}P f_2
	\nonumber\\
	&=
	 - \epsilon e_1' \frac{2}{I_0\alpha_2}  \left(f_2'+\tau f_1\right)d_3 + \mathcal K_2(z, f_1,f_2,e_1,e_2)    +\mathcal M_2(z, f_1,f_2,e_1,e_2),
	\label{s63-reduced-f2}
\end{align}
 where
\begin{align*}
\mathcal K_2(z, f_1,f_2,e_1,e_2)   = 	-\varpi\frac{\epsilon}{ C_\beta I_0}
	 \mathcal F_6 (z, f_1,f_2,e_1,e_2)  	 +\varpi\frac{ \widetilde\Pi_{2}  (z, f_1,f_2,e_1,e_2)  }
	{\epsilon^2 C_\beta I_0},
\end{align*}
\begin{align*}
\mathcal M_2(z, f_1,f_2,e_1,e_2)  =   -\varpi \epsilon\frac{\widetilde{\mathcal F}_2  (z, f_1,f_2,e_1,e_2) }{ C_\beta I_0}+ \varpi\frac{\Pi_{2}^*  (z, f_1,f_2,e_1,e_2)  }
	{\epsilon^2 C_\beta I_0}.
\end{align*}

\smallskip\noindent$\clubsuit$
Combining \eqref{project 6.13-3} with
\eqref{s63-balance} gives
\[
-\frac1{\varpi^3}\int_{\mathbb R^2}
\eta_\delta^\epsilon(|(s_1,s_2)|)
\sum_{i=1}^2\mathcal E_i\mathrm z_i\,{\mathrm d}x
= \widetilde\Pi_{3} +  \Pi_{3}^*.
\]
Substituting \eqref{s613-final-projection}, moving the
principal eigenmode term to the other side, and dividing
by $\epsilon C_\beta/\alpha_2^2$, we obtain

\begin{align}   \label{s63-reduced-e1}
  &\left[\lambda_0e_1
	+\epsilon^2\varpi^{-2}e_1''\right]
	\nonumber\\
	& = -\epsilon\lambda_0\mathbf b_2f_1e_1-\frac{\alpha_2\epsilon^2}{\varpi^2}
	(\mathbf b_2f_1''+2\mathbf b_2'f_1'+\mathbf b_2''f_1)\hat d_2
	\nonumber\\
	&\quad+ \epsilon \alpha_2\Bigg\{
	\frac{\kappa^2}{\varpi^2}  \hat{d}_6
	-\frac{(\varpi')^2}{\varpi^4}
  \hat{d}_7
	-\frac{\varpi''}{\varpi^3}  \hat{d}_8
	+\frac{P_{t_1t_1}+P_{t_2t_2}}{4\varpi^4} \hat{d}_9  	-\frac{q_1^2+q_2^2}{2}  	\hat{d}_{10}
	+\frac{P_{t_1t_1}f_1^2+2P_{t_1t_2}f_1f_2+P_{t_2t_2}f_2^2}
	{2\varpi^2} \hat{d}_{11}\Bigg\}
	\nonumber\\
	&\quad+ \epsilon\alpha_2
	\left[\mathbf b_1^2\hat d_1+\mathbf b_2^2f_1^2\hat d_2
	+\frac{\mathbf b_1\mathbf b_2}{\varpi}\hat d_3
	+\mathbf b_1^2\hat d_4+\mathbf b_2^2f_1^2\hat d_5\right] + \epsilon\alpha_2
	\left[ \frac{e_1^2}{\alpha_2^2}\hat{d}_{12}
	+   \frac{(\mathrm a+\mathrm c-3)e_2^2}{\alpha_1^2} \hat{d}_{13} \right]
	\nonumber\\
	&\quad-   2\varpi^{-2}\epsilon^3e_1''  f_1 +
	 \mathcal K_3(z, f_1,f_2,e_1,e_2)  + \mathcal M_3(z, f_1,f_2,e_1,e_2),
\end{align}
 where
 \begin{align*}
\mathcal K_3(z, f_1,f_2,e_1,e_2)   =  	\epsilon^2 \frac{\alpha_2^2} {C_\beta}  \sum_{i =7, 8, 9, 10} \mathcal F_i(\theta,f_1,f_2,e_1,e_2)
	   - \alpha_2^2\frac{ \widetilde\Pi_{3}  (z, f_1,f_2,e_1,e_2)  }
	{\epsilon\mathfrak C_\beta}
\end{align*}
\begin{align*}
\mathcal M_3(z, f_1,f_2,e_1,e_2)  =   \epsilon^2 \frac{\alpha_2^2} {C_\beta} \widetilde{\mathcal F}_3
	(\theta,f_1,f_2,e_1, e_2)- \alpha_2^2\frac{\Pi_{3}^*  (z, f_1,f_2,e_1,e_2)  }
	{\epsilon\mathfrak C_\beta}.
\end{align*}

\smallskip\noindent$\clubsuit$
Combining \eqref{project 6.13-4} with
\eqref{s63-balance} gives
\[
-\frac1{\varpi^3}\int_{\mathbb R^2}
\eta_\delta^\epsilon(|(s_1,s_2)|)
\sum_{i=1}^2\mathcal E_i\widehat{\mathrm z}_i\,{\mathrm d}x
= \widetilde\Pi_{4} +  \Pi_{4}^*.
\]
Substituting \eqref{s614-final-projection} and rearranging,
we obtain
\begin{align}
	  &\frac{\epsilon^2}{\varpi^2}e_2''
	+\hat\lambda_0(1+\epsilon\mathbf b_2f_1)e_2
	 \nonumber\\
	={}
	&-\epsilon\hat\lambda_0\mathbf b_2f_1e_2+ \epsilon (\mathrm a+\mathrm c-3)
	\mathbf b_2f_1e_2 \hat{d}_{14}   + \epsilon
	\left[\frac{(\mathrm a+\mathrm c-3)}{\alpha_2}e_1e_2\hat{d}_{15}
	+(\mu_2-\mu_1)\alpha_2e_2^2
	\hat{d}_{16}\right]
	\nonumber\\
	& -  2\varpi^{-2}\epsilon^3e_2''  f_1 +  \mathcal K_4(z, f_1,f_2,e_1,e_2)  + \mathcal M_4(z, f_1,f_2,e_1,e_2),
	\label{s63-reduced-e2}
\end{align}
  where
   where
 \begin{align*}
\mathcal K_4(z, f_1,f_2,e_1,e_2)   =  	\epsilon^2 \frac{\alpha_1^2} {C_\beta}  \sum_{i =11}^{14}\mathcal F_i(\theta,f_1,f_2,e_1,e_2)
	   - \alpha_1^2\frac{ \widetilde\Pi_{3}  (z, f_1,f_2,e_1,e_2)  }
	{\epsilon\mathfrak C_\beta}
\end{align*}
\begin{align*}
\mathcal M_4(z, f_1,f_2,e_1,e_2)  =   \epsilon^2 \frac{\alpha_1^2} {C_\beta} \widetilde{\mathcal F}_4
	(\theta,f_1,f_2,e_1, e_2)- \alpha_1^2\frac{\Pi_{3}^*  (z, f_1,f_2,e_1,e_2)  }
	{\epsilon\mathfrak C_\beta}.
\end{align*}

Equations \eqref{s63-reduced-f1}--\eqref{s63-reduced-e2},
together with
\begin{align}
	f_k(0)=f_k(\ell),\qquad
	f_k'(0)=f_k'(\ell),\qquad
	e_k(0)=e_k(\ell),\qquad
	e_k'(0)=e_k'(\ell),
	\quad k=1,2,
	\label{s63-periodic}
\end{align}
form the reduced system.
They are understood in $L^2(0,\ell)$ for parameters satisfying
\eqref{constraint-f}--\eqref{constraint-e}.
Here we know that
 $\mathcal K_r(z, f_1,f_2,e_1,e_2),  r=1,2, 3, 4$ define compact operators of pair $(f_1,f_2,e_1,e_2)$ into $L^2(0, \ell)$, while $\mathcal M_{r} (f_1,f_2,e_1,e_2), r=1,2,3,4$
 satisfy the following Lipschitz continuity
\begin{align}\label{lipschitz for k Mr12}
 \| \mathcal M_{r}  (f_1,f_2,e_1,e_2)- \mathcal M_{r} (f_1,f_2,e_1,e_2) \|_{L^2(0, \ell)}  \le  C\epsilon
	  \sum_{i=1}^2
	\left(\|\widetilde f_i-f_i\|_*+
	\|\widetilde e_i-e_i\|_{**}\right), \quad r= 1, 2,
 \end{align}
 \begin{align}\label{lipschitz for k Mr34}
 \| \mathcal M_{r}  (f_1,f_2,e_1,e_2)- \mathcal M_{r} (f_1,f_2,e_1,e_2) \|_{L^2(0, \ell)}  \le  C\epsilon^2
	  \sum_{i=1}^2
	\left(\|\widetilde f_i-f_i\|_*+
	\|\widetilde e_i-e_i\|_{**}\right), \quad r= 3, 4,
 \end{align}
 for any $(f_1, f_2, e_1, e_2), (\widetilde f_1, \widetilde f_2, \widetilde e_1, \widetilde e_2)  $ with the constraints in \eqref{constraint-f}, \eqref{constraint-e}.
  Moreover, there hold
  \begin{align}   \label{estimate for k Mr12}
  \|\mathcal K_r(z, f_1,f_2,e_1,e_2) \|_{L^2(0, \ell)}  +   \|\mathcal K_r(z, f_1,f_2,e_1,e_2) \|_{L^2(0, \ell)}   \le C\epsilon, \quad r= 1, 2,
  \end{align}
   \begin{align}  \label{estimate for k Mr34}
  \|\mathcal K_r(z, f_1,f_2,e_1,e_2) \|_{L^2(0, \ell)}  +   \|\mathcal K_r(z, f_1,f_2,e_1,e_2) \|_{L^2(0, \ell)}   \le C\epsilon^2,  \quad r= 3, 4.
  \end{align}

For the correction supplied by Proposition~\ref{proposition6.5},
solving this system enforces
\eqref{project 6.13-1-2}--\eqref{project 6.13-4}
and hence makes all four Lagrange multipliers vanish.

\medskip
\section{Solving the reduced system} \label{Section8}
 For the sake of later use,  we provided the following resolution result  from \cite{delPKowWei1}.

 Now we consider the linear problem
  \begin{equation} \label{linear equation for f1f2}
	\begin{cases}
		(h_1'-\tau h_2)'
		+
		\sigma  \frac{P_\theta}{P} (h_1'-\tau h_2)
		-
		\tau(h_2'+\tau h_1)
		-
		\left[
		\sigma  \frac{P_{t_1t_1}}{P}
		-
		(\sigma^{-1}+1)\kappa^2
		\right]h_1
		-
		\sigma  \frac{P_{t_1t_2}}{P}h_2
		= \mathfrak m_1,\\[3mm]
		(h_2'+\tau h_1)'
		+
			\sigma  \frac{P_\theta}{P} (h_2'+\tau h_1)
		+
		\tau(h_1'-\tau h_2)
		-
		\sigma  \frac{P_{t_1t_2}}{P}h_1
		-
		\sigma  \frac{P_{t_2t_2}}{P}h_2
		=\mathfrak m_2,\\[3mm]
		h_1(0)=h_1(\ell),\quad h_1'(0)=h_1'(\ell),  \quad
		h_2(0)=h_2(\ell),\quad h_2'(0)=h_2'(\ell).
	\end{cases}
\end{equation}
Based on the non-degenerate result, we state the following obvious conclusion without proof.
\begin{proposition}
   Suppose  the non-degenerate assumption  holds.   Then problem \eqref{linear equation for f1f2}  has a unique solution $(h_1, h_2)$ and satisfy
  \begin{align}  \label{estimatefor f1f2}
  \|h_1\|_* + \|h_2\|_*  \le C\left( \|\mathfrak m_1\|_{L^2(0,  \ell)}+  \|\mathfrak m_2\|_{L^2(0,  \ell)} \right).
  \end{align}
\end{proposition}

 \medskip

The amplitude equations below are periodic weighted Sturm--Liouville problems. Indeed, for a spectral parameter \(\lambda>0\), the homogeneous equation
\(\epsilon^2\varpi^{-2}e''+\lambda e=0\) is equivalent to
\[
-e''=\frac{\lambda}{\epsilon^2}\varpi^2e.
\]
The weight is positive, and the boundary conditions are periodic; see \cite{LevitanSargsjan} for the underlying Sturm--Liouville spectral theory.
The parameter-dependent resolvent estimate under \textbf{(B2)} is the one used in \cite{delPKowWei1}.

 Consider  the boundary problem
 \begin{align}   \label{reduced for e2 new}
 \begin{cases}
 \frac{\epsilon^2}{\varpi^2}e_1''
	+\hat\lambda_0 e_1 = {\rm h}_1,      \quad  \frac{\epsilon^2}{\varpi^2}e_2'' +\hat\lambda_0 e_2  =  {\rm h}_2,  \quad \text{in}~(0, \ell)\\[4mm]
	e_k(0)=e_k(\ell),\quad
	e_k'(0)=e_k'(\ell),
	\quad k=1,2.
	\end{cases}
 \end{align}

\begin{proposition} \label{linear theory for e}
Suppose that condition {\bf{(B2)}}  hold.
If $ {\rm h}_i\in L^2(0,  \ell), i =1,2$, there exits a unique solution $ (e_1, e_2)\in H^2 (0,  \ell) \times H^2 (0,  \ell) $ to the linear problem \eqref{reduced for e2 new}, which satisfies the estimates
\begin{align} \label{estimate norm of e1}
 \|e_i\|_{**}
:\,=\,
 \|e_i\|_{L^\infty(0,  \ell)}
+  \epsilon\|e_i'\|_{L^2 (0,  \ell)}
+ \epsilon^2\|e_i''\|_{L^2(0,  \ell)}
\leq \frac{C} {\epsilon} \|{\rm h}_i \|_{L^2(0,  \ell)}, \quad i =1, 2.
\end{align}
 \end{proposition}
\begin{proof}
The proof of this Lemma can be found in \cite{delPKowWei1}.
\end{proof}

  \medskip
   Note that for any pair $(f_1,f_2,e_1,e_2)$ with the constraints in \eqref{constraint-f}-\eqref{constraint-e}, there hold
$$
 \|f_k \|_*\leq \epsilon^{\frac 12+\sigma}, \quad \|e \|_{**}\leq \epsilon^{\frac12 +\sigma}, \, \, k =1,2.
$$
 We denote $\hat{\mathcal L} (f_1,f_2,e_1,e_2)= \left( \hat {\mathcal L}_1, \hat {\mathcal L}_2 \right) (f_1,f_2,e_1,e_2), $ with
\begin{align*}
 \hat {\mathcal L}_1 (f_1,f_2,e_1,e_2):
\,=\, & (f_1'-\tau f_2)'
	+\sigma\frac{P_\theta}{P}(f_1'-\tau f_2)
	-\tau(f_2'+\tau f_1)
	-\left[
	\sigma\frac{P_{t_1t_1}}P
	-(\sigma^{-1}+1)\kappa^2
	\right]f_1
	-\sigma\frac{P_{t_1t_2}}P f_2,
\nonumber\\[2mm]
\hat {\mathcal L}_2 (f_1,f_2,e_1,e_2):
\,=\, &  (f_2'+\tau f_1)'
	+\sigma\frac{P_\theta}{P}(f_2'+\tau f_1)
	+\tau(f_1'-\tau f_2)
	-\sigma\frac{P_{t_1t_2}}P f_1
	-\sigma\frac{P_{t_2t_2}}P f_2,
	\nonumber\\[2mm]
	\hat {\mathcal L}_3 (f_1,f_2,e_1,e_2): \,=\, &
	\epsilon^2\varpi^{-2}e_1'' +\lambda_0 e_1,
	\nonumber\\[2mm]
	\hat {\mathcal L}_4 (f_1,f_2,e_1,e_2):\,=\, & \frac{\epsilon^2}{\varpi^2}e_2''
	+\hat\lambda_0 e_2.
\end{align*}
By  the non-degeneracy condition  and Proposition \ref{linear theory for e} provided in Section \ref{Section6.3}, we know that the problem
\[ \hat {\mathcal L} (f_1,f_2,e_1,e_2) = \left({\rm h}_1, {\rm h}_2, {\rm h}_3, {\rm h}_4\right) \]
with the boundary conditions
\begin{align}
f_k(0) \,=\, f_k(\ell), \quad f'(0) \,=\, f_k' (\ell), \quad e_k(0) \,=\, e_k(\ell), \quad e_k'(0) \,=\, e_k' (\ell),
\label{boundaryhatf-e}
\end{align}
is invertible in the sense that
\begin{align}
 \sum_{i=1}^2\|f_i\|_* \le C \sum_{i=1}^2\|{\rm h}_i\|_{L^2(0, 2\pi)}, \quad  \sum_{i=1}^2\|e_i\|_{**} \le \frac{C}{\epsilon}  \sum_{i=1}^2\|{\rm h}_i\|_{L^2(0, 2\pi)}.
\end{align}

  \medskip
Next, we denote
\begin{align*}
 \mathcal Q_{1} (f_1,f_2,e_1,e_2)
=   -\frac{\kappa(d_1+d_2)}{\alpha_2I_0}e_1 + \epsilon e_1' \frac{2}{I_0\alpha_2} d_3  (f_1'-\tau f_2),
\end{align*}
and
\begin{align*}
\mathcal Q_{2} (f_1,f_2,e_1,e_2)
& =   - \epsilon e_1' \frac{2}{I_0\alpha_2}  \left(f_2'+\tau f_1\right)d_3,
\end{align*}
\begin{align*}
 & \mathcal Q_{3} (f_1,f_2,e_1,e_2)
	\nonumber\\
& =  -\epsilon\lambda_0\mathbf b_2f_1e_1-\frac{\alpha_2\epsilon^2}{\varpi^2}
	(\mathbf b_2f_1''+2\mathbf b_2'f_1'+\mathbf b_2''f_1)\hat d_2
+ \epsilon \alpha_2\Bigg\{
	\frac{\kappa^2}{\varpi^2}  \hat{d}_6
	-\frac{(\varpi')^2}{\varpi^4}
  \hat{d}_7
	-\frac{\varpi''}{\varpi^3}  \hat{d}_8
		\nonumber\\
	&\quad  \quad   	+\frac{P_{t_1t_1}+P_{t_2t_2}}{4\varpi^4} \hat{d}_9  -\frac{q_1^2+q_2^2}{2}  	\hat{d}_{10}
	+\frac{P_{t_1t_1}f_1^2+2P_{t_1t_2}f_1f_2+P_{t_2t_2}f_2^2}
	{2\varpi^2} \hat{d}_{11}\Bigg\}-  2\varpi^{-2}\epsilon^3e_1''  f_1,
\end{align*}
\begin{align*}
 & \mathcal Q_{4} (f_1,f_2,e_1,e_2)
	\nonumber\\
& =
   -\epsilon\hat\lambda_0\mathbf b_2f_1e_2 +  \epsilon (\mathrm a+\mathrm c-3)
	\mathbf b_2f_1e_2 \hat{d}_{14}   + \epsilon
	\left[\frac{(\mathrm a+\mathrm c-3)}{\alpha_2}e_1e_2\hat{d}_{15}
	+(\mu_2-\mu_1)\alpha_2e_2^2
	\hat{d}_{16}\right]-  2\varpi^{-2}\epsilon^3e_2''  f_1.
\end{align*}
 the nonlinear coupling problem
\begin{align} \label{7-138}
 \hat {\mathcal L} (f_1,f_2,e_1,e_2) = \Big[\left(\mathcal Q_{1}, \mathcal Q_{2}, \mathcal Q_3, \mathcal Q_4\right) -  \left(\mathcal M_1, \mathcal M_2, \mathcal M_3 , \mathcal M_4\right)  \Big](f_1,f_2,e_1,e_2)
\,+\,   \left({\rm h}_1, {\rm h}_2, {\rm h}_3, {\rm h}_4\right),
\end{align}
with boundary conditions in \eqref{boundaryhatf-e},
we can deduce from the contraction mapping principle that the problem is uniquely solvable if
$$
\|{\rm h}_i\|_{L^2(0, 2\pi)} \le {C} \epsilon^{\frac12+\sigma},    \, \, \text{with}~i =1,2,  \quad \|{\rm h}_i\|_{L^2(0, 2\pi)} \le C \epsilon^2, \, \, \text{with}~i =1,2, .
$$
In fact, define the set
\[
\tilde{\mathcal B} = \Bigg\{ (f_1,f_2,e_1,e_2)\,:\, (f_1,f_2,e_1,e_2)~\text{satisfies} ~\eqref{boundaryhatf-e}~\text{and}~ \|f_k \|_*\leq \epsilon^{\frac 12+\sigma}, \quad \|e_k \|_{**}\leq \epsilon^{\frac12 +\sigma}, \, \, k =1,2\Bigg\}.
\]
with $\bar C$ large enough.
Problem \eqref{7-138} can be transformed into the following fixed point problem
\begin{align} \label{fixed point problem}
 (f_1,f_2,e_1,e_2) =\, & \hat {\mathcal L}^{-1}\Bigg( \Big[ \left(\mathcal Q_{1}, \mathcal Q_{2}, \mathcal Q_3, \mathcal Q_4\right) - \left(\mathcal M_1, \mathcal M_2, \mathcal M_3 , \mathcal M_4\right) \Big] (f_1,f_2,e_1,e_2)
 \,+\,
 \left({\mathfrak h}, d\right)\Bigg)
\nonumber\\[2mm]
: = \, & \mathbb{T} (f_1,f_2,e_1,e_2),
\end{align}
where
\begin{align*}
\hat {\mathcal L}^{-1} = \left( \hat {\mathcal L}_1^{-1}, \hat {\mathcal L}_2^{-1}, \hat {\mathcal L}_3^{-1}, \hat {\mathcal L}_4^{-1}\right).
\end{align*}
 By the results provided in  Proposition  \ref{linear theory for e},  estimate \eqref{estimatefor f1f2}   and combining  \eqref{lipschitz for k Mr12}, \eqref{lipschitz for k Mr34},   we can show that
$\mathbb{T} $ is a contradiction map from $\tilde{\mathcal B}$ to itself. From the contraction mapping principle, problem \eqref{fixed point problem} has a fixed point in $\tilde{\mathcal B}$.

\medskip
Finally, we consider the problem
\begin{align} \label{7-}
 \hat {\mathcal L} (f_1,f_2,e_1,e_2)
 = \Big[\left(\mathcal Q_{1}, \mathcal Q_{2}, \mathcal Q_3, \mathcal Q_4\right)
 - \left(\mathcal M_1, \mathcal M_2, \mathcal M_3 , \mathcal M_4\right)
 - \left(\mathcal K_{1}, \mathcal K_{2}, \mathcal K_3, \mathcal K_4\right)  \Big](f_1,f_2,e_1,e_2),
\end{align}
 under the boundary condition \eqref{boundaryhatf-e}.
 Denote by
\begin{align*}
 \tilde {\mathcal L} (e,f)
 = \hat {\mathcal L} (f_1,f_2,e_1,e_2)
 - \Big[\left(\mathcal Q_{1}, \mathcal Q_{2}, \mathcal Q_3, \mathcal Q_4\right)  - \left(\mathcal M_1, \mathcal M_2, \mathcal M_3 , \mathcal M_4\right) \Big] (f_1,f_2,e_1,e_2).
\end{align*}
 Then we transfer problem \eqref{7-} into the following fixed point problem
\begin{align*}
 (f_1,f_2,e_1,e_2) = \underbrace{- \tilde {\mathcal L}^{-1}   \left(\mathcal K_{1}, \mathcal K_{2}, \mathcal K_3, \mathcal K_4\right) }_{\text{compact operator}} (f_1,f_2,e_1,e_2).
\end{align*}
 By Schauder's fixed point theorem and the estimates provided in \eqref{estimate for k Mr12}-\eqref{estimate for k Mr34}, we can get the existence of $(f_1,f_2,e_1,e_2)$ for \eqref{7-}, which satisfies \eqref{constraint-f}-\eqref{constraint-e}.
 \qed

\begin{appendix}

\section{Linearized theory of the linearization operator around positive solution for the codimension-one Schrödinger system} \label{Appendix}
Recall   the  codimension one   limit system   to \eqref{ellptic system-epsilon}
\begin{align*}
\begin{cases}
-\Delta u_1 + u_1 = \mu_1 u_1^3 + \beta u_2^2 u_1,  \\[3mm]
-\Delta u_2 + u_2 = \mu_2 u_2^3 + \beta u_1^2 u_2,
\end{cases}
 ~~\text{in}~ \mathbb{R}^{N-1},
\end{align*}
which has a positive radial solution
\[
(U_1, U_2)({\bf y}') = ({\alpha_1} W, {\alpha_2} W) ({\bf y}'),     \quad {\bf y}' \in \mathbb{R}^{N-1}.
\]
 Here   $W({\bf y}')$  solves
\begin{align*}
 - \Delta w+ w = w^{3}, \quad   \text{in}~ \R^{N-1},
\end{align*}
and
\[
{\alpha_1} = \sqrt{\frac{\mu_2 - \beta}{\mu_1 \mu_2 - \beta^2}}, \quad {\alpha_2} = \sqrt{ \frac{\mu_1 - \beta}{\mu_1 \mu_2 - \beta^2}}.
\]
 provided \(-\sqrt{\mu_1 \mu_2} < \beta < \min\{\mu_1, \mu_2\}\) or \(\beta > \max\{\mu_1, \mu_2\}\).

 Now for \(-\sqrt{\mu_1 \mu_2} < \beta < 0\) or \(0 < \beta < \min\{\mu_1, \mu_2\}\), linearization of equations  \eqref{limit-system}  at \((U_1, U_2)\) gives us

\begin{align} \label{L}
\mathbb{L}\left(\phi, \psi\right)  : =  \begin{cases}
-\Delta \phi + \phi -  W^2(\mathrm{a}\phi + \mathrm{b}\psi) = 0,   \\
-\Delta \psi + \psi -W^2(\mathrm{b}\phi + \mathrm{c}\psi) = 0,
\end{cases} ~~ \text{in}~ \mathbb{R}^{N-1},
\end{align}
where
\[\mathrm{a}(\beta) = \frac{3\mu_1 \mu_2 - 2\mu_1\beta - \beta^2}{\mu_1 \mu_2 - \beta^2}, \quad \mathrm b(\beta) = 2\beta \frac{\sqrt{(\mu_1 - \beta)(\mu_2 - \beta)}}{|\mu_1 \mu_2 - \beta^2|}
\]
%
and
\[
\mathrm c(\beta) = \frac{3\mu_1 \mu_2 - 2\mu_2\beta - \beta^2}{\mu_1 \mu_2 - \beta^2}.
\]

 We first give the non-degenerate result for $(U_1, U_2)$.
 \begin{lemma} \label{lem:transverse-nondegeneracy}
 There exists a decreasing sequence \( \{\beta_k\} \subset (-\sqrt{\mu_1\mu_2}, 0) \) with
\(\beta_k \to -\sqrt{\mu_1\mu_2}\) as \(k \to \infty\) such that for
\(\beta \in (-\sqrt{\mu_1\mu_2}, 0) \cup (0, \min\{\mu_1, \mu_2\}) \cup (\max\{\mu_1, \mu_2\}, \infty)\)
and \(\beta \ne \beta_k\) for any \(k\), \((U_1, U_2)\) is non-degenerate for the system  \eqref{limit-system}  in \(H^1(\mathbb{R}^i) \times H^1(\mathbb{R}^i)\).
That is, for $i = 1$, the kernel of the linearized operator $\mathbb{L} \left(\phi, \psi\right)$ is given by
 $\text{span}\left\{(\theta(\beta) \frac{\p W_1} {\p y_1},   \frac{\p W_1} {\p y_1})\right\}$;  for $i = 2$, the kernel of the linearized operator $\mathbb{L}\left(\phi, \psi\right)$ is given by  $\text{span}\left\{ \left(\, \theta(\beta) \frac{\p W_2} {\p y_j},   \frac{\p W_2} {\p y_j} \right), \big|~j=1,2 \right\}$.
 \end{lemma}
 \begin{proof}
 The result follows by adapting the argument of Peng and Wang \cite{PengWang2013}.
 \end{proof}

We recall  some known results about   the linear eigenvalue problem on $H^1({\mathbb{R}^{N-1}})$
\begin{align}
\label{eigenvalue}
\Delta h-h+3W^{2}h\,=\, \lambda h\quad \mbox{in }\,\mathbb{R}^{N-1}, ~~h\in H^1(\mathbb{R}^{N-1}).
\end{align}
Reader can refer to Proposition 4.5 in \cite{machiodi} for more details.
Problem \eqref{eigenvalue} possesses a unique positive eigenvalue $\lambda_0$ which is simple and the corresponding eigenfunction $\mathcal Z$ is radial and exponential decreasing.

 Consider  the eigenvalue problem
\begin{align} \label{linearization eigenvalue problem}
\begin{cases}
\Delta \phi  - \phi + W^2(\mathrm{a}\phi + \mathrm{b}\psi)= \lambda \phi,   \\[3mm]
\Delta \psi- \psi  + W^2(\mathrm{b}\phi + \mathrm{c}\psi)=  \lambda \psi
\end{cases}
~~\text{in}~\mathbb{R}^{N-1}.
\end{align}
\begin{lemma}  \label{lemma on eigenvalue}
When $\beta \in(\max\{\mu_1,\mu_2\},\infty)$, the eigenvalue problem \eqref{linearization eigenvalue problem} possesses a unique positive eigenvalue $\lambda_0$. When $\beta\in(0,\min\{\mu_1,\mu_2\})$, problem \eqref{linearization eigenvalue problem} has two positive eigenvalues $\lambda_0$ and $\hat\lambda_0$, with $\lambda_0>\hat\lambda_0$.
Moreover, the associated eigenfunction for $\lambda_0$ is
\[
l\left(\frac{\mathrm b}{3-\mathrm a}\mathcal Z,\mathcal Z\right)
\]
and, in the case $0<\beta<\min\{\mu_1,\mu_2\}$, the associated eigenfunction for $\hat\lambda_0$ is
\[
l\left(\frac{\mathrm a-3}{\mathrm b}\hat{\mathcal Z},\hat{\mathcal Z}\right),
\qquad l\in\mathbb R\setminus\{0\}.
\]
Here $\mathcal Z$ is the positive eigenfunction of \eqref{eigenvalue}, and $\hat{\mathcal Z}$ is the positive eigenfunction corresponding to $\hat\lambda_0$ of  eigenvalue problem \eqref{reduced new problem-1}.
\end{lemma}

\begin{proof}
	Let
	\[
	A_\beta=\begin{pmatrix}
		\mathrm a & \mathrm b\\
		\mathrm b & \mathrm c
	\end{pmatrix}.
	\]
	Using the explicit expressions of $\mathrm a,\mathrm b,\mathrm c$, one verifies that
	\[
	\det(A_\beta-3I)=0,\qquad \operatorname{tr}A_\beta=\mathrm a+\mathrm c.
	\]
	Hence the two eigenvalues of $A_\beta$ are
	\[
	3,\qquad \chi:=\mathrm a+\mathrm c-3.
	\]
	An eigenvector corresponding to $3$ is
	\[
	\mathbf{q}_3 = \left(\frac{\mathrm b}{3-\mathrm a},1\right)^T,
	\]
	and an eigenvector corresponding to $\chi$ is
	\[
	\mathbf{q}_\chi = \left(\frac{\mathrm a-3}{\mathrm b},1\right)^T,
	\]
	provided $\mathrm b\ne0$.
	
	Therefore \eqref{linearization eigenvalue problem} splits into two scalar eigenvalue problems. In fact,
	since $q_3$ and $q_\chi$ are linearly independent, any eigenfunction
	\[
	\Phi=(\phi,\psi)^T
	\]
	of \eqref{linearization eigenvalue problem} can be written uniquely as
	\[
	\Phi=h_1 \mathbf{q}_3+h_2 \mathbf{q}_\chi .
	\]
	Substituting this expression into
	\[
	(\Delta-1)\Phi+W^2A_\beta\Phi=\lambda\Phi,
	\]
	we obtain
	\[
	\begin{aligned}
		(\Delta h_1-h_1)\mathbf{q}_3+(\Delta h_2-h_2)\mathbf{q}_\chi
		+W^2\bigl(3h_1\mathbf{q}_3+\chi h_2\mathbf{q}_\chi\bigr)
		=\lambda h_1\mathbf{q}_3+\lambda h_2\mathbf{q}_\chi .
	\end{aligned}
	\]
	Comparing the coefficients of the two linearly independent vectors
	$\mathbf{q}_3$ and $\mathbf{q}_\chi$, we get
	\[
	\Delta h_1-h_1+3W^2h_1=\lambda h_1,
	\]
	and
	\[
	\Delta h_2-h_2+\chi W^2h_2=\lambda h_2.
	\]
	The branch corresponding to the eigenvalue $3$ is exactly
	\[
	\Delta h-h+3W^2h=\lambda h,
	\]
	which has a unique positive eigenvalue $\lambda_0$ with positive radial eigenfunction $\mathcal Z$. Reader can refer to Proposition 4.5 in \cite{machiodi} for more details. This gives the eigenfunction
	\[
	l\left(\frac{\mathrm b}{3-\mathrm a}\mathcal Z,\mathcal Z\right), l\neq 0.
	\]
	
	The second branch is
	\[
	\Delta h-h+\chi W^2h=\lambda h,
	\qquad \chi=\mathrm a+\mathrm c-3.
	\]
	Equivalently,
	\[
	-\Delta h+h-\chi W^2h=-\lambda h.
	\]
	Set
	\[
	L_\chi=-\Delta+1-\chi W^2 .
	\]
	Then the second branch is precisely
	\[
	L_\chi h=-\lambda h.
	\]
	Hence a positive eigenvalue $\lambda>0$ of the original scalar eigenvalue problem is equivalent to a negative eigenvalue $-\lambda<0$ of $L_\chi$.
	
	To count the negative eigenvalues of $L_\chi$, consider the weighted eigenvalue problem
	\[
	-\Delta \Phi+\Phi=\tilde\lambda W^2\Phi,
	\]
	or equivalently
	\[
	-\Delta\Phi+\Phi-\tilde\lambda W^2\Phi=0.
	\]
	Its first threshold is $\tilde\lambda_0=1$, with positive radial eigenfunction $W$, because
	\[
	-\Delta W+W=W^3=W^2W.
	\]
	The next threshold after $1$ is $\tilde\lambda=3$, corresponding to the translation modes $\partial_{x_j}W$, $j=1,\ldots,N-1$, since differentiating the equation of $W$ gives
	\[
	-\Delta W_{x_j}+W_{x_j}=3W^2W_{x_j}.
	\]
	By the variational characterization
	\[
	\tilde\lambda_k
	=\inf_{\dim E=k+1}\ \sup_{\Phi\in E\setminus\{0\}}
	\frac{\int_{\mathbb R^{N-1}}\left(|\nabla\Phi|^2+\Phi^2\right)}
	{\int_{\mathbb R^{N-1}}W^2\Phi^2},
	\]
	and the Min--Max principle applied to the quadratic form
	\[
	Q_\chi(\Phi)
	=\int_{\mathbb R^{N-1}}\left(|\nabla\Phi|^2+\Phi^2\right)
	-\chi\int_{\mathbb R^{N-1}}W^2\Phi^2,
	\]
	the number of negative eigenvalues of $L_\chi$ is exactly the number of weighted thresholds $\tilde\lambda_k$ satisfying $\tilde\lambda_k<\chi$, counted with multiplicity. Therefore, if $\chi<1$, $L_\chi$ has no negative eigenvalue and the second branch has no positive $\lambda$. If $1<\chi<3$, only the first threshold $\tilde\lambda_0=1$ lies below $\chi$, so $L_\chi$ has exactly one negative eigenvalue; equivalently, the second branch has exactly one positive eigenvalue, denoted by $\hat\lambda_0$.
	
	It remains to determine the range of $\chi$. We have
	\[
	\chi-1=\mathrm a+\mathrm c-4
	=2\frac{(\beta-\mu_1)(\beta-\mu_2)}{\mu_1\mu_2-\beta^2},
	\]
	and
	\[
	\chi-3=\mathrm a+\mathrm c-6
	=2\beta\,\frac{-\mu_1-\mu_2+2\beta}{\mu_1\mu_2-\beta^2}.
	\]
	Thus
	\[
		\chi>3
		\quad\text{if}\quad
		-\sqrt{\mu_1\mu_2}<\beta<0,
	\]
	\[
		\chi<1
		\quad\text{if}\quad
		\beta\in(\max\{\mu_1,\mu_2\},\infty),
	\]
	and
	\[
	1<\chi<3
	\quad\text{if}\quad
	0<\beta<\min\{\mu_1,\mu_2\}.
	\]
	
		Consequently, when $\beta\in(\max\{\mu_1,\mu_2\},\infty)$ only the $3$-branch contributes a positive eigenvalue, namely $\lambda_0$. When $0<\beta<\min\{\mu_1,\mu_2\}$, the $\chi$-branch contributes one additional positive eigenvalue $\hat\lambda_0$, with eigenfunction
	\[
	l\left(\frac{\mathrm a-3}{\mathrm b}\hat{\mathcal Z},\hat{\mathcal Z}\right), l\neq 0.
	\]
\end{proof}
\begin{remark}
	For $-\sqrt{\mu_1\mu_2}<\beta<0$ one has $\chi>3$. Hence the $\chi$-branch is not covered by the one-positive-eigenvalue or two-positive-eigenvalue conclusion above and requires a separate spectral discussion.
\end{remark}

Consider the eigenvalue problem
   \begin{align}    \label{reduced new problem-1}
\Delta \psi  - \psi +  \chi W^2\psi = \lambda \psi, \qquad \text{in } \mathbb{R}^{N-1}.
 \end{align}

\begin{lemma}\label{lem:second-branch-eigenvalue}
Assume that $0<\beta<\min\{\mu_1,\mu_2\}$. Then problem \eqref{reduced new problem-1} has exactly one positive eigenvalue, denoted by $\hat\lambda_0$. Moreover,
\[
0<\hat\lambda_0<\lambda_0,
\]
and the associated eigenfunction $\hat{\mathcal Z}$ may be chosen positive, radial and exponentially decaying. We normalize it by
\[
\int_{\mathbb R^{N-1}}\hat{\mathcal Z}^2\,dy=1.
\]
\end{lemma}
\begin{proof}
Let
\[
\chi=\mathrm a+\mathrm c-3.
\]
By the computation in Lemma \ref{lemma on eigenvalue}, if
\[
0<\beta<\min\{\mu_1,\mu_2\},
\]
then
\[
1<\chi<3.
\]
Therefore \eqref{reduced new problem-1} has exactly one positive eigenvalue, denoted by $\hat\lambda_0$.

The corresponding eigenfunction can be chosen positive by
the simplicity of the principal eigenvalue and the maximum
principle \cite{Gilbarg}. Since \(W\) is radial, the principal
eigenfunction is also radial. Elliptic regularity and comparison
with exponentially decaying barriers give exponential decay
at infinity; see \cite{Gilbarg} for the elliptic estimates
and comparison principle.

Finally, since $\chi<3$, the quadratic forms satisfy
\[
Q_\chi(\Phi)=Q_3(\Phi)+(3-\chi)\int_{\mathbb R^{N-1}}W^2\Phi^2>Q_3(\Phi)
\]
for every nonzero relevant eigenfunction $\Phi$. Thus, by the Rayleigh quotient and Min--Max characterization, the unique negative eigenvalue of $L_\chi$ is strictly larger than the unique negative eigenvalue of $L_3$. Since these two negative eigenvalues are $-\hat\lambda_0$ and $-\lambda_0$, respectively, we obtain
\[
0<\hat\lambda_0<\lambda_0.
\]
\end{proof}

 \end{appendix}


\newpage
\begin{thebibliography}{99}
	

%

\bibitem{AMNconjecture1}
A. Ambrosetti, A. Malchiodi and W.-M. Ni,
\emph{Singularly perturbed elliptic equations with symmetry: existence of solutions concentrating on spheres I},
Comm. Math. Phys.
235 (2003), no. 3, 427-466.




\bibitem{AMNconjecture2}
A. Ambrosetti, A. Malchiodi and W.-M. Ni,
\emph{Singularly perturbed elliptic equations with symmetry: existence of solutions concentrating on spheres II},
Indiana Univ. Math. J.
53 (2004), no. 2, 297-329.


\bibitem{Ambrosetti}
A. Ambrosetti, M. Badiale and S. Cingolani,
\emph{Semiclassical states of nonlinear Schr\"odinger equations},
Arch. Rat. Mech. Anal.
{140} (1997), 285-300.


\bibitem{AmbMalSecc2001}
A. Ambrosetti, A. Malchiodi and S. Secchi,
\emph{Multiplicity results for some nonlinear Schr\"odinger equations with potentials},
Arch. Rat. Mech. Anal.
159 (2001), 253-271.


\bibitem{Bao}
W. Bao and Y. Cai,
\emph{Mathematical theory and numerical methods for Bose-Einstein condensation},
Kinetic and Related Models
{6} (2013), 1-135.

%

\bibitem{BP}
T. Bartsch and S. Peng,
\emph{Semiclassical symmetric Schr\"odinger equations: existence of solutions concentrating simultaneously on several spheres},
Z. Angew. Math. Phys.
58 (2007), 778--804.

\bibitem{BP1}
T. Bartsch and S. Peng,
\emph{Existence of solutions concentrating on higher dimensional subsets for singularly perturbed elliptic equations I},
Indiana Univ. Math. J.
57 (2008), 1599--1632.

\bibitem{BP2}
T. Bartsch and S. Peng,
\emph{Solutions concentrating on higher dimensional subsets for singularly perturbed elliptic equations II},
J. Differential Equations
248 (2010), 2746--2767.



\bibitem{bartsch2013}
T. Bartsch and S. de Valeriola,
Normalized solutions of nonlinear Schrödinger equations,
\emph{Arch. Math. (Basel)} \textbf{100} (1) (2013), 75--83.

\bibitem{bartsch2018}
T. Bartsch and L. Jeanjean,
Normalized solutions for nonlinear Schrödinger systems,
\emph{Proc. R. Soc. Edinb. A} \textbf{148} (2) (2018), 225--244.

\bibitem{bartsch2016}
T. Bartsch, L. Jeanjean, and N. Soave,
Normalized solutions for a system of coupled cubic Schrödinger equations on \(\mathbb{R}^3\),
\emph{J. Math. Pures Appl.} (9) \textbf{106} (4) (2016), 583--614.



\bibitem{bartsch2017}
T. Bartsch and N. Soave,
A natural constraint approach to normalized solutions of nonlinear Schrödinger equations and systems,
\emph{J. Funct. Anal.} \textbf{272} (12) (2017), 4998--5037.

\bibitem{bartsch2019}
T. Bartsch and N. Soave,
Multiple normalized solutions for a competing system of Schrödinger equations,
\emph{Calc. Var. Partial Differ. Equ.} \textbf{58} (1) (2019), Art. 22, 24.






\bibitem{Bloch}
I. Bloch, J. Dalibard and W. Zwerger,
\emph{Many-body physics with ultracold gases},
Rev. Mod. Phys.
{80} (2008), 885.


\bibitem{CPY2019}
D. Cao, S. Peng and S. Yan,
\emph{Singularly perturbed methods for nonlinear elliptic problems},
Cambridge Studies in Advanced Mathematics, 191.
Cambridge University Press, Cambridge, 2021.

\bibitem{ChenZou2013}
Z. Chen and W. Zou,
\emph{An optimal constant for the existence of least energy solutions
	of a coupled Schr\"odinger system},
Calc. Var. Partial Differential Equations \textbf{48} (2013),
nos.~3--4, 695--711.




\bibitem{DY10}
E. Dancer and S. Yan,
\emph{A new type of concentration solutions for a singularly perturbed elliptic problem},
Trans. Amer. Math. Soc.
359 (2007), 1765-1790.



\bibitem{delPFelmer1996}
M. del Pino and P. Felmer,
\emph{Local mountain passes for semilinear elliptic problems in unbounded domains},
Calc. Var. Partial Differential Equations
4 (1996), no. 2, 121-137.




\bibitem{delPFelmer1997}
M. del Pino and P. Felmer,
\emph{Semi-classical states for nonlinear Schr\"odinger equations},
J. Funct. Anal.
149 (1997), no. 1, 245-265.




\bibitem{delPKowWei0} 
M. del Pino, M. Kowalczyk and J. Wei,
\emph{Resonance and interior layers in an inhomogeneous phase transition model},
SIAM J. Math. Anal. 38 (2006/07), no. 5, 1542-1564.



\bibitem{delPKowWei1} 
M. del Pino, M. Kowalczyk and J. Wei,
\emph{Concentration on curves for nonlinear Schr\"odinger equations},
Comm. Pure Appl. Math. {60} (2007), no. 1, 113-146.



\bibitem{delPKowWeiYang}
M. del Pino, M. Kowalczyk and J. Wei, J. Yang,
\emph{Interface foliation near minimal submanifolds in Riemannian manifolds with positive Ricci curvature},
Geom. Funct. Anal. 20 (2010), no. 4, 918-957.


\bibitem{delPinoLiuMussoWeiYangGL}
M. del Pino, Y. Liu, M. Musso, J. Wei and W. Yang,
\emph{Nondegeneracy and Morse index of Ginzburg--Landau vortices},
preprint, 2026.
{arXiv:2608.04976}.

\bibitem{docarmo}
M. P. do Carmo, Differential geometry of curves and surfaces,
Translated from the Portuguese. Prentice-Hall, Inc., Englewood Cliffs, N.J., 1976. viii+503 pp.

  \bibitem{DWY}
 L. Duan, S. Wei and J. Yang,
 Solutions with one dimensional concentration for a two dimensional Gross-Pitaevskii model with general potential, arXiv:2602.20554.

%












\bibitem{FloerWein1986}
 A. Floer and A. Weinstein,
 \emph{Nonspreading wave packets for the cubic Schr\"odinger equation with a bounded potential},
 J. Funct. Anal.
 69 (1986), no. 3, 397-408.

\bibitem{Gilbarg}
D. Gilbarg and N. Trudinger,
\emph{Elliptic partial differential equations of second order}, Second edition. Springer-Verlag, Berlin, 1983.






\bibitem{Gross}
E. Gross,
\emph{Structure of a quantized vortex in boson systems},
Nuovo Cimento
20 (1961), 454-466.



\bibitem {Guoqidong1}
 Q. Guo, R. He, B. Li and S. Yan,
Normalized solutions for nonlinear Schr\"odinger equations involving mass subcritical and supercritical exponents.
 J. Differential Equations 413 (2024), 462-496.

\bibitem {Guoqing-chunhua}
Q. Guo, P. Luo, C. Wang and J. Yang,
\emph{Existence and local uniqueness of normalized peak solutions
for a Schr\"odinger--Newton system},
Ann. Sc. Norm. Super. Pisa Cl. Sci. (5) \textbf{24} (2023),
no.~2, 879--925.


\bibitem {Zhouyang}
Q. Guo, S. Tian and Y. Zhou,
\emph{Curve-like concentration for Bose-Einstein condensates},
Calc. Var. Partial Differential Equations
61 (2022), no. 2, Paper No. 63, 20 pp.

\bibitem{GuoYang}
Y. Guo and J. Yang,
\emph{Concentration on surfaces for a singularly perturbed Neumann problem in three-dimensional domains},
J. Differential Equations 255 (2013), no. 8, 2220-2266.


\bibitem{Guo JMPA}
Y. Guo,
\emph{ The nonexistence of vortices for rotating Bose-Einstein condensates in non-radially symmetric traps},
 J. Math. Pures Appl. (9) 170 (2023), 1-32.


\bibitem{Guo-luo-peng}
Y. Guo, Y. Luo and S. Peng,
\emph{Local uniqueness of ground states for rotating Bose-Einstein condensates with attractive interactions},
 Calc. Var. Partial Differential Equations 60 (2021), no. 6, Paper No. 237, 27 pp.

\bibitem{GS}
Y. Guo and R. Seiringer,
\emph{On the mass concentration for Bose-Einstein condensates with attractive interactions},
Lett. Math. Phys.
104 (2014), 141-156.




\bibitem{Guo}
Y. Guo, Z. Wang, X. Zeng and H. Zhou,
\emph{Properties of ground states of attractive Gross-Pitaevskii equations with multi-well potentials},
Nonlinearity
31 (2018), 957-979.


\bibitem{Guo1}
Y. Guo, X. Zeng and H. Zhou,
\emph{Energy estimates and symmetry breaking in attractive Bose-Einstein condensates with ring-shaped potentials},
Ann. Inst. H. Poincar\'e Anal. Non Lin\'eaire
33 (2016), 809-828.


\bibitem{HeWang2016}
Q. He and C. Wang,
\emph{Nodal vector solutions with clustered peaks for nonlinear
	elliptic equations in \(\mathbb R^3\)},
Proc. Roy. Soc. Edinburgh Sect. A \textbf{146} (2016), no. 5, 947--982.


\bibitem{HuangPistoiaTroestlerWang}
X. Huang, A. Pistoia, C. Troestler and C. Wang,
\emph{Normalized vector solutions of nonlinear Schr\"odinger systems},
Discrete Contin. Dyn. Syst. \textbf{53} (2026), 188--209.


\bibitem{KG}
G. Karali and C. Sourdis,
\emph{The ground state of a Gross-Pitaevskii energy with general potential in the Thomas-Fermi limit},
Arch. Ration. Mech. Anal.
217 (2015), no. 2, 439-523.

\bibitem{Kwong1989}
M. K. Kwong,
\emph{Uniqueness of positive solutions of
\(\Delta u-u+u^p=0\) in \(\mathbb R^n\)},
Arch. Rational Mech. Anal. \textbf{105} (1989), no.~3, 243--266.


\bibitem{LevitanSargsjan}
B. M. Levitan and I. S. Sargsjan,
Sturm-Liouville and Dirac operators. Mathematics and Its Applications
(Soviet Series), 59. Kluwer Academic Publishers Group, Dordrecht, 1991.

\bibitem{LPY2007}
G. Li, S. Peng, S. Yan,
A new type of solutions for a singularly perturbed elliptic Neumann problem.
Rev. Mat. Iberoam. \textbf{23} (2007), 1039--1066.

\bibitem{LiuLiuWang2015}
J. Liu, X. Liu, and Z.-Q. Wang,
\emph{Multiple mixed states of nodal solutions for nonlinear Schr\"odinger systems},
Calc. Var. Partial Differential Equations
\textbf{52} (2015), 565--586.

\bibitem{LiuPeng2017}
W. Liu and Y. Peng,
\emph{Spike vector solutions for nonlinear Schr\"odinger systems with magnetic fields},
Appl. Anal. \textbf{96} (2017), no.~7, 1077--1106.

\bibitem{LiuWang2010}
Z. Liu and Z.-Q. Wang,
\emph{Ground states and bound states of a nonlinear Schr\"odinger system},
Adv. Nonlinear Stud. \textbf{10} (2010), 175--193.



\bibitem{Lieb2}
E. Lieb, R. Seiringer and J. Yngvason,
\emph{A rigorous derivation of the Gross-Pitaevskii energy functional for a two-dimensional Bose gas},
Commun. Math. Phys.
224 (2001), 17-31.



\bibitem{LinNiTak1988}
C.-S. Lin, W.-M. Ni and I. Takagi,
\emph{Large amplitude stationary solutions to a chemotaxis system},
J. Differential Equations
72 (1988), no. 1, 1-27.

\bibitem{LinWei2005}
T.-C. Lin and J. Wei,
\emph{Ground state of $N$ coupled nonlinear Schr\"odinger equations
	in $\mathbb R^n$, $n\leq3$},
Comm. Math. Phys. \textbf{255} (2005), no.~3, 629--653;
Erratum, Comm. Math. Phys. \textbf{277} (2008), 573--576.

\bibitem{LiuWang2008}
Z. Liu and Z.-Q. Wang,
\emph{Multiple bound states of nonlinear Schr\"odinger systems},
Comm. Math. Phys. \textbf{282} (2008), no.~3, 721--731.

\bibitem{LongWang2015}
W. Long and Q. Wang,
\emph{Segregated and synchronized vector solutions to linearly coupled systems of Schr\"odinger equations},
J. Math. Phys. \textbf{56} (2015), no.~9, 091507.

\bibitem{Luo}
P. Luo, S. Peng, J. Wei and S. Yan,
\emph{Excited states of Bose-Einstein condensates with degenerate attractive interactions},
Calc. Var. Partial Differential Equations
60, 155 (2021).





\bibitem{machiodi}
 F. Mahmoudi, A. Malchiodi and M. Montenegro,
\emph{Solutions to the nonlinear Schr\"{o}dinger equation carrying momentum along a curve},
Comm. Pure Appl. Math.
62 (2009), no. 9, 1155-1264.

\bibitem{MahmoudiSubiabreYao2015}
F. Mahmoudi, F. Subiabre S\'anchez and W. Yao,
\emph{On the Ambrosetti--Malchiodi--Ni conjecture for general submanifolds},
J. Differential Equations \textbf{258} (2015), no. 2, 243--280.

\bibitem{Malchodi1}
A. Malchiodi and M. Montenegro,
\emph{Boundary concentration phenomena for a singularly perturbed elliptic problem},
Comm. Pure Appl. Math.
55 (2002), no. 12, 1507-1568.

\bibitem{Mandel2015}
R. Mandel,
\emph{Minimal energy solutions for cooperative nonlinear Schr\"odinger systems},
NoDEA Nonlinear Differential Equations Appl.
\textbf{22} (2015), 239--262.

\bibitem{Oh1990}
Y.-G. Oh,
\emph{On positive multi-lump bound states of nonlinear Schr\"odinger equations under multiple well potential},
Comm. Math. Phys. \textbf{131} (1990), 223--253.



\bibitem{Pistoia}
B. Pellacci, A. Pistoia, G. Vaira and G. Verzini,
\emph{Normalized concentrating solutions to nonlinear elliptic problems},
 J. Differential Equations 275 (2021), 882-919.


\bibitem{PengWangWang2019}
S. Peng, Q. Wang, and Z.-Q. Wang,
\emph{On coupled nonlinear Schr\"odinger systems with mixed couplings},
Trans. Amer. Math. Soc. \textbf{371} (2019), 7559--7583.

\bibitem{PengWang2013}
S. Peng and Z. Q. Wang,
\emph{Segregated and Synchronized Vector Solutions for Nonlinear Schrödinger Systems},
Arch Rational Mech Anal 208 (2013), 305--339.

\bibitem{Pethick-Smith}
C. Pethick and H. Smith,
\emph{Bose-Einstein Condensation in Dilute Gases},
 Cambridge University Press, Cambridge, UK, 2002.


\bibitem{Pitaevskii}
L. Pitaevskii,
\emph{Vortex lines in an imperfect Bose gas},
Sov. Phys. JETP
13 (1961), 451-454.

\bibitem{Rabinowitz1992}
P. H. Rabinowitz,
\emph{On a class of nonlinear Schr\"odinger equations},
Z. Angew. Math. Phys. \textbf{43} (1992), 270--291.

\bibitem{WangWeiYang}
L. Wang, J. Wei and J. Yang,
\emph{On Ambrosetti-Malchiodi-Ni conjecture for general hypersurfaces},
Comm. Partial Differential Equations
36 (2011), no. 12, 2117-2161.

\bibitem{WangYangZheng2019}
L. Wang, M. Yang, and Y. Zheng,
\emph{Infinitely many segregated solutions for coupled nonlinear
	Schr\"odinger systems},
Discrete Contin. Dyn. Syst. \textbf{39} (2019), no.~10, 6069--6102.

\bibitem{Wangzhao}
L. Wang and C. Zhao,
\emph{Concentration on curves for a nonlinear Schr\"{o}dinger problem with electromagnetic potential},
J. Differential Equations
266 (2019), no. 8, 4800-4834.

\bibitem{Wang1993}
X. Wang,
\emph{On concentration of positive bound states of nonlinear Schr\"odinger equations},
Comm. Math. Phys. \textbf{153} (1993), 229--244.

\bibitem{WeiYang}
J. Wei and J. Yang,
\emph{Concentration on lines for a singularly perturbed Neumann problem in two-dimensional domains},
Indiana Univ. Math. J. 56 (2007), no. 6, 3025-3073.


  \bibitem{weinstein1983}
M.I. Weinstein,
Nonlinear Schr\"odinger equations and sharp interpolation estimates,
\emph{Commun. Math. Phys.} \textbf{87} (4) (1982/1983), 567--576.



\bibitem{Wei-xu-yang}
S. Wei, B. Xu and J. Yang,
\emph{On Ambrosetti-Malchiodi-Ni conjecture on two-dimensional smooth bounded domains},
Calc. Var. Partial Differential Equations
57 (2018), no. 3, Paper No. 87, 45 pp.

\bibitem{SWei-Yang}
S. Wei and J. Yang,
\emph{On Ambrosetti-Malchiodi-Ni conjecture on two-dimensional smooth bounded domains: clustering concentration layers},
J. Funct. Anal.
281 (2021), no. 10, Paper No. 109220, 102 pp.






\end{thebibliography}
\end{document}